\documentclass[11pt]{amsart}

\usepackage{amsmath,amssymb,amsthm}
\usepackage{mathrsfs}
\numberwithin{equation}{section}

\theoremstyle{plain}
\newtheorem{theorem}{Theorem}[section]
\newtheorem{proposition}[theorem]{Proposition}
\newtheorem{lemma}[theorem]{Lemma}
\newtheorem{corollary}[theorem]{Corollary}
\newtheorem*{theoremA}{Theorem A}
\newtheorem*{theoremB}{Theorem B}
\newtheorem*{theoremC}{Theorem C}

\theoremstyle{definition}

\newtheorem{remark}[theorem]{Remark}

\DeclareMathOperator{\Ext}{Ext}
\DeclareMathOperator{\Hom}{Hom}
\DeclareMathOperator{\End}{End}

\DeclareMathOperator{\im}{im}
\DeclareMathOperator{\coker}{coker}
\DeclareMathOperator{\Spec}{Spec}
\DeclareMathOperator{\SL}{SL}
\DeclareMathOperator{\GL}{GL}
\DeclareMathOperator{\PGL}{PGL}
\DeclareMathOperator{\Sp}{Sp}
\DeclareMathOperator{\Ad}{Ad}
\DeclareMathOperator{\ad}{ad}
\DeclareMathOperator{\Pic}{Pic}
\DeclareMathOperator{\Br}{Br}
\DeclareMathOperator{\Pf}{Pf}
\DeclareMathOperator{\Frac}{Frac}
\DeclareMathOperator{\GKdim}{GKdim}
\DeclareMathOperator{\Mat}{Mat}
\DeclareMathOperator{\per}{per}
\DeclareMathOperator{\ind}{ind}
\DeclareMathOperator{\rk}{rk}
\DeclareMathOperator{\codim}{codim}
\DeclareMathOperator{\Supp}{Supp}
\DeclareMathOperator{\Tor}{Tor}
\DeclareMathOperator{\Tors}{Tors}
\DeclareMathOperator{\Ass}{Ass}
\DeclareMathOperator{\depth}{depth}
\DeclareMathOperator{\pd}{pd}
\DeclareMathOperator{\gldim}{gldim}
\DeclareMathOperator{\htid}{ht}

\DeclareMathOperator{\Span}{Span}
\DeclareMathOperator{\Rep}{Rep}
\DeclareMathOperator{\Res}{Res}
\DeclareMathOperator{\CT}{CT}
\DeclareMathOperator{\Tilt}{Tilt}

\newcommand{\cO}{\mathcal{O}}
\newcommand{\cE}{\mathcal{E}}

\newcommand{\cI}{\mathcal{I}}
\newcommand{\cM}{\mathcal{M}}
\newcommand{\cD}{\mathcal{D}}
\newcommand{\cA}{\mathcal{A}}
\newcommand{\cB}{\mathcal{B}}
\newcommand{\cP}{\mathcal{P}}
\newcommand{\cQ}{\mathcal{Q}}
\newcommand{\cS}{\mathcal{S}}
\newcommand{\cT}{\mathcal{T}}
\newcommand{\cX}{\mathcal{X}}
\newcommand{\dd}{\mathrm{d}}
\newcommand{\degPI}{\operatorname{deg}_{\mathrm{PI}}}

\newcommand{\Fr}{\mathrm{Fr}}

\usepackage[colorlinks=true,linkcolor=blue,citecolor=blue,urlcolor=blue,
pdftitle={Division algebras for quantized character varieties and higher-rank skein unicity on closed surfaces},
pdfauthor={Jun Peng}]{hyperref}

\begin{document}

\title[Division algebras and higher-rank skein unicity on closed surfaces]{Division algebras for quantized character varieties and higher-rank skein unicity on closed surfaces}
\author{Jun Peng}

\begin{abstract}
For every closed, connected, oriented surface of genus $g \ge 2$ and every nontrivial connected, simply connected, semisimple complex algebraic group $G$, we prove that the quantized character variety is a two-sided Ore domain at generic parameters, and a Noetherian domain at roots of unity of order $N \ge 3$ coprime to a genus-independent integer, whose generic localization is a central division algebra of Brauer period $N$ and Schur index $N^{(g - 1)\dim G}$. As applications to closed-surface skein algebras, we prove the two-sided Ore domain property for generic $\mathrm{SL}_n$ for all $n \ge 2$ and for the $\mathrm{SL}_3$, $\mathrm{Sp}_4$, and $G_2$ spider algebras over their defining characteristic-zero rings, resolving the generic-parameter characteristic-zero case of the Frohman--Sikora Ore Domain Conjecture. We also establish the closed-surface $\mathrm{SL}_n$ Unicity Theorem at roots of unity of odd order $N > n$ coprime to $2n$.
\end{abstract}

\keywords{Skein algebra, quantized character variety, Unicity Theorem, Ore domain, Azumaya algebra, Brauer group, period--index problem, quantum Hamiltonian reduction}
\subjclass[2020]{57K31, 16H05, 17B37, 14D20, 16S38, 53D30}
\maketitle

\makeatletter\renewcommand{\tocsection}[3]{\indentlabel{\@ifnotempty{#2}{\hb@xt@2em{#2.\hfil}\quad}}#3}\makeatother
\setcounter{tocdepth}{1}
\tableofcontents

\section{Introduction}\label{sec:intro}

Since the foundational works of Przytycki \cite{Prz91}, Turaev \cite{Tur91}, and Przytycki--Sikora \cite{PS00}, the Kauffman bracket skein algebra of an oriented surface has been understood as a canonical deformation quantization of its $\SL_2$-character variety equipped with the Atiyah--Bott--Goldman Poisson structure \cite{AB83,Gol84,Gol86}. At generic quantum parameters, Bonahon--Wong \cite{BW11} embedded triangulable punctured-surface Kauffman bracket skein algebras into quantum tori, and Przytycki--Sikora \cite{PS19} proved for all connected finite-type oriented surfaces that the Kauffman bracket skein algebra has no zero divisors, is Noetherian, and satisfies the two-sided Ore condition. At roots of unity, Bonahon--Wong \cite{BW16} constructed the Chebyshev--Frobenius central homomorphism, Frohman--Kania-Bartoszy\'nska--L\^e \cite{FKL19} proved on connected finite-type oriented surfaces that the root-of-unity skein algebra is finite over its center and Azumaya over a dense open locus, and Ganev--Jordan--Safronov \cite[Thm.~1.2]{GJS25} proved on closed connected oriented surfaces at odd orders at least $3$ that the Azumaya locus contains the smooth locus of the character variety.

For higher-rank groups, spider web categories were introduced by Kuperberg \cite{Kup96} for the rank-two simple groups $\SL_3$, $\Sp_4$, and $G_2$ and extended to surface web skein algebras in \cite{Sik05,SW07,BBH25}, while surface $\SL_n$-skein algebras for all $n \ge 2$ were developed via Sikora's $n$-valent ribbon graph skein theory \cite{Sik05}, the Cautis--Kamnitzer--Morrison spider categories \cite{CKM14}, and L\^e--Sikora's stated $\SL_n$-skein modules \cite{LS24}; on closed surfaces where boundary relations are absent, over integral domains in which $[n]_q!$ and the defining fractional powers of $q$ are invertible, these $\SL_n$-skein presentations yield isomorphic algebras by \cite[\S 2.1, Thm.~7.2, Cor.~7.2]{Pou25} once the $(-1)^{n - 1}$ framing convention is matched for even $n$ via a spin structure as in Section~\ref{subsec:unicity-proof}, compare \cite[Thm.~1]{Bar99} for $n = 2$. On triangulable punctured or punctured-bordered surfaces, ideal triangulations exist and quantum trace homomorphisms map $\SL_n$-skein algebras into explicit Fock--Goncharov quantum tori \cite{FG06,BW11,LY23}; these homomorphisms embed punctured-surface skein algebras for $n \le 3$ and stated skein algebras of essentially bordered surfaces without interior punctures for all $n \ge 2$ \cite{BW11,LY23}, yielding the corresponding domain properties and the punctured-surface unicity theorems for $n = 2, 3$ at roots of unity \cite{FKL19,KW24}.

On a closed, connected, oriented surface $\Sigma_g$ of genus $g \ge 2$, there is no ideal triangulation and hence no quantum trace into a quantum torus: capping off the last puncture replaces a braided tensor product of single-handle algebras by a noncommutative quantum Hamiltonian reduction along the identity fiber of the $g$-fold commutator morphism, together with topological handle-slide relations across the capped disk. Both the absence of zero divisors and the root-of-unity Unicity Theorem have therefore remained open on closed surfaces of genus $g \ge 2$ in all ranks above one \cite{FS22,KW24,SW26}; in particular, Frohman and Sikora \cite[Conj.~22]{FS22} conjectured that reduced $\SL_3$-web skein algebras of surfaces are Ore domains, while Kim and Wang \cite[Rem.~5.28, Conj.~7.18]{KW24} highlighted the closed-surface domain obstacle to the $\SL_3$ Unicity Theorem and conjectured the closed-surface center-rank formula. In this paper we establish for all genera $g \ge 2$ the closed-surface $\SL_n$ Ore domain property at generic rational parameters and the closed-surface $\SL_n$ Unicity Theorem at odd root-of-unity orders $N > n$ coprime to $2n$ for all $n \ge 2$, together with the Ore domain property for the $\SL_3$, $\Sp_4$, and $G_2$ spider algebras over their defining characteristic-zero Laurent rings, as consequences of a general theorem on quantized character varieties of closed surfaces for arbitrary nontrivial connected, simply connected, semisimple complex algebraic groups.

\subsection{Main results}\label{subsec:main-results}

Throughout the remainder of this introduction, let $\Sigma_g$ be a closed, connected, oriented surface of genus $g \ge 2$. For any nontrivial connected, simply connected, semisimple complex algebraic group $G$ with weight lattice $P$, root lattice $Q$, weight-to-root lattice index $d_{\mathrm{wt}} = [P : Q]$, and an indeterminate $\hat{q}$, we relate the quantum parameter $q$ to $\hat{q}$ by
\[
q = \hat{q}^{2 d_{\mathrm{wt}}}, \qquad
[m]_q = \frac{q^m - q^{-m}}{q - q^{-1}}.
\]

For $G = \SL_n$ with $n \ge 2$, we have $d_{\mathrm{wt}} = n$, $q = \hat{q}^{2n}$, and $q^{1/n} = \hat{q}^2$. Transporting the $(-1)^{n - 1}$-twisted skein-algebra isomorphism of \cite[\S\S 3.1--3.2, Thm.~7.2, Cor.~7.2]{Pou25} across the parameter-independent spin-structure unit-tangent cycle sign map of Section~\ref{subsec:unicity-proof} when $n$ is even, whose spin-structure dependence cancels between the two untwisted sides, canonically identifies the untwisted interior closed-surface $\SL_n$-skein presentations of \cite{Sik05} and \cite{CKM14} over $\mathbb{Z}\bigl[q^{\pm 1/n}, ([n]_q!)^{-1}\bigr] \subset \mathbb{Q}(q^{1/n})$, which agrees directly for odd $n$ and via any spin structure on $\Sigma_g$ for even $n$ with the $(-1)^{n - 1}$-twisted closed-surface algebra of \cite[\S 3.2]{Pou25}, whose interior skein presentation matches \cite[\S\S 3--4]{LS24} upon base change to a ring containing a root $\hat{\omega}$ with $\hat{\omega}^{2n} = q^{1/n}$, compare \cite[Thm.~1]{Bar99} for $n = 2$; we define $\cS_F(\Sigma_g, \SL_n)$ by base change from this untwisted $\mathbb{Z}\bigl[q^{\pm 1/n}, ([n]_q!)^{-1}\bigr]$-skein algebra over each of the rational function fields
\[
F \in \bigl\{\mathbb{Q}(q^{1/n}),\, \mathbb{Q}(\hat{q}),\, \mathbb{C}(q^{1/n}),\, \mathbb{C}(\hat{q})\bigr\}.
\]
For the rank-two simple groups $G \in \{\SL_3, \Sp_4, G_2\}$, where $d_{\mathrm{wt}}$ equals $3$, $2$, and $1$, respectively, Kuperberg's rank-two spider parameter is $q_{\mathrm{Kup}} = q^2 = \hat{q}^{4 d_{\mathrm{wt}}}$ \cite[\S 2, \S\S 4--6]{Kup96}, \cite[\S\S 5--7, \S 9]{SW07}. Set
\[
\delta_{\SL_3}(\hat{q}) = 1, \qquad
\delta_{\Sp_4}(\hat{q}) = [2]_q = \hat{q}^4 + \hat{q}^{-4}, \qquad
\delta_{G_2}(\hat{q}) = [12]_q = \frac{\hat{q}^{24} - \hat{q}^{-24}}{\hat{q}^2 - \hat{q}^{-2}}.
\]
For any integral domain $R$ of characteristic zero, define the coefficient rings
\[
R_G = R\bigl[\hat{q}^{\pm 1}, \delta_G(\hat{q})^{-1}\bigr]
\]
together with the defining spider subrings
\[
R_{\SL_3}^\circ = R\bigl[q^{\pm 1/3}\bigr], \qquad
R_{\Sp_4}^\circ = R\bigl[q^{\pm 1}, [2]_q^{-1}\bigr], \qquad
R_{G_2}^\circ = R\bigl[q^{\pm 1}, [12]_q^{-1}\bigr],
\]
and write $\cS_{R_G^\circ}(\Sigma_g, G)$ and $\cS_{R_G}(\Sigma_g, G)$ for the corresponding closed-surface spider skein algebras, defined via the $A_2$-web relations of \cite[\S\S 4--5]{Kup96}, \cite[\S 5, \S 9]{SW07} at $q_{\mathrm{Kup}} = q^2$ for $G = \SL_3$, whose opposite $R_{\SL_3}^\circ$-algebra via vertical reflection on $\Sigma_g \times [0, 1]$ is the $q_{\mathrm{Kup}} = q^{-2}$ presentation of \cite[\S 3]{FS22} base-changing to $\cS_F(\Sigma_g, \SL_3)$ above, the two-strand $B_2$-web relations of \cite[\S\S 4--5]{Kup96}, \cite[\S 6, \S 9]{SW07} for $G = \Sp_4$, and the complete two-strand $G_2$-web relations of \cite[Def.~1, Prop.~1, Thm.~2]{SY17}, \cite[Defs.~2.2--2.3]{BBH25} for $G = G_2$, compare \cite[Thm.~1.1]{Kup94}, \cite[\S\S 4--5]{Kup96}, \cite[Rem.~2.5]{BBH25}. Recall that a nonzero unital associative ring $D$ without zero divisors is a two-sided Ore domain if every pair of nonzero elements admits nonzero common left and right multiples, or equivalently if $D$ admits a classical two-sided skew field of fractions whose elements all have the forms $a b^{-1}$ and $c^{-1} d$ with $a, d \in D$ and $b, c \in D \setminus \{0\}$ \cite[0.1, 2.1.3, Thm.~2.1.12]{MR01}.

\begin{theoremA}
\leavevmode
\begin{enumerate}
\item[\rm(i)] For every integer $n \ge 2$ and each field $F \in \bigl\{\mathbb{Q}(q^{1/n}), \mathbb{Q}(\hat{q}), \mathbb{C}(q^{1/n}), \mathbb{C}(\hat{q})\bigr\}$, the closed-surface $\SL_n$-skein algebra $\cS_F(\Sigma_g, \SL_n)$ is a two-sided Ore domain.
\item[\rm(ii)] For each $G \in \{\SL_3, \Sp_4, G_2\}$ and every integral domain $R$ of characteristic zero, both spider skein algebras $\cS_{R_G^\circ}(\Sigma_g, G)$ and $\cS_{R_G}(\Sigma_g, G)$ are two-sided Ore domains.
\end{enumerate}
\end{theoremA}

Taking $R = \mathbb{Z}$ in Theorem~A{\rm(ii)} shows that $\cS_{\mathbb{Z}[q^{\pm 1/3}]}(\Sigma_g, \SL_3)$, $\cS_{\mathbb{Z}[\hat{q}^{\pm 1}]}(\Sigma_g, \SL_3)$, $\cS_{\mathbb{Z}_{\Sp_4}^\circ}(\Sigma_g, \Sp_4)$, $\cS_{\mathbb{Z}_{\Sp_4}}(\Sigma_g, \Sp_4)$, $\cS_{\mathbb{Z}_{G_2}^\circ}(\Sigma_g, G_2)$, and $\cS_{\mathbb{Z}_{G_2}}(\Sigma_g, G_2)$ are two-sided Ore domains. In particular, Theorem~A{\rm(ii)} resolves the generic-parameter characteristic-zero case of the Ore Domain Conjecture of Frohman and Sikora \cite[Conj.~22]{FS22} on all closed surfaces of genus $g \ge 2$, over both $R[q^{\pm 1/3}]$ and $R[\hat{q}^{\pm 1}]$ for every characteristic-zero integral domain $R$.

We next turn to roots of unity. Fix an integer $n \ge 2$, an odd integer $N > n$ with $\gcd(N, 2n) = 1$, and a primitive $N$-th root of unity $\hat{\varepsilon} \in \mathbb{C}^\times$, and set $\varepsilon = \hat{\varepsilon}^{2n}$. Write
\[
Y_0 = \cX(\Sigma_g, \SL_n) = \Hom\bigl(\pi_1(\Sigma_g), \SL_n\bigr) /\!/ \SL_n
\]
for the affine $\SL_n$-character variety of $\Sigma_g$, with coordinate ring $Z_0 = \mathbb{C}[Y_0]$, function field $K = \mathbb{C}(Y_0)$, and smooth free-orbit locus $U_0 \subseteq Y_0$ consisting of closed $\SL_n$-orbits with trivial $\PGL_n$-stabilizer. When $n$ is even, we fix a spin structure on $\Sigma_g$ to identify the $(-1)^{n - 1}$-twisted framing convention of \cite{LS24} with the untwisted Reshetikhin--Turaev ribbon convention on $\Rep(\SL_n)$ and $\Rep^{\mathrm{int}}\bigl(U_\varepsilon^{\mathrm{lus}}(\mathfrak{sl}_n)\bigr)$ via the tagged unit-tangent cycle isomorphism of Section~\ref{subsec:unicity-proof}; compare \cite[Thm.~1]{Bar99}, \cite[\S 4.4]{GJS25}. Since $N > n$ and $\gcd(N, 2n) = 1$, $\varepsilon$ has odd order $N$ and $[n]_\varepsilon! \in \mathbb{C}^\times$; let $\cS_\varepsilon(\Sigma_g, \SL_n)$ and $\cS_1(\Sigma_g, \SL_n)$ denote the $\mathbb{C}$-specializations at $q^{1/n} = \hat{\varepsilon}^2$ and $q^{1/n} = 1$ of the untwisted closed-surface $\mathbb{Z}\bigl[q^{\pm 1/n}, ([n]_q!)^{-1}\bigr]$-skein algebra of $\Sigma_g$ as in Section~\ref{subsec:unicity-proof}, let $\mathrm{ev}_{\mathrm{cl}} \colon \cS_1(\Sigma_g, \SL_n) \xrightarrow{\sim} Z_0$ denote the classical evaluation isomorphism induced by Reshetikhin--Turaev evaluation at $q^{1/n} = 1$ in Theorem~\ref{thm:unicity}, compare \cite[Thm.~3.7]{Sik01} and \cite[Cor.~20]{Sik05}, and let
\[
\Fr_N \colon \cS_1(\Sigma_g, \SL_n) \longrightarrow Z\bigl(\cS_\varepsilon(\Sigma_g, \SL_n)\bigr)
\]
denote the Chebyshev--Frobenius central homomorphism induced by \cite[Thm.~8.11, Props.~9.4, 9.6]{KLW25}, which is independent of the choice of spin structure when $n$ is even because $N$ is odd; see Lemma~\ref{lem:frobenius-unprojected}{\rm(ii)} below. Set $Z_{\Fr} = \im(\Fr_N)$.

\begin{theoremB}
\leavevmode
\begin{enumerate}
\item[\rm(i)] The composite $\Fr_N \circ \mathrm{ev}_{\mathrm{cl}}^{-1}$ maps $Z_0$ isomorphically onto $Z_{\Fr}$, over which $\cS_\varepsilon(\Sigma_g, \SL_n)$ is a finitely generated module and a two-sided Noetherian algebra.
\item[\rm(ii)] Over $U_0$, the skein algebra $\cS_\varepsilon(\Sigma_g, \SL_n)$ restricts to an Azumaya $\cO_{U_0}$-algebra of degree $N^{(n^2 - 1)(g - 1)}$, and for every character $x \in U_0(\mathbb{C})$ there is up to isomorphism a unique finite-dimensional irreducible representation of $\cS_\varepsilon(\Sigma_g, \SL_n)$ with Frobenius central character $x$, which has dimension $N^{(n^2 - 1)(g - 1)}$.
\end{enumerate}
\end{theoremB}

Both Theorems~A and~B are deduced from a general theorem on quantized character varieties of closed surfaces. Fix an arbitrary nontrivial connected, simply connected, semisimple complex algebraic group $G$, let $d_G \in \{1, 2, 3\}$ be the maximum lacing number of its simple factors, let $d_{\mathrm{wt}} = [P : Q]$ be its weight-to-root lattice index, and write
\[
Y_0 = \cX(\Sigma_g, G) = \Hom\bigl(\pi_1(\Sigma_g), G\bigr) /\!/ G
\]
for the affine $G$-character variety of $\Sigma_g$, which by Proposition~\ref{prop:char-var} is an irreducible normal variety of dimension $2(g - 1)\dim G$ with coordinate ring $Z_0 = \mathbb{C}[Y_0]$, function field $K = \mathbb{C}(Y_0)$, and smooth dense open free-orbit locus $U_0 \subseteq Y_0$ of closed $G$-orbits with trivial stabilizer in the adjoint group $G_{\ad} = G / Z(G)$. Over $\mathbb{C}(\hat{q})$ at $q = \hat{q}^{2 d_{\mathrm{wt}}}$, let $\cO_{\mathbb{C}(\hat{q})}^{\mathrm{RE}}(G)$ be the braided reflection-equation algebra of $G$, let $\cD_{\mathbb{C}(\hat{q})}(G) = \cA_{\mathbb{C}(\hat{q})}(\Sigma_{1, 1}, G)$ be the braided single-handle algebra \cite[\S 5.2]{BBJ18a}, and form the $g$-handle braided tensor product algebra
\[
\cB_{\mathbb{C}(\hat{q})} = \cA_{\mathbb{C}(\hat{q})}(\Sigma_{g, 1}, G) \cong \bigl(\cD_{\mathbb{C}(\hat{q})}(G)\bigr)^{\widetilde{\otimes} g}
\]
equipped with the quantum moment map $\mu_{\hat{q}} \colon \cO_{\mathbb{C}(\hat{q})}^{\mathrm{RE}}(G) \to \cB_{\mathbb{C}(\hat{q})}$. Using factorization homology and quantum Hamiltonian reduction along $\mu_{\hat{q}}$ \cite{BBJ18a,BBJ18b}, Ben-Zvi, Brochier, and Jordan defined the generic quantized character variety algebra over $\mathbb{C}(\hat{q})$, denoted $\cA^{\mathrm{GJS}}_{\mathbb{C}(\hat{q})}(\Sigma_g, G)$ in the moment-map coinvariant realization of \cite[\S 5.2, Thm.~5.4]{BBJ18b}, \cite[Def.~3.8, Prop.~3.13]{GJS25}, and Ganev, Jordan, and Safronov \cite[\S 4.2]{GJS25} constructed at $\varepsilon = \hat{\varepsilon}^{2 d_{\mathrm{wt}}}$, for any primitive $N$-th root of unity $\hat{\varepsilon}$ of odd order $N \ge 3$ coprime to $2 d_G d_{\mathrm{wt}}$, its root-of-unity Frobenius reduction as a coherent sheaf $\cA^{\mathrm{GJS}}_\varepsilon(\Sigma_g, G)$ of $\cO_{Y_0}$-algebras on $Y_0$ with global section algebra $\Gamma\bigl(Y_0, \cA^{\mathrm{GJS}}_\varepsilon(\Sigma_g, G)\bigr)$. While \cite[Thms.~1.1, 3.32, 4.5, \S 4.3]{GJS25} proved that $\cA^{\mathrm{GJS}}_\varepsilon(\Sigma_g, G)$ restricts over $U_0$ to an Azumaya $\cO_{U_0}$-algebra of degree $N^{(g - 1)\dim G}$, it left open whether the global algebra $\Gamma\bigl(Y_0, \cA^{\mathrm{GJS}}_\varepsilon(\Sigma_g, G)\bigr)$ has zero divisors or $Z_0$-torsion over $Y_0 \setminus U_0$, whether its generic central simple $K$-algebra
\[
\cD_{K, \varepsilon} = \Gamma\bigl(Y_0, \cA^{\mathrm{GJS}}_\varepsilon(\Sigma_g, G)\bigr) \otimes_{Z_0} K
\]
splits into proper matrix factors or remains a division algebra, and whether $\cA^{\mathrm{GJS}}_{\mathbb{C}(\hat{q})}(\Sigma_g, G)$ is a domain.

\begin{theoremC}
\leavevmode
\begin{enumerate}
\item[\rm(i)] At generic parameter $\hat{q}$, the algebra $\cA^{\mathrm{GJS}}_{\mathbb{C}(\hat{q})}(\Sigma_g, G)$ is a two-sided Ore domain of finite Gelfand--Kirillov dimension.
\item[\rm(ii)] There exists a genus-independent integer $M_G \ge 2$ divisible by every prime factor of $2 d_G d_{\mathrm{wt}}$, with $M_{\SL_2} = 2$, such that for every integer $N \ge 3$ with $\gcd(N, M_G) = 1$ and every primitive $N$-th root of unity $\hat{\varepsilon}$ with $\varepsilon = \hat{\varepsilon}^{2 d_{\mathrm{wt}}}$, the global algebra $\Gamma\bigl(Y_0, \cA^{\mathrm{GJS}}_\varepsilon(\Sigma_g, G)\bigr)$ is a two-sided Noetherian domain finitely generated as a module over its center $Z_0$, and $\cD_{K, \varepsilon}$ is a central division algebra over $K$ of Brauer period $N$ and Schur index $N^{(g - 1)\dim G}$.
\end{enumerate}
\end{theoremC}

Specializing back to $G = \SL_n$ when $N > n$ and $\gcd(N, M_{\SL_n}) = 1$, identifying $Z_{\Fr}$ with $Z_0$ via Theorem~B{\rm(i)} and combining Theorem~C{\rm(ii)} with the open-locus identification in the proof of Theorem~B shows that the generic localization
\[
\cS_\varepsilon(\Sigma_g, \SL_n) \otimes_{Z_{\Fr}} K \cong \cD_{K, \varepsilon}
\]
is a central division algebra over $K$ of Brauer period $N$ and Schur index $N^{(n^2 - 1)(g - 1)}$, and the $Z_{\Fr}$-torsion-free quotient
\[
\overline{\cS}_\varepsilon(\Sigma_g, \SL_n) = \cS_\varepsilon(\Sigma_g, \SL_n) \big/ \Tors_{Z_{\Fr}}\bigl(\cS_\varepsilon(\Sigma_g, \SL_n)\bigr)
\]
is a two-sided Noetherian domain finitely generated as a module over its center $Z_{\Fr}$ that agrees with $\cS_\varepsilon(\Sigma_g, \SL_n)$ over all of $U_0$.

\subsection{Strategy and organization}\label{subsec:strategy}

On triangulable surfaces where a quantum trace embedding into a quantum torus is available, the domain property follows directly from that of the ambient quantum torus at both generic parameters and roots of unity. On a closed surface $\Sigma_g$, where no quantum torus embedding exists, our argument proceeds from prime roots of unity to generic parameters: we first prove that at infinitely many prime roots of unity $\varepsilon_p$, the global quantized character variety $\Gamma\bigl(Y_0, \cA^{\mathrm{GJS}}_{\varepsilon_p}(\Sigma_g, G)\bigr)$ embeds as a torsion-free order into a central division algebra $\cD_{K, \varepsilon_p}$, and we then lift the absence of zero divisors from prime roots of unity back to generic parameters $\hat{q}$. The argument is carried out in Sections~\ref{sec:MCM}--\ref{sec:generic}.

In Section~\ref{sec:MCM}, we establish global torsion-freeness of the root-of-unity quantum moment fiber. Because the non-free-orbit complement $Y_0 \setminus U_0$ is nonempty in every genus $g \ge 2$, Azumaya local freeness on $U_0$ alone does not exclude zero divisors supported over $Y_0 \setminus U_0$. Working in the representation category of Lusztig's restricted quantum group $U_\varepsilon^{\mathrm{lus}}(\mathfrak{g})$ with the braided reflection-equation algebra $\cO_\varepsilon^{\mathrm{RE}}(G)$, the $g$-handle algebra $\cB_\varepsilon \cong \cD_\varepsilon(G)^{\widetilde{\otimes} g}$, and the quantum moment map $\mu_\varepsilon \colon \cO_\varepsilon^{\mathrm{RE}}(G) \to \cB_\varepsilon$, we use De~Concini--Lyubashenko's projective Frobenius structure on $\cO_\varepsilon(G)$ \cite{DCL94} and triviality of the braiding on Frobenius pullbacks to show that $\cB_\varepsilon$ is locally free of constant rank $N^{2g \dim G}$ over all of $G^{2g}$. Over the preimage $V^\circ = \mu^{-1}(G^\circ) \subset G^{2g}$ of the open big Bruhat cell $G^\circ = B_- B_+ \subset G$ under the $g$-fold commutator morphism $\mu \colon G^{2g} \to G$, an integral refinement of Rosso's double-braiding homomorphism \cite{Ros90,JL92,DCP93,LTV26} identifies the localized reflection-equation algebra $A^\circ$ with the even weight-lattice De~Concini--Kac algebra $U_\varepsilon^{\mathrm{DK}, \mathrm{ev}}(\mathfrak{g})$ of global dimension $\dim G$. For the counit ideal $I_1 = \ker(\epsilon) \subset \cO_\varepsilon^{\mathrm{RE}}(G)$ and $I_1^\circ = I_1 A^\circ$, we tensor a finite projective resolution of the trivial module $\mathbb{C}_\epsilon = A^\circ / I_1^\circ$ with $\Gamma(V^\circ, \cB_\varepsilon)$ and combine flatness of $\mu$ \cite{Ree64,LW54,LS05} with the Peskine--Szpiro acyclicity lemma \cite{PS73} to prove that all higher Tor modules vanish and that the quantum moment fiber
\[
\cP_\varepsilon = \cB_\varepsilon / \cB_\varepsilon \mu_\varepsilon(I_1), \qquad
\Gamma\bigl(Y_0, \cA^{\mathrm{GJS}}_\varepsilon(\Sigma_g, G)\bigr) = (\cP_\varepsilon)^{U_\varepsilon^{\mathrm{lus}}(\mathfrak{g})}
\]
has projective dimension $\dim G$ over $\cO(V^\circ)$. By the Auslander--Buchsbaum formula, $\cP_\varepsilon$ is a maximal Cohen--Macaulay module over the reduced, irreducible local complete intersection $\mu^{-1}(1)$, so $\Ass_{\cO(\mu^{-1}(1))}(\cP_\varepsilon) = \{(0)\}$ and $\Gamma\bigl(Y_0, \cA^{\mathrm{GJS}}_\varepsilon(\Sigma_g, G)\bigr)$ is a globally $Z_0$-torsion-free, finitely generated $Z_0$-module and two-sided Noetherian algebra with center $Z_0$.

In Section~\ref{sec:division}, we compute the Brauer period and Schur index of $\cD_{K, \varepsilon}$ and establish Theorem~C{\rm(ii)}. Global $Z_0$-torsion-freeness embeds $\Gamma\bigl(Y_0, \cA^{\mathrm{GJS}}_\varepsilon(\Sigma_g, G)\bigr)$ into $\cD_{K, \varepsilon}$, which is a domain if and only if its Schur index equals its degree $N^{(g - 1)\dim G}$. Over the preimage $G_{\ad}$-torsor $\varpi \colon \widetilde{U}_0 \to U_0$ in $\mu^{-1}(1)$, writing $\widetilde{\cP}_\varepsilon$ for the quasi-coherent sheaf on $\mu^{-1}(1)$ associated to $\cP_\varepsilon$, we show that $\widetilde{\cP}_\varepsilon|_{\widetilde{U}_0}$ is a Morita equivalence bimodule yielding the Brauer identity
\[
\varpi^*\bigl[\cA^{\mathrm{GJS}}_\varepsilon(\Sigma_g, G)\big|_{U_0}\bigr] = \bigl[\cB_\varepsilon\big|_{\widetilde{U}_0}\bigr] \in \Br(\widetilde{U}_0).
\]
Applying Cauchon's deleting-derivations algorithm \cite{Cau03} to the Gauss-factorized Heisenberg double of a single handle $\Sigma_{1,1}$ \cite{BBJ18a,GJS25}, Alekseev's multi-handle decoupling \cite[\S 2]{Ale94} over a finite \'etale elementary abelian $2$-cover of a dense open subvariety of $V^\circ$, finite \'etale cohomological transfer, Gysin extension across $V^\circ$, and skew normal form for root-of-unity quantum tori \cite{New72,DCP93}, we lift an explicit coprime-to-$N$ multiple of $\bigl[\cB_\varepsilon|_{V^\circ}\bigr]$ for all $N \ge 3$ coprime to a single-handle Cauchon localization integer $M_{\mathrm{Cau}}(G)$ to an $N$-independent global integral Betti class on $V^\circ$ representing an explicit integer multiple of $(2\pi\sqrt{-1})^{-2}$ times the Fock--Rosly--Alekseev--Malkin symplectic $2$-form.

In the Leray spectral sequence of the $G_{\ad}$-torsor $\widetilde{U}_{0, K} \to \Spec K$ \cite{San81}, the kernel of $\varpi_K^*$ is annihilated by $|\Pic(G_{\ad, \bar{K}})| = d_{\mathrm{wt}}$, forcing $\per_K(\cD_{K, \varepsilon}) \mid N$. To prove the matching lower bound $\ind_K(\cD_{K, \varepsilon}) \ge N^{(g - 1)\dim G}$, we construct a dominant regular pants-twist gluing chart on an open subvariety $U \subseteq \mathbb{G}_m^{2(g - 1)\dim G}$ associated to a loopless decomposition of $\Sigma_g$ into $2g - 2$ pairs of pants along $3g - 3$ disjoint curves. Goldman's twist Hamiltonian theorem \cite{Gol86}, collar-standardized flat connections, and Drinfeld's standard Poisson--Lie structure on double Bruhat cells identify the twist blocks and the fixed-holonomy internal block of the pulled-back Atiyah--Bott $2$-form with constant matrices, while a unimodular monomial degeneration isolates a smooth boundary torus divisor where Gysin residue subtraction, complete discrete-valuation-ring Brauer rigidity \cite{Gro68}, and Cauchy period integration extract an integral symbol matrix whose Pfaffian has only genus-independent prime divisors. The resulting algebra over an iterated Laurent series field embeds directly into an iterated skew Laurent series division ring, which gives $\per_K(\cD_{K, \varepsilon}) = N$ and $\ind_K(\cD_{K, \varepsilon}) = N^{(g - 1)\dim G}$.

In Section~\ref{sec:unicity}, we connect the topological skein algebra $\cS_\varepsilon(\Sigma_g, \SL_n)$ to $\cA^{\mathrm{GJS}}_\varepsilon(\Sigma_g, \SL_n)$ and prove Theorem~B. Combining Elias's integral $\SL_n$-spider equivalence \cite{Eli15}, Cooke's skein factorization homology \cite{Coo23,BBJ18a}, and Ringel-dual tilting resolutions of finite-dimensional quasi-hereditary truncations of $\cO_\varepsilon(\SL_n)$ \cite{CPS88,Rin91,AW92,Par94,RH03}, we identify the once- and twice-punctured skein algebras at $\varepsilon$ with the $U_\varepsilon^{\mathrm{lus}}(\mathfrak{sl}_n)$-invariants of $\cB_\varepsilon$ and $\cB_\varepsilon \widetilde{\otimes} \cO_\varepsilon^{\mathrm{RE}}(\SL_n)$, prove that the puncture-enlarging kernel in stated skein theory vanishes so that \cite[Thm.~8.11, Props.~9.4, 9.6]{KLW25} yields the unprojected central Frobenius homomorphism $\Fr_N$, and compare the two puncture-filling surjections $\cS_\varepsilon(\Sigma_{g,2}, \SL_n) \rightrightarrows \cS_\varepsilon(\Sigma_{g,1}, \SL_n)$ \cite{BBJ18b,GJS25} to obtain under $\cS_\varepsilon(\Sigma_{g,1}, \SL_n) \cong (\cB_\varepsilon)^{U_\varepsilon^{\mathrm{lus}}(\mathfrak{sl}_n)}$ and $\Pi_\varepsilon(b \otimes u) = b \mu_\varepsilon(u)$ the exact handle-slide identity
\[
\ker\bigl(\cS_\varepsilon(\Sigma_{g,1}, \SL_n) \twoheadrightarrow \cS_\varepsilon(\Sigma_g, \SL_n)\bigr)
= \im\Bigl(\Pi_\varepsilon \colon \bigl(\cB_\varepsilon \otimes_{\mathbb{C}} I_1\bigr)^{U_\varepsilon^{\mathrm{lus}}(\mathfrak{sl}_n)} \longrightarrow (\cB_\varepsilon)^{U_\varepsilon^{\mathrm{lus}}(\mathfrak{sl}_n)}\Bigr).
\]
For the maximal ideal $\mathfrak{m}_1 \subset \cO(\SL_n)$ of the identity and the small quantum group $\mathfrak{u}_\varepsilon(\mathfrak{sl}_n)$, this image contains the $\SL_n$-invariants of $\mu^*(\mathfrak{m}_1)(\cB_\varepsilon)^{\mathfrak{u}_\varepsilon(\mathfrak{sl}_n)}$, so Hilbert's finiteness theorem implies directly that $\cS_\varepsilon(\Sigma_g, \SL_n)$ is a finitely generated $Z_{\Fr}$-module and a two-sided Noetherian algebra for all $n \ge 2$. Over every principal affine open $W \subseteq U_0$, the quantum Steinberg module \cite{APW91,And03} and Larson--Sweedler's theorem on Hopf modules \cite{LS69} show that $\cB_\varepsilon$, $\cP_\varepsilon$, and $J_\varepsilon = \cB_\varepsilon \mu_\varepsilon(I_1)$ are locally projective over $\mathfrak{u}_\varepsilon(\mathfrak{sl}_n)$, so passing to $U_\varepsilon^{\mathrm{lus}}(\mathfrak{sl}_n)$-invariants is exact and identifies the localization of $\cS_\varepsilon(\Sigma_g, \SL_n)$ on $W$ with the Azumaya algebra $\Gamma\bigl(W, \cA^{\mathrm{GJS}}_\varepsilon(\Sigma_g, \SL_n)|_W\bigr)$.

In Section~\ref{sec:generic}, we pass from prime roots of unity back to generic and integral parameters to establish Theorem~C{\rm(i)} and Theorem~A. Over $R' = \mathbb{C}[\hat{q}^{\pm 1}, h_0(\hat{q})^{-1}]$, for a finite product $h_0(\hat{q})$ of quantum integers, we construct a $3g$-factor star-graph braided FRT algebra $\widetilde{\cB}_{R'}$ containing Lusztig's integral braided $g$-handle algebra $\cB_{R'}$ as a handlewise left-translation $U_{R'}^{\mathrm{lus}}(\mathfrak{g})$-invariant subalgebra with a free right $\cB_{R'}$-module decomposition \cite{AGS95,BBJ18a}
\[
\widetilde{\cB}_{R'} \cong \cO_{R'}(G)^{\otimes_{R'} g} \otimes_{R'} \cB_{R'}, \qquad
\widetilde{\cP}_{R'} = \widetilde{\cB}_{R'} \otimes_{\cB_{R'}} \cP_{R'},
\]
and equip $\widetilde{\cB}_{R'}$ with a four-component lexicographic $\mathbb{N}$-filtration whose associated graded algebra is a quotient of a finitely generated $\hat{q}$-commutative polynomial ring. Irving's generic freeness theorem for iterated Ore extensions \cite{Irv79} produces for the integral moment fiber $\cP_{R'}$ and its induction $\widetilde{\cP}_{R'}$ a nonzero element $h(\hat{q}) \in R'$ such that $\widetilde{\cP}_{R'}[h^{-1}]$ is a free $R'[h^{-1}]$-module; its direct summand $\cP_{R'}[h^{-1}]$ is therefore free over the principal ideal domain $R'[h^{-1}]$ and $R'[h^{-1}]$-torsion-free, so nonzero elements remain nonzero under cofinitely many prime specializations.

After clearing $R'$-denominators, any two nonzero elements of $\cA^{\mathrm{GJS}}_{\mathbb{C}(\hat{q})}(\Sigma_g, G)$ thus specialize for all sufficiently large primes $p > M_G$ to nonzero elements of the domain $\Gamma\bigl(Y_0, \cA^{\mathrm{GJS}}_{\varepsilon_p}(\Sigma_g, G)\bigr) \hookrightarrow \cD_{K, \varepsilon_p}$, so their product is nonzero. Because the induced $\mathbb{N}$-filtration bounds the dimension growth of $\cA^{\mathrm{GJS}}_{\mathbb{C}(\hat{q})}(\Sigma_g, G)$ polynomially, Jategaonkar's growth argument \cite[Cor.~8.1.21]{MR01} upgrades the absence of zero divisors to the two-sided Ore condition. This establishes Theorem~C{\rm(i)}, and Theorem~A follows via factorization homology \cite{CKM14,Pou25,Coo23,BBJ18b}, the non-elliptic web basis \cite{Kup96,SW07,BBH25}, and finite cyclic graded descent from $R_G$ to $R_G^\circ$.

In Appendix~\ref{app:type-A-matrices}, we carry out two explicit integer matrix computations in type~$A$ supplementing Theorem~C{\rm(ii)}: we determine the $6 \times 6$ single-handle quantum-torus exponent matrix $\widehat{B}_{\SL_2, 1}$ and its skew normal form $\operatorname{diag}(2 J_2, 8 J_2, 8 J_2)$ with $J_2 = \bigl(\begin{smallmatrix} 0 & 1 \\ -1 & 0 \end{smallmatrix}\bigr)$ to establish $M_{\SL_2} = 2$ without odd Cauchon denominators, and we prove for $n \ge 3$ by an upper-unitriangular pivot on the ideal-triangle quiver that all $(n - 1)(n - 2)$ nonzero Smith normal form invariant factors of Fock--Goncharov's single-pants exchange matrix $B_{\Sigma_{0,3}, \SL_n}$ equal $1$, so that the fixed-holonomy internal single-pants Atiyah--Bott matrix has integral entries and Pfaffian $\pm 1$, contributing no prime divisors to $M_{\SL_n}$.

\section{Maximal Cohen--Macaulayness of the Frobenius quantum moment fiber}\label{sec:MCM}

Throughout this section, let $\Sigma_g$ be a closed, connected, oriented surface of genus $g \ge 2$, and let $G$ be a nontrivial connected, simply connected, semisimple complex algebraic group of rank $r_G$ and dimension $D_G = \dim G$, with Lie algebra $\mathfrak{g}$, center $Z(G)$, and adjoint group $G_{\ad} = G / Z(G)$. Fix a maximal torus $T \subset G$ and opposite Borel subgroups $B_+, B_- \subset G$ satisfying $B_+ \cap B_- = T$, with unipotent radicals $U_+ \subset B_+$ and $U_- \subset B_-$. Write $\Phi$ for the root system of $(G, T)$, $\Phi_+$ for the positive roots determined by $B_+$, $\{\alpha_1, \dots, \alpha_{r_G}\}$ for the simple roots, $\{\varpi_1, \dots, \varpi_{r_G}\}$ for the fundamental weights, $Q = \mathbb{Z}\Phi$ for the root lattice, and $P = \bigoplus_{i=1}^{r_G} \mathbb{Z}\varpi_i$ for the weight lattice. Let $d_{\mathrm{wt}} = [P : Q] = |Z(G)|$ denote the weight-to-root lattice index, let $d_G \in \{1, 2, 3\}$ denote the maximum ratio of squared root lengths within any simple factor of $G$, and set
\[
\rho = (g - 1) D_G.
\]

\subsection{The commutator morphism and the free-orbit locus}\label{subsec:commutator}

Fix a standard presentation of the surface group
\[
\pi_1(\Sigma_g) = \bigl\langle a_1, b_1, \dots, a_g, b_g \;\big|\; [a_1, b_1]\cdots [a_g, b_g] = 1 \bigr\rangle,
\]
where $[A, B] = A B A^{-1} B^{-1}$ for $A, B \in G$. Under evaluation on the generators $a_1, b_1, \dots, a_g, b_g$, the affine representation scheme $\Hom\bigl(\pi_1(\Sigma_g), G\bigr)$ identifies with the scheme-theoretic fiber $\mu^{-1}(1)$ of the $g$-fold commutator morphism
\begin{equation}\label{eq:commutator-map}
\mu \colon G^{2g} \longrightarrow G, \qquad
\mu(A_1, B_1, \dots, A_g, B_g) = \prod_{i=1}^g [A_i, B_i].
\end{equation}
The group $G$ acts on $G^{2g}$ by simultaneous conjugation, factoring through $G_{\ad}$, and $\mu$ is $G$-equivariant with respect to conjugation on $G$. Write
\[
Y_0 = \cX(\Sigma_g, G) = \mu^{-1}(1) /\!/ G = \Spec Z_0, \qquad
Z_0 = \cO\bigl(\mu^{-1}(1)\bigr)^G,
\]
for the affine GIT quotient character variety, with quotient morphism $\pi \colon \mu^{-1}(1) \to Y_0$. Define the stable free-orbit locus
\begin{equation}\label{eq:free-orbit-locus}
\widetilde{U}_0 = \bigl\{ x \in \mu^{-1}(1) \;:\; G \cdot x \text{ is closed in } G^{2g} \text{ and } Z_{G_{\ad}}(x) = \{1\} \bigr\},
\end{equation}
where $Z_{G_{\ad}}(x) \subseteq G_{\ad}$ is the stabilizer of $x$ under simultaneous conjugation, and denote by $U_0 = \pi(\widetilde{U}_0) \subseteq Y_0$ its image in $Y_0$, with restricted quotient morphism $\varpi = \pi|_{\widetilde{U}_0} \colon \widetilde{U}_0 \to U_0$.

\begin{proposition}\label{prop:char-var}
\leavevmode
\begin{enumerate}
\item[\rm(i)] The morphism $\mu \colon G^{2g} \to G$ is flat, and its scheme-theoretic identity fiber $\mu^{-1}(1)$ is an irreducible, scheme-theoretically reduced, normal local complete intersection in $G^{2g}$ of dimension $(2g - 1) D_G$.
\item[\rm(ii)] The character variety $Y_0$ is an irreducible normal affine variety of dimension $2\rho$, the locus $\widetilde{U}_0$ is a nonempty $G$-saturated open subvariety of $\mu^{-1}(1)^{\mathrm{sm}}$, and $\varpi \colon \widetilde{U}_0 \to U_0$ is an \'etale-locally trivial principal $G_{\ad}$-bundle onto a smooth dense open subvariety $U_0 \subseteq Y_0$ satisfying $\codim_{Y_0}(Y_0 \setminus U_0) \ge 2$.
\end{enumerate}
\end{proposition}

\begin{proof}
Decompose the simply connected semisimple group $G \cong \prod_{\nu=1}^s G_\nu$ into its simply connected simple factors, so that $\mu = \prod_{\nu=1}^s \mu_{G_\nu}$. Fix $1 \le \nu \le s$ and let $\mathcal{G}_\nu$ be the split simply connected simple Chevalley group scheme over $\mathbb{Z}$ with $\mathcal{G}_{\nu, \mathbb{C}} \cong G_\nu$. Because $G_\nu^{2g}$ and $G_\nu$ are smooth and $\mu_{G_\nu}$ is surjective by Ree's commutator theorem \cite[Thm.]{Ree64}, every irreducible component of every scheme-theoretic fiber $\mu_{G_\nu}^{-1}(z)$ for $z \in G_\nu(\mathbb{C})$ has dimension at least $(2g - 1)\dim G_\nu$. If $d = \dim \mu_{G_\nu}^{-1}(z) \ge (2g - 1)\dim G_\nu + 1$ for some $z \in G_\nu(\mathbb{C})$, choose a finitely generated $\mathbb{Z}$-subalgebra $A \subset \mathbb{C}$ with $z \in \mathcal{G}_\nu(A)$ over which a $d$-dimensional irreducible component of $\mu_{G_\nu}^{-1}(z)_{\mathrm{red}}$ spreads out as a closed subscheme $\Spec B \subseteq \mu_{\mathcal{G}_\nu, A}^{-1}(z)$ admitting a finite Noether normalization $A[t_1, \dots, t_d] \hookrightarrow B$. Localizing $A$ by generic freeness \cite[Thm.~24.1]{Mat89} applied to the finite $A[t_1, \dots, t_d]$-module $B / A[t_1, \dots, t_d]$ so that $B / A[t_1, \dots, t_d]$ is free and hence flat over $A$, reducing modulo a maximal ideal $\mathfrak{m} \subset A$ with finite residue field $\mathbb{F}_{q_0}$ preserves the finite Noether injection of dimension $d$ \cite[Thms.~9.3, 9.4(i)]{Mat89},
\[
\mathbb{F}_{q_0}[t_1, \dots, t_d] \hookrightarrow B / \mathfrak{m} B, \qquad
\Spec(B / \mathfrak{m} B) \subseteq \mu_{\mathcal{G}_\nu, \mathbb{F}_{q_0}}^{-1}(\bar{z}).
\]

Base-changing to $\overline{\mathbb{F}}_{q_0}$ preserves this finite injection, so descending a top-dimensional irreducible component of $\mu_{\mathcal{G}_\nu, \overline{\mathbb{F}}_{q_0}}^{-1}(\bar{z})_{\mathrm{red}}$ to a finite extension $\mathbb{F}_{q_0^{m_0}}$ yields a geometrically irreducible affine subvariety $W_0 \subseteq \mu_{\mathcal{G}_\nu, \mathbb{F}_{q_0^{m_0}}}^{-1}(\bar{z})$ of dimension at least $d$. Along $m = m_0 r$ with $r \ge 1$, applying the Lang--Weil estimate \cite[Thm.~1]{LW54} to the projective closure of $W_0$ and subtracting its lower-dimensional boundary gives a constant $c_0 > 0$ such that
\[
\bigl|\mu_{\mathcal{G}_\nu(\mathbb{F}_{q_0^m})}^{-1}(\bar{z})\bigr| \ge \bigl|W_0(\mathbb{F}_{q_0^m})\bigr| \ge c_0\, q_0^{m\bigl((2g - 1)\dim G_\nu + 1\bigr)}
\]
for all sufficiently large $r$. On the other hand, for $r \ge 2$ one has $q_0^m \ge 4$, so the finite group $\Gamma = \mathcal{G}_\nu(\mathbb{F}_{q_0^m})$ is quasisimple and Frobenius' character formula gives
\begin{align*}
\bigl|\mu_\Gamma^{-1}(\bar{z})\bigr|
&= |\Gamma|^{2g - 1} \sum_{\chi \in \mathrm{Irr}(\Gamma)} \frac{\chi(\bar{z})}{\chi(1)^{2g - 1}} \\
&\le |\Gamma|^{2g - 1} \sum_{\chi \in \mathrm{Irr}(\Gamma)} |\chi(\bar{z})|\,\chi(1)^{1 - 2g}
\le |\Gamma|^{2g - 1} \sum_{\chi \in \mathrm{Irr}(\Gamma)} \chi(1)^{2 - 2g}.
\end{align*}
Because $2g - 2 \ge 2 > 1$, Liebeck--Shalev \cite[Thm.~1.1(i)]{LS05} gives $\sum_{\chi \in \mathrm{Irr}(\Gamma)} \chi(1)^{2 - 2g} = 1 + o(1)$ as $r \to \infty$, while $|\Gamma| = (1 + o(1)) q_0^{m \dim G_\nu}$, contradicting the lower bound above. Thus all scheme-theoretic fibers of $\mu_{G_\nu}$, and hence of $\mu \colon G^{2g} \to G$, have pure dimension $(2g - 1) D_G = \dim G^{2g} - \dim G$. By miracle flatness \cite[Thm.~23.1]{Mat89}, $\mu$ is flat and $\mu^{-1}(1)$ is a local complete intersection in $G^{2g}$ of codimension $D_G$. In particular, $\mu^{-1}(1)$ is Cohen--Macaulay and satisfies Serre's condition $S_2$.

For any closed point $x \in \mu^{-1}(1)(\mathbb{C})$ with associated representation $\varrho_x \colon \pi_1(\Sigma_g) \to G$, Goldman's differential formula \cite[\S 1.4]{Gol84} identifies the image of $\dd\mu_x \colon T_x G^{2g} \to T_1 G = \mathfrak{g}$ with the orthogonal complement under a nondegenerate $\Ad$-invariant bilinear form on $\mathfrak{g}$ of the centralizer subalgebra $\mathfrak{z}_{\mathfrak{g}}(x) = \operatorname{Lie} Z_G(x)$, so that
\[
\rk(\dd\mu_x) = D_G - \dim Z_G(x).
\]
Thus $x$ is a scheme-theoretically smooth point of $\mu^{-1}(1)$ if and only if $\dim Z_G(x) = 0$. By Herbig--Schwarz--Seaton \cite[Thm.~7.1(1)]{HSS24}, the affine scheme $\mu^{-1}(1)$ has rational singularities for every $g \ge 2$; in particular, $\mu^{-1}(1)$ is scheme-theoretically reduced and normal, hence a disjoint union of irreducible normal varieties, and its closed singular locus
\[
Z_{\mathrm{sing}} = \bigl\{ x \in \mu^{-1}(1) \;:\; \dim Z_G(x) > 0 \bigr\}
\]
has codimension at least $2$ in $\mu^{-1}(1)$. Since $G$ is simply connected, $\mu^{-1}(1)$ is connected by Li \cite[Thm.~0.1]{Li93}, so $\mu^{-1}(1)$ is irreducible, which proves~{\rm(i)}.

For~{\rm(ii)}, given any finitely generated commutative $\mathbb{C}$-algebra $A$ with a rational $G$-action, choosing a finite-dimensional $G$-stable generating subspace $W \subset A$ gives a $G$-equivariant surjection $S_W = \operatorname{Sym}(W) \twoheadrightarrow A$; applying the $S_W^G$-linear Reynolds projection of the linearly reductive group $G$ to finite homogeneous generators in $S_{W, +}^G$ of $S_W S_{W, +}^G$ and inducting on degree shows that $S_W^G$, and hence $A^G = \im(S_W^G \twoheadrightarrow A^G)$, is finitely generated over $\mathbb{C}$. In particular, $Z_0 = \cO(\mu^{-1}(1))^G$ is an integrally closed affine domain because $\cO(\mu^{-1}(1))$ is, so $Y_0 = \Spec Z_0$ is an irreducible normal affine variety.

By Richardson \cite[Thm.~16.4, Prop.~16.7]{Ric88}, a tuple $x = (x_1, \dots, x_{2g}) \in G^{2g}$ has closed $G$-orbit in $G^{2g}$ with finite $G$-stabilizer if and only if $x_1, \dots, x_{2g}$ lie in no common proper parabolic subgroup of $G$. By properness of the flag varieties $G / P_i$ for the standard maximal proper parabolic subgroups $P_1, \dots, P_{r_G} \subset G$, this irreducible locus $G^{2g}_{\mathrm{irr}} \subseteq G^{2g}$ is $G$-invariant and Zariski-open, and Luna's \'etale slice theorem \cite[III, \S 1, Thm., Cor.~1]{Lun73} shows that the trivial-$G_{\ad}$-stabilizer sublocus of $G^{2g}_{\mathrm{irr}}$ is Zariski-open in $G^{2g}$. Its intersection $\widetilde{U}_0$ with $\mu^{-1}(1)$ is therefore a $G$-invariant open subvariety of $\mu^{-1}(1)$ contained in $\mu^{-1}(1)^{\mathrm{sm}}$.

To see that $\widetilde{U}_0$ is nonempty, choose $A_1 \in T(\mathbb{C})$ generating a Zariski-dense subgroup of $T$. Then $Z_G(A_1) = Z_G(T) = T$, and every proper parabolic subgroup of $G$ containing $A_1$ is closed and therefore belongs to the finite set of proper parabolics containing $T$. In the dense open cell $B_+ B_- = U_+ T U_- \subset G$, pick $B_1 = u_+ t_1 u_-$ outside those finitely many parabolics such that $u_+$ has nonzero projection in every simple-root factor of $U_+ / [U_+, U_+]$. Then $(A_1, B_1)$ lies in no proper parabolic of $G$. Moreover, if $g \in G$ represents an element of $Z_{G_{\ad}}(A_1, B_1)$, then $g A_1 g^{-1} = A_1$ forces $g \in Z_G(A_1) = T$, and $g B_1 g^{-1} = B_1$ together with uniqueness of Gauss factorization in $U_+ \times T \times U_-$ gives $(g u_+ g^{-1}, t_1, g u_- g^{-1}) = (u_+, t_1, u_-)$, hence $g u_+ g^{-1} = u_+$, $\alpha_i(g) = 1$ for all $1 \le i \le r_G$, and $g \in Z(G)$, so $Z_{G_{\ad}}(A_1, B_1) = \{1\}$. Choosing $(A_2, B_2) \in G^2$ with $[A_2, B_2] = [A_1, B_1]^{-1}$ by Ree's commutator theorem \cite[Thm.]{Ree64} and setting $A_j = B_j = 1$ for $3 \le j \le g$ gives $(A_1, B_1, \dots, A_g, B_g) \in \widetilde{U}_0(\mathbb{C})$.

For every $x \in \widetilde{U}_0(\mathbb{C})$, the orbit $G \cdot x$ is the unique closed orbit in $\pi^{-1}(\pi(x))$ and has maximal orbit dimension $\dim G_{\ad} = D_G$, so $\pi^{-1}(\pi(x)) = G \cdot x \subseteq \widetilde{U}_0$. Thus $\widetilde{U}_0 = \pi^{-1}(U_0)$ is $G$-saturated under $\pi$, its image $U_0 = \pi(\widetilde{U}_0)$ is dense open in $Y_0$, and Luna's \'etale slice theorem \cite[III, \S 1, Thm., Cor.~1]{Lun73} shows that $\varpi \colon \widetilde{U}_0 \to U_0$ is an \'etale-locally trivial principal $G_{\ad}$-bundle onto a smooth variety $U_0$ of dimension $(2g - 1) D_G - D_G = 2\rho$.

Finally, let $y \in (Y_0 \setminus U_0)(\mathbb{C})$, and let $G \cdot x \subset \mu^{-1}(1)$ be the unique closed $G$-orbit in $\pi^{-1}(y)$. Because $G \cdot x$ is affine, $Z_G(x)$ is reductive. If $\dim Z_G(x) > 0$, then $Z_G(x)^\circ$ contains a nontrivial torus whose centralizer in $G$ is a proper Levi subgroup $L \subsetneq G$ containing all $2g$ coordinates of $x$, with associated parabolic subgroup $L \ltimes U_L$ satisfying
\[
\dim G - \dim L = 2 \dim U_L \ge 2 \dim Z(L)^\circ \ge 2.
\]
Up to $G$-conjugation there are finitely many standard proper Levi subgroups $L \subsetneq G$. For each standard Levi $L$, the simple coroots of $[L, L]$ form a subset of the $\mathbb{Z}$-basis $\{\alpha_1^\vee, \dots, \alpha_{r_G}^\vee\}$ of $X_*(T)$, so their $\mathbb{Z}$-span is a direct summand of $X_*(T)$ coinciding with $X_*\bigl((T \cap [L, L])^\circ\bigr)$, and $[L, L]$ is trivial or connected, simply connected, and semisimple. In either case, part~{\rm(i)} and the dimension computation above give $\dim\bigl(\mu_{[L, L]}^{-1}(1) /\!/ [L, L]\bigr) = 2(g - 1)\dim [L, L]$. Because the central isogeny $Z(L)^\circ \times [L, L] \twoheadrightarrow L$ has finite central kernel $K_L = Z(L)^\circ \cap [L, L]$ and central factors cancel in commutators, taking $[L, L]$-invariants and then $K_L^{2g}$-invariants gives a finite surjection
\[
(Z(L)^\circ)^{2g} \times \bigl(\mu_{[L, L]}^{-1}(1) /\!/ [L, L]\bigr) \;\twoheadrightarrow\; \bigl(\mu^{-1}(1) \cap L^{2g}\bigr) /\!/ L
\]
through which $\pi|_{\mu^{-1}(1) \cap L^{2g}}$ factors, so $\pi\bigl(\mu^{-1}(1) \cap L^{2g}\bigr) \subseteq Y_0$ has dimension at most
\begin{align*}
2g \dim Z(L)^\circ + 2(g - 1)\dim [L, L]
&= 2(g - 1)\dim L + 2 \dim Z(L)^\circ \\
&= 2\rho - 2(g - 1)(\dim G - \dim L) + 2 \dim Z(L)^\circ \\
&\le 2\rho - (4g - 6)\dim Z(L)^\circ \le 2\rho - 2.
\end{align*}

If instead $\dim Z_G(x) = 0$, then $x \in G^{2g}_{\mathrm{irr}} \cap \mu^{-1}(1)^{\mathrm{sm}}$ has nontrivial finite stabilizer $F = Z_{G_{\ad}}(x) \neq \{1\}$; because $\widetilde{U}_0$ is dense in the irreducible variety $\mu^{-1}(1)$ and $\operatorname{char}(\mathbb{C}) = 0$, shrinking a Luna \'etale slice for $\mu^{-1}(1)$ at $x$ yields a connected $F$-invariant $2\rho$-dimensional slice $S_x \subset G^{2g}_{\mathrm{irr}} \cap \mu^{-1}(1)^{\mathrm{sm}}$ on which $F$ acts faithfully, and hence faithfully and symplectically on $T_x S_x \cong H^1(\Sigma_g; \mathfrak{g}_{\Ad \varrho_x})$ via Goldman's pairing \cite[\S 1.7, Thm., \S 1.8]{Gol84}. Because every eigenvalue $\lambda \neq 1$ in $\Sp_{2\rho}(\mathbb{C})$ is paired with $\lambda^{-1}$ and $-1$ has even multiplicity, every $\gamma \in F \setminus \{1\}$ satisfies $\rk(\gamma - \mathrm{id}_{T_x S_x}) \ge 2$ and has no pseudo-reflections, so the non-free locus in $S_x / F$ has local codimension at least $2$ at the image of $x$, which maps \'etale-locally to $y \in Y_0$ \cite[III, \S 1, Thm.]{Lun73}; compare \cite[Thm.~7.1]{HSS24}. Hence $\codim_{Y_0}(Y_0 \setminus U_0) \ge 2$, proving~{\rm(ii)}.
\end{proof}

Write $K = \Frac(Z_0) = \mathbb{C}(Y_0)$ for the function field of $Y_0$.

\subsection{Braided handle algebras and Frobenius local freeness}\label{subsec:hopf-local-free}

Fix an odd integer $N \ge 3$ with $\gcd(N, 2 d_G d_{\mathrm{wt}}) = 1$ and a primitive $N$-th root of unity $\hat{\varepsilon} \in \mathbb{C}^\times$, and put $\varepsilon = \hat{\varepsilon}^{2 d_{\mathrm{wt}}}$, which is again a primitive $N$-th root of unity. Normalize the Weyl-invariant inner product $(-,-)$ on $Q \otimes_{\mathbb{Z}} \mathbb{Q}$ so that $(\alpha, \alpha) = 2$ for short roots in every simple factor of $G$, and set $d_\alpha = \frac{1}{2}(\alpha, \alpha) \in \{1, \dots, d_G\}$ for $\alpha \in \Phi$. For every simple root $\alpha_i$ and weight $\mu \in P$, one has $(\alpha_i, \mu) = d_{\alpha_i}\langle \mu, \alpha_i^\vee \rangle \in \mathbb{Z}$, so $(Q, P) \subseteq \mathbb{Z}$; since $d_{\mathrm{wt}} P \subseteq Q$, it follows that $d_{\mathrm{wt}}(\lambda, \mu) \in \mathbb{Z}$ for all $\lambda, \mu \in P$. Set $\varepsilon_\alpha = \varepsilon^{d_\alpha}$ for each $\alpha \in \Phi$. Because $\gcd(N, 2 d_G) = 1$ and $N \ge 3$ is odd, we have $d_G < N$, every $\varepsilon_\alpha$ is a primitive $N$-th root of unity with $\varepsilon_\alpha - \varepsilon_\alpha^{-1} \in \mathbb{C}^\times$, and the quantum integers
\[
[m]_{\varepsilon_\alpha} = \frac{\varepsilon_\alpha^m - \varepsilon_\alpha^{-m}}{\varepsilon_\alpha - \varepsilon_\alpha^{-1}}
\]
are nonzero for all $1 \le m < N$.

Over $\cA_0 = \mathbb{C}[\hat{q}, \hat{q}^{-1}]$ at $q = \hat{q}^{2 d_{\mathrm{wt}}}$, let $U_{\cA_0}^{\mathrm{lus}}(\mathfrak{g}) \subset U_{\mathbb{C}(\hat{q})}(\mathfrak{g})$ be Lusztig's weight-lattice divided-powers $\cA_0$-subalgebra of the rational weight-lattice quantum group $U_{\mathbb{C}(\hat{q})}(\mathfrak{g})$, generated over $\cA_0$ by $L_\lambda$ for $\lambda \in P$ and $E_i^{(k)}, F_i^{(k)}$ for $1 \le i \le r_G$ and $k \ge 1$, with $K_i = L_{\alpha_i}$, $q_\alpha = q^{d_\alpha}$ for $\alpha \in \Phi$, $q_i = q_{\alpha_i}$, counit $\epsilon_U(L_\lambda) = 1$, $\epsilon_U(E_i^{(k)}) = \epsilon_U(F_i^{(k)}) = 0$, and coproduct
\[
\Delta(L_\lambda) = L_\lambda \otimes L_\lambda, \qquad
\Delta(E_i) = E_i \otimes 1 + K_i \otimes E_i, \qquad
\Delta(F_i) = F_i \otimes K_i^{-1} + 1 \otimes F_i.
\]
It contains the Cartan divided powers $\genfrac{[}{]}{0pt}{0}{K_i; 0}{t}_{q_i} = \prod_{s=1}^t \frac{K_i q_i^{1-s} - K_i^{-1} q_i^{s-1}}{q_i^s - q_i^{-s}}$ for $t \ge 1$ via $[E_i^{(t)}, F_i^{(t)}]$ \cite[Ch.~31, \S 36.2]{Lus93}; specializing $\hat{q} \mapsto \hat{\varepsilon}$ and imposing the central relations $L_\lambda^N = 1$ for all $\lambda \in P$, where $\gcd(N, d_{\mathrm{wt}}) = 1$ identifies $\{L_\lambda\}_{\lambda \in P}$ with $\{L_\beta\}_{\beta \in Q}$, yields Lusztig's restricted divided-powers quantum group $U_\varepsilon^{\mathrm{lus}}(\mathfrak{g})$ over $\mathbb{C}$ with counit $\epsilon_U$ \cite[Ch.~35, \S 36.2]{Lus93}, \cite[\S 3.1, Thm.~3.2]{GJS25}. It contains the small quantum group $\mathfrak{u}_\varepsilon(\mathfrak{g})$ of dimension $N^{D_G}$, generated by $\{L_\lambda\}_{\lambda \in P}$ and $\{E_i, F_i\}_{i=1}^{r_G}$, as a normal Hopf subalgebra with Hopf quotient
\[
U_\varepsilon^{\mathrm{lus}}(\mathfrak{g}) \big/ U_\varepsilon^{\mathrm{lus}}(\mathfrak{g}) \mathfrak{u}_\varepsilon(\mathfrak{g})^+ \cong U(\mathfrak{g}),
\]
where $\mathfrak{u}_\varepsilon(\mathfrak{g})^+$ is the augmentation ideal of $\mathfrak{u}_\varepsilon(\mathfrak{g})$.

Since the Cartan matrices $A_\nu$ of the simple factors $G_\nu$ of $G \cong \prod_{\nu=1}^s G_\nu$ satisfy $\prod_{\nu=1}^s \det(A_\nu) = [P : Q] = d_{\mathrm{wt}}$ and $\gcd(N, 2 d_G d_{\mathrm{wt}}) = 1$, the pair $(G, N)$ satisfies \cite[Assumption~3.1]{GJS25}; let $\mathcal{C}_\varepsilon = \Rep^{\mathrm{int}}\bigl(U_\varepsilon^{\mathrm{lus}}(\mathfrak{g})\bigr)$ denote the balanced braided monoidal category of locally finite type-$1$ $U_\varepsilon^{\mathrm{lus}}(\mathfrak{g})$-modules, whose finite-dimensional objects form a full ribbon subcategory $\mathcal{C}_\varepsilon^{\mathrm{fd}} \subset \mathcal{C}_\varepsilon$, equipped with the braiding \cite[Ch.~32]{Lus93}, \cite[\S 3.1]{GJS25}
\[
\sigma_{W_1, W_2} = (\Theta_\varepsilon \circ \Upsilon_\varepsilon^{-1}) \circ \tau, \qquad
\Upsilon_\varepsilon(w_1 \otimes w_2) = \hat{\varepsilon}^{2 d_{\mathrm{wt}}(\mu, \nu)} w_1 \otimes w_2,
\]
for weight vectors $w_1 \in W_{1, \mu}$ and $w_2 \in W_{2, \nu}$ with $\mu, \nu \in P$, where $\tau$ is the vector-space flip and $\Theta_\varepsilon$ is the specialization of Lusztig's quasi-$R$-matrix. For every object $M \in \mathcal{C}_\varepsilon$, the subspace $M^{\mathfrak{u}_\varepsilon(\mathfrak{g})}$ carries a rational action of $G$, and
\[
M^{U_\varepsilon^{\mathrm{lus}}(\mathfrak{g})} = \bigl(M^{\mathfrak{u}_\varepsilon(\mathfrak{g})}\bigr)^G.
\]
Under the orthogonal simple-factor decomposition $G \cong \prod_{\nu=1}^s G_\nu$ with $P = \bigoplus_{\nu=1}^s P_\nu$ and $\gcd(N, 2 d_{G_\nu}) = 1$, let $\cO_\varepsilon(G) \cong \bigotimes_{\nu=1}^s \cO_\varepsilon(G_\nu)$ be the matrix-coefficient Hopf algebra of $\mathcal{C}_\varepsilon$, equipped factorwise with Lusztig's central quantum Frobenius Hopf embedding
\[
\Fr^* \colon \cO(G) \hookrightarrow Z\bigl(\cO_\varepsilon(G)\bigr)
\]
dual to the Frobenius pullback functor $\Fr^{\mathrm{pb}} \colon \Rep(G) \to \mathcal{C}_\varepsilon$ \cite[Thm.~7.2]{DCL94}.

Let $\cO_\varepsilon^{\mathrm{RE}}(G)$ be the braided reflection-equation algebra in $\mathcal{C}_\varepsilon$ obtained from $\cO_\varepsilon(G)$ by Majid transmutation \cite[Def.~4.17, \S 6.1, Cor.~6.4]{BBJ18a}, \cite[\S 3.3]{GJS25}: as an object of $\mathcal{C}_\varepsilon$ under the quantum coadjoint action of $U_\varepsilon^{\mathrm{lus}}(\mathfrak{g})$, $\cO_\varepsilon^{\mathrm{RE}}(G)$ coincides with $\cO_\varepsilon(G)$, with the same unit $1$ and counit algebra homomorphism $\epsilon \colon \cO_\varepsilon^{\mathrm{RE}}(G) \to \mathbb{C}$, and with multiplication twisted by $\sigma_{-,-}$. Write $I_1 = \ker(\epsilon)$, which is a two-sided ideal of $\cO_\varepsilon^{\mathrm{RE}}(G)$ and a $U_\varepsilon^{\mathrm{lus}}(\mathfrak{g})$-subobject. Let $\cD_\varepsilon(G) = \cA_\varepsilon(\Sigma_{1, 1}, G)$ be the single-handle algebra in $\mathcal{C}_\varepsilon$ whose underlying object is $\cO_\varepsilon^{\mathrm{RE}}(G) \otimes \cO_\varepsilon^{\mathrm{RE}}(G)$ with braided handle cross-multiplication \cite[\S 5.2]{BBJ18a}, and form the $g$-handle braided tensor product algebra
\[
\cB_\varepsilon = \cA_\varepsilon(\Sigma_{g, 1}, G) \cong \bigl(\cD_\varepsilon(G)\bigr)^{\widetilde{\otimes} g}
\]
in $\mathcal{C}_\varepsilon$. It carries the central Frobenius embedding $\Fr^* \colon \cO(G^{2g}) \hookrightarrow Z(\cB_\varepsilon)$ and the quantum moment map $\mu_\varepsilon \colon \cO_\varepsilon^{\mathrm{RE}}(G) \to \cB_\varepsilon$ satisfying $\mu_\varepsilon \circ \Fr^* = \Fr^* \circ \mu^*$ \cite[\S 4.1, \S 4.2]{GJS25}. Set
\begin{equation}\label{eq:moment-fiber-def}
J_\varepsilon = \cB_\varepsilon \mu_\varepsilon(I_1), \qquad
\cP_\varepsilon = \cB_\varepsilon / J_\varepsilon, \qquad
\Gamma\bigl(Y_0, \cA^{\mathrm{GJS}}_\varepsilon(\Sigma_g, G)\bigr) = (\cP_\varepsilon)^{U_\varepsilon^{\mathrm{lus}}(\mathfrak{g})}.
\end{equation}

Recall from \cite[Thm.~1.1, Cor.~1.3, Thm.~4.3, \S 5.2, Thm.~5.4]{BBJ18b} and \cite[Def.~3.8, Prop.~3.13, \S 4.2]{GJS25} how $(\cP_\varepsilon)^{U_\varepsilon^{\mathrm{lus}}(\mathfrak{g})}$ inherits an associative $\mathbb{C}$-algebra multiplication, right action on $\cP_\varepsilon$, and central $Z_0$-algebra structure. In $\mathcal{C}_\varepsilon$, the quantum moment map axiom states that
\begin{equation}\label{eq:qmm-axiom}
m_{\cB_\varepsilon} \circ (\mu_\varepsilon \otimes \mathrm{id}_{\cB_\varepsilon})
= m_{\cB_\varepsilon} \circ (\mathrm{id}_{\cB_\varepsilon} \otimes \mu_\varepsilon) \circ \cQ_{\cO_\varepsilon^{\mathrm{RE}}(G), \cB_\varepsilon},
\end{equation}
where the functorial field-goal half-braiding in $\mathcal{C}_\varepsilon$ \cite[Def.~4.17]{BBJ18a}, \cite[\S 4.2, Thm.~4.3]{BBJ18b},
\[
\cQ_{\cO_\varepsilon^{\mathrm{RE}}(G), M} \colon \cO_\varepsilon^{\mathrm{RE}}(G) \otimes M \longrightarrow M \otimes \cO_\varepsilon^{\mathrm{RE}}(G),
\]
induced on the coend $\cO_\varepsilon^{\mathrm{RE}}(G) = \int^{V \in \mathcal{C}_\varepsilon^{\mathrm{fd}}} V^* \otimes V$ via $V^* \otimes V \to \cO_\varepsilon^{\mathrm{RE}}(G)$ by the dinatural family $(\sigma_{M, V^*}^{-1} \otimes \mathrm{id}_V) \circ (\mathrm{id}_{V^*} \otimes \sigma_{V, M})$, acts on the unit object $\mathbf{1} \in \mathcal{C}_\varepsilon$ as the flip $u \otimes 1 \mapsto 1 \otimes u$. For any element $s \in \cB_\varepsilon$ whose coset $\bar{s} = s + J_\varepsilon$ lies in $(\cP_\varepsilon)^{U_\varepsilon^{\mathrm{lus}}(\mathfrak{g})} = \Hom_{\mathcal{C}_\varepsilon}(\mathbf{1}, \cP_\varepsilon)$, functoriality of $\cQ_{\cO_\varepsilon^{\mathrm{RE}}(G), -}$ applied to $\cB_\varepsilon \twoheadrightarrow \cP_\varepsilon$ and $\mathbf{1} \xrightarrow{\bar{s}} \cP_\varepsilon$ in $\mathcal{C}_\varepsilon$ yields
\[
\cQ_{\cO_\varepsilon^{\mathrm{RE}}(G), \cB_\varepsilon}(u \otimes s) \equiv s \otimes u \pmod{J_\varepsilon \otimes \cO_\varepsilon^{\mathrm{RE}}(G)}
\]
for every $u \in \cO_\varepsilon^{\mathrm{RE}}(G)$. Because $I_1 = \ker(\epsilon)$ is a two-sided ideal of $\cO_\varepsilon^{\mathrm{RE}}(G)$ and $\mu_\varepsilon$ is an algebra homomorphism, one has
\[
J_\varepsilon \cdot \mu_\varepsilon\bigl(\cO_\varepsilon^{\mathrm{RE}}(G)\bigr) = \cB_\varepsilon \mu_\varepsilon\bigl(I_1 \cO_\varepsilon^{\mathrm{RE}}(G)\bigr) \subseteq J_\varepsilon.
\]
Applying $m_{\cB_\varepsilon} \circ (\mathrm{id}_{\cB_\varepsilon} \otimes \mu_\varepsilon)$ and \eqref{eq:qmm-axiom} gives
\begin{equation}\label{eq:qmm-commutation}
\mu_\varepsilon(u) s - s \mu_\varepsilon(u) \in J_\varepsilon
\end{equation}
for all $u \in \cO_\varepsilon^{\mathrm{RE}}(G)$ and all $s \in \cB_\varepsilon$ with $s + J_\varepsilon \in (\cP_\varepsilon)^{U_\varepsilon^{\mathrm{lus}}(\mathfrak{g})}$. When $u \in I_1$, we also have $s \mu_\varepsilon(u) \in J_\varepsilon$, so $\mu_\varepsilon(u) s \in J_\varepsilon$ and $J_\varepsilon \cdot s \subseteq J_\varepsilon$; moreover, if $b + J_\varepsilon \in (\cP_\varepsilon)^{U_\varepsilon^{\mathrm{lus}}(\mathfrak{g})}$ as well, then $h \triangleright (bs) = \sum (h_{(1)} \triangleright b)(h_{(2)} \triangleright s) \equiv \epsilon_U(h) bs \pmod{\cB_\varepsilon J_\varepsilon + J_\varepsilon \cdot s}$ lies in $\epsilon_U(h) bs + J_\varepsilon$ for every $h \in U_\varepsilon^{\mathrm{lus}}(\mathfrak{g})$. Consequently, $(b + J_\varepsilon)(s + J_\varepsilon) = bs + J_\varepsilon$ makes $(\cP_\varepsilon)^{U_\varepsilon^{\mathrm{lus}}(\mathfrak{g})}$ an associative $\mathbb{C}$-algebra and $\cP_\varepsilon$ a $\bigl(\cB_\varepsilon, (\cP_\varepsilon)^{U_\varepsilon^{\mathrm{lus}}(\mathfrak{g})}\bigr)$-bimodule.

Moreover, for the maximal ideal $\mathfrak{m}_1 \subset \cO(G)$ of $1 \in G$, one has $\Fr^*(\mathfrak{m}_1) \subseteq I_1$ and $\Fr^*\bigl(\mu^*(\mathfrak{m}_1)\cO(G^{2g})\bigr) \subseteq J_\varepsilon$. By Proposition~\ref{prop:char-var}(i), $\cO\bigl(\mu^{-1}(1)\bigr) = \cO(G^{2g}) / \mu^*(\mathfrak{m}_1)\cO(G^{2g})$ acts centrally on $\cP_\varepsilon$ via $\Fr^*$, compatibly with the $\cO(\mu^{-1}(1))$-linear action of $\mathfrak{u}_\varepsilon(\mathfrak{g})$ and the $Z_0$-linear action of $U_\varepsilon^{\mathrm{lus}}(\mathfrak{g})$. Write $\widetilde{\cP}_\varepsilon$ for the quasi-coherent $\cO_{\mu^{-1}(1)}$-module associated to $\cP_\varepsilon$ and
\[
\cA^{\mathrm{GJS}}_\varepsilon(\Sigma_g, G) = (\pi_* \widetilde{\cP}_\varepsilon)^{U_\varepsilon^{\mathrm{lus}}(\mathfrak{g})}
\]
for the resulting sheaf of $\cO_{Y_0}$-algebras on $Y_0$. Lifting $f \in Z_0 = \cO(\mu^{-1}(1))^G$ by linear reductivity of $G$ to $\tilde{f} \in \cO(G^{2g})^G$, so that $\Fr^*(\tilde{f}) \in (\cB_\varepsilon)^{U_\varepsilon^{\mathrm{lus}}(\mathfrak{g})}$, defines a central algebra homomorphism
\[
\iota_{Z_0} \colon Z_0 \longrightarrow Z\bigl(\Gamma(Y_0, \cA^{\mathrm{GJS}}_\varepsilon(\Sigma_g, G))\bigr), \qquad
\iota_{Z_0}(f) = \Fr^*(\tilde{f}) + J_\varepsilon,
\]
and over $U_0$ the restriction $\cA^{\mathrm{GJS}}_\varepsilon(\Sigma_g, G)|_{U_0} = \bigl(\varpi_*(\widetilde{\cP}_\varepsilon|_{\widetilde{U}_0})\bigr)^{U_\varepsilon^{\mathrm{lus}}(\mathfrak{g})}$ is an Azumaya $\cO_{U_0}$-algebra of degree $N^\rho$ \cite[Thms.~1.1, 4.5, \S 4.3]{GJS25}.

\begin{lemma}\label{lem:hopf-local-free}
One has $\Fr^*\bigl(\cO(G)\bigr) \subseteq Z\bigl(\cO_\varepsilon^{\mathrm{RE}}(G)\bigr)$ and $\Fr^*\bigl(\cO(G^{2g})\bigr) \subseteq Z(\cB_\varepsilon)$. As modules over $\cO(G)$ and $\cO(G^{2g})$ via $\Fr^*$, both $\cO_\varepsilon(G)$ and $\cO_\varepsilon^{\mathrm{RE}}(G)$ are locally free of constant rank $N^{D_G}$, and $\cB_\varepsilon$ is locally free of constant rank $N^{2g D_G}$.
\end{lemma}

\begin{proof}
Decompose $G \cong \prod_{\nu=1}^s G_\nu$ into its simply connected simple factors, so $H_0 = \cO_\varepsilon(G) \cong \bigotimes_{\nu=1}^s \cO_\varepsilon(G_\nu)$ over $C = \Fr^*(\cO(G)) \cong \bigotimes_{\nu=1}^s \Fr^*(\cO(G_\nu)) \subseteq Z(H_0)$. Because $N \ge 3$ is odd and $\gcd(N, 2 d_{G_\nu}) = 1$ for every $\nu$, applying De~Concini and Lyubashenko \cite[Thm.~7.2]{DCL94} to each simple factor $G_\nu$ and tensoring over $\mathbb{C}$ shows that $H_0$ is a finitely generated projective $C$-module of constant rank $\prod_{\nu=1}^s N^{\dim G_\nu} = N^{D_G}$, hence locally free of constant rank $N^{D_G}$ over $G$.

Fix a reduced expression $w_0 = s_{i_1}\cdots s_{i_m}$ of the longest Weyl group element, with convex ordering $\beta_1, \dots, \beta_m$ of $\Phi_+$ \cite[\S 1.7, Prop.~1.7]{DCK90} and Lusztig's root vectors $E_{\beta_r} = T''_{i_1, 1}\cdots T''_{i_{r-1}, 1}(E_{i_r})$ and $F_{\beta_r} = T''_{i_1, 1}\cdots T''_{i_{r-1}, 1}(F_{i_r})$ defined via $T''_{i, 1}(L_\lambda) = L_{s_i(\lambda)}$, $T''_{i, 1}(E_i) = -F_i K_i^{-1}$, $T''_{i, 1}(F_i) = -K_i E_i$, and, for $i \neq j$,
\[
T''_{i, 1}(E_j) = \sum_{r + s = -\langle \alpha_j, \alpha_i^\vee \rangle} (-1)^r q_i^r E_i^{(s)} E_j E_i^{(r)}, \qquad
T''_{i, 1}(F_j) = \sum_{r + s = -\langle \alpha_j, \alpha_i^\vee \rangle} (-1)^r q_i^{-r} F_i^{(r)} F_j F_i^{(s)}
\]
\cite[37.1.3, \S 41.1]{Lus93}. Over $\mathbb{C}(\hat{q})$, Lusztig's quasi-$R$-matrix factors as the ordered product $\Theta = \Theta_{\beta_1}\Theta_{\beta_2}\cdots \Theta_{\beta_m}$ \cite[Thm.~4.1.2, Prop.~4.1.3, 24.1.2, 37.3.2, Prop.~38.2.3]{Lus93}, where for each $\beta = \beta_r$ the root factor $\Theta_\beta$ takes the form
\[
\sum_{k=0}^\infty (-1)^k q_\beta^{-k(k-1)/2} \frac{(q_\beta - q_\beta^{-1})^k}{[k]_{q_\beta}!} F_\beta^k \otimes E_\beta^k
= \sum_{k=0}^\infty (-1)^k q_\beta^{-k(k-1)/2} (q_\beta - q_\beta^{-1})^k [k]_{q_\beta}!\, \bigl(F_\beta^{(k)} \otimes E_\beta^{(k)}\bigr),
\]
whose right-hand divided-power series lies over $\cA_0 = \mathbb{C}[\hat{q}, \hat{q}^{-1}]$ in $U_{\cA_0}^{\mathrm{lus}}(\mathfrak{g})$. Upon specialization to $\hat{q} = \hat{\varepsilon}$, one has $[k]_{\varepsilon_\beta}! = 0$ for all $k \ge N$, while for $1 \le k \le N - 1$, because the simple-root divided powers in $T''_{i, 1}$ have degree at most $d_G < N$ and $[k]_{\varepsilon_\beta}! \in \mathbb{C}^\times$, the divided powers $F_\beta^{(k)}$ and $E_\beta^{(k)}$ lie in $\mathfrak{u}_\varepsilon(\mathfrak{g})^+$ and annihilate every Frobenius pullback $\Fr^{\mathrm{pb}}(V)$ for $V \in \Rep(G)$. Moreover, every weight of $\Fr^{\mathrm{pb}}(V)$ lies in $N P$, so for any weight $\mu \in P$ of any object $W \in \mathcal{C}_\varepsilon$, the Cartan factor $\Upsilon_\varepsilon^{\pm 1}$ acts by
\[
\hat{\varepsilon}^{\pm 2 d_{\mathrm{wt}}(N\lambda, \mu)} = \bigl(\hat{\varepsilon}^N\bigr)^{\pm 2 d_{\mathrm{wt}}(\lambda, \mu)} = 1,
\]
since $d_{\mathrm{wt}}(\lambda, \mu) \in \mathbb{Z}$ and $\hat{\varepsilon}^N = 1$. Therefore $\sigma_{\Fr^{\mathrm{pb}}(V), W}$, $\sigma_{W, \Fr^{\mathrm{pb}}(V)}$, $\sigma_{\Fr^{\mathrm{pb}}(V), W}^{-1}$, and $\sigma_{W, \Fr^{\mathrm{pb}}(V)}^{-1}$ all reduce to the vector-space flip \cite[Thm.~3.2]{GJS25}. Consequently, Majid transmutation on $\cO_\varepsilon^{\mathrm{RE}}(G)$, the braided handle cross-multiplication inside each handle factor $\cD_\varepsilon(G)$, and the $g$-fold braided tensor product in $\cB_\varepsilon \cong \bigl(\cD_\varepsilon(G)\bigr)^{\widetilde{\otimes} g}$ induce on $\cO_\varepsilon^{\mathrm{RE}}(G)$ and $\cB_\varepsilon$ the same left and right $\Fr^*(\cO(G))$- and $\Fr^*(\cO(G^{2g}))$-multiplications as ordinary componentwise multiplication in $H_0$ and $H_0^{\otimes 2g}$. Hence $\Fr^*(\cO(G)) \subseteq Z\bigl(\cO_\varepsilon^{\mathrm{RE}}(G)\bigr)$ and $\Fr^*(\cO(G^{2g})) \subseteq Z(\cB_\varepsilon)$, $\cO_\varepsilon^{\mathrm{RE}}(G)$ is locally free of constant rank $N^{D_G}$ over $G$, and $\cB_\varepsilon$ is locally free of constant rank $N^{2g D_G}$ over $G^{2g}$.
\end{proof}

\subsection{Big-cell global dimension and maximal Cohen--Macaulayness}\label{subsec:MCM-proof}

Consider the open big Bruhat cell $G^\circ = B_- B_+ = U_- T U_+ \subset G$. For each $1 \le i \le r_G$, choose a nonzero highest-weight vector $\bar{v}_{\varpi_i}$ of weight $\varpi_i$ in the irreducible $G$-representation $V(\varpi_i)$ of highest weight $\varpi_i$, let $\bar{\xi}_{\varpi_i} \in V(\varpi_i)^*$ be the dual functional vanishing on all weight spaces of weight different from $\varpi_i$ and satisfying $\langle \bar{\xi}_{\varpi_i}, \bar{v}_{\varpi_i} \rangle = 1$, and define $\Delta_i \in \cO(G)$ by $\Delta_i(g) = \langle \bar{\xi}_{\varpi_i}, g \bar{v}_{\varpi_i} \rangle$. Because $U_+$ fixes $\bar{v}_{\varpi_i}$ and $U_-$ fixes $\bar{\xi}_{\varpi_i}$, every $g = u_- t u_+ \in B_- B_+$ satisfies $\Delta_i(g) = \varpi_i(t) \neq 0$ with $\Delta_i(1) = 1$, whereas on every Bruhat stratum $B_- w B_+$ with $w \neq 1$ at least one $i$ satisfies $w(\varpi_i) < \varpi_i$ and $\Delta_i(g) = 0$. Thus $G^\circ$ is the principal affine open subvariety
\[
G^\circ = D_G(\Delta_{\mathrm{Bru}}) \subset G, \qquad
\Delta_{\mathrm{Bru}} = \prod_{i=1}^{r_G} \Delta_i \in \cO(G), \qquad
\Delta_{\mathrm{Bru}}(1) = 1,
\]
and its preimage under $\mu \colon G^{2g} \to G$ is the smooth principal affine open subvariety
\[
V^\circ = \mu^{-1}(G^\circ) = D_{G^{2g}}\bigl(\mu^*(\Delta_{\mathrm{Bru}})\bigr) \subset G^{2g}
\]
containing $\mu^{-1}(1)$. Also writing $\cB_\varepsilon$ for the quasi-coherent sheaf of $\cO_{G^{2g}}$-algebras associated to $\cB_\varepsilon$ via $\Fr^*$, set
\[
A^\circ = \cO_\varepsilon^{\mathrm{RE}}(G)\bigl[\Fr^*(\Delta_{\mathrm{Bru}})^{-1}\bigr], \qquad
B^\circ = \Gamma(V^\circ, \cB_\varepsilon) = \cB_\varepsilon\bigl[\Fr^*\bigl(\mu^*(\Delta_{\mathrm{Bru}})\bigr)^{-1}\bigr],
\]
and write $\mu_\varepsilon^\circ \colon A^\circ \to B^\circ$ for the localized quantum moment map. Because $\Fr^* \colon \cO(G) \hookrightarrow \cO_\varepsilon(G)$ is a Hopf algebra homomorphism, one has $\epsilon\bigl(\Fr^*(f)\bigr) = f(1)$ for every $f \in \cO(G)$; in particular $\epsilon\bigl(\Fr^*(\Delta_{\mathrm{Bru}})\bigr) = \Delta_{\mathrm{Bru}}(1) = 1$, so $\epsilon$ extends to an algebra homomorphism $\epsilon^\circ \colon A^\circ \to \mathbb{C}$ with augmentation ideal and trivial left $A^\circ$-module
\[
I_1^\circ = \ker(\epsilon^\circ) = I_1 A^\circ, \qquad
\mathbb{C}_\epsilon = A^\circ / I_1^\circ.
\]

Let $U_\varepsilon^{\mathrm{DK}}(\mathfrak{g})$ denote the unrestricted weight-lattice De~Concini--Kac $\mathbb{C}$-algebra at $\varepsilon$, generated by $L_\lambda$ for $\lambda \in P$ with $L_0 = 1$ and $L_\lambda L_\mu = L_{\lambda + \mu}$, together with $E_i, F_i$ for $1 \le i \le r_G$, subject to the quantum Serre relations and
\[
L_\lambda E_j = \varepsilon^{(\lambda, \alpha_j)} E_j L_\lambda, \qquad
L_\lambda F_j = \varepsilon^{-(\lambda, \alpha_j)} F_j L_\lambda, \qquad
E_i F_j - F_j E_i = \delta_{ij}\, \frac{K_i - K_i^{-1}}{\varepsilon_i - \varepsilon_i^{-1}},
\]
where $K_i = L_{\alpha_i}$ and $\varepsilon_i = \varepsilon_{\alpha_i}$. Let $U_\varepsilon^{\mathrm{DK}, \mathrm{ev}}(\mathfrak{g}) \subset U_\varepsilon^{\mathrm{DK}}(\mathfrak{g})$ denote the even weight-lattice De~Concini--Kac subalgebra generated by $L_{2\varpi_1}^{\pm 1}, \dots, L_{2\varpi_{r_G}}^{\pm 1}$, $E_i$, and $\widetilde{F}_i = F_i K_i^{-1}$ for $1 \le i \le r_G$, equipped with the restricted counit $\epsilon_U \colon U_\varepsilon^{\mathrm{DK}, \mathrm{ev}}(\mathfrak{g}) \to \mathbb{C}$ sending $L_{2\varpi_i} \mapsto 1$, $E_i \mapsto 0$, and $\widetilde{F}_i \mapsto 0$. With the reduced expression $w_0 = s_{i_1}\cdots s_{i_m}$ and convex ordering $\beta_1, \dots, \beta_m$ of $\Phi_+$ fixed in the proof of Lemma~\ref{lem:hopf-local-free}, where $m = |\Phi_+|$, let $E_{\beta_k}, F_{\beta_k} \in U_\varepsilon^{\mathrm{DK}}(\mathfrak{g})$ for $1 \le k \le m$ be the corresponding PBW root vectors defined via $T''_{i, 1}$ \cite[37.1.3]{Lus93}. For each $\beta_k = \sum_{i=1}^{r_G} n_i \alpha_i \in Q_+$, set $K_{\beta_k} = \prod_{i=1}^{r_G} K_i^{n_i}$ and $\widetilde{F}_{\beta_k} = F_{\beta_k} K_{\beta_k}^{-1} \in U_\varepsilon^{\mathrm{DK}, \mathrm{ev}}(\mathfrak{g})$, and define the central Frobenius subalgebra
\[
Z_{\Fr}^{\mathrm{ev}} = \mathbb{C}\bigl[\widetilde{F}_{\beta_1}^N, \dots, \widetilde{F}_{\beta_m}^N,\, L_{2\varpi_1}^{\pm N}, \dots, L_{2\varpi_{r_G}}^{\pm N},\, E_{\beta_1}^N, \dots, E_{\beta_m}^N\bigr] \subseteq Z\bigl(U_\varepsilon^{\mathrm{DK}, \mathrm{ev}}(\mathfrak{g})\bigr).
\]

\begin{lemma}\label{lem:big-cell-gldim}
There exists an isomorphism of $\mathbb{C}$-algebras $\varrho_\varepsilon^\circ \colon A^\circ \xrightarrow{\sim} U_\varepsilon^{\mathrm{DK}, \mathrm{ev}}(\mathfrak{g})$ satisfying $\epsilon_U \circ \varrho_\varepsilon^\circ = \epsilon^\circ$ and mapping $\Fr^*\bigl(\cO(G^\circ)\bigr)$ isomorphically onto $Z_{\Fr}^{\mathrm{ev}}$. Moreover, $A^\circ$ is two-sided Noetherian of global dimension $D_G$.
\end{lemma}

\begin{proof}
Let $A_{il} = \langle \alpha_i, \alpha_l^\vee \rangle$ be the Cartan matrix of $G$, so that $(\alpha_i, \alpha_j) = d_{\alpha_j} A_{ij} = d_{\alpha_i} A_{ji}$,
\[
K_i^2 = L_{2\alpha_i} = \prod_{l=1}^{r_G} L_{2\varpi_l}^{A_{il}},
\]
and the generators of $U_\varepsilon^{\mathrm{DK}, \mathrm{ev}}(\mathfrak{g})$ satisfy
\[
E_i \widetilde{F}_j - \varepsilon_i^{A_{ji}} \widetilde{F}_j E_i = \delta_{ij}\, \frac{1 - L_{-2\alpha_i}}{\varepsilon_i - \varepsilon_i^{-1}} \in \mathbb{C}\bigl[L_{2\varpi_1}^{\pm 1}, \dots, L_{2\varpi_{r_G}}^{\pm 1}\bigr].
\]
Factoring $U_\varepsilon^{\mathrm{DK}}(\mathfrak{g}) \cong \bigotimes_{\nu=1}^s U_\varepsilon^{\mathrm{DK}}(\mathfrak{g}_\nu)$ across the simple factors $G_\nu$ of $G$, where the bar automorphism $\hat{q} \mapsto \hat{q}^{-1}, L_\mu \mapsto L_{-\mu}$ conjugates $T''_{i, -1}$ to $T''_{i, 1}$ \cite[37.2.4]{Lus93}, in the PBW basis $F_{\beta_1}^{a_1} \cdots F_{\beta_m}^{a_m} L_\mu E_{\beta_m}^{b_m} \cdots E_{\beta_1}^{b_1}$ with $\mu \in P$ of $U_\varepsilon^{\mathrm{DK}}(\mathfrak{g})$ \cite[3.2.4]{Lus93}, \cite[Prop.~1.7]{DCK90}, \cite[\S 9, Thm.~9.3]{DCP93}, each $\widetilde{F}_{\beta_k} = F_{\beta_k} K_{\beta_k}^{-1}$ lies in the subalgebra generated by $\widetilde{F}_1, \dots, \widetilde{F}_{r_G}$ and the parity condition $\mu + \sum_{k=1}^m a_k \beta_k \in 2P$ cuts out a subspace stable under $L_{2\varpi_i}^{\pm 1}, E_i, \widetilde{F}_i$, so the ordered PBW monomials
\begin{equation}\label{eq:ev-PBW-basis}
\widetilde{F}_{\beta_1}^{a_1} \cdots \widetilde{F}_{\beta_m}^{a_m} L_{2\lambda} E_{\beta_m}^{b_m} \cdots E_{\beta_1}^{b_1}, \qquad
a_k, b_k \in \mathbb{Z}_{\ge 0},\quad \lambda \in P,
\end{equation}
form a $\mathbb{C}$-basis of $U_\varepsilon^{\mathrm{DK}, \mathrm{ev}}(\mathfrak{g})$. By \cite[Cor.~3.1]{DCK90}, \cite[Thm.~19.1]{DCP93} together with $(P, Q) \subseteq \mathbb{Z}$, the elements $E_{\beta_k}^N$, $F_{\beta_k}^N$, and $L_\mu^N$ for $\mu \in P$ are central in $U_\varepsilon^{\mathrm{DK}}(\mathfrak{g})$; since oddness of $N$ gives $N \mid \binom{N}{2}$, the elements $L_{2\varpi_i}^{\pm N}$ and
\[
\widetilde{F}_{\beta_k}^N = \varepsilon_{\beta_k}^{2\binom{N}{2}} F_{\beta_k}^N K_{\beta_k}^{-N} = F_{\beta_k}^N K_{\beta_k}^{-N}
\]
are central in $U_\varepsilon^{\mathrm{DK}, \mathrm{ev}}(\mathfrak{g})$. By \eqref{eq:ev-PBW-basis}, $Z_{\Fr}^{\mathrm{ev}}$ is a polynomial-Laurent domain of Krull dimension $2m + r_G = D_G$, over which $U_\varepsilon^{\mathrm{DK}, \mathrm{ev}}(\mathfrak{g})$ is a free module of rank $N^{D_G}$ on the monomials \eqref{eq:ev-PBW-basis} with $0 \le a_k, b_k < N$ and $\lambda \in \sum_{i=1}^{r_G} \{0, \dots, N - 1\}\varpi_i$.

To construct $\varrho_\varepsilon^\circ$, define the localized ring
\[
\cA_1 = \mathbb{C}[\hat{q}^{\pm 1}]\Bigl[\prod_{\alpha \in \Phi_+} (q_\alpha - q_\alpha^{-1})^{-1} \prod_{l=1}^{d_G} [l]_{q_\alpha}^{-1}\Bigr] \subset \mathcal{K} = \mathbb{C}(\hat{q}),
\]
which admits specialization $\hat{q} \mapsto \hat{\varepsilon}$ since $d_G < N$. Let $U_{\cA_1}^{\mathrm{DK}, \mathrm{ev}}(\mathfrak{g}) \subset U_{\mathcal{K}}(\mathfrak{g})$ be the $\cA_1$-subalgebra generated by $L_{2\varpi_i}^{\pm 1}, E_i, \widetilde{F}_i$; because $T''_{i, 1}$ and the rank-two PBW straightening laws of \cite[37.1.3]{Lus93}, \cite[\S 1.7, Prop.~1.7]{DCK90} involve simple-root divided powers of degree at most $d_G$, the same parity decomposition in $U_{\cA_1}^{\mathrm{DK}}(\mathfrak{g})$ makes $U_{\cA_1}^{\mathrm{DK}, \mathrm{ev}}(\mathfrak{g})$ a free $\cA_1$-module direct summand on \eqref{eq:ev-PBW-basis} specializing to $U_\varepsilon^{\mathrm{DK}, \mathrm{ev}}(\mathfrak{g})$. Let $\cO_{\cA_1}(G) \cong \bigotimes_{\nu=1}^s \cO_{\cA_1}(G_\nu)$ be Lusztig's coordinate Hopf algebra over $\cA_1$, whose finite-rank $\cA_1$-free cell subcoalgebras and $\cA_1$-invertible antipode (via $(\sum_{\alpha \in \Phi_+} \alpha, P) \subseteq \mathbb{Z}$) specialize factorwise to $\cO_\varepsilon(G)$ \cite[\S\S 29.1--29.2, 29.5.1]{Lus93}, \cite[\S 7.1]{DCL94}, \cite[\S 3.2]{GJS25}. Since $\Theta$ and $\Upsilon^{-1}$ factor across the orthogonal simple factors $G_\nu$, act $\cA_0$-linearly on integrable lattices over $U_{\cA_1}^{\mathrm{lus}}(\mathfrak{g}) = U_{\cA_0}^{\mathrm{lus}}(\mathfrak{g}) \otimes_{\cA_0} \cA_1$, and specialize directly to $\Theta_\varepsilon$ and $\Upsilon_\varepsilon^{-1}$ at $\hat{q} = \hat{\varepsilon}$, Majid transmutation \cite[Def.~4.17, \S 6.1]{BBJ18a}, \cite[\S 3.3]{GJS25} defines the reflection-equation algebra $\cO_{\cA_1}^{\mathrm{RE}}(G) \cong \bigotimes_{\nu=1}^s \cO_{\cA_1}^{\mathrm{RE}}(G_\nu)$ specializing factorwise to $\cO_\varepsilon^{\mathrm{RE}}(G)$.

Over $\mathcal{K}$, for $\mathcal{R}^{-1} = \Theta \circ \Upsilon^{-1}$ \cite[Thm.~4.1.2, Prop.~4.1.3, Ch.~32, Prop.~38.2.3]{Lus93} so that $\sigma_{W_1, W_2} = \tau \circ \mathcal{R}_{21}^{-1}$, Rosso's left double-braiding homomorphism \cite[Props.~9, 11]{Ros90}, \cite[Thm.~6.4]{JL92}, \cite[\S 9.4, Ex.~9.4.10]{Maj95}, \cite[Cor.~6.4]{BBJ18a}, \cite[\S 3.3.1]{GJS25},
\[
\varrho_{\mathcal{K}} \colon \cO_{\mathcal{K}}^{\mathrm{RE}}(G) \hookrightarrow U_{\mathcal{K}}(\mathfrak{g}), \qquad
\varrho_{\mathcal{K}}(c_{\xi, v}) = (\mathrm{id} \otimes c_{\xi, v})(\mathcal{R}_{21}^{-1} \mathcal{R}_{12}^{-1}),
\]
satisfies $\epsilon_U \circ \varrho_{\mathcal{K}} = \epsilon$ since $(\epsilon_U \otimes \mathrm{id})(\mathcal{R}_{21}^{-1} \mathcal{R}_{12}^{-1}) = \mathrm{id}$. Writing $\Theta = \Theta_{\beta_1}\cdots \Theta_{\beta_m}$ in the dual mixed ordered-product forms \cite[37.1.3, \S 41.1]{Lus93}
\begin{align*}
\widehat{\Theta} &= \widehat{\Theta}_{\beta_1}\cdots \widehat{\Theta}_{\beta_m}, & \widehat{\Theta}_\beta &= \sum_{k \ge 0} (-1)^k q_\beta^{-k(k - 1)/2} (q_\beta - q_\beta^{-1})^k\, F_\beta^k \otimes E_\beta^{(k)}, \\
\widehat{\Theta}' &= \widehat{\Theta}'_{\beta_1}\cdots \widehat{\Theta}'_{\beta_m}, & \widehat{\Theta}'_\beta &= \sum_{k \ge 0} (-1)^k q_\beta^{-k(k - 1)/2} (q_\beta - q_\beta^{-1})^k\, F_\beta^{(k)} \otimes E_\beta^k,
\end{align*}
so that $\mathcal{R}_{12}^{-1} = \widehat{\Theta}_{12} \circ \Upsilon_{12}^{-1}$ and $\mathcal{R}_{21}^{-1} = \widehat{\Theta}'_{21} \circ \Upsilon_{21}^{-1}$, for any integrable $U_{\cA_1}^{\mathrm{lus}}(\mathfrak{g})$-lattice $W$, weight vector $v \in W_\mu$, and $\xi \in W^*$, the second leg of $\mathcal{R}_{21}^{-1} \mathcal{R}_{12}^{-1}$ acts $\cA_1$-linearly on $W$ while the first leg is an $\cA_0$-linear combination of products
\[
E_{(\gamma')} L_{-\mu - \gamma} F_{(\gamma)} L_{-\mu} = q^{(\mu + \gamma, \gamma)} E_{(\gamma')} (F_{(\gamma)} K_\gamma^{-1}) L_{-2\mu} \in U_{\cA_1}^{\mathrm{DK}, \mathrm{ev}}(\mathfrak{g}),
\]
where $E_{(\gamma')} = E_{\beta_1}^{l_1}\cdots E_{\beta_m}^{l_m}$ and $F_{(\gamma)} = F_{\beta_1}^{k_1}\cdots F_{\beta_m}^{k_m}$ in $U_{\cA_1}^{\mathrm{DK}}(\mathfrak{g})$ have weights $\gamma', -\gamma$ with $\gamma, \gamma' \in Q_+$. Hence $\varrho_{\mathcal{K}}$ restricts to $\varrho_{\cA_1} \colon \cO_{\cA_1}^{\mathrm{RE}}(G) \to U_{\cA_1}^{\mathrm{DK}, \mathrm{ev}}(\mathfrak{g})$ and specializes at $\hat{q} = \hat{\varepsilon}$ via $(\widehat{\mathcal{R}}'_\varepsilon)_{21}^{-1} = \widehat{\Theta}'_{\varepsilon, 21} \circ \Upsilon_{\varepsilon, 21}^{-1}$ and $\widehat{\mathcal{R}}_{\varepsilon, 12}^{-1} = \widehat{\Theta}_{\varepsilon, 12} \circ \Upsilon_{\varepsilon, 12}^{-1}$ to
\[
\varrho_\varepsilon \colon \cO_\varepsilon^{\mathrm{RE}}(G) \longrightarrow U_\varepsilon^{\mathrm{DK}, \mathrm{ev}}(\mathfrak{g}), \qquad
\epsilon_U \circ \varrho_\varepsilon = \epsilon;
\]
compare \cite[\S\S 11--12]{DCP93}, \cite[\S 9]{LTV26}.

On any Frobenius pullback $W = \Fr^{\mathrm{pb}}(V_0)$ with $V_0 \in \Rep(G)$, every weight has the form $N\bar{\mu}$ with $\bar{\mu} \in P$, and $E_{\beta_r}^{(k_r)}|_{\Fr^{\mathrm{pb}}(V_0)} = 0$ and $F_{\beta_r}^{(l_r)}|_{\Fr^{\mathrm{pb}}(V_0)} = 0$ unless $k_r = N a_r$ and $l_r = N b_r$ with $a_r, b_r \in \mathbb{Z}_{\ge 0}$, in which case centrality of $F_{\beta_r}^N$ and $K_{\beta_r}^{-N}$ gives $E_{(\gamma')} = \prod_{r=1}^m (E_{\beta_r}^N)^{b_r}$ and $F_{(\gamma)} K_\gamma^{-1} = \prod_{r=1}^m (F_{\beta_r}^N K_{\beta_r}^{-N})^{a_r} = \prod_{r=1}^m (\widetilde{F}_{\beta_r}^N)^{a_r}$ at $\hat{q} = \hat{\varepsilon}$. Consequently, $\varrho_\varepsilon\bigl(\Fr^*(f)\bigr) \in Z_{\Fr}^{\mathrm{ev}}$ for all $f \in \cO(G)$. Taking $V_0 = V(\varpi_i)$ with highest-weight pair $(\bar{\xi}_{\varpi_i}, \bar{v}_{\varpi_i})$, every $E_\beta^{(k)}$ with $k \ge 1$ annihilates $\bar{v}_{\varpi_i}$ and every $F_\beta^{(l)} \bar{v}_{\varpi_i}$ with $l \ge 1$ has weight strictly below $N\varpi_i$ and is annihilated by $\bar{\xi}_{\varpi_i}$, leaving only the Cartan factors at weight $N\varpi_i$:
\[
\varrho_\varepsilon\bigl(\Fr^*(\Delta_i)\bigr) = L_{-N\varpi_i} L_{-N\varpi_i} = L_{2\varpi_i}^{-N} \in (Z_{\Fr}^{\mathrm{ev}})^\times.
\]
Hence $\varrho_\varepsilon\bigl(\Fr^*(\Delta_{\mathrm{Bru}})\bigr) = \prod_{i=1}^{r_G} L_{2\varpi_i}^{-N}$ is a central unit in $U_\varepsilon^{\mathrm{DK}, \mathrm{ev}}(\mathfrak{g})$, so $\varrho_\varepsilon$ extends uniquely to a $\mathbb{C}$-algebra homomorphism $\varrho_\varepsilon^\circ \colon A^\circ \to U_\varepsilon^{\mathrm{DK}, \mathrm{ev}}(\mathfrak{g})$ satisfying $\epsilon_U \circ \varrho_\varepsilon^\circ = \epsilon^\circ$ and $\varrho_\varepsilon^\circ\bigl(\Fr^*(\cO(G^\circ))\bigr) \subseteq Z_{\Fr}^{\mathrm{ev}}$.

For each $1 \le i \le r_G$, let $W_{\cA_1}(\varpi_i)$ be the Weyl $U_{\cA_1}^{\mathrm{lus}}(\mathfrak{g})$-lattice of highest weight $\varpi_i$ with highest-weight vector $v_{\varpi_i}$, set $w_i = F_i v_{\varpi_i}$ of weight $\varpi_i - \alpha_i$, which satisfies $E_i w_i = v_{\varpi_i}$, and let $\xi_{\varpi_i}, \eta_i \in W_{\cA_1}(\varpi_i)^*$ be the dual weight functionals normalized by $\langle \xi_{\varpi_i}, v_{\varpi_i} \rangle = 1$ and $\langle \eta_i, w_i \rangle = 1$. Since $E_{\beta_r} = E_i$ and $F_{\beta_r} = F_i$ whenever $\beta_r = \alpha_i$ \cite[Prop.~40.1.3]{Lus93}, specializing $c_{\xi_{\varpi_i}, v_{\varpi_i}}, c_{\eta_i, v_{\varpi_i}}, c_{\xi_{\varpi_i}, w_i}$ to $\cO_\varepsilon^{\mathrm{RE}}(G)$ and writing $\Delta_{i, \varepsilon}$ for the specialization of $c_{\xi_{\varpi_i}, v_{\varpi_i}}$, direct evaluation of $(\widehat{\mathcal{R}}'_\varepsilon)_{21}^{-1} \widehat{\mathcal{R}}_{\varepsilon, 12}^{-1}$ gives
\begin{gather*}
\varrho_\varepsilon(\Delta_{i, \varepsilon}) = L_{-2\varpi_i}, \qquad
\varrho_\varepsilon(c_{\eta_i, v_{\varpi_i}}) = -(\varepsilon_i - \varepsilon_i^{-1}) E_i L_{-2\varpi_i}, \\
\varrho_\varepsilon(c_{\xi_{\varpi_i}, w_i}) = -(\varepsilon_i - \varepsilon_i^{-1}) \varepsilon_i\, \widetilde{F}_i L_{-2\varpi_i + 2\alpha_i}.
\end{gather*}
Because $L_{2\varpi_i} = \varrho_\varepsilon^\circ\bigl(\Delta_{i, \varepsilon}^{N - 1} \Fr^*(\Delta_i)^{-1}\bigr)$ and $\varepsilon_i - \varepsilon_i^{-1} \in \mathbb{C}^\times$, all generators $L_{2\varpi_i}^{\pm 1}, E_i, \widetilde{F}_i$ lie in $\im(\varrho_\varepsilon^\circ)$, so $\varrho_\varepsilon^\circ \colon A^\circ \twoheadrightarrow U_\varepsilon^{\mathrm{DK}, \mathrm{ev}}(\mathfrak{g})$ is surjective.

Set $C^\circ = \Fr^*\bigl(\cO(G^\circ)\bigr) \cong \cO(G^\circ)$ and $Z_1 = \varrho_\varepsilon^\circ(C^\circ) \subseteq Z_{\Fr}^{\mathrm{ev}}$. Since $A^\circ$ is projective of rank $N^{D_G}$ over $C^\circ$ by Lemma~\ref{lem:hopf-local-free} and the finitely generated $\mathbb{C}$-algebra $Z_1$ is Noetherian, surjectivity of $\varrho_\varepsilon^\circ$ makes $U_\varepsilon^{\mathrm{DK}, \mathrm{ev}}(\mathfrak{g})$ and its $Z_1$-submodule $Z_{\Fr}^{\mathrm{ev}}$ module-finite over $Z_1$, so $\dim(Z_1) = \dim(Z_{\Fr}^{\mathrm{ev}}) = D_G = \dim(C^\circ)$ \cite[Thms.~9.3, 9.4(i)]{Mat89}; since the subring $Z_1 \subseteq Z_{\Fr}^{\mathrm{ev}}$ is a domain, $\ker(C^\circ \twoheadrightarrow Z_1)$ is a height-$0$ prime ideal of the domain $C^\circ$ \cite[Thm.~5.6]{Mat89}, giving $C^\circ \xrightarrow{\sim} Z_1$. Tensoring $\varrho_\varepsilon^\circ$ with $K_1 = \Frac(C^\circ)$ maps an $N^{D_G}$-dimensional $K_1$-space onto a $[\Frac(Z_{\Fr}^{\mathrm{ev}}) : K_1] N^{D_G}$-dimensional space, forcing $\Frac(Z_{\Fr}^{\mathrm{ev}}) = K_1$, $Z_1 = Z_{\Fr}^{\mathrm{ev}}$ by normality of $G^\circ$, and $\ker(\varrho_\varepsilon^\circ) = 0$ by $C^\circ$-projectivity of $A^\circ$. Thus $\varrho_\varepsilon^\circ \colon A^\circ \xrightarrow{\sim} U_\varepsilon^{\mathrm{DK}, \mathrm{ev}}(\mathfrak{g})$ is an isomorphism.

To determine $\gldim(A^\circ)$, set $A^{(0)} = U_\varepsilon^{\mathrm{DK}, \mathrm{ev}}(\mathfrak{g})$ and assign to each PBW monomial \eqref{eq:ev-PBW-basis} the total root height
\[
d_0 = \sum_{k=1}^m (a_k + b_k)\operatorname{ht}(\beta_k) \in \mathbb{Z}_{\ge 0}.
\]
For all $1 \le j, k \le m$, the difference $E_{\beta_j} \widetilde{F}_{\beta_k} - \varepsilon^{(\beta_j, \beta_k)} \widetilde{F}_{\beta_k} E_{\beta_j}$ has strictly smaller $d_0$-degree, whereas the Levendorskii--Soibelman straightening relations within $\{E_{\beta_k}\}$ and within $\{\widetilde{F}_{\beta_k}\}$ are $d_0$-homogeneous \cite[Prop.~1.7]{DCK90}, \cite[Thm.~9.3]{DCP93}; compare also \cite[Thm.~B]{BG97}. Thus $d_0$ defines an $\mathbb{N}$-filtration on $A^{(0)}$ whose associated graded algebra $A^{(1)} = \operatorname{gr}^{d_0} A^{(0)}$ satisfies
\[
E_{\beta_j} \widetilde{F}_{\beta_k} = \varepsilon^{(\beta_j, \beta_k)} \widetilde{F}_{\beta_k} E_{\beta_j}.
\]
In the Levendorskii--Soibelman law on $A^{(1)}$, the skew-commutator of $\widetilde{F}_{\beta_k}$ and $\widetilde{F}_{\beta_j}$ for $j < k$ is a polynomial in $\widetilde{F}_{\beta_{j+1}}, \dots, \widetilde{F}_{\beta_{k-1}}$ alone, and symmetrically for $E_{\beta_k}$ and $E_{\beta_j}$; hence filtering $A^{(1)}$ successively by $a_1, \dots, a_m$ and then by $b_1, \dots, b_m$ produces a chain of $2m + 1$ $\mathbb{N}$-filtrations
\[
A^{(0)} \leadsto A^{(1)} \leadsto A^{(2)} \leadsto \cdots \leadsto A^{(2m + 1)}
\]
whose final associated graded algebra $A^{(2m + 1)}$ is an $\varepsilon$-commutative skew polynomial ring in $2m$ variables over $\mathbb{C}[L_{2\varpi_1}^{\pm 1}, \dots, L_{2\varpi_{r_G}}^{\pm 1}]$. As a $D_G$-step iterated skew polynomial and Laurent extension of $\mathbb{C}$ with $D_G = r_G + 2m$, the algebra $A^{(2m + 1)}$ is two-sided Noetherian of global dimension $D_G$ \cite[Thms.~1.2.9, 1.4.5, 7.5.3(ii),(iii)]{MR01}. By \cite[Thm.~1.6.9, Cor.~7.6.18]{MR01} applied successively along the $2m + 1$ $\mathbb{N}$-filtrations on both sides, $A^\circ$ is two-sided Noetherian of left and right global dimension at most $D_G$. Conversely, because $A^\circ$ is centrally projective over $\cO(G^\circ)$ by Lemma~\ref{lem:hopf-local-free}, every projective left or right $A^\circ$-module resolution of $\mathbb{C}_\epsilon$ restricts to a projective $\cO(G^\circ)$-module resolution of $\mathbb{C}_\epsilon \cong \cO(G^\circ) / \mathfrak{m}_1^\circ$, where $\mathfrak{m}_1^\circ \subset \cO(G^\circ)$ is the maximal ideal of $1 \in G^\circ$; since $\cO_{G^\circ, 1}$ is regular of dimension $D_G$, both left and right projective dimensions satisfy
\[
D_G = \pd_{\cO(G^\circ)}(\mathbb{C}_\epsilon) \le \pd_{A^\circ}(\mathbb{C}_\epsilon) \le \gldim(A^\circ) \le D_G,
\]
establishing $\gldim(A^\circ) = D_G$.
\end{proof}

\begin{theorem}\label{thm:MCM}
\leavevmode
\begin{enumerate}
\item[\rm(i)] For all $i \ge 1$, one has $\Tor_i^{A^\circ}(B^\circ, \mathbb{C}_\epsilon) = 0$.
\item[\rm(ii)] The quantum moment fiber $\cP_\varepsilon$ has projective dimension $D_G$ over $\cO(V^\circ)$, is maximal Cohen--Macaulay and torsion-free over $\cO(\mu^{-1}(1))$, and $\Gamma\bigl(Y_0, \cA^{\mathrm{GJS}}_\varepsilon(\Sigma_g, G)\bigr)$ is torsion-free over $Z_0$.
\item[\rm(iii)] The global algebra $\Gamma\bigl(Y_0, \cA^{\mathrm{GJS}}_\varepsilon(\Sigma_g, G)\bigr)$ is a finitely generated $Z_0$-module and a two-sided Noetherian algebra, and $\iota_{Z_0}$ maps $Z_0$ isomorphically onto its center.
\end{enumerate}
\end{theorem}

\begin{proof}
By Lemma~\ref{lem:big-cell-gldim}, $A^\circ$ is left Noetherian of global dimension $D_G$. Since $\mathbb{C}_\epsilon = A^\circ / I_1^\circ$ is finitely generated, $\mathbb{C}_\epsilon$ admits a projective left $A^\circ$-module resolution of length $D_G$ in which every term is finitely generated:
\begin{equation}\label{eq:counit-res}
0 \longrightarrow P_{D_G} \xrightarrow{\;d_{D_G}\;} P_{D_G - 1} \longrightarrow \cdots \xrightarrow{\;d_1\;} P_0 \longrightarrow \mathbb{C}_\epsilon \longrightarrow 0.
\end{equation}
Set $R = \cO(V^\circ)$. Through $\Fr^* \colon R \hookrightarrow Z(B^\circ)$ on the left and $\mu_\varepsilon^\circ \colon A^\circ \to B^\circ$ on the right, $B^\circ$ is an $(R, A^\circ)$-bimodule. Form the complex $C_\bullet = B^\circ \otimes_{A^\circ} P_\bullet$ with differentials $\mathrm{id}_{B^\circ} \otimes d_i$. Since each $P_i$ is a direct summand of a finite free left $A^\circ$-module and $B^\circ$ is a finitely generated projective $R$-module by Lemma~\ref{lem:hopf-local-free}, each $C_i$ is a finitely generated projective $R$-module and each differential $\mathrm{id}_{B^\circ} \otimes d_i$ is $R$-linear. Moreover, $\Delta_{\mathrm{Bru}} - 1 \in \mathfrak{m}_1 \subset \cO(G)$ satisfies $\Fr^*(\Delta_{\mathrm{Bru}} - 1) \in I_1$, so
\[
\Fr^*\bigl(\mu^*(\Delta_{\mathrm{Bru}})\bigr) - 1 = \mu_\varepsilon\bigl(\Fr^*(\Delta_{\mathrm{Bru}} - 1)\bigr) \in J_\varepsilon.
\]
Hence $\Fr^*\bigl(\mu^*(\Delta_{\mathrm{Bru}})\bigr)$ acts as $1$ on $\cP_\varepsilon = \cB_\varepsilon / J_\varepsilon$, giving
\[
H_0(C_\bullet) = B^\circ \otimes_{A^\circ} \mathbb{C}_\epsilon = B^\circ / B^\circ \mu_\varepsilon^\circ(I_1^\circ) \cong \cP_\varepsilon\bigl[\Fr^*\bigl(\mu^*(\Delta_{\mathrm{Bru}})\bigr)^{-1}\bigr] = \cP_\varepsilon,
\]
while $H_i(C_\bullet) = \Tor_i^{A^\circ}(B^\circ, \mathbb{C}_\epsilon)$ for all $i \ge 1$.

For every $\bar{z} \in \mathfrak{m}_1^\circ \subset \cO(G^\circ)$, the element $z = \Fr^*(\bar{z}) \in Z(A^\circ) \cap I_1^\circ$ is central in $A^\circ$ and annihilates $\mathbb{C}_\epsilon$. Left multiplication $L_z \colon P_\bullet \to P_\bullet$ is therefore a left $A^\circ$-linear chain endomorphism lifting $0 \colon \mathbb{C}_\epsilon \to \mathbb{C}_\epsilon$, so there exist left $A^\circ$-linear maps $s_i \colon P_i \to P_{i+1}$ satisfying $L_z = d_{i+1} s_i + s_{i-1} d_i$ on $P_i$. Applying $B^\circ \otimes_{A^\circ} -$ and noting that for every $b \in B^\circ$ and $p \in P_i$,
\[
(\mathrm{id}_{B^\circ} \otimes L_z)(b \otimes_{A^\circ} p)
= b \otimes_{A^\circ} (z p)
= \bigl(b \cdot \mu_\varepsilon^\circ(z)\bigr) \otimes_{A^\circ} p
= \bigl(\Fr^*(\mu^*(\bar{z})) \cdot b\bigr) \otimes_{A^\circ} p,
\]
we see that multiplication by $\mu^*(\bar{z}) \in R$ on $C_\bullet$ is chain-homotopic to $0$ via $\mathrm{id}_{B^\circ} \otimes s_\bullet$, and therefore annihilates $H_i(C_\bullet)$ for every $0 \le i \le D_G$. By Proposition~\ref{prop:char-var}(i), the scheme-theoretic ideal $\mathfrak{p}_1 = \mu^*(\mathfrak{m}_1^\circ) R \subset R$ of $\mu^{-1}(1) \subset V^\circ$ is a prime ideal of height $D_G$. Since $\mathfrak{p}_1$ annihilates $H_i(C_\bullet)$, we have $\Supp_R\bigl(H_i(C_\bullet)\bigr) \subseteq V(\mathfrak{p}_1)$ for all $0 \le i \le D_G$.

Suppose for contradiction that $\mathcal{S} = \bigcup_{i=1}^{D_G} \Supp_R\bigl(H_i(C_\bullet)\bigr)$ is nonempty, and choose a minimal element $\mathfrak{q} \in \mathcal{S}$ with respect to inclusion. Because $\mathfrak{p}_1 \subseteq \mathfrak{q}$, the localization $(R_{\mathfrak{q}}, \mathfrak{m}_{\mathfrak{q}})$ of the smooth $\mathbb{C}$-algebra $R = \cO(V^\circ)$ is a regular local ring of dimension $\htid(\mathfrak{q}) \ge \htid(\mathfrak{p}_1) = D_G$. Since each $C_i$ is a finitely generated projective $R$-module, $(C_i)_{\mathfrak{q}}$ is a finitely generated free $R_{\mathfrak{q}}$-module for every $0 \le i \le D_G$; for $1 \le i \le D_G$, either $(C_i)_{\mathfrak{q}} = 0$ with $\depth_{R_{\mathfrak{q}}}(0) = +\infty$, or $(C_i)_{\mathfrak{q}} \neq 0$ with
\[
\depth_{R_{\mathfrak{q}}}\bigl((C_i)_{\mathfrak{q}}\bigr) = \depth(R_{\mathfrak{q}}) = \htid(\mathfrak{q}) \ge D_G \ge i.
\]
By exactness of localization, $H_i\bigl((C_\bullet)_{\mathfrak{q}}\bigr) \cong H_i(C_\bullet)_{\mathfrak{q}}$ is a finitely generated $R_{\mathfrak{q}}$-module for each $1 \le i \le D_G$, and minimality of $\mathfrak{q}$ in $\mathcal{S}$ implies $\Supp_{R_{\mathfrak{q}}}\bigl(H_i((C_\bullet)_{\mathfrak{q}})\bigr) \subseteq \{\mathfrak{m}_{\mathfrak{q}}\}$; whenever $H_i\bigl((C_\bullet)_{\mathfrak{q}}\bigr) \neq 0$, one therefore has $\mathfrak{m}_{\mathfrak{q}} \in \Ass_{R_{\mathfrak{q}}}\bigl(H_i((C_\bullet)_{\mathfrak{q}})\bigr)$ and $\depth_{R_{\mathfrak{q}}}\bigl(H_i((C_\bullet)_{\mathfrak{q}})\bigr) = 0$. Applying the Peskine--Szpiro acyclicity lemma \cite[Ch.~I, Lem.~1.8]{PS73}, \cite[Ex.~1.4.24]{BH98} to the finite free $R_{\mathfrak{q}}$-complex $(C_\bullet)_{\mathfrak{q}}$ forces $H_i(C_\bullet)_{\mathfrak{q}} \cong H_i\bigl((C_\bullet)_{\mathfrak{q}}\bigr) = 0$ for all $1 \le i \le D_G$, contradicting $\mathfrak{q} \in \mathcal{S}$. Thus $\Tor_i^{A^\circ}(B^\circ, \mathbb{C}_\epsilon) = 0$ for all $i \ge 1$, which proves~{\rm(i)}, and
\[
0 \longrightarrow C_{D_G} \longrightarrow C_{D_G - 1} \longrightarrow \cdots \longrightarrow C_0 \longrightarrow \cP_\varepsilon \longrightarrow 0
\]
is a projective $R$-module resolution of $\cP_\varepsilon$, so $\pd_R(\cP_\varepsilon) \le D_G$.

By Proposition~\ref{prop:char-var}(ii), the open subvariety $U_0 \subseteq Y_0$ is nonempty, and $\cA^{\mathrm{GJS}}_\varepsilon(\Sigma_g, G)|_{U_0} = \bigl(\varpi_*(\widetilde{\cP}_\varepsilon|_{\widetilde{U}_0})\bigr)^{U_\varepsilon^{\mathrm{lus}}(\mathfrak{g})}$ is an Azumaya $\cO_{U_0}$-algebra of degree $N^\rho \ge 1$ \cite[Thms.~1.1(4), 4.5, \S 4.3]{GJS25}; hence $\Gamma\bigl(W, \cA^{\mathrm{GJS}}_\varepsilon(\Sigma_g, G)\big|_W\bigr) \neq 0$ on every nonempty principal affine open $W \subseteq U_0$, forcing $\cP_\varepsilon \neq 0$ and $\Ass_R(\cP_\varepsilon) \neq \varnothing$. For any associated prime $\mathfrak{q} \in \Ass_R(\cP_\varepsilon)$, one has $\mathfrak{p}_1 \subseteq \operatorname{Ann}_R(\cP_\varepsilon) \subseteq \mathfrak{q}$, so $\htid(\mathfrak{q}) \ge \htid(\mathfrak{p}_1) = D_G$. On the regular local ring $R_{\mathfrak{q}}$, one has $\depth_{R_{\mathfrak{q}}}\bigl((\cP_\varepsilon)_{\mathfrak{q}}\bigr) = 0$ and $\pd_{R_{\mathfrak{q}}}\bigl((\cP_\varepsilon)_{\mathfrak{q}}\bigr) \le \pd_R(\cP_\varepsilon) \le D_G$, so the Auslander--Buchsbaum formula \cite[Thm.~1.3.3]{BH98} yields
\[
D_G \le \htid(\mathfrak{q}) = \depth(R_{\mathfrak{q}}) = \depth_{R_{\mathfrak{q}}}\bigl((\cP_\varepsilon)_{\mathfrak{q}}\bigr) + \pd_{R_{\mathfrak{q}}}\bigl((\cP_\varepsilon)_{\mathfrak{q}}\bigr) \le D_G.
\]
It follows that $\htid(\mathfrak{q}) = D_G$, $\pd_R(\cP_\varepsilon) = D_G$, and $\mathfrak{q} = \mathfrak{p}_1$ since $\mathfrak{p}_1 \subseteq \mathfrak{q}$ are both prime ideals of height $D_G$. Over $R$ and over the integral domain $\bar{R} = R / \mathfrak{p}_1 = \cO(\mu^{-1}(1))$, we obtain
\[
\Ass_R(\cP_\varepsilon) = \{\mathfrak{p}_1\}, \qquad
\Ass_{\bar{R}}(\cP_\varepsilon) = \{(0)\}.
\]

In particular, $(\cP_\varepsilon)_{\mathfrak{p}_1} \neq 0$, so $(\cP_\varepsilon)_{\mathfrak{q}} \neq 0$ for every prime $\mathfrak{q} \supseteq \mathfrak{p}_1$ in $R$. For every prime ideal $\bar{\mathfrak{q}} = \mathfrak{q} / \mathfrak{p}_1 \in \Spec(\bar{R})$, the regular local ring $R_{\mathfrak{q}}$ is Cohen--Macaulay of dimension $\htid(\mathfrak{q})$, so $\bar{R}_{\bar{\mathfrak{q}}} \cong R_{\mathfrak{q}} / \mathfrak{p}_1 R_{\mathfrak{q}}$ has dimension $\htid(\mathfrak{q}) - D_G$ \cite[Thm.~17.4(i)]{Mat89}; since $\mathfrak{p}_1$ annihilates $\cP_\varepsilon$, $(\cP_\varepsilon)_{\mathfrak{q}}$-regular sequences in $\mathfrak{m}_{\mathfrak{q}}$ correspond to $(\cP_\varepsilon)_{\bar{\mathfrak{q}}}$-regular sequences in $\mathfrak{m}_{\mathfrak{q}} / \mathfrak{p}_1 R_{\mathfrak{q}}$, and the Auslander--Buchsbaum formula over $R_{\mathfrak{q}}$ gives
\[
\depth_{\bar{R}_{\bar{\mathfrak{q}}}}\bigl((\cP_\varepsilon)_{\bar{\mathfrak{q}}}\bigr)
= \depth_{R_{\mathfrak{q}}}\bigl((\cP_\varepsilon)_{\mathfrak{q}}\bigr)
= \htid(\mathfrak{q}) - \pd_{R_{\mathfrak{q}}}\bigl((\cP_\varepsilon)_{\mathfrak{q}}\bigr)
\ge \htid(\mathfrak{q}) - D_G = \dim \bar{R}_{\bar{\mathfrak{q}}},
\]
so $\cP_\varepsilon$ is a maximal Cohen--Macaulay $\cO(\mu^{-1}(1))$-module. Because $\Ass_{\cO(\mu^{-1}(1))}(\cP_\varepsilon) = \{(0)\}$, every nonzero element of $\cO(\mu^{-1}(1))$ is a non-zero-divisor on $\cP_\varepsilon$; in particular, every nonzero element of $Z_0 = \cO(\mu^{-1}(1))^G \subseteq \cO(\mu^{-1}(1))$ acts injectively on $\cP_\varepsilon$ and hence on its $Z_0$-submodule $\Gamma\bigl(Y_0, \cA^{\mathrm{GJS}}_\varepsilon(\Sigma_g, G)\bigr) = (\cP_\varepsilon)^{U_\varepsilon^{\mathrm{lus}}(\mathfrak{g})}$. This proves~{\rm(ii)}.

Because $U_\varepsilon^{\mathrm{lus}}(\mathfrak{g})$ acts $Z_0$-linearly on the $Z_0$-torsion-free module $\cP_\varepsilon$, every nonzero $f \in Z_0$ satisfies
\begin{equation}\label{eq:inv-loc}
\bigl(\cP_\varepsilon[f^{-1}]\bigr)^{U_\varepsilon^{\mathrm{lus}}(\mathfrak{g})} = (\cP_\varepsilon)^{U_\varepsilon^{\mathrm{lus}}(\mathfrak{g})}[f^{-1}],
\end{equation}
embedding $\Gamma\bigl(Y_0, \cA^{\mathrm{GJS}}_\varepsilon(\Sigma_g, G)\bigr)$ into $\Gamma\bigl(Y_0, \cA^{\mathrm{GJS}}_\varepsilon(\Sigma_g, G)\bigr) \otimes_{Z_0} K$. Since $\cP_\varepsilon$ is finitely generated over the Noetherian ring $\bar{R} = \cO(\mu^{-1}(1))$ and $\mathfrak{u}_\varepsilon(\mathfrak{g})$ acts $\bar{R}$-linearly on $\cP_\varepsilon$, the rational $G$-module $\cP_\varepsilon^{\mathfrak{u}_\varepsilon(\mathfrak{g})}$ is generated over $\bar{R}$ by a finite-dimensional $G$-submodule $V \subset \cP_\varepsilon^{\mathfrak{u}_\varepsilon(\mathfrak{g})}$; by the Reynolds-projection argument in the proof of Proposition~\ref{prop:char-var}, the graded invariant algebra $\bigl(\bar{R} \otimes_{\mathbb{C}} \operatorname{Sym}(V)\bigr)^G$ is finitely generated over $\mathbb{C}$, so its degree-$1$ component $(\bar{R} \otimes_{\mathbb{C}} V)^G$ is finitely generated over its degree-$0$ subring $\bar{R}^G = Z_0$, and linear reductivity of $G$ gives a $Z_0$-module surjection
\[
(\bar{R} \otimes_{\mathbb{C}} V)^G \;\twoheadrightarrow\; \bigl(\cP_\varepsilon^{\mathfrak{u}_\varepsilon(\mathfrak{g})}\bigr)^G = \Gamma\bigl(Y_0, \cA^{\mathrm{GJS}}_\varepsilon(\Sigma_g, G)\bigr),
\]
making $\Gamma\bigl(Y_0, \cA^{\mathrm{GJS}}_\varepsilon(\Sigma_g, G)\bigr)$ a finitely generated $Z_0$-module and a two-sided Noetherian algebra; compare \cite[Thm.~1.1(3), Thm.~4.5]{GJS25}.

For every principal affine open $W = D_{Y_0}(f) \subseteq U_0$ with $0 \neq f \in Z_0$, $G$-saturation of $\widetilde{U}_0 = \pi^{-1}(U_0)$ from Proposition~\ref{prop:char-var}(ii) gives $\varpi^{-1}(W) = D_{\mu^{-1}(1)}(f) \subseteq \widetilde{U}_0$, so \eqref{eq:inv-loc} identifies
\[
\Gamma\bigl(Y_0, \cA^{\mathrm{GJS}}_\varepsilon(\Sigma_g, G)\bigr)[f^{-1}] = \Gamma\bigl(W, \cA^{\mathrm{GJS}}_\varepsilon(\Sigma_g, G)\big|_W\bigr).
\]
Since $\cA^{\mathrm{GJS}}_\varepsilon(\Sigma_g, G)|_{U_0}$ is an Azumaya $\cO_{U_0}$-algebra of degree $N^\rho \ge 1$ \cite[Thms.~1.1, 4.5]{GJS25}, $\iota_{Z_0}$ is injective and every central element $z \in Z\bigl(\Gamma(Y_0, \cA^{\mathrm{GJS}}_\varepsilon(\Sigma_g, G))\bigr)$ maps into $Z_0[f^{-1}]$ inside $\Gamma\bigl(Y_0, \cA^{\mathrm{GJS}}_\varepsilon(\Sigma_g, G)\bigr) \otimes_{Z_0} K$ for every $D_{Y_0}(f) \subseteq U_0$. By normality of $Y_0$ and $\codim_{Y_0}(Y_0 \setminus U_0) \ge 2$ from Proposition~\ref{prop:char-var}(ii), every height-$1$ prime ideal of $Z_0$ lies in $U_0$, so $\Gamma(U_0, \cO_{Y_0}) = Z_0$ \cite[Thm.~11.5]{Mat89} and $z \in \iota_{Z_0}(Z_0)$. This proves~{\rm(iii)}.
\end{proof}

\section{Division algebras and exact period--index saturation at roots of unity}\label{sec:division}

Retain the notation of Section~\ref{sec:MCM}, and write $\cA^{\mathrm{GJS}}_\varepsilon = \cA^{\mathrm{GJS}}_\varepsilon(\Sigma_g, G)$. By \cite[Thms.~1.1, 4.5, \S 4.3]{GJS25}, the restriction $\cA^{\mathrm{GJS}}_\varepsilon|_{U_0}$ is an Azumaya $\cO_{U_0}$-algebra of degree $N^\rho$, where $\rho = (g - 1) D_G$, so its generic localization
\[
\cD_{K, \varepsilon} = \Gamma\bigl(Y_0, \cA^{\mathrm{GJS}}_\varepsilon(\Sigma_g, G)\bigr) \otimes_{Z_0} K
\]
is a central simple algebra of degree $N^\rho$ over $K = \mathbb{C}(Y_0)$. In this section we compute the Brauer period and Schur index of $\cD_{K, \varepsilon}$ and establish Theorem~C{\rm(ii)}.

\subsection{Morita transport and the Cauchon Betti lift}\label{subsec:cauchon-betti}

Let $\kappa_0$ denote the $\Ad$-invariant symmetric bilinear form on $\mathfrak{g}$ whose restriction to $\mathfrak{t}$ is dual to the inner product $(-,-)$ of Section~\ref{subsec:hopf-local-free}, so that $\kappa_0(\alpha_i^\vee, H) = d_{\alpha_i}^{-1} \alpha_i(H)$ for all $H \in \mathfrak{t}$ and $1 \le i \le r_G$. On $G^{2g}$, let $\pi_{\mathrm{FR}}$ denote the Fock--Rosly--Alekseev--Malkin algebraic Poisson structure associated to the standard lower-Borel factorizable classical $r$-matrix $r_{\mathrm{AM}} \in \mathfrak{b}_- \otimes \mathfrak{b}_+$ satisfying $r_{\mathrm{AM}} + r_{\mathrm{AM}}^{21} = \Omega_{\kappa_0}$ with symmetric Cartan part $\frac{1}{2}\Omega_{\mathfrak{t}}$, where $\Omega_{\kappa_0} \in (\mathfrak{g} \otimes \mathfrak{g})^G$ and $\Omega_{\mathfrak{t}} \in \mathfrak{t} \otimes \mathfrak{t}$ are the Casimir elements of $\kappa_0$ and $\kappa_0|_{\mathfrak{t}}$ \cite[\S 2.2]{AM95}, \cite[\S 2.1, \S 4.1]{GJS25}. By \cite[Thm.~2]{AM95} and \cite[Thm.~1.1(2), Thm.~2.15, Prop.~4.3, Thm.~4.5]{GJS25}, with positive and negative Borel labels reversed relative to \cite[\S 2.1, Thm.~2.15]{GJS25}, the open subvariety $V^\circ = \mu^{-1}(G^\circ) \subset G^{2g}$ is a smooth $2g D_G$-dimensional symplectic leaf of $(G^{2g}, \pi_{\mathrm{FR}})$ whose symplectic $2$-form $\omega_{\mathrm{FR}} \in H^0(V^\circ, \Omega^2_{V^\circ/\mathbb{C}})$ pulls back on $\widetilde{U}_0 \subset \mu^{-1}(1) \subset V^\circ$ to $\omega_{\mathrm{FR}}|_{\widetilde{U}_0} = \varpi^* \omega_{\mathrm{AB}}$, where $\omega_{\mathrm{AB}}$ is the Atiyah--Bott--Goldman symplectic $2$-form on $U_0$ normalized by $\kappa_0$ \cite[\S 9]{AB83}, \cite[\S\S 1.7--1.8]{Gol84}, and $\cB_\varepsilon|_{V^\circ}$ is an Azumaya $\cO_{V^\circ}$-algebra of degree $b = N^{g D_G}$.

\begin{lemma}\label{lem:brauer-bimodule}
Over $\widetilde{U}_0$, the $\cO_{\widetilde{U}_0}$-module $\widetilde{\cP}_\varepsilon|_{\widetilde{U}_0}$ is locally free of constant rank $N^{(2g - 1) D_G}$ and induces an isomorphism of Azumaya $\cO_{\widetilde{U}_0}$-algebras
\begin{equation}\label{eq:morita-azumaya}
\cB_\varepsilon\big|_{\widetilde{U}_0} \otimes_{\cO_{\widetilde{U}_0}} \varpi^*\bigl(\cA^{\mathrm{GJS}}_\varepsilon\big|_{U_0}\bigr)^{\mathrm{op}}
\;\xrightarrow{\;\;\sim\;\;}\;
\cE nd_{\cO_{\widetilde{U}_0}}\bigl(\widetilde{\cP}_\varepsilon\big|_{\widetilde{U}_0}\bigr),
\end{equation}
so that $\varpi^*\bigl[\cA^{\mathrm{GJS}}_\varepsilon|_{U_0}\bigr] = \bigl[\cB_\varepsilon|_{\widetilde{U}_0}\bigr]$ in $\Br(\widetilde{U}_0)$.
\end{lemma}

\begin{proof}
Set $a = N^\rho = N^{(g - 1) D_G}$. By \eqref{eq:qmm-commutation} and \eqref{eq:inv-loc}, left multiplication by $\cB_\varepsilon$ and localized right multiplication by $(\cP_\varepsilon)^{U_\varepsilon^{\mathrm{lus}}(\mathfrak{g})}$ commute and equip $\widetilde{\cP}_\varepsilon|_{\widetilde{U}_0}$ with a left module structure over the Azumaya $\cO_{\widetilde{U}_0}$-algebra $\cB_\varepsilon|_{\widetilde{U}_0} \otimes_{\cO_{\widetilde{U}_0}} \varpi^*\bigl(\cA^{\mathrm{GJS}}_\varepsilon|_{U_0}\bigr)^{\mathrm{op}}$ of degree $b a = N^{g D_G} N^{(g - 1) D_G} = N^{(2g - 1) D_G}$.

Let $x \in \widetilde{U}_0(\mathbb{C})$ be any closed point, with image $y = \varpi(x) \in U_0(\mathbb{C})$. Because $\cB_\varepsilon|_{V^\circ}$ is Azumaya of degree $b = N^{g D_G}$, its fiber $\cB_{\varepsilon, x} = \cB_\varepsilon / \mathfrak{m}_x \cB_\varepsilon$ is isomorphic to $\End_{\mathbb{C}}(W_x)$ for a simple left $\cB_{\varepsilon, x}$-module $W_x$ of dimension $b$. Under the isomorphism $\varrho_\varepsilon^\circ \colon A^\circ \xrightarrow{\sim} U_\varepsilon^{\mathrm{DK}, \mathrm{ev}}(\mathfrak{g})$ of Lemma~\ref{lem:big-cell-gldim}, the ideal $\Fr^*(\mathfrak{m}_1^\circ) = \Fr^*(\cO(G^\circ)) \cap I_1^\circ$ maps onto $Z_{\Fr}^{\mathrm{ev}} \cap \ker(\epsilon_U)$, which is generated by $L_{2\varpi_i}^N - 1$, $\widetilde{F}_{\beta_k}^N$, and $E_{\beta_k}^N$. Because the Cartan matrix $A$ satisfies $\det(2A) = 2^{r_G} d_{\mathrm{wt}}$ coprime to $N$, the matrix $2A$ is invertible modulo $N$, and the relations $L_{2\varpi_i}^N = 1$, $\widetilde{F}_{\beta_k}^N = 0$, and $E_{\beta_k}^N = 0$ identify
\[
A^\circ / \Fr^*(\mathfrak{m}_1^\circ) A^\circ \;\xrightarrow{\;\;\sim\;\;}\; H = \mathfrak{u}_\varepsilon(\mathfrak{g}),
\]
mapping the image of $I_1^\circ$ onto the augmentation ideal $H^+$. Thus $\mu_\varepsilon^\circ$ equips $W_x$ with a left $H$-module structure compatible with the adjoint $H$-action on $\End_{\mathbb{C}}(W_x)$ \cite[Props.~3.29, 3.30]{GJS25}. Since $\dd\mu_x$ is surjective by Proposition~\ref{prop:char-var}, \cite[Lem.~3.31, Thm.~3.32, \S 4.3]{GJS25} shows that $W_x \cong H^{\oplus a}$ is a free left $H$-module of rank $b / N^{D_G} = a$. By Larson--Sweedler \cite[\S 2, Thm., p.~79]{LS69}, the space of left integrals $H^H \subset H$ is one-dimensional, so $\dim_{\mathbb{C}}(W_x^H) = a$. Under the identification $\cB_{\varepsilon, x} \cong W_x \otimes_{\mathbb{C}} W_x^*$, right multiplication by $H^+$ acts only on the second tensor factor $W_x^*$, so
\[
\cP_{\varepsilon, x} = \cB_{\varepsilon, x} \big/ \cB_{\varepsilon, x} H^+
\cong W_x \otimes_{\mathbb{C}} \bigl(W_x^* / W_x^* H^+\bigr)
\cong W_x \otimes_{\mathbb{C}} (W_x^H)^*.
\]
Since $\widetilde{U}_0$ is reduced, $\widetilde{\cP}_\varepsilon$ is coherent over $\cO_{\mu^{-1}(1)}$ by Lemma~\ref{lem:hopf-local-free}, and the fiber dimension $\dim_{\mathbb{C}}(\cP_{\varepsilon, x}) = \dim_{\mathbb{C}}(W_x)\dim_{\mathbb{C}}(W_x^H) = b a = N^{(2g - 1) D_G}$ is constant on $\widetilde{U}_0(\mathbb{C})$, Nakayama's lemma implies that $\widetilde{\cP}_\varepsilon|_{\widetilde{U}_0}$ is locally free over $\cO_{\widetilde{U}_0}$ of constant rank $b a$. The natural action homomorphism \eqref{eq:morita-azumaya} is therefore a morphism between Azumaya $\cO_{\widetilde{U}_0}$-algebras of equal rank $(ba)^2$, which is bijective on every residue-field fiber by central simplicity \cite[I, Thm.~5.1]{Gro68} and hence an isomorphism by Nakayama's lemma. Because $\cE nd_{\cO_{\widetilde{U}_0}}(\widetilde{\cP}_\varepsilon|_{\widetilde{U}_0})$ is trivial in $\Br(\widetilde{U}_0)$, \eqref{eq:morita-azumaya} yields $\varpi^*\bigl[\cA^{\mathrm{GJS}}_\varepsilon|_{U_0}\bigr] = \bigl[\cB_\varepsilon|_{\widetilde{U}_0}\bigr]$ in $\Br(\widetilde{U}_0)$.
\end{proof}

To express Brauer classes of cyclic symbol algebras in Betti cohomology for an arbitrary primitive $N$-th root of unity $\varepsilon$, fix $\zeta_N = e^{2\pi\sqrt{-1}/N} \in \mu_N(\mathbb{C})$. For any quasi-compact scheme $W$, let $\Br'(W) = H^2_{\text{\'et}}(W, \mathbb{G}_m)_{\mathrm{tors}}$ denote its cohomological Brauer group, into which $\Br(W)$ injects via $\Br(W) \hookrightarrow \Br'(W)$ \cite[I, \S 2]{Gro68} normalized to agree on generic fields with the crossed-product boundary map of \cite[Ch.~X, \S 5]{Ser79}, with $\Br(W) = \Br'(W) = H^2_{\text{\'et}}(W, \mathbb{G}_m)$ whenever $W$ is the spectrum of a field or a complete discrete valuation ring \cite[I, \S 2, Thm.~6.1; II, Cor.~1.5, Cor.~1.8, Cor.~2.2; III, \S 2]{Gro68}. Write $\varepsilon = \zeta_N^{r_\varepsilon}$ with $\gcd(r_\varepsilon, N) = 1$, choose $r_\varepsilon^* \in \mathbb{Z}$ satisfying $r_\varepsilon r_\varepsilon^* \equiv 1 \pmod N$, and for any smooth complex algebraic variety $W$ define the homomorphism
\begin{equation}\label{eq:psi-eps-def}
\psi_\varepsilon \colon H^2(W^{\mathrm{an}}, \mathbb{Z}) \longrightarrow \Br'(W)[N], \qquad
\psi_\varepsilon(\gamma) = \iota_{N*}\bigl(\gamma \otimes \zeta_N^{-r_\varepsilon^*}\bigr),
\end{equation}
where the Betti-to-\'etale map $H^2(W^{\mathrm{an}}, \mathbb{Z}) \otimes_{\mathbb{Z}} \mu_N \xrightarrow{\sim} H^2_{\text{\'et}}(W, \mu_N)$ is Artin's comparison isomorphism and $\iota_{N*} \colon H^2_{\text{\'et}}(W, \mu_N) \to \Br'(W)[N]$ is induced by the Kummer inclusion $\mu_N \hookrightarrow \mathbb{G}_m$ \cite[II, \S 1]{Gro68}. For any regular unit $u \in \cO(W)^\times$, let $c_{\mathbb{Z}}(u) \in H^1(W^{\mathrm{an}}, \mathbb{Z})$ be the pullback of the positive generator of $H^1(\mathbb{C}^\times, \mathbb{Z})$, which maps in $H^1(W^{\mathrm{an}}, \mathbb{C})$ to $(2\pi\sqrt{-1})^{-1}[\dd\log u]$ and under the Kummer connecting map to $c_{\mathbb{Z}}(u) \otimes \zeta_N \in H^1_{\text{\'et}}(W, \mu_N)$. For any $u, v \in \cO(W)^\times$, let $(u, v)_\varepsilon$ denote the degree-$N$ cyclic Azumaya $\cO_W$-algebra generated by $U, V$ subject to
\[
U^N = u, \qquad V^N = v, \qquad U V = \varepsilon V U.
\]
Because replacing $U$ by $U^{r_\varepsilon^*}$ yields $(u, v)_\varepsilon \cong (u^{r_\varepsilon^*}, v)_{\zeta_N}$, whose relation $U V = \zeta_N V U$ is opposite to $V U = \zeta_N U V$ in \cite[Ch.~XIV, \S 2, Prop.~5]{Ser79} and matches $\zeta_N^{-r_\varepsilon^*}$ in \eqref{eq:psi-eps-def}, cyclic-symbol compatibility \cite[Ch.~XIV, \S 2, Prop.~5]{Ser79} gives
\begin{equation}\label{eq:symbol-betti}
\psi_\varepsilon\bigl(c_{\mathbb{Z}}(u) \smile c_{\mathbb{Z}}(v)\bigr)
= (r_\varepsilon^* \bmod N)\, \bigl[(u, v)_{\zeta_N}\bigr]
= \bigl[(u, v)_\varepsilon\bigr] \in \Br(W)[N].
\end{equation}
Furthermore, since $\varepsilon = \hat{\varepsilon}^{2 d_{\mathrm{wt}}}$ with $\gcd(N, 2 d_{\mathrm{wt}}) = 1$, replacing $U$ by $U^{2 d_{\mathrm{wt}}}$ in $(u, v)_{\hat{\varepsilon}}$ gives
\[
(u, v)_{\hat{\varepsilon}} \cong (u^{2 d_{\mathrm{wt}}}, v)_\varepsilon, \qquad
\bigl[(u, v)_{\hat{\varepsilon}}\bigr] = (2 d_{\mathrm{wt}} \bmod N)\bigl[(u, v)_\varepsilon\bigr] \in \Br(W)[N].
\]

Over the ring $\cA_1$ of Lemma~\ref{lem:big-cell-gldim}, $\cA_1$-freeness of the cell subcoalgebras of $\cO_{\cA_1}(G)$ makes $\varrho_{\cA_1} \colon \cO_{\cA_1}^{\mathrm{RE}}(G) \hookrightarrow U_{\cA_1}^{\mathrm{DK}, \mathrm{ev}}(\mathfrak{g})$ injective; since $\varrho_{\cA_1}(\Delta_{i, q}) = L_{-2\varpi_i}$, $\varrho_{\cA_1}(c_{\eta_i, v_{\varpi_i}}) = -(q_i - q_i^{-1}) E_i L_{-2\varpi_i}$, and $\varrho_{\cA_1}(c_{\xi_{\varpi_i}, w_i}) = -(q_i - q_i^{-1}) q_i \widetilde{F}_i L_{-2\varpi_i + 2\alpha_i}$ with $q_i, q_i - q_i^{-1} \in \cA_1^\times$, the $\hat{q}$-commuting elements $\Delta_{1, q}, \dots, \Delta_{r_G, q}$ form a regular two-sided Ore set in $\cO_{\cA_1}^{\mathrm{RE}}(G)$ inducing an $\cA_1$-algebra isomorphism $\varrho_{\cA_1}^\circ \colon \cO_{\cA_1}^{\mathrm{RE}}(G)[\Delta_{1, q}^{-1}, \dots, \Delta_{r_G, q}^{-1}] \xrightarrow{\sim} U_{\cA_1}^{\mathrm{DK}, \mathrm{ev}}(\mathfrak{g})$, where $U_{\cA_1}^{\mathrm{DK}, \mathrm{ev}}(\mathfrak{g})$ is a left coideal subalgebra of $U_{\cA_1}^{\mathrm{DK}}(\mathfrak{g})$ satisfying $\Delta\bigl(U_{\cA_1}^{\mathrm{DK}, \mathrm{ev}}(\mathfrak{g})\bigr) \subseteq U_{\cA_1}^{\mathrm{DK}}(\mathfrak{g}) \otimes_{\cA_1} U_{\cA_1}^{\mathrm{DK}, \mathrm{ev}}(\mathfrak{g})$ via $\Delta(L_{2\varpi_i}^{\pm 1}) = L_{2\varpi_i}^{\pm 1} \otimes L_{2\varpi_i}^{\pm 1}$, $\Delta(E_i) = E_i \otimes 1 + K_i \otimes E_i$, and $\Delta(\widetilde{F}_i) = \widetilde{F}_i \otimes L_{-2\alpha_i} + K_i^{-1} \otimes \widetilde{F}_i$. On a single handle $g = 1$, let $\mu_1 \colon G^2 \to G$ denote the commutator morphism, with open symplectic leaf $V_1^\circ = \mu_1^{-1}(G^\circ) \subset G^2$ carrying the single-handle Fock--Rosly--Alekseev--Malkin Poisson structure $\pi_{\mathrm{FR}, 1}$ and symplectic $2$-form $\omega_{\mathrm{FR}, 1}$. Over $\cA_0 = \mathbb{C}[\hat{q}^{\pm 1}]$ at $q = \hat{q}^{2 d_{\mathrm{wt}}}$, braided handle untwisting identifies $\cD_{\cA_0}(G) = \cA_{\cA_0}(\Sigma_{1,1}, G)$ with the smash product $\cO_{\cA_0}(G) \# \cO_{\cA_0}^{\mathrm{RE}}(G)$ \cite[\S 4.1]{AGS95}, \cite[\S\S 6.4--6.5, Cor.~6.9]{BBJ18a}, \cite[\S 4.1]{GJS25}. In the classical untwisted smash-product coordinates on $G^2$ fixing $(1, 1) \in V_1^\circ$ \cite[\S 6.5, Cor.~6.9]{BBJ18a}, \cite[\S 4.1]{GJS25}, let $G^\circ_- = B_+ B_- \subset G$ be the opposite big Bruhat cell, define the nonempty open subvariety $U_{\mathrm{big}} = (G^\circ_- \times G^\circ) \cap V_1^\circ \subset G^2$ with factor projections $p_1 \colon U_{\mathrm{big}} \to G^\circ_-$ and $p_2 \colon U_{\mathrm{big}} \to G^\circ$, and let $\pi_{1, 0} \colon \widetilde{U}_{\mathrm{big}} \to U_{\mathrm{big}}$ be the irreducible finite \'etale $(\mathbb{Z}/2\mathbb{Z})^{r_G}$-cover defined by $z_{2, i}^2 = p_2^*(\Delta_i)$ for $1 \le i \le r_G$. For any skew-symmetric integer matrix $B \in \Mat_{2 D_G \times 2 D_G}(\mathbb{Z})$ and unital commutative ring $R$ with $v \in R^\times$, let $\cT_{B, R}(v)$ denote the quantum torus over $R$ generated by $Y_1^{\pm 1}, \dots, Y_{2 D_G}^{\pm 1}$ subject to $Y_i Y_j = v^{B_{ij}} Y_j Y_i$, write $\cT_B(v) = \cT_{B, \mathbb{C}}(v)$, and set $J_2 = \begin{pmatrix} 0 & 1 \\ -1 & 0 \end{pmatrix}$.

\begin{proposition}\label{prop:single-handle-cauchon}
There exist a genus-independent positive integer $m_{\mathrm{Cau}}(G) \ge 1$ depending only on $G$, with $m_{\mathrm{Cau}}(\SL_2) = 1$ and $M_{\mathrm{Cau}}(G) = 2 d_G d_{\mathrm{wt}} m_{\mathrm{Cau}}(G)$, a localization $\cA' \subset \mathcal{K} = \mathbb{C}(\hat{q})$ of $\cA_0$ whose inverted elements are nonzero at every primitive $N$-th root of unity $\hat{\varepsilon} \in \mathbb{C}^\times$ with $N \ge 3$ and $\gcd\bigl(N, M_{\mathrm{Cau}}(G)\bigr) = 1$, and a skew-symmetric integer matrix $\widehat{B}_{G, 1} \in \Mat_{2 D_G \times 2 D_G}(\mathbb{Z})$ of rank $2 D_G$ whose top positive skew invariant factor $d_0(G)$ over $\mathbb{Z}$ has every prime divisor dividing $M_{\mathrm{Cau}}(G)$, satisfying the following properties:
\begin{enumerate}
\item[\rm(i)] Over $\cA'$ with $m = |\Phi_+|$, the localized smash-product algebra $\mathcal{H}_{\cA'} = \cO_{\cA'}(G^\circ_-) \# U_{\cA'}^{\mathrm{DK}}(\mathfrak{g})$ containing $\cD_{\cA_0}(G)$ is a free $\cA'$-module and $4m$-step iterated Ore domain admitting Cauchon's $4m$-step Ore localization
\[
\mathcal{H}_{\cA'} \hookrightarrow \mathcal{H}_{\cA'}^{\mathrm{Cau}} \;\xrightarrow{\;\;\sim\;\;}\; \cT_{\widehat{B}_{G, 1}, \cA'}(\hat{q})
\]
inverting backward pivots $x_{4m}^{(4m)}, \dots, x_1^{(1)}$.
\item[\rm(ii)] For every integer $N \ge 3$ with $\gcd\bigl(N, M_{\mathrm{Cau}}(G)\bigr) = 1$ and every primitive $N$-th root of unity $\hat{\varepsilon}$ with $\varepsilon = \hat{\varepsilon}^{2 d_{\mathrm{wt}}}$, the specialization $\mathcal{H}_{\hat{\varepsilon}} = \mathcal{H}_{\cA'} \otimes_{\cA'} \mathbb{C}_{\hat{\varepsilon}}$ is an iterated Ore domain containing the central subalgebra $Z_{\Fr, 0} = \Fr^*\bigl(\cO(G^\circ_-)\bigr) \otimes Z_{\Fr}^{\mathrm{ev}}\bigl[L_{\varpi_1}^{\pm N}, \dots, L_{\varpi_{r_G}}^{\pm N}\bigr]$ with
\[
\Gamma\bigl(\widetilde{U}_{\mathrm{big}}, \pi_{1, 0}^* \cD_\varepsilon(G)\bigr) \cong \mathcal{H}_{\hat{\varepsilon}} \otimes_{Z_{\Fr, 0}} \cO(\widetilde{U}_{\mathrm{big}}),
\]
and there exists a nonempty principal affine open $W_1 \subseteq U_{\mathrm{big}}$ with restricted cover $\pi_1 \colon \widetilde{W}_1 \to W_1$ on which $(x_s^{(s)})^N \in \cO(\widetilde{W}_1)^\times$ for $1 \le s \le 4m$, $y_i = Y_i^N \in \cO(\widetilde{W}_1)^\times$ for $1 \le i \le 2 D_G$ satisfy $\mathbb{C}(\widetilde{W}_1) = \mathbb{C}(y_1, \dots, y_{2 D_G})$, and Cauchon localization induces an $\cO(\widetilde{W}_1)$-algebra isomorphism
\begin{equation}\label{eq:single-handle-cauchon-iso}
\Gamma\bigl(\widetilde{W}_1, \pi_1^* \cD_\varepsilon(G)\bigr)
\;\xrightarrow{\;\;\sim\;\;}\;
\cT_{\widehat{B}_{G, 1}}(\hat{\varepsilon}) \otimes_{\mathbb{C}[y_1^{\pm 1}, \dots, y_{2 D_G}^{\pm 1}]} \cO(\widetilde{W}_1).
\end{equation}
\end{enumerate}
\end{proposition}

\begin{proof}
Decomposing $G \cong \prod_{\nu=1}^s G_\nu$ into its simply connected simple factors, let $m_{\mathrm{DCL}}(G) = \max_{1 \le \nu \le s} m_{\mathrm{DCL}}(G_\nu) \ge d_G$ denote the maximum of the quantum Gauss-factorization integer bounds of De~Concini and Lyubashenko \cite[\S\S 4.2, 5, Prop.~5.1]{DCL94} across the simple factors $G_\nu$, taken to be $m_{\mathrm{DCL}}(\SL_2) = 1$ when $G = \SL_2$, and define the localized base ring
\[
\cA_{\mathrm{DCL}} = \mathbb{C}\bigl[\hat{q}^{\pm 1}\bigr]\Bigl[\prod_{\alpha \in \Phi_+} (q_\alpha - q_\alpha^{-1})^{-1} \prod_{l=1}^{m_{\mathrm{DCL}}(G)} [l]_{q_\alpha}^{-1}\Bigr] \subset \mathcal{K} = \mathbb{C}(\hat{q}).
\]
In the Weyl lattice $W_{\cA_{\mathrm{DCL}}}(-w_0 \varpi_i)$, let $v_{-\varpi_i}$ be a lowest-weight generator of weight $-\varpi_i$, set $w_i^- = E_i v_{-\varpi_i}$, and let $\xi_{-\varpi_i}, \eta_i^- \in W_{\cA_{\mathrm{DCL}}}(-w_0 \varpi_i)^*$ be the dual weight functionals normalized by $\langle \xi_{-\varpi_i}, v_{-\varpi_i} \rangle = 1$ and $\langle \eta_i^-, w_i^- \rangle = 1$, so the lowest-weight quantum Bruhat minors $\Delta_{i, q}^- = c_{\xi_{-\varpi_i}, v_{-\varpi_i}}$ specialize at $\hat{q} = 1$ to the minors $\Delta_i^-$ cutting out $G^\circ_- = B_+ B_- \subset G$. With Lusztig's coproduct acting on $\cO_{\cA_{\mathrm{DCL}}}(G)$ by $u \triangleright c_{\xi, v} = c_{\xi, u v}$, localizing the second factor of $\cD_{\cA_{\mathrm{DCL}}}(G)$ at the highest-weight quantum Bruhat minors $\Delta_{i, q} = c_{\xi_{\varpi_i}, v_{\varpi_i}}$ of Lemma~\ref{lem:big-cell-gldim}, adjoining $L_{\varpi_1}^{\pm 1}, \dots, L_{\varpi_{r_G}}^{\pm 1}$, and localizing the first factor at $\Delta_{1, q}^-, \dots, \Delta_{r_G, q}^-$ to $G^\circ_-$ yields via $\varrho_{\cA_1}^\circ$ and the left-coideal property of $U_{\cA_1}^{\mathrm{DK}, \mathrm{ev}}(\mathfrak{g})$ the smash product
\[
\mathcal{H} = \cO_{\cA_{\mathrm{DCL}}}(G^\circ_-) \# U_{\cA_{\mathrm{DCL}}}^{\mathrm{DK}}(\mathfrak{g}).
\]

For $c_i = c_{\xi_{-\varpi_i}, w_i^-}$ and $b_{\eta_i} = c_{\eta_i^-, v_{-\varpi_i}}$, set $\bar{c}_i = (\Delta_{i, q}^-)^{-1} c_i$ and $\bar{b}_i = b_{\eta_i} (\Delta_{i, q}^-)^{-1}$. Truncating $\Theta$ on $\Span(v_{-\varpi_i}, w_i^-)$ gives
\begin{gather*}
\Delta_{i, q}^- \Delta_{j, q}^- = \Delta_{j, q}^- \Delta_{i, q}^-, \qquad
\bar{b}_j \bar{c}_i = \bar{c}_i \bar{b}_j, \\
\Delta_{i, q}^- \bar{c}_j = q^{-(\varpi_i, \alpha_j)} \bar{c}_j \Delta_{i, q}^-, \qquad
\Delta_{i, q}^- \bar{b}_j = q^{-(\varpi_i, \alpha_j)} \bar{b}_j \Delta_{i, q}^-.
\end{gather*}
Applying \cite[1.2.1--1.2.5]{Lus93} and \cite[\S\S 4.2, 5, Prop.~5.1]{DCL94} on each simple factor $G_\nu$, the assignments $\theta_i \mapsto \bar{c}_i$ and $\theta_i \mapsto \bar{b}_i$ embed two copies $\cO_{\cA_{\mathrm{DCL}}}(U_\mp)$ of Lusztig's positive-part algebra $\mathbf{f}$ into $\cO_{\cA_{\mathrm{DCL}}}(G^\circ_-) \cong \bigotimes_{\nu=1}^s \cO_{\cA_{\mathrm{DCL}}}(G_{\nu, -}^\circ)$ with multiplication isomorphism
\[
\cO_{\cA_{\mathrm{DCL}}}(U_-) \otimes_{\cA_{\mathrm{DCL}}} \cA_{\mathrm{DCL}}\bigl[(\Delta_{1, q}^-)^{\pm 1}, \dots, (\Delta_{r_G, q}^-)^{\pm 1}\bigr] \otimes_{\cA_{\mathrm{DCL}}} \cO_{\cA_{\mathrm{DCL}}}(U_+) \;\xrightarrow{\;\;\sim\;\;}\; \cO_{\cA_{\mathrm{DCL}}}(G^\circ_-).
\]

Over the rank-$2 r_G$ quantum torus
\[
R_0 = \cA_{\mathrm{DCL}}\bigl[(\Delta_{1, q}^-)^{\pm 1}, \dots, (\Delta_{r_G, q}^-)^{\pm 1},\, L_{\varpi_1}^{\pm 1}, \dots, L_{\varpi_{r_G}}^{\pm 1}\bigr] \subset \mathcal{H},
\]
where
\begin{gather*}
L_\lambda \Delta_{i, q}^- = q^{-(\lambda, \varpi_i)} \Delta_{i, q}^- L_\lambda, \qquad
L_\lambda \bar{c}_i = q^{(\lambda, \alpha_i)} \bar{c}_i L_\lambda, \qquad
L_\lambda \bar{b}_i = \bar{b}_i L_\lambda, \\
[F_j, \Delta_{i, q}^-] = [F_j, \bar{b}_i] = 0, \qquad
[F_j, \bar{c}_i] = \delta_{ij} K_i^{-1},
\end{gather*}
define
\begin{gather*}
\widehat{F}_j = F_j K_j, \qquad
e^\flat_i = (q_i - q_i^{-1}) K_i^{-1} E_i - K_i^{-1} \bar{c}_i, \qquad
\widetilde{e}^\flat_i = (1 - q_i^{-2})^{-1} e^\flat_i, \\
M_i = K_i^{-1} \prod_{l=1}^{r_G} (\Delta_{l, q}^-)^{-A_{il}} \in R_0^\times, \qquad
Y^{(3)}_i = M_i^{-1} e^\flat_i.
\end{gather*}
Direct substitution gives
\begin{gather*}
[\widehat{F}_j, \bar{b}_i] = 0, \qquad
\widehat{F}_j \bar{c}_i - q^{(\alpha_i, \alpha_j)} \bar{c}_i \widehat{F}_j = \delta_{ij} q_i^2, \qquad
[e^\flat_i, \Delta_{j, q}^-] = 0, \\
L_\lambda \widetilde{e}^\flat_i = q^{(\lambda, \alpha_i)} \widetilde{e}^\flat_i L_\lambda, \qquad
\widetilde{e}^\flat_i F_j - q^{(\alpha_i, \alpha_j)} F_j \widetilde{e}^\flat_i = \delta_{ij}(1 - q_i^{-2})^{-1}.
\end{gather*}
Moreover, $E_i^2 v_{-\varpi_i} = 0$ gives $[e^\flat_i, \bar{c}_i] = 0$, while for $j \neq i$ the element $X_{ij} = K_i [e^\flat_i, \bar{c}_j] \in \cO_{\mathcal{K}}(U_-)_{\alpha_i + \alpha_j}$ satisfies $[F_k, X_{ij}] = 0$ for all $k$ and hence vanishes, so $[\widetilde{e}^\flat_i, \bar{c}_j] = [Y^{(3)}_i, \bar{c}_j] = 0$.

For $i \neq j$ and $\gamma = (1 - A_{ij})\alpha_i + \alpha_j$, vanishing of $r_k$ on the quantum Serre polynomial $S_{ij}$ in the free algebra \cite[Lem.~1.2.15, Prop.~1.4.3]{Lus93} gives $[F_k, K_\gamma S_{ij}(\widetilde{e}^\flat)] = 0$ for all $k$; in $K_\gamma S_{ij}(\widetilde{e}^\flat) \in \cO_{\mathcal{K}}(U_-) \otimes_{\mathcal{K}} U^+_{\mathcal{K}}$ the top $E$-degree term vanishes by $S_{ij}(E) = 0$, and the highest surviving $E$-height coefficients in $\cO_{\mathcal{K}}(U_-)$ have positive root weight, commute with all $F_k$, and vanish by \cite[Prop.~1.2.3]{Lus93}, so $\theta_i \mapsto \widehat{F}_i, \widetilde{e}^\flat_i, Y^{(3)}_i$ define homomorphisms $\mathbf{f} \to \mathcal{H}$ by symmetry of $(\alpha_i, \alpha_j)$. Finally, $[e^\flat_i, \bar{b}_j] = 0$ for $j \neq i$, whereas evaluating the lowest-weight $2 \times 2$ quantum minor
\[
\Delta_{i, q}^- c_{\eta_i^-, w_i^-} - q_i^{-1} b_{\eta_i} c_i = \prod_{l \neq i} (\Delta_{l, q}^-)^{-A_{il}}
\]
in $W_{\mathcal{K}}(-w_0 \varpi_i)^{\otimes 2}$ gives
\[
e^\flat_i \bar{b}_j - \bar{b}_j e^\flat_i = \delta_{ij}(q_i - q_i^{-1}) M_i, \qquad
\bar{b}_k Y^{(3)}_i - q^{(\alpha_i, \alpha_k)} Y^{(3)}_i \bar{b}_k = -\delta_{ik} q_i^2(q_i - q_i^{-1}).
\]

Fix a reduced expression $w_0 = s_{i_1} \cdots s_{i_m}$, with convex root ordering $\beta_1, \dots, \beta_m$ of $\Phi_+$ and, under the identification $\mathbf{f} \xrightarrow{\sim} U^+_{\mathcal{K}}(\mathfrak{g})$ sending $\theta_i \mapsto E_i$, Lusztig's orthogonal PBW root vectors $\theta_{\beta_k} = T''_{i_1, 1}\cdots T''_{i_{k-1}, 1}(\theta_{i_k}) \in \mathbf{f}$ for $1 \le k \le m$ \cite[37.1.3, 37.3.2, Prop.~38.2.3]{Lus93}. Because $(\theta_{\beta_k}, \theta^{\mathbf{a}} \theta^{\mathbf{b}})_{\mathrm{Lus}} = 0$ whenever all factors of $\theta^{\mathbf{a}}$ precede all factors of $\theta^{\mathbf{b}}$ unless one factor is $1$, Levendorskii--Soibelman convexity implies
\[
r(\theta_{\beta_k}) - \theta_{\beta_k} \otimes 1 - 1 \otimes \theta_{\beta_k} \in \Span_{> k}(\theta) \otimes \Span_{< k}(\theta), \qquad 1 \le k \le m,
\]
where $\Span_{> k}(\theta)$ and $\Span_{< k}(\theta)$ denote the subalgebras generated by $\{\theta_{\beta_l} : l > k\}$ and $\{\theta_{\beta_l} : l < k\}$. Moreover, for any two homomorphisms $\iota_+, \iota_- \colon \mathbf{f} \to \mathcal{H}$ satisfying $\iota_+(\theta_i)\iota_-(\theta_j) - q^{(\alpha_i, \alpha_j)} \iota_-(\theta_j)\iota_+(\theta_i) = \delta_{ij} \kappa_i$ with $\kappa_i \in \cA_{\mathrm{DCL}}^\times$, induction on degree gives for all homogeneous $x, y \in \mathbf{f}$ the bosonized commutation formula
\begin{equation}\label{eq:bosonized-comm}
\iota_+(x)\, \iota_-(y) = \sum q^{(\mathrm{wt}(x_{(1)}),\, \mathrm{wt}(y_{(2)}))}\, (x_{(2)}, y_{(1)}^*)'\, \iota_-(y_{(2)})\, \iota_+(x_{(1)}),
\end{equation}
where $r(x) = \sum x_{(1)} \otimes x_{(2)}$, $r(y) = \sum y_{(1)} \otimes y_{(2)}$, $*$ is the $\mathcal{K}$-algebra anti-involution of $\mathbf{f}$ fixing $\theta_i^* = \theta_i$ \cite[1.2.8]{Lus93}, and $(-,-)'$ is the rescaled form on $\mathbf{f}$ with $(\theta_i, \theta_j)' = \delta_{ij}\kappa_i$. Let $\bar{c}_{\beta_k}, \widehat{F}_{\beta_k}, F^{\mathbf{f}}_{\beta_k}, \widetilde{e}^\flat_{\beta_k}, Y^{(3)}_{\beta_k}, \bar{b}_{\beta_k}$ denote the images of $\theta_{\beta_k}$ under $\theta_i \mapsto \bar{c}_i, \widehat{F}_i, F_i, \widetilde{e}^\flat_i, Y^{(3)}_i, \bar{b}_i$. By symmetry of $(\alpha_i, \alpha_j)$ and $[\Delta_{l, q}^-, \widetilde{e}^\flat_i] = 0$, each $\widehat{F}_{\beta_k}$ and $Y^{(3)}_{\beta_k}$ is a single $R_0^\times$-multiple of $F^{\mathbf{f}}_{\beta_k}$ and $\widetilde{e}^\flat_{\beta_k}$, respectively, so the subalgebra generated over $R_0$ by $\{\bar{c}_{\beta_k}, \widehat{F}_{\beta_k}\}$ coincides with that generated over $R_0$ by $\{\bar{c}_{\beta_k}, F^{\mathbf{f}}_{\beta_k}\}$, and after adjoining $\{\widetilde{e}^\flat_{\beta_k}\}$ it also contains $\{Y^{(3)}_{\beta_k}\}$. By \eqref{eq:bosonized-comm} applied successively to $(\iota_+, \iota_-) = (\widehat{F}, \bar{c})$, $(\widetilde{e}^\flat, F)$, and $(\bar{b}, Y^{(3)})$, together with \cite[Prop.~1.7]{DCK90} on each simple factor $G_\nu$ and unitriangularity of $\widetilde{e}^\flat_i$ in $E_i$, adjoining the $4m$ root generators to $R_0$ in the four-block order
\[
\bar{c}_{\beta_1}, \dots, \bar{c}_{\beta_m},\quad
\widehat{F}_{\beta_m}, \dots, \widehat{F}_{\beta_1},\quad
\widetilde{e}^\flat_{\beta_m}, \dots, \widetilde{e}^\flat_{\beta_1},\quad
\bar{b}_{\beta_m}, \dots, \bar{b}_{\beta_1}
\]
presents $\mathcal{H} = R_{4m}$ as a $4m$-step iterated Ore extension $R_s = R_{s-1}[x_s; \sigma_s, \delta_s]$ over $R_0$.

At each step $1 \le s \le 4m$ of root $\gamma = \beta_{r_s}$, we have $\delta_s(R_0) = 0$, while $\sigma_s$ scales every preceding generator by an integer power of $\hat{q}$ since $2 d_{\mathrm{wt}}(\lambda, \mu) \in \mathbb{Z}$ for all $\lambda, \mu \in P$. Equipping $R_s$ on the four successive blocks with the $P$-gradings
\begin{align*}
\deg_1(\Delta_{l, q}^-) &= \varpi_l, & \deg_1(L_\lambda) &= -\lambda, & \deg_1(\bar{c}_{\beta_j}) &= \beta_j, \\
\deg_2(\Delta_{l, q}^-) &= -\varpi_l, & \deg_2(L_\lambda) &= \lambda, & \deg_2(\bar{c}_{\beta_j}) &= \beta_j, & \deg_2(\widehat{F}_{\beta_l}) &= -\beta_l, \\
\deg_3(\Delta_{l, q}^-) &= 0, & \deg_3(L_\lambda) &= -\lambda, & \deg_3(\bar{c}_{\beta_j}) &= 0, & \deg_3(F^{\mathbf{f}}_{\beta_j}) &= \beta_j, & \deg_3(\widetilde{e}^\flat_{\beta_l}) &= -\beta_l, \\
\deg_4(L_\lambda) &= 0, & \deg_4(\Delta_{l, q}^-) &= \varpi_l, & \deg_4(R_{2m}^{\mathrm{unip}}) &= 0, & \deg_4(Y^{(3)}_{\beta_j}) &= \beta_j, & \deg_4(\bar{b}_{\beta_l}) &= -\beta_l,
\end{align*}
where $R_{2m}^{\mathrm{unip}}$ is generated by $\{\bar{c}_{\beta_j}, \widehat{F}_{\beta_j}\}$ and hence $\deg_3(\widehat{F}_{\beta_j}) = \deg_4(\widetilde{e}^\flat_{\beta_j}) = 0$, every homogeneous element $w \in R_{s-1}$ on block $r \in \{1, 2, 3, 4\}$ satisfies $\sigma_s(w) = q^{(\gamma, \deg_r(w))} w$, with $\deg_1\bigl(\delta_s(w)\bigr) = \deg_1(w) + \gamma$ for $r = 1$ and $\deg_r\bigl(\delta_s(w)\bigr) = \deg_r(w) - \gamma$ for $r \in \{2, 3, 4\}$. Hence every step obeys Cauchon's skew-derivation relation
\[
\delta_s \circ \sigma_s = \hat{q}^{c_s} (\sigma_s \circ \delta_s), \qquad
c_s = \begin{cases} -4 d_{\mathrm{wt}} d_\gamma, & 1 \le s \le m, \\ 4 d_{\mathrm{wt}} d_\gamma, & m < s \le 4m. \end{cases}
\]
Furthermore, for $w_{k-1} = s_{i_1}\cdots s_{i_{k-1}}$ and $w_k = w_{k-1} s_{i_k}$, one has $w_{k-1}^{-1}(\beta_k) = \alpha_{i_k}$ while $w_{k-1}^{-1}(\beta_l) \in \Phi_-$ for $l < k$, and $w_k^{-1}(\beta_k) = -\alpha_{i_k}$ while $w_k^{-1}(\beta_l) \in \Phi_+$ for $l > k$. Comparing $\alpha_{i_k}$-coefficients shows that $\delta_s$ is nilpotent on all earlier generators in the same block, while on the preceding block \eqref{eq:bosonized-comm} strictly decreases $\operatorname{ht}(\mathrm{wt}(y))$ because $x_{(1)} = \theta_{\beta_k}$ forces $x_{(2)} = 1$ and belongs to the subtracted $\sigma_s$-term. Thus $\delta_s$ is locally nilpotent on $R_{s-1}$, with a finite nilpotency bound $n_{\max, s} \ge 0$ on the preceding generators depending only on $G$. Cauchon's deleting-derivations algorithm \cite[\S 2, Prop.~2.1.1; \S 3.2, Thm.~3.2.1]{Cau03} therefore identifies $\Frac(\mathcal{H})$ with the division ring of fractions of a quantum torus $\cT_{\widehat{B}_{G, 1}}(\hat{q})$ on $2 D_G$ generators $Y_1^{\pm 1}, \dots, Y_{2 D_G}^{\pm 1}$ for a skew-symmetric integer matrix $\widehat{B}_{G, 1} \in \Mat_{2 D_G \times 2 D_G}(\mathbb{Z})$ depending only on $G$, via backward substitutions of the finite polynomial form
\begin{equation}\label{eq:cauchon-subst}
\tilde{x} = \sum_{n=0}^{n_{\max, s}} \frac{(-1)^n \hat{q}^{c_s n(n - 1)/2}}{\prod_{j=1}^n (1 - \hat{q}^{j c_s})}\, y^{-n} \delta_s^n(x).
\end{equation}
Define the genus-independent integers
\[
m_{\mathrm{Cau}}(G) = m_{\mathrm{DCL}}(G)!\, \prod_{s=1}^{4m} (n_{\max, s}!), \qquad
M_{\mathrm{Cau}}(G) = 2 d_G d_{\mathrm{wt}} m_{\mathrm{Cau}}(G),
\]
where $m_{\mathrm{Cau}}(\SL_2) = 1$ is verified in Lemma~\ref{lem:sl2-single-handle}.

Let $\cA' \subset \mathcal{K}$ be the localization of $\cA_{\mathrm{DCL}}$ inverting $1 - \hat{q}^{j c_s}$ for $1 \le j \le n_{\max, s}$ and $1 \le s \le 4m$. Because $R_{0, \cA'} = R_0 \otimes_{\cA_{\mathrm{DCL}}} \cA'$ is free over $\cA'$, the $4m$-step iterated Ore extension $\mathcal{H}_{\cA'} = \mathcal{H} \otimes_{\cA_{\mathrm{DCL}}} \cA'$ is a free $\cA'$-module and iterated Ore domain. Proceeding downward for $s = 4m, \dots, 1$, local nilpotency of $\delta_s$ and $\hat{q}$-commutation with the already extracted skew-Laurent pivots $(x_t^{(t)})^{\pm 1}$ for $t > s$ make $\{(x_s^{(s)})^k\}_{k \ge 0}$ a regular two-sided Ore set without denominators in the stage-$(s + 1)$ $\cA'$-Cauchon algebra, whose base subalgebra $R_{s-1, \cA'}^{(s+1)}$ identifies over $\mathcal{K}$ with $R_{s-1, \mathcal{K}}$ by \cite[\S 3.2, Thm.~3.2.1]{Cau03} so that $\delta_s^{n_{\max, s} + 1}(x_t^{(s+1)}) = 0$ on its generators $x_t^{(s+1)}$ for $t < s$; hence the injective $\mathcal{K}$-algebra homomorphism $\varphi_s$ of \cite[\S 2, Prop.~2.1.1]{Cau03} maps each $x_t^{(s+1)}$ via \eqref{eq:cauchon-subst} into the $\cA'$-localization, while downward triangular back-substitution on $\varphi_s\bigl(\delta_s^k(x_t^{(s+1)})\bigr)$ for $k = n_{\max, s}, \dots, 0$ recovers $x_t^{(s+1)}$ over $\cA'$ using only $1 - \hat{q}^{j c_s} \in (\cA')^\times$ for $1 \le j \le n_{\max, s}$. This yields Cauchon's $4m$-step $\cA'$-algebra Ore localization $\mathcal{H}_{\cA'} \hookrightarrow \mathcal{H}_{\cA'}^{\mathrm{Cau}} \xrightarrow{\sim} \cT_{\widehat{B}_{G, 1}, \cA'}(\hat{q})$ inverting $x_{4m}^{(4m)}, \dots, x_1^{(1)}$, proving~{\rm(i)}.

For any integer $N \ge 3$ with $\gcd\bigl(N, M_{\mathrm{Cau}}(G)\bigr) = 1$ and any primitive $N$-th root of unity $\hat{\varepsilon}$ with $\varepsilon = \hat{\varepsilon}^{2 d_{\mathrm{wt}}}$, we have $N > n_{\max, s}$, each $\hat{\varepsilon}^{c_s}$ has order $N$, and $\cA'$ specializes into $\mathbb{C}$ at $\hat{q} = \hat{\varepsilon}$, presenting $\mathcal{H}_{\hat{\varepsilon}} = \mathcal{H}_{\cA'} \otimes_{\cA'} \mathbb{C}_{\hat{\varepsilon}}$ as an iterated Ore domain over $R_{0, \hat{\varepsilon}}$. Because $U_\varepsilon^{\mathrm{DK}}(\mathfrak{g})$ acts on $\Fr^*(\cO(G^\circ_-))$ via $\epsilon_U$ and the central Hopf subalgebra $Z_{\Fr}^{\mathrm{ev}}[L_{\varpi_1}^{\pm N}, \dots, L_{\varpi_{r_G}}^{\pm N}]$ of $U_\varepsilon^{\mathrm{DK}}(\mathfrak{g})$ \cite[\S 3.2]{DCP93} acts via $\epsilon_U$ on $\cO_\varepsilon(G^\circ_-)$, the subalgebra $Z_{\Fr, 0}$ is central in $\mathcal{H}_{\hat{\varepsilon}}$; since $N$ is odd, $P = 2P + N P$, so on the $(\mathbb{Z}/2\mathbb{Z})^{r_G}$-cover $\pi_{1, 0} \colon \widetilde{U}_{\mathrm{big}} \to U_{\mathrm{big}}$ with $p_2^*(\Delta_i)^{-1} = L_{2\varpi_i}^N$ under $\varrho_\varepsilon^\circ \circ \Fr^*$, setting $L_{\varpi_i} = z_{2, i}^{-1} L_{2\varpi_i}^{-(N - 1)/2}$ gives $L_{\varpi_i}^2 = L_{2\varpi_i}$ and $L_{\varpi_i}^N = z_{2, i}^{-1}$ and identifies $\Gamma(\widetilde{U}_{\mathrm{big}}, \pi_{1, 0}^* \cD_\varepsilon(G)) \cong \mathcal{H}_{\hat{\varepsilon}} \otimes_{Z_{\Fr, 0}} \cO(\widetilde{U}_{\mathrm{big}})$. Inducting downward for $s = 4m, \dots, 1$ inside the finite-dimensional central simple division ring $\mathcal{H}_{\hat{\varepsilon}} \otimes_{Z_{\Fr, 0}} \mathbb{C}(\widetilde{U}_{\mathrm{big}})$, specializing the stage-$(s + 1)$ $\cA'$-Cauchon algebra to $\hat{q} = \hat{\varepsilon}$ embeds it into that division ring with nonzero Ore pivot $x_s^{(s)} = x_s^{(s+1)} \neq 0$, making $x_s^{(s)}$ invertible there, and $(x_s^{(s)})^N$ commutes via $\sigma_{s, \hat{\varepsilon}}^N = \mathrm{id}$ and $\hat{\varepsilon}^N = 1$ with both the derivation-deleted stage-$s$ Cauchon subalgebra $R_{s-1, \hat{\varepsilon}}^{(s)}$ and the previously extracted skew-Laurent pivots $x_t^{(t)}$ for $t > s$, placing $(x_s^{(s)})^N$ in $\mathbb{C}(\widetilde{U}_{\mathrm{big}})^\times$. Inverting a $(\mathbb{Z}/2\mathbb{Z})^{r_G}$-invariant common denominator for $(x_1^{(1)})^{\pm N}, \dots, (x_{4m}^{(4m)})^{\pm N}$ defines a nonempty principal affine open $W_1 \subseteq U_{\mathrm{big}}$ with restricted cover $\pi_1 \colon \widetilde{W}_1 \to W_1$ on which $(x_s^{(s)})^N \in \cO(\widetilde{W}_1)^\times$, and $Y_1^{\pm 1}, \dots, Y_{2 D_G}^{\pm 1}$ together with $y_i = Y_i^N \in \cO(\widetilde{W}_1)^\times$ induce a surjection between torsion-free projective $\cO(\widetilde{W}_1)$-modules of equal rank $N^{2 D_G}$, hence the isomorphism \eqref{eq:single-handle-cauchon-iso}; since $Y_1^{\pm 1}, \dots, Y_{2 D_G}^{\pm 1}$ generate $\mathcal{D}_1 = \mathcal{H}_{\hat{\varepsilon}} \otimes_{Z_{\Fr, 0}} \mathbb{C}(\widetilde{W}_1)$ over $F_y = \mathbb{C}(y_1, \dots, y_{2 D_G}) \subseteq \mathbb{C}(\widetilde{W}_1)$, the bound $[\mathbb{C}(\widetilde{W}_1) : F_y] N^{2 D_G} = \dim_{F_y}(\mathcal{D}_1) \le N^{2 D_G}$ yields $\mathbb{C}(\widetilde{W}_1) = \mathbb{C}(y_1, \dots, y_{2 D_G})$.

Finally, let $P_0 \in \GL_{2 D_G}(\mathbb{Z})$ put $\widehat{B}_{G, 1}$ into skew normal form \cite[Thm.~IV.1]{New72} with diagonal blocks $\tilde{d}_1 J_2, \dots, \tilde{d}_{r'} J_2$ and $2 D_G - 2 r'$ zero rows. For every prime $p \nmid M_{\mathrm{Cau}}(G)$, the algebra $\cD_{\varepsilon_p}(G)|_{V_1^\circ}$ is Azumaya of PI-degree $p^{D_G}$ \cite[Thm.~1.1(2), Thm.~4.5]{GJS25}, whereas the right-hand side of \eqref{eq:single-handle-cauchon-iso} at $\hat{\varepsilon}_p$ has PI-degree $\prod_{k=1}^{r'} \bigl(p / \gcd(p, \tilde{d}_k)\bigr)$ \cite[Prop.~7.1]{DCP93}. Equating PI-degrees gives $r' = D_G$, $\rk(\widehat{B}_{G, 1}) = 2 D_G$, and $\gcd(p, \tilde{d}_k) = 1$ for all $1 \le k \le D_G$. In particular, every prime divisor of the top positive skew invariant factor $d_0(G)$ of $\widehat{B}_{G, 1}$ divides $M_{\mathrm{Cau}}(G)$, proving~{\rm(ii)}.
\end{proof}

\begin{lemma}\label{lem:single-handle-poisson}
There exists a universal sign $\varepsilon_0 \in \{+1, -1\}$ independent of $N$, $\hat{\varepsilon}$, and the simple factors of $G$ such that for every integer $N \ge 3$ with $\gcd\bigl(N, M_{\mathrm{Cau}}(G)\bigr) = 1$ and every primitive $N$-th root of unity $\hat{\varepsilon}$, the $(\hat{q}^{N^2} - 1)$-normalized deformation Poisson bracket $\{-,-\}_{\mathrm{def}}$ on $\cO(\widetilde{W}_1)$ at $\hat{q} = \hat{\varepsilon}$ satisfies
\[
\{y_i, y_j\}_{\mathrm{def}} = (\widehat{B}_{G, 1})_{ij} y_i y_j, \qquad
\bigl\{\Fr^*(f), \Fr^*(g)\bigr\}_{\mathrm{def}} = 4 \varepsilon_0 d_{\mathrm{wt}}\, \Fr^*\bigl(\{f, g\}_{\mathrm{FR}, 1}\bigr)
\]
for all $1 \le i, j \le 2 D_G$ and $f, g \in \cO(G^2)$, and under $\iota_{X_f}\omega = \dd f$ with $\{f, g\} = X_f(g)$ the dual logarithmic symplectic $2$-form $\omega_{\Fr, 1}$ on $\widetilde{W}_1$ satisfies
\[
\omega_{\Fr, 1}
= \sum_{1 \le i < j \le 2 D_G} \bigl(\widehat{B}_{G, 1}^{-1}\bigr)_{ij}\, \dd\log y_i \wedge \dd\log y_j
= \frac{\varepsilon_0}{4 d_{\mathrm{wt}}}\, \pi_1^* \omega_{\mathrm{FR}, 1}.
\]
\end{lemma}

\begin{proof}
Set $R_2 = \cA' / (\hat{q} - \hat{\varepsilon})^2$ with square-zero uniformizer $\epsilon = \hat{q} - \hat{\varepsilon} \bmod (\hat{q} - \hat{\varepsilon})^2$. Writing $\cO(\widetilde{W}_1) = Z_{\Fr, 0}[\bar{h}_1^{-1}]$ for a nonzero central denominator $\bar{h}_1 \in Z_{\Fr, 0}$, which satisfies $\bar{h}_1 \in Z\bigl(\cT_{\widehat{B}_{G, 1}}(\hat{\varepsilon})\bigr) \setminus \{0\}$ under $\mathcal{H}_{\hat{\varepsilon}} \hookrightarrow \cT_{\widehat{B}_{G, 1}}(\hat{\varepsilon}) \hookrightarrow \Frac(\mathcal{H}_{\hat{\varepsilon}})$ from \eqref{eq:single-handle-cauchon-iso}, and choosing a lift $\tilde{h}_1 \in \mathcal{H}_{R_2} = \mathcal{H}_{\cA'} \otimes_{\cA'} R_2$, freeness of $\mathcal{H}_{\cA'}$ and $\cT_{\widehat{B}_{G, 1}, \cA'}(\hat{q})$ over $\cA'$ together with the domain property of their specializations $\mathcal{H}_{\hat{\varepsilon}}$ and $\cT_{\widehat{B}_{G, 1}}(\hat{\varepsilon})$ from Proposition~\ref{prop:single-handle-cauchon} makes $\tilde{h}_1$ regular and $\{\tilde{h}_1^k\}_{k \ge 0}$ a regular two-sided Ore set in both $\mathcal{H}_{R_2}$ and $\mathcal{H}_{R_2}^{\mathrm{Cau}} = \mathcal{H}_{\cA'}^{\mathrm{Cau}} \otimes_{\cA'} R_2$ via $\tilde{h}_1^2 r = (r \tilde{h}_1 + 2[\tilde{h}_1, r])\tilde{h}_1$. Because $(x_s^{(s)})^N \in \cO(\widetilde{W}_1)^\times$ and $\epsilon^2 = 0$, downward induction on $s = 4m, \dots, 1$ makes each $x_s^{(s)}$ invertible in $\Lambda_2 = \mathcal{H}_{R_2}[\tilde{h}_1^{-1}]$, yielding a flat $R_2$-algebra isomorphism
\[
\Lambda_2 = \mathcal{H}_{R_2}[\tilde{h}_1^{-1}] \;\xrightarrow{\;\;\sim\;\;}\; \cT_{\widehat{B}_{G, 1}, R_2}(\hat{q})[\tilde{h}_1^{-1}].
\]
Since $\gcd(N, d_0(G)) = 1$ gives $Z\bigl(\cT_{\widehat{B}_{G, 1}}(\hat{\varepsilon})\bigr) = \mathbb{C}[y_1^{\pm 1}, \dots, y_{2 D_G}^{\pm 1}]$ \cite[Prop.~7.1]{DCP93} and hence $\mathbb{C}[y_1^{\pm 1}, \dots, y_{2 D_G}^{\pm 1}][\bar{h}_1^{-1}] = Z_{\Fr, 0}[\bar{h}_1^{-1}] = \cO(\widetilde{W}_1)$, this isomorphism reduces modulo $\epsilon$ to \eqref{eq:single-handle-cauchon-iso}.

Since multiplication by $\hat{q}^{N^2} - 1 \equiv N^2 \hat{\varepsilon}^{-1} \epsilon \pmod{(\hat{q} - \hat{\varepsilon})^2}$ maps $\Lambda_2 / \epsilon \Lambda_2$ bijectively onto $\epsilon \Lambda_2$ and $[\epsilon u, \tilde{g}] = 0$ whenever $\tilde{g} \bmod \epsilon \in \cO(\widetilde{W}_1)$, any $\bar{f}, \bar{g} \in \cO(\widetilde{W}_1)$ with lifts $\tilde{f}, \tilde{g} \in \Lambda_2$ determine a unique Poisson bracket $\{\bar{f}, \bar{g}\}_{\mathrm{def}} \in \cO(\widetilde{W}_1)$ by $[\tilde{f}, \tilde{g}] = (\hat{q}^{N^2} - 1)\{\bar{f}, \bar{g}\}_{\mathrm{def}}$ in $\epsilon \Lambda_2$, coinciding on $\cA'$-lifts with
\[
\{\bar{f}, \bar{g}\}_{\mathrm{def}} = \left.\frac{[\tilde{f}, \tilde{g}]}{\hat{q}^{N^2} - 1}\right|_{\hat{q} = \hat{\varepsilon}}
\]
independently of the choice of lifts and compatibly with \eqref{eq:single-handle-cauchon-iso} and $\cD_{\cA_0}(G) \to \Lambda_2$. Lifting $y_i$ to $\tilde{y}_i = Y_i^N$ in $\cT_{\widehat{B}_{G, 1}}(\hat{q})$ gives
\[
\tilde{y}_i \tilde{y}_j = \hat{q}^{N^2 (\widehat{B}_{G, 1})_{ij}} \tilde{y}_j \tilde{y}_i, \qquad
\{y_i, y_j\}_{\mathrm{def}} = (\widehat{B}_{G, 1})_{ij} y_i y_j.
\]
Decompose $G = \prod_{\nu=1}^s G_\nu$ into its simply connected simple factors, so that $\cD_{\cA_0}(G) \cong \bigotimes_{\nu=1}^s \cD_{\cA_0}(G_\nu)$ and $(G^2, \pi_{\mathrm{FR}, 1}) = \prod_{\nu=1}^s (G_\nu^2, \pi_{\mathrm{FR}, 1, G_\nu})$. On each simple factor $G_\nu$, because $\hat{q}^{N^2} - 1 \equiv N^2 \hat{\varepsilon}^{-1}(\hat{q} - \hat{\varepsilon}) \pmod{(\hat{q} - \hat{\varepsilon})^2}$ differs from $\hat{q} - \hat{\varepsilon}$ by a nonzero scalar, the classical degeneration of the $G_\nu$-Hamiltonian Frobenius Poisson order $(\cD_\varepsilon(G_\nu), \cO(G_\nu^2))$ identifies $\{-,-\}_{\mathrm{def}}$ on $\Fr^*(\cO(G_\nu^2))$ with $s_0(G_\nu)^{-1} \Fr^*\bigl(\{-,-\}_{\mathrm{FR}, 1, G_\nu}\bigr)$ for a nonzero scalar $s_0(G_\nu)$ \cite[\S 8]{DCL94}, \cite[Props.~3.24, 3.28, 4.3, \S 4.1]{GJS25}.

To compute $s_0(G_\nu)$ uniformly across all simple factors $G_\nu$, embed $\cO_{\cA_0}(G)$ into $\cD_{\cA_0}(G) \xrightarrow{\sim} \cO_{\cA_0}(G) \# \cO_{\cA_0}^{\mathrm{RE}}(G)$ \cite[\S 4.1]{AGS95}, \cite[\S\S 6.4--6.5, Cor.~6.9]{BBJ18a}, compatibly with specialization to $\hat{q} = 1$ and with $\Fr^* \colon \cO(G) \hookrightarrow Z\bigl(\cO_\varepsilon(G)\bigr)$ at $\hat{q} = \hat{\varepsilon}$ \cite[Prop.~3.24, \S 4.1]{GJS25}. For $q = \hat{q}^{2 d_{\mathrm{wt}}} = e^\hbar$, Lusztig's universal $R$-matrix $\mathcal{R} = \Upsilon \circ \Theta^{-1} = 1 + \hbar r_{\mathrm{cl}} + O(\hbar^2)$ has Cartan linear term $\Omega_{\mathfrak{t}}$ and root linear term $2 \sum_{\beta \in \Phi_+} d_\beta F_\beta \otimes E_\beta$; since $[E_i, F_i] = \alpha_i^\vee$ and $\kappa_0(\alpha_i^\vee, H) = d_{\alpha_i}^{-1} \alpha_i(H)$ give $\kappa_0(E_\beta, F_\beta) = d_\beta^{-1}$, one has $r_{\mathrm{cl}} + r_{\mathrm{cl}}^{21} = 2 \Omega_{\kappa_0}$ and $r_{\mathrm{cl}} = 2 r_{\mathrm{AM}}$. The expansion of the FRT relation $R_{12} T_1 T_2 = T_2 T_1 R_{12}$ at $\hbar = 0$ gives $[T_1, T_2] = -2\hbar [r_{\mathrm{AM}}, T_1 T_2] + O(\hbar^2)$, so for a universal sign $\varepsilon_0 \in \{+1, -1\}$ independent of $N$, $\hat{\varepsilon}$, and $\nu$, every $f_{\mathrm{cl}}, g_{\mathrm{cl}} \in \cO(G)$ with lifts $\tilde{f}, \tilde{g} \in \cO_{\cA_0}(G)$ satisfies
\[
\left.\frac{[\tilde{f}, \tilde{g}]}{q - q^{-1}}\right|_{\hat{q} = 1} = \varepsilon_0\, \{f_{\mathrm{cl}}, g_{\mathrm{cl}}\}_{\mathrm{FR}, 1}.
\]

Fix a simple root $\alpha_i$ in $G_\nu$, let $e_1 = v_{\varpi_i}$ and $e_2 = F_i v_{\varpi_i}$ in the Weyl lattice $V_{\cA_0}(\varpi_i)$ with highest-weight dual functional $\xi_1^*$ satisfying $\langle \xi_1^*, e_1 \rangle = 1$, and set $a_i = T_{11} = c_{\xi_1^*, e_1}$ and $b'_i = T_{12} = c_{\xi_1^*, e_2}$ in $\cO_{\cA_0}(G_\nu)$. Because $\xi_1^* \circ U^-_{-\eta} = 0$ and $U^+_\eta e_1 = 0$ for all $\eta \in Q_+ \setminus \{0\}$, the $(\xi_1^* \otimes \xi_1^*, e_2 \otimes e_1)$ matrix entry of $R_{12} T_1 T_2 = T_2 T_1 R_{12}$ has no off-diagonal terms and reads
\[
\hat{q}^{2 d_{\mathrm{wt}}(\varpi_i, \varpi_i)} b'_i a_i = \hat{q}^{2 d_{\mathrm{wt}}(\varpi_i - \alpha_i, \varpi_i)} a_i b'_i, \qquad
a_i b'_i = \hat{q}^{2 d_{\mathrm{wt}} d_{\alpha_i}} b'_i a_i = q^{d_{\alpha_i}} b'_i a_i.
\]
Hence $\{a_{i,\mathrm{cl}}, b'_{i,\mathrm{cl}}\}_{\mathrm{FR}, 1} = \frac{1}{2} \varepsilon_0 d_{\alpha_i} a_{i,\mathrm{cl}} b'_{i,\mathrm{cl}} \neq 0$.

At $\hat{q} = \hat{\varepsilon}$, one has $\Fr^*(a_{i,\mathrm{cl}}) = a_i^N$; moreover, because $\alpha_i$ is simple and $\xi_1^*$ vanishes off weight $\varpi_i$, a PBW element $F^{(m)} u_0 E^{(k)} \in U_\varepsilon^{\mathrm{lus}}(\mathfrak{g}_\nu)$ pairs nontrivially between $(\xi_1^*)^{\otimes N}$ and $e_2^{\otimes N}$ only when $m = 0$ and $E^{(k)} = E_i^{(N)}$, where $\mathrm{wt}(E_i^{(a_t)} e_2) = \varpi_i + (a_t - 1)\alpha_i$ forces $(a_1, \dots, a_N) = (1, \dots, 1)$ in $\Delta^{(N-1)}(E_i^{(N)})$ and gives $\Fr^*(b'_{i,\mathrm{cl}}) = (b'_i)^N$. In $\cO_{\cA_0}(G_\nu)$ the lifts $a_i^N$ and $(b'_i)^N$ satisfy $a_i^N (b'_i)^N = \hat{q}^{2 d_{\mathrm{wt}} d_{\alpha_i} N^2} (b'_i)^N a_i^N$, and dividing $[a_i^N, (b'_i)^N]$ by $\hat{q}^{N^2} - 1$ at $\hat{q} = \hat{\varepsilon}$ yields
\[
\bigl\{\Fr^*(a_{i,\mathrm{cl}}), \Fr^*(b'_{i,\mathrm{cl}})\bigr\}_{\mathrm{def}}
= 2 d_{\mathrm{wt}} d_{\alpha_i}\, \Fr^*(a_{i,\mathrm{cl}} b'_{i,\mathrm{cl}})
= 4 \varepsilon_0 d_{\mathrm{wt}}\, \Fr^*\bigl(\{a_{i,\mathrm{cl}}, b'_{i,\mathrm{cl}}\}_{\mathrm{FR}, 1}\bigr).
\]
Consequently, $s_0(G_\nu) = \varepsilon_0 (4 d_{\mathrm{wt}})^{-1}$ for every simple factor $G_\nu$, yielding $\{\Fr^*(f), \Fr^*(g)\}_{\mathrm{def}} = 4 \varepsilon_0 d_{\mathrm{wt}} \Fr^*\bigl(\{f, g\}_{\mathrm{FR}, 1}\bigr)$ on all of $\cO(G^2)$ and the stated formula for $\omega_{\Fr, 1}$ on $\widetilde{W}_1$.
\end{proof}

\begin{lemma}\label{lem:cauchon-betti}
For every genus $g \ge 2$ and every integer $N \ge 3$ with $\gcd\bigl(N, M_{\mathrm{Cau}}(G)\bigr) = 1$, one has $\bigl[\cB_\varepsilon|_{V^\circ}\bigr] \in \Br(V^\circ)[N]$ and there exists a unique Betti class $\Gamma^{\mathbb{Z}}_{V^\circ} \in H^2\bigl((V^\circ)^{\mathrm{an}}, \mathbb{Z}\bigr)$ whose image in $H^2\bigl((V^\circ)^{\mathrm{an}}, \mathbb{C}\bigr)$ equals
\[
-\varepsilon_0\, 2^{g r_G - 1} d_0(G)\, (2\pi\sqrt{-1})^{-2}[\omega_{\mathrm{FR}}]
\]
and which satisfies
\begin{equation}\label{eq:betti-brauer-B}
\psi_\varepsilon\bigl(\Gamma^{\mathbb{Z}}_{V^\circ}\bigr)
= \bigl(2^{g r_G} d_0(G) \bmod N\bigr)\, \bigl[\cB_\varepsilon\big|_{V^\circ}\bigr] \in \Br(V^\circ)[N].
\end{equation}
\end{lemma}

\begin{proof}
On the single-handle cover $\pi_1 \colon \widetilde{W}_1 \to W_1$, write $P_0 = (P_{ai}) \in \GL_{2 D_G}(\mathbb{Z})$ with
\[
P_0 \widehat{B}_{G, 1} P_0^{\mathsf{T}} = \operatorname{diag}(\tilde{d}_1 J_2, \dots, \tilde{d}_{D_G} J_2), \qquad
-\widehat{B}_{G, 1}^{-1} = P_0^{\mathsf{T}} \operatorname{diag}(\tilde{d}_1^{-1} J_2, \dots, \tilde{d}_{D_G}^{-1} J_2) P_0,
\]
where each $\tilde{d}_k$ divides $d_0(G)$. Define
\[
U_a = Y_1^{P_{a1}} \cdots Y_{2 D_G}^{P_{a, 2 D_G}}, \qquad
v_a = U_a^N = \prod_{i=1}^{2 D_G} y_i^{P_{ai}} \in \cO(\widetilde{W}_1)^\times,
\]
because $N$ is odd and divides $\binom{N}{2}$ \cite[Prop.~7.1]{DCP93}; then $U_a U_b = \hat{\varepsilon}^{(P_0 \widehat{B}_{G, 1} P_0^{\mathsf{T}})_{ab}} U_b U_a$ and $\dd\log v_a = \sum_{i=1}^{2 D_G} P_{ai}\, \dd\log y_i$. Substituting into Lemma~\ref{lem:single-handle-poisson} and \eqref{eq:single-handle-cauchon-iso} of Proposition~\ref{prop:single-handle-cauchon} yields both the logarithmic $2$-form identity
\begin{align*}
-\frac{\varepsilon_0}{2}\, d_0(G)\, \pi_1^* \omega_{\mathrm{FR}, 1}
&= 2 d_{\mathrm{wt}} \sum_{k=1}^{D_G} \frac{d_0(G)}{\tilde{d}_k}\, \dd\log v_{2k - 1} \wedge \dd\log v_{2k} \\
&= \sum_{1 \le i < j \le 2 D_G} 2 d_{\mathrm{wt}} \bigl(-d_0(G) \widehat{B}_{G, 1}^{-1}\bigr)_{ij}\, \dd\log y_i \wedge \dd\log y_j
\end{align*}
with integer coefficients $2 d_{\mathrm{wt}} (-d_0(G) \widehat{B}_{G, 1}^{-1})_{ij} \in \mathbb{Z}$, and the cyclic tensor decomposition
\[
\Gamma\bigl(\widetilde{W}_1, \pi_1^* \cD_\varepsilon(G)\bigr) \otimes_{\cO(\widetilde{W}_1)} \mathbb{C}(\widetilde{W}_1)
\cong \bigotimes_{k=1}^{D_G} (v_{2k-1}, v_{2k})_{\hat{\varepsilon}^{\tilde{d}_k}}.
\]
Because every prime divisor of $2 d_{\mathrm{wt}} d_0(G)$ divides $M_{\mathrm{Cau}}(G)$, we have $\gcd(N, 2 d_{\mathrm{wt}} d_0(G)) = 1$ and
\[
\bigl[(v_{2k-1}, v_{2k})_{\hat{\varepsilon}^{\tilde{d}_k}}\bigr]
= (\tilde{d}_k \bmod N)^{-1} \bigl[(v_{2k-1}, v_{2k})_{\hat{\varepsilon}}\bigr]
= (\tilde{d}_k \bmod N)^{-1} (2 d_{\mathrm{wt}} \bmod N)\, \bigl[(v_{2k-1}, v_{2k})_\varepsilon\bigr].
\]

For the class
\[
\Gamma^{\mathbb{Z}}_{\widetilde{W}_1}
= \sum_{1 \le i < j \le 2 D_G} 2 d_{\mathrm{wt}} \bigl(-d_0(G) \widehat{B}_{G, 1}^{-1}\bigr)_{ij}\, c_{\mathbb{Z}}(y_i) \smile c_{\mathbb{Z}}(y_j)
\in H^2(\widetilde{W}_1^{\mathrm{an}}, \mathbb{Z}),
\]
formula \eqref{eq:symbol-betti} and injectivity of $\Br'(\widetilde{W}_1) \hookrightarrow \Br\bigl(\mathbb{C}(\widetilde{W}_1)\bigr)$ \cite[II, Cor.~1.8]{Gro68} show that $\pi_1^*\bigl[\cD_\varepsilon(G)|_{W_1}\bigr]$ has order dividing $N$ and satisfies
\[
\psi_\varepsilon\bigl(\Gamma^{\mathbb{Z}}_{\widetilde{W}_1}\bigr)
= \bigl(d_0(G) \bmod N\bigr)\, \pi_1^*\bigl[\cD_\varepsilon(G)\big|_{W_1}\bigr] \in \Br(\widetilde{W}_1)[N].
\]
Since $\operatorname{cor}_{\widetilde{W}_1 / W_1} \circ \pi_1^* = 2^{r_G}$ and $\cD_\varepsilon(G)|_{W_1}$ has degree $N^{D_G}$ with $\gcd(2, N) = 1$, injectivity of $\Br(W_1) \hookrightarrow \Br\bigl(\mathbb{C}(W_1)\bigr)$ \cite[II, Cor.~1.8, Cor.~1.10]{Gro68} gives $\bigl[\cD_\varepsilon(G)|_{W_1}\bigr] \in \Br(W_1)[N]$, and the same coprimality argument via $\Br(V^\circ) \hookrightarrow \Br\bigl(\mathbb{C}(V^\circ)\bigr)$ below gives $\bigl[\cB_\varepsilon|_{V^\circ}\bigr] \in \Br(V^\circ)[N]$; thus finite \'etale transfer $\Gamma^{\mathbb{Z}}_{W_1} = \pi_{1*}(\Gamma^{\mathbb{Z}}_{\widetilde{W}_1}) \in H^2(W_1^{\mathrm{an}}, \mathbb{Z})$ and Brauer corestriction $\operatorname{cor}_{\widetilde{W}_1 / W_1}$ of degree $2^{r_G}$ give de Rham image $-\varepsilon_0\, 2^{r_G - 1} d_0(G)(2\pi\sqrt{-1})^{-2}\bigl[\omega_{\mathrm{FR}, 1}|_{W_1}\bigr]$ and
\[
\psi_\varepsilon\bigl(\Gamma^{\mathbb{Z}}_{W_1}\bigr) = \bigl(2^{r_G} d_0(G) \bmod N\bigr)\, \bigl[\cD_\varepsilon(G)\big|_{W_1}\bigr] \in \Br(W_1)[N].
\]

To decouple $\cB_\varepsilon \cong \cD_\varepsilon(G)^{\widetilde{\otimes} g}$, set $\mu_{\le k} = \prod_{i=1}^k [A_i, B_i]$ on $G^{2g}$, let $V_{\mathrm{dec}} = \bigcap_{k=1}^g \mu_{\le k}^{-1}(G^\circ) \subseteq V^\circ$, and form the degree-$2^{(g - 1) r_G}$ \'etale cover $\pi_{\mathrm{dec}} \colon \widetilde{V}_{\mathrm{dec}} \to V_{\mathrm{dec}}$ defined by $z_{k, i}^2 = \mu_{\le k}^*(\Delta_i)$ for $1 \le k \le g - 1$ and $1 \le i \le r_G$. For any algebras $\mathcal{M}_1, \mathcal{M}_2$ in $\mathcal{C}_{\cA_1}$ with moment map $\mu_{\mathcal{M}_1} \colon \cO_{\cA_1}^{\mathrm{RE}}(G) \to \mathcal{M}_1$, inverting the $\hat{q}$-commuting elements $\mu_{\mathcal{M}_1}(\Delta_{i, q})$ and adjoining skew square roots $\ell_{k, \varpi_i}^{\pm 1}$ subject to
\[
\ell_{k, \varpi_i}^2 = \mu_{\mathcal{M}_1}^\circ(\Delta_{i, q})^{-1}, \qquad
\ell_{k, \varpi_i} m_1 = \hat{q}^{2 d_{\mathrm{wt}}(\varpi_i, \mathrm{wt}(m_1))} m_1 \ell_{k, \varpi_i},
\]
extends $\mu_{\mathcal{M}_1}^\circ \circ (\varrho_{\cA_1}^\circ)^{-1}$ to $\tilde{\mu}_{\mathcal{M}_1} \colon U_{\cA_1}^{\mathrm{DK}}(\mathfrak{g}) \to \widetilde{\mathcal{M}}_1^\circ$ satisfying
\[
\tilde{\mu}_{\mathcal{M}_1}(u) m_1 = \sum (u_{(1)} \triangleright m_1)\tilde{\mu}_{\mathcal{M}_1}(u_{(2)})
\]
\cite[Def.~3.8, Rem.~3.10]{GJS25}. At $\hat{q} = \hat{\varepsilon}$, the powers $z_{k, i} = \ell_{k, \varpi_i}^{-N}$ are central and satisfy
\[
z_{k, i}^2 = \Fr^*\bigl(\mu_{\le k}^*(\Delta_i)\bigr), \qquad
\ell_{k, \varpi_i} = z_{k, i}^{-1} \mu_{\mathcal{M}_1, \varepsilon}^\circ(\Delta_{i, \varepsilon})^{(N - 1)/2}.
\]

Moreover, the quantum adjoint action $u \triangleright y = \sum \tilde{\mu}_{\mathcal{M}_1}(u_{(1)})\, y\, \tilde{\mu}_{\mathcal{M}_1}\bigl(S(u_{(2)})\bigr)$ extends the $P$-graded $U_{\cA_1}^{\mathrm{DK}}(\mathfrak{g})$-module algebra action to $\widetilde{\mathcal{M}}_1^\circ$. Since $\mathcal{R}^{-1} = \widehat{\Theta} \circ \Upsilon^{-1}$ applies only $F_\beta^n \in U_{\cA_1}^{\mathrm{DK}}(\mathfrak{g})$ to $\widetilde{\mathcal{M}}_1^\circ$ and locally nilpotent divided powers $E_\beta^{(n)}$ to $\mathcal{M}_2 \in \mathcal{C}_{\cA_1}$, while the central Hopf subalgebra \cite[Cor.~3.1]{DCK90}, \cite[\S 3.2]{DCP93}
\[
Z_0^- = \mathbb{C}\bigl[F_{\beta_1}^N, \dots, F_{\beta_m}^N,\, K_1^{\pm N}, \dots, K_{r_G}^{\pm N}\bigr], \qquad
\tilde{\mu}_{\mathcal{M}_1, \varepsilon}(Z_0^-) \subseteq Z(\widetilde{\mathcal{M}}_{1, \varepsilon}^\circ),
\]
forces $F_\beta^N \triangleright y = 0$ at $\hat{q} = \hat{\varepsilon}$, the braided tensor product $\widetilde{\mathcal{M}}_1^\circ \widetilde{\otimes} \mathcal{M}_2$ is well defined over $\cA_1$ and specializes at $\hat{q} = \hat{\varepsilon}$ to the central localization of $\mathcal{M}_{1, \varepsilon} \widetilde{\otimes} \mathcal{M}_{2, \varepsilon}$ adjoining $z_{k, i}^{\pm 1}$. Set
\[
\widehat{\Theta}^{\mathrm{inv}} = \widehat{\Theta}^{\mathrm{inv}}_{\beta_m}\cdots \widehat{\Theta}^{\mathrm{inv}}_{\beta_1} = \sum_\alpha F^{\mathrm{inv}}_\alpha \otimes E^{\mathrm{inv}}_\alpha, \qquad
\widehat{\Theta}^{\mathrm{inv}}_\beta = \sum_{n \ge 0} q_\beta^{n(n - 1)/2}(q_\beta - q_\beta^{-1})^n F_\beta^n \otimes E_\beta^{(n)},
\]
with $\mathrm{wt}(E^{\mathrm{inv}}_\alpha) = \gamma_\alpha \in Q_+$. The hexagon identities for $R = \Upsilon \circ \widehat{\Theta}^{\mathrm{inv}}$ show that for $m_2 \in \mathcal{M}_{2, \nu}$ and $\nu \in P$, the assignment
\[
m_1 \otimes m_2 \;\longmapsto\; (m_1 \otimes 1)\sum_\alpha \bigl(1 \otimes (E^{\mathrm{inv}}_\alpha \triangleright m_2)\bigr)\bigl(\tilde{\mu}_{\mathcal{M}_1}(L_{\nu + \gamma_\alpha} F^{\mathrm{inv}}_\alpha) \otimes 1\bigr)
\]
defines an algebra homomorphism $\widetilde{\mathcal{M}}_1^\circ \otimes \mathcal{M}_2 \to \widetilde{\mathcal{M}}_1^\circ \widetilde{\otimes} \mathcal{M}_2$ over $\cA_1$, which is bijective by invertibility of $\tilde{\mu}_{\mathcal{M}_1}(L_\lambda)$ and local upper-unitriangularity of $\widehat{\Theta}^{\mathrm{inv}}$ in the weight filtration on $\mathcal{M}_2$, and whose specialization at $\hat{q} = \hat{\varepsilon}$ maps the Frobenius center isomorphically onto the Frobenius center while preserving $\{-,-\}_{\mathrm{def}}$; compare \cite[\S 2]{Ale94}, \cite[\S 6.6]{BBJ18a}, \cite[Prop.~3.11]{GJS25}.

Because the first-handle $\cA_0$-inclusion $\cD_{\cA_0}(G) \hookrightarrow \cB_{\cA_0}$ intertwines $\pi_{\mathrm{FR}}$ with $\pi_{\mathrm{FR}, 1}$ without cross-handle terms \cite[Thm.~4.10]{Mou17}, \cite[\S 4.1]{GJS25}, Lemma~\ref{lem:single-handle-poisson} likewise gives $\{\Fr^*(f), \Fr^*(g)\}_{\mathrm{def}} = 4 \varepsilon_0 d_{\mathrm{wt}} \Fr^*\bigl(\{f, g\}_{\mathrm{FR}}\bigr)$ on $\cB_\varepsilon$. Iterating for $k = g - 1, \dots, 1$ induces an isomorphism onto an \'etale elementary abelian $2$-cover after inverting the decoupled single-handle minors on $(G^2)^g$, hence defines an \'etale dominant Poisson morphism between smooth varieties of dimension $2g D_G$,
\[
\Phi_{\mathrm{dec}} \colon (\widetilde{V}_{\mathrm{dec}}, \pi_{\mathrm{dec}}^* \pi_{\mathrm{FR}}) \longrightarrow \bigl((G^2)^g, \pi_{\mathrm{FR}, 1}^{\boxplus g}\bigr),
\]
satisfying on $\Phi_{\mathrm{dec}}^{-1}\bigl((V_1^\circ)^g\bigr)$ the pullback identities
\[
\pi_{\mathrm{dec}}^*\bigl(\cB_\varepsilon\big|_{V_{\mathrm{dec}}}\bigr) \;\xrightarrow{\;\;\sim\;\;}\; \Phi_{\mathrm{dec}}^*\bigl(\cD_\varepsilon(G)^{\boxtimes g}\bigr), \qquad
\pi_{\mathrm{dec}}^*(\omega_{\mathrm{FR}}) = \Phi_{\mathrm{dec}}^*\bigl(\omega_{\mathrm{FR}, 1}^{\boxplus g}\bigr);
\]
compare \cite[Thm.~2]{AM95}. Choosing a nonempty smooth affine open $T_{\mathrm{cl}, N} \subseteq V_{\mathrm{dec}} \setminus \pi_{\mathrm{dec}}\bigl(\widetilde{V}_{\mathrm{dec}} \setminus \Phi_{\mathrm{dec}}^{-1}(W_1^g)\bigr)$ so that $\Phi_{\mathrm{dec}} \colon \widetilde{T}_{\mathrm{cl}, N} = \pi_{\mathrm{dec}}^{-1}(T_{\mathrm{cl}, N}) \to W_1^g$ has components $\mathrm{pr}_1, \dots, \mathrm{pr}_g$, applying $\pi_{\mathrm{dec}*}$ and $\operatorname{cor}_{\widetilde{T}_{\mathrm{cl}, N} / T_{\mathrm{cl}, N}}$ of degree $2^{(g - 1) r_G}$ to $\sum_{s=1}^g \mathrm{pr}_s^*(\Gamma^{\mathbb{Z}}_{W_1})$ produces $\Gamma^{\mathbb{Z}}_{T_{\mathrm{cl}, N}} \in H^2(T_{\mathrm{cl}, N}^{\mathrm{an}}, \mathbb{Z})$ satisfying
\[
\psi_\varepsilon\bigl(\Gamma^{\mathbb{Z}}_{T_{\mathrm{cl}, N}}\bigr)
= \bigl(2^{g r_G} d_0(G) \bmod N\bigr)\, \bigl[\cB_\varepsilon\big|_{T_{\mathrm{cl}, N}}\bigr] \in \Br(T_{\mathrm{cl}, N})[N],
\]
while $\Gamma^{\mathbb{Z}}_{T_{\mathrm{cl}, N}}$ maps in $H^2(T_{\mathrm{cl}, N}^{\mathrm{an}}, \mathbb{C})$ to
\[
-\varepsilon_0\, 2^{g r_G - 1} d_0(G)\, (2\pi\sqrt{-1})^{-2}\bigl[\omega_{\mathrm{FR}}\big|_{T_{\mathrm{cl}, N}}\bigr].
\]

Finally, $\Pic(G) = \Pic(G^{2g}) = 0$ \cite[Lem.~6.9(iii), (iv)]{San81} implies $\Pic(V^\circ) = 0$. Since $G^\circ \cong \mathbb{C}^{2m} \times T$ has $H^1\bigl((G^\circ)^{\mathrm{an}}, \mathbb{Z}\bigr) = \bigoplus_{i=1}^{r_G} \mathbb{Z}\, c_{\mathbb{Z}}(\Delta_i)$, with $\operatorname{ord}_{B_- s_i B_+}(\Delta_l) = \delta_{il}$ and $\Delta_l|_{B_- s_i B_+}$ inducing $\pm \varpi_l$ on $T$ for $l \neq i$, injectivity of the topological Gysin residue on both $H^1$ and $H^2$ across the codimension-$1$ cells $B_- s_i B_+ \subset G \setminus G^\circ$ gives $H^1(G^{\mathrm{an}}, \mathbb{Z}) = H^2(G^{\mathrm{an}}, \mathbb{Z}) = 0$; hence $H^2\bigl((G^{2g})^{\mathrm{an}}, \mathbb{Z}\bigr) = 0$ by K\"unneth, and the Gysin residue along the smooth locus of $G^{2g} \setminus V^\circ$ embeds $H^2\bigl((V^\circ)^{\mathrm{an}}, \mathbb{Z}\bigr)$ into a direct sum of torsion-free $H^1(-, \mathbb{Z})$ groups, making $H^2\bigl((V^\circ)^{\mathrm{an}}, \mathbb{Z}\bigr) \hookrightarrow H^2\bigl((V^\circ)^{\mathrm{an}}, \mathbb{C}\bigr)$ injective. Excising a closed subvariety $Z' \subset V^\circ \setminus T_{\mathrm{cl}, N}$ of complex codimension at least $2$ leaves pairwise disjoint smooth divisors $P_1^\circ, \dots, P_t^\circ$ in $V^\circ \setminus Z'$ without changing $H^2\bigl((V^\circ)^{\mathrm{an}}, \mathbb{Z}\bigr)$. In the topological Gysin sequence
\[
\bigoplus_{l=1}^t H^0\bigl((P_l^\circ)^{\mathrm{an}}, \mathbb{Z}\bigr)
\longrightarrow H^2\bigl((V^\circ)^{\mathrm{an}}, \mathbb{Z}\bigr)
\longrightarrow H^2\bigl(T_{\mathrm{cl}, N}^{\mathrm{an}}, \mathbb{Z}\bigr)
\longrightarrow \bigoplus_{l=1}^t H^1\bigl((P_l^\circ)^{\mathrm{an}}, \mathbb{Z}\bigr),
\]
the first map vanishes because $\Pic(V^\circ \setminus Z') = \Pic(V^\circ) = 0$ gives $c_1^{\mathrm{top}}\bigl(\cO_{V^\circ \setminus Z'}(P_l^\circ)\bigr) = 0$, while each torsion-free group $H^1\bigl((P_l^\circ)^{\mathrm{an}}, \mathbb{Z}\bigr)$ injects into $H^1\bigl((P_l^\circ)^{\mathrm{an}}, \mathbb{C}\bigr)$, where the Gysin residue of $\Gamma^{\mathbb{Z}}_{T_{\mathrm{cl}, N}}$ vanishes by regularity of $\omega_{\mathrm{FR}}$ on $V^\circ$. Hence $\Gamma^{\mathbb{Z}}_{T_{\mathrm{cl}, N}}$ extends uniquely to $\Gamma^{\mathbb{Z}}_{V^\circ} \in H^2\bigl((V^\circ)^{\mathrm{an}}, \mathbb{Z}\bigr)$, whose de Rham image agrees with the asserted class on $V^\circ$ because the $\mathbb{C}$-coefficient Gysin sequence likewise makes $H^2\bigl((V^\circ)^{\mathrm{an}}, \mathbb{C}\bigr) \to H^2\bigl(T_{\mathrm{cl}, N}^{\mathrm{an}}, \mathbb{C}\bigr)$ injective, and injectivity of $\Br'(V^\circ) \hookrightarrow \Br'(T_{\mathrm{cl}, N}) \hookrightarrow \Br\bigl(\mathbb{C}(V^\circ)\bigr)$ \cite[II, Cor.~1.8]{Gro68} yields \eqref{eq:betti-brauer-B}.
\end{proof}

\subsection{Boundary degeneration of pants-twist gluing and proof of Theorem~C(ii)}\label{subsec:pants-pfaffian}

Recall the $\Ad$-invariant symmetric bilinear form $\kappa_0$ on $\mathfrak{g}$ from Section~\ref{subsec:cauchon-betti}. Because $(\alpha_i, \alpha_i) = 2 d_{\alpha_i}$ with $d_{\alpha_i} \in \{1, 2, 3\}$ and $d_{\alpha_i} \le d_G \le 3$, every simple root $\alpha_i$ satisfies $d_{\alpha_i} \mid 2 d_G$ and
\begin{equation}\label{eq:coroot-pairing}
\kappa_0(\alpha_i^\vee, H) = \frac{1}{d_{\alpha_i}}\, \alpha_i(H), \qquad
c_i = \frac{2 d_G}{d_{\alpha_i}} \in \{2, 3, 4, 6\}, \qquad
c_i \mid 2 d_G
\end{equation}
for all $H \in \mathfrak{t}$. Set $C_G = \operatorname{diag}(c_1, \dots, c_{r_G}) \in \Mat_{r_G \times r_G}(\mathbb{Z})$, so every prime factor of $\det C_G = \prod_{i=1}^{r_G} c_i$ divides $2 d_G$.

On a three-punctured sphere $\Sigma_{0,3}$, cluster Poisson theory equips the $D_G$-dimensional moduli space $\mathcal{X}_{G_{\ad}, \Sigma_{0,3}}$ of framed $G_{\ad}$-local systems with birational logarithmic torus charts in which the boundary Cartan holonomies are Laurent monomials; see \cite[\S 9]{FG06} in type~$A$, \cite[\S\S 2--5]{Le19} for classical groups, and \cite[\S 2, Thm.~1.12]{GS19}, \cite[\S\S 3.1--3.2, Thms.~1.1, 3.3]{She22} for arbitrary semisimple $G_{\ad}$. To lift such a chart explicitly to the simply connected group $G$ and verify constancy of its internal logarithmic symplectic block across all ranks and types, let $\overline{\Sigma}_{0,3}$ be a compact oriented pair of pants with cuff boundary circles $\partial_1, \partial_2, \partial_3$ carrying the induced boundary orientations and basepoints $q_k \in \partial_k$ connected to an interior basepoint $p_0 \in \operatorname{int}(\overline{\Sigma}_{0,3})$ so that the resulting boundary loops in $\pi_1(\overline{\Sigma}_{0,3}, p_0)$ satisfy $\partial_1 \partial_2 \partial_3 = 1$.

\begin{proposition}\label{prop:single-pants-log}
For every nontrivial connected, simply connected, semisimple complex algebraic group $G$, there exist a positive integer $e_0(G)$ divisible by $2 d_{\mathrm{wt}}$ depending only on $G$, with $e_0(\SL_2) = 4$, a nondegenerate skew-symmetric rational matrix $B^{\mathrm{int}}_{\Sigma_{0,3}, G}$ of size $(D_G - 3 r_G) \times (D_G - 3 r_G)$, understood as the empty $0 \times 0$ matrix of Pfaffian $1$ when $D_G = 3 r_G$, regular framing morphisms $\gamma_1, \gamma_2, \gamma_3 \colon \mathbb{G}_m^{D_G - 3 r_G} \times T^3 \to G$, and a regular morphism
\[
\Psi_{\Sigma_{0,3}} \colon \mathbb{G}_m^{D_G - 3 r_G} \times T^3 \longrightarrow \Hom\bigl(\pi_1(\overline{\Sigma}_{0,3}, p_0), G\bigr)
\]
in coordinates $(\hat{\mathbf{x}}^{\mathrm{int}}; \hat{\mathbf{h}}_{\partial_1}, \hat{\mathbf{h}}_{\partial_2}, \hat{\mathbf{h}}_{\partial_3})$ with $\mathbf{h}_{\partial_k} = \hat{\mathbf{h}}_{\partial_k}^{\,e_0(G)} \in T$ for $1 \le k \le 3$, satisfying the following properties:
\begin{enumerate}
\item[\rm(i)] The induced morphism $\mathbb{G}_m^{D_G - 3 r_G} \times T^3 \to G_{\ad}^2 /\!/ G_{\ad}$ is dominant, and for each $1 \le k \le 3$ the framed cuff monodromy $\gamma_k \Psi_{\Sigma_{0,3}}(\partial_k) \gamma_k^{-1}$ lies in $\mathbf{h}_{\partial_k} U_+ \subset B_+$.
\item[\rm(ii)] On the open locus where $\beta(\mathbf{h}_{\partial_k}) \neq 1$ for all $\beta \in \Phi_+$ and $1 \le k \le 3$, let $v_{+, k} \in U_+$ be the unique unipotent element satisfying $v_{+, k}\bigl(\gamma_k \Psi_{\Sigma_{0,3}}(\partial_k) \gamma_k^{-1}\bigr)v_{+, k}^{-1} = \mathbf{h}_{\partial_k}$. At any fixed triple $(\hat{\mathbf{h}}_{\partial_1}, \hat{\mathbf{h}}_{\partial_2}, \hat{\mathbf{h}}_{\partial_3}) \in T^3$ with $\mathbf{h}_{\partial_k} = \exp(H_{\partial_k})$ and $w(\mathbf{h}_{\partial_k})\mathbf{h}_{\partial_k}^{-1} \notin Z(G)$ for all $w \in W_G \setminus \{1\}$ and $\beta(\mathbf{h}_{\partial_k}) \neq 1$ for all $\beta \in \Phi_+$, there exists a smooth family of flat $\mathfrak{g}$-connections $A$ on $\overline{\Sigma}_{0,3}$ parametrized by $\hat{\mathbf{x}}^{\mathrm{int}} \in \mathbb{G}_m^{D_G - 3 r_G}$ whose holonomy at $p_0$ is $\Psi_{\Sigma_{0,3}}(\hat{\mathbf{x}}^{\mathrm{int}}; \hat{\mathbf{h}}_{\partial_1}, \hat{\mathbf{h}}_{\partial_2}, \hat{\mathbf{h}}_{\partial_3})$, whose parallel transport from $p_0$ to $q_k$ is $v_{+, k} \gamma_k$, and which restricts on a unit-speed collar $s_k \in [0, 1]$ of each $\partial_k$ to $-H_{\partial_k}\, \dd s_k$; any such family satisfies
\begin{equation}\label{eq:single-pants-int-form}
\frac{1}{2}\int_{\overline{\Sigma}_{0,3}} \kappa_0(\delta A \wedge \delta A)
= (2 d_{\mathrm{wt}})^2 \sum_{1 \le s < t \le D_G - 3 r_G} \bigl(B^{\mathrm{int}}_{\Sigma_{0,3}, G}\bigr)_{st}\, \dd\log \hat{x}^{\mathrm{int}}_s \wedge \dd\log \hat{x}^{\mathrm{int}}_t.
\end{equation}
\end{enumerate}
\end{proposition}

\begin{proof}
Fix Chevalley generators $\{e_i, f_i, \alpha_i^\vee\}_{i=1}^{r_G}$ of $\mathfrak{g}$ satisfying $[e_i, f_i] = \alpha_i^\vee$, and set $\overline{s}_i = \exp(e_i)\exp(-f_i)\exp(e_i) \in N_G(T)$. Since $\{\overline{s}_i\}_{i=1}^{r_G}$ satisfies the braid relations of $W_G$ \cite[eqs.~(1.8)--(1.9)]{FZ99}, every $w \in W_G$ has a well-defined lift $\overline{w} \in N_G(T)$ with $\overline{w' w''} = \overline{w'}\,\overline{w''}$ whenever $\ell(w' w'') = \ell(w') + \ell(w'')$. Because $c = s_1 \cdots s_{r_G}$ is a product of distinct simple reflections, $\ell(c) = r_G$ and $\ell(c^{-1} w_0) = m - r_G$, so there exists a reduced expression $w_0 = s_{i_1} \cdots s_{i_m}$ with $(i_1, \dots, i_{r_G}) = (1, \dots, r_G)$, taken when $G = \SL_n$ to be the standard reduced word $(1, \dots, n - 1;\, 1, \dots, n - 2;\, \dots;\, 1)$. Set $\beta_k^\vee = s_{i_1} \cdots s_{i_{k-1}}(\alpha_{i_k}^\vee) \in \Phi_+^\vee$ for $1 \le k \le m$. For every $1 \le j \le r_G$ and $u \in \mathbb{G}_m$, one has in $G$ the $\SL_2$-identity
\[
\exp(u e_j) = \exp(u^{-1} f_j)\, \alpha_j^\vee(u)\, \overline{s}_j\, \exp(u^{-1} f_j).
\]
For $1 \le k \le m$, set $w_{k-1} = s_{i_1} \cdots s_{i_{k-1}}$ and $l = i_k$; decomposing $U_- = U_{-, -\alpha_l} \cdot U_-^l$, where $\overline{w}_{k-1} U_{-, -\alpha_l} \overline{w}_{k-1}^{-1} \subset U_-$ because $w_{k-1}(-\alpha_l) = -\beta_k \in \Phi_-$ and $\overline{s}_l^{-1} U_-^l \overline{s}_l = U_-^l \subset U_-$, induction on $k$ shows that Lusztig's morphism $x_{\mathbf{i}} \colon \mathbb{G}_m^m \to U_+$, $x_{\mathbf{i}}(u_1, \dots, u_m) = \exp(u_1 e_{i_1}) \cdots \exp(u_m e_{i_m})$, takes values everywhere in $U_+ \cap B_- w_0 B_-$ with unique global Bruhat factorization
\begin{equation}\label{eq:lusztig-bruhat-fact}
x_{\mathbf{i}}(\mathbf{u}) = y_-(\mathbf{u})\, W(\mathbf{u}), \qquad
W(\mathbf{u}) = h_0(\mathbf{u})\, \overline{w}_0\, z_-(\mathbf{u}), \qquad
h_0(\mathbf{u}) = \prod_{k=1}^m \beta_k^\vee(u_k) \in T,
\end{equation}
where $y_-, z_- \colon \mathbb{G}_m^m \to U_-$ are regular morphisms. Quotienting the simply connected open embedding $T \times \mathbb{G}_m^m \hookrightarrow G^{e, w_0}$ of \cite[Thm.~1.2]{FZ99} by the central kernel $Z(G) \subset T$ embeds $T_{\ad} \times \mathbb{G}_m^m$ via $(t, \mathbf{u}) \mapsto t \bar{x}_{\mathbf{i}}(\mathbf{u})$ as an open subvariety of $G_{\ad}^{e, w_0} = B_{+, \ad} \cap B_{-, \ad} w_0 B_{-, \ad}$. For $\mathbf{v} \in \mathbb{G}_m^{m - r_G}$, set $\mathbf{u}_{\mathrm{sl}}(\mathbf{v}) = (1, \dots, 1, v_1, \dots, v_{m - r_G}) \in \mathbb{G}_m^m$ and $\bar{u}_+(\mathbf{v}) = \bar{x}_{\mathbf{i}}\bigl(\mathbf{u}_{\mathrm{sl}}(\mathbf{v})\bigr)$; because $t \bar{u}_+(\mathbf{v}) t^{-1} = \bar{x}_{\mathbf{i}}\bigl(\alpha_1(t), \dots, \alpha_{r_G}(t), \dots\bigr)$ for $t \in T_{\ad}$ and $\bar{x}_{\mathbf{i}}$ is injective on $\mathbb{G}_m^m$, the triple of pairwise transverse flags $\bigl(B_{+, \ad}, B_{-, \ad}, \bar{u}_+(\mathbf{v}) B_{-, \ad} \bar{u}_+(\mathbf{v})^{-1}\bigr)$ has trivial stabilizer in $G_{\ad}$ and determines $\mathbf{v}$ uniquely up to $G_{\ad}$-conjugation.

Decompose $\overline{\Sigma}_{0,3} = \widehat{T}_0 \cup_{e_1, e_2, e_3} (-\widehat{T}_1)$ into two compact hexagons glued along three arcs $e_1, e_2, e_3$ such that $\partial_1$ meets $e_3$ and $e_2$, $\partial_2$ meets $e_1$ and $e_3$, and $\partial_3$ meets $e_2$ and $e_1$, with cuff basepoints $q_1 \in e_3 \cap \partial_1$, $q_2 \in e_1 \cap \partial_2$, and $q_3 \in e_2 \cap \partial_3$. Letting $\alpha_k$ denote the directed path from $p_0 \in \operatorname{int}(\widehat{T}_0)$ across $e_k$ to $p_1 \in \operatorname{int}(\widehat{T}_1)$ so that parallel transport along $\alpha_3$ followed by $\alpha_2^{-1}$ encircles $\partial_1$, we have $\partial_1 \partial_2 \partial_3 = 1$ with holonomies $M_1 = g_2 g_3^{-1}$, $M_2 = g_3 g_1^{-1}$, and $M_3 = g_1 g_2^{-1}$ whenever $\alpha_k$ carries parallel transport $g_k^{-1}$. On the $D_G$-dimensional torus $\mathbb{G}_{m, X}^{D_G} = \mathbb{G}_m^{m - r_G} \times \mathbb{G}_m^{m - r_G} \times T_{\ad}^3$ with coordinates $(\mathbf{v}^{(0)}, \mathbf{v}^{(1)}, \bar{t}_1, \bar{t}_2, \bar{t}_3)$, where $(\alpha_1, \dots, \alpha_{r_G}) \colon T_{\ad} \xrightarrow{\sim} \mathbb{G}_m^{r_G}$, write $\bar{u}_+^{(\epsilon)} = \bar{x}_{\mathbf{i}}\bigl(\mathbf{u}_{\mathrm{sl}}(\mathbf{v}^{(\epsilon)})\bigr) = \bar{y}_-^{(\epsilon)} \bar{h}_0^{(\epsilon)} \overline{w}_0 \bar{z}_-^{(\epsilon)}$ in $G_{\ad}$ for $\epsilon \in \{0, 1\}$, and set
\[
\bar{g}_1 = \bar{y}_-^{(0)} \bar{t}_1 (\bar{y}_-^{(1)})^{-1}, \qquad
\bar{g}_2 = \bar{u}_+^{(0)} \bar{t}_2 (\bar{u}_+^{(1)})^{-1}, \qquad
\bar{g}_3 = \bar{t}_3.
\]
Then $\bar{M}_1 = \bar{g}_2 \bar{g}_3^{-1} \in \bar{\mathbf{h}}_{\partial_1} U_{+, \ad}$, $\overline{w}_0^{-1} \bar{M}_2 \overline{w}_0 \in \bar{\mathbf{h}}_{\partial_2} U_{+, \ad}$, and $(\bar{y}_-^{(0)})^{-1} \bar{M}_3 \bar{y}_-^{(0)} \in \bar{\mathbf{h}}_{\partial_3} U_{+, \ad}$, where
\[
\bar{\mathbf{h}}_{\partial_1} = \bar{t}_2 \bar{t}_3^{-1}, \qquad
\bar{\mathbf{h}}_{\partial_2} = w_0(\bar{t}_3 \bar{t}_1^{-1}), \qquad
\bar{\mathbf{h}}_{\partial_3} = \bar{t}_1 w_0(\bar{t}_2^{-1}) \bar{h}_0^{(1)} (\bar{h}_0^{(0)})^{-1}
\]
define a torus homomorphism $\mathbb{G}_{m, X}^{D_G} \to T_{\ad}^3$.

At $P_* = (\mathbf{1}, \mathbf{1}, e^{2 c \rho^\vee}, e^{c \rho^\vee}, e^{4 c \rho^\vee}) \in \mathbb{G}_{m, X}^{D_G}$ for small $c > 0$, where $\rho^\vee = \sum_{i=1}^{r_G} \varpi_i^\vee$ satisfies $w_0(\rho^\vee) = -\rho^\vee$, the values $(\bar{\mathbf{h}}_{\partial_1}, \bar{\mathbf{h}}_{\partial_2}, \bar{\mathbf{h}}_{\partial_3}) = (e^{-3 c \rho^\vee}, e^{-2 c \rho^\vee}, e^{3 c \rho^\vee})$ lie in $T_{\ad}^{\mathrm{reg}}$, so $M_k^* = \bar{M}_k(P_*) \in G_{\ad}^{\mathrm{rs}}$ for $1 \le k \le 3$. Consider the conjugation morphism
\[
F_{\mathrm{conj}} \colon G_{\ad} \times \mathbb{G}_{m, X}^{D_G} \longrightarrow G_{\ad}^2, \qquad
F_{\mathrm{conj}}(x, Q) = \bigl(x \bar{M}_1(Q) x^{-1},\, x \bar{M}_2(Q) x^{-1}\bigr).
\]
For any $(x, Q) \in F_{\mathrm{conj}}^{-1}(M_1^*, M_2^*)$, since $\bar{u}_+^{(0)} B_{-, \ad} (\bar{u}_+^{(0)})^{-1} = \bar{y}_-^{(0)} B_{+, \ad} (\bar{y}_-^{(0)})^{-1}$ by \eqref{eq:lusztig-bruhat-fact}, the three flags
\[
x B_{+, \ad} x^{-1}, \qquad
x B_{-, \ad} x^{-1}, \qquad
x \bar{u}_+^{(0)}(Q) B_{-, \ad} \bar{u}_+^{(0)}(Q)^{-1} x^{-1}
\]
are fixed by $M_1^*$, $M_2^*$, and $M_3^* = (M_1^* M_2^*)^{-1}$, respectively, leaving at most $|W_G|^3$ choices; each choice uniquely determines $\mathbf{v}^{(0)}(Q)$ and, by triviality of the triple-flag stabilizer in $G_{\ad}$, uniquely determines $x \in G_{\ad}$. With $x$ and $\mathbf{v}^{(0)}(Q)$ fixed, the factorization
\[
\bar{u}_+^{(0)}(Q)^{-1} \bar{M}_1(Q) = h_{\mathrm{f}} v_{\mathrm{f}}^{-1} \in T_{\ad} U_{+, \ad}, \qquad
\bar{t}_2(Q) = h_{\mathrm{f}} \bar{t}_3(Q), \qquad
v_{\mathrm{f}} = \bar{t}_3(Q) \bar{u}_+^{(1)}(Q) \bar{t}_3(Q)^{-1},
\]
fixes $h_{\mathrm{f}} \in T_{\ad}$ and $v_{\mathrm{f}} \in U_{+, \ad}$; by injectivity of $\bar{x}_{\mathbf{i}}$ on $\mathbb{G}_m^m$, this uniquely determines $\alpha_i\bigl(\bar{t}_3(Q)\bigr)$ for $1 \le i \le r_G$ along with $\mathbf{v}^{(1)}(Q)$, hence uniquely determines $\bar{t}_3(Q)$, $\bar{t}_2(Q)$, and $\bar{t}_1(Q)$. Thus $F_{\mathrm{conj}}^{-1}(M_1^*, M_2^*)$ is finite of cardinality at most $|W_G|^3$; since $\dim(G_{\ad} \times \mathbb{G}_{m, X}^{D_G}) = 2 D_G = \dim G_{\ad}^2$ and both varieties are irreducible, $F_{\mathrm{conj}}$ is dominant, so $\mathbb{G}_{m, X}^{D_G} \to G_{\ad}^2 /\!/ G_{\ad}$ is dominant and generically \'etale.

On the nonempty dense open locus in $G_{\ad}^2$ of pairs $(g'_1, g'_2)$ with $Z_{G_{\ad}}(g'_1, g'_2) = \{1\}$ from the proof of Proposition~\ref{prop:char-var} such that $g'_1$, $g'_2$, and $g'_3 = (g'_1 g'_2)^{-1}$ all lie in $G_{\ad}^{\mathrm{rs}}$, any covector $(\xi_1, \xi_2, \xi_3) \in \bigoplus_{k=1}^3 \mathfrak{g}^{\Ad(g'_k)}$ orthogonal under $\kappa_0$ to the differential of $(g'_1, g'_2) \mapsto \bigl(\chi(g'_1), \chi(g'_2), \chi(g'_3)\bigr) \in (T_{\ad} /\!/ W_G)^3$ satisfies $\xi_1 = \Ad((g'_3)^{-1})\xi_3 = \xi_3$ and $\xi_2 = \Ad(g'_2)\xi_3$, whence $\xi_3 \in \mathfrak{g}^{\Ad(g'_1)} \cap \mathfrak{g}^{\Ad(g'_2)} = \operatorname{Lie} Z_{G_{\ad}}(g'_1, g'_2) = \{0\}$ and $\xi_1 = \xi_2 = \xi_3 = 0$. Hence $\mathbb{G}_{m, X}^{D_G} \to T_{\ad}^3$ is dominant of full exponent rank $3 r_G$. A unimodular $\GL_{D_G}(\mathbb{Z})$ monomial basis change aligning the saturated rank-$(D_G - 3 r_G)$ integer kernel of its exponent matrix with the first $D_G - 3 r_G$ factors separates $\mathbb{G}_{m, X}^{D_G}$ into internal coordinates $(x^{\mathrm{int}}_1, \dots, x^{\mathrm{int}}_{D_G - 3 r_G})$ and boundary coordinates $\mathbf{z} = (z_1, \dots, z_{3 r_G})$ on which $\alpha_i(\bar{\mathbf{h}}_{\partial_k})$ has nonsingular exponent matrix $H_\partial \in \Mat_{3 r_G \times 3 r_G}(\mathbb{Z})$. Choose a positive integer $e_0(G)$ divisible by $2 d_{\mathrm{wt}}$ depending only on $G$ such that
\[
\frac{e_0(G)}{2 d_{\mathrm{wt}}}\, H_\partial^{-1} A^{\oplus 3} \in \Mat_{3 r_G \times 3 r_G}(\mathbb{Z}),
\]
where $A = (A_{ij})$ with $A_{ij} = \alpha_i(\alpha_j^\vee)$ is the Cartan matrix of $G$; for $G = \SL_2$, taking $(z_1, z_2, z_3) = \bigl(\alpha_1(\bar{t}_1), \alpha_1(\bar{t}_2), \alpha_1(\bar{t}_3)^{-1}\bigr)$ gives $\alpha_1(\bar{\mathbf{h}}_{\partial_k}) = z_{k+1} z_{k+2}$ with indices modulo $3$ and $H_\partial^{-1} A^{\oplus 3} \in \Mat_{3 \times 3}(\mathbb{Z})$, so we set $e_0(\SL_2) = 2 d_{\mathrm{wt}} = 4$.

Under $x^{\mathrm{int}}_s = (\hat{x}^{\mathrm{int}}_s)^{2 d_{\mathrm{wt}}}$ for $1 \le s \le D_G - 3 r_G$ and $\mathbf{h}_{\partial_k} = \hat{\mathbf{h}}_{\partial_k}^{\,e_0(G)}$ for $\hat{\mathbf{h}}_{\partial_k} \in T$, where $\alpha_i(\mathbf{h}_{\partial_k}) = \prod_{j=1}^{r_G} \varpi_j(\hat{\mathbf{h}}_{\partial_k})^{e_0(G) A_{ij}}$, the integrality of $\frac{e_0(G)}{2 d_{\mathrm{wt}}} H_\partial^{-1} A^{\oplus 3}$ and the inverse $\GL_{D_G}(\mathbb{Z})$ change of basis define integer-exponent Laurent monomials $(\hat{\mathbf{v}}^{(0)}, \hat{\mathbf{v}}^{(1)})$ and $\hat{\zeta}_{k, i}$ on $\mathbb{G}_m^{D_G - 3 r_G} \times T^3$ taking the value $1$ at $(\mathbf{1}; 1, 1, 1)$ whose $(2 d_{\mathrm{wt}})$-th powers equal $(\mathbf{v}^{(0)}, \mathbf{v}^{(1)})$ and $\alpha_i(\bar{t}_k)$. Because $d_{\mathrm{wt}} \varpi_i^\vee \in X_*(T)$, setting in $G$
\begin{gather*}
t_k = \prod_{i=1}^{r_G} (2 d_{\mathrm{wt}} \varpi_i^\vee)(\hat{\zeta}_{k, i}) \in T, \qquad
u_+^{(\epsilon)} = x_{\mathbf{i}}\bigl(\mathbf{u}_{\mathrm{sl}}(\mathbf{v}^{(\epsilon)})\bigr) = y_-^{(\epsilon)} h_0^{(\epsilon)} \overline{w}_0 z_-^{(\epsilon)}, \\
g_1 = y_-^{(0)} t_1 (y_-^{(1)})^{-1}, \qquad
g_2 = u_+^{(0)} t_2 (u_+^{(1)})^{-1}, \qquad
g_3 = t_3,
\end{gather*}
defines $\Psi_{\Sigma_{0,3}}$ by $M_1 = g_2 g_3^{-1}$, $M_2 = g_3 g_1^{-1}$, and $M_3 = g_1 g_2^{-1}$, with framing morphisms
\[
\gamma_1 = 1, \qquad
\gamma_2 = \overline{w}_0^{-1}, \qquad
\gamma_3 = (y_-^{(0)})^{-1}.
\] For each $1 \le k \le 3$, the Cartan factor of $\gamma_k M_k \gamma_k^{-1} \in B_+$ projects to $\bar{\mathbf{h}}_{\partial_k}$ in $T_{\ad}$ and equals $1$ at $(\mathbf{1}; 1, 1, 1)$ on the connected variety $\mathbb{G}_m^{D_G - 3 r_G} \times T^3$, hence coincides identically with $\mathbf{h}_{\partial_k}$ in $T$. This proves~{\rm(i)}.

For~{\rm(ii)}, any two smooth families $A, A'$ satisfying the stated holonomy, parallel-transport, and collar conditions are intertwined by a unique smooth gauge map $h \colon \overline{\Sigma}_{0,3} \to G$ with $h(p_0) = 1$, $h(q_k) = 1$ for $1 \le k \le 3$, and $\dd h - [H_{\partial_k}\,\dd s_k, h] = 0$ on each cuff collar, whence $h|_{\partial\overline{\Sigma}_{0,3}} \equiv 1$, $h^{-1}\delta h|_{\partial\overline{\Sigma}_{0,3}} \equiv 0$, and $\int_{\overline{\Sigma}_{0,3}} \kappa_0(\delta A' \wedge \delta A') = \int_{\overline{\Sigma}_{0,3}} \kappa_0(\delta A \wedge \delta A)$ by Stokes's theorem. To build an explicit model $A$ on $\overline{\Sigma}_{0,3} = \widehat{T}_0 \cup_{e_1, e_2, e_3} (-\widehat{T}_1)$, set $F_k = (v_{+, k} \gamma_k)^{-1}$ for $1 \le k \le 3$, so $M_k = F_k \mathbf{h}_{\partial_k} F_k^{-1}$, $F_1 = v_{+, 1}^{-1} \in U_+$, $F_2 = v_{-, 2}^{-1} \overline{w}_0$ with $v_{-, 2} = \overline{w}_0 v_{+, 2} \overline{w}_0^{-1} \in U_-$, and $F_3 = y_-^{(0)} v_{+, 3}^{-1}$. Along each cuff $\partial_k$, define on $\partial_k \cap \widehat{T}_1$ for $s_k \in [0, \frac{1}{2}]$ and on $\partial_k \cap \widehat{T}_0$ for $s_k \in [\frac{1}{2}, 1]$, with indices modulo $3$,
\[
G_1(s_k) = g_{k-1}^{-1} F_k \exp(-s_k H_{\partial_k}), \qquad
G_0(s_k) = F_k \exp\bigl((1 - s_k) H_{\partial_k}\bigr),
\] so $g_{k-1} G_1(0) = G_0(1) = F_k$ at $q_k$ and $g_{k+1} G_1(\frac{1}{2}) = M_k F_k \exp(-\frac{1}{2} H_{\partial_k}) = G_0(\frac{1}{2})$. Extending $G_1$ smoothly along $e_1, e_2, e_3$, setting $G_0|_{e_k} = g_k G_1|_{e_k}$, and extending $G_\epsilon$ smoothly across $\widehat{T}_\epsilon$ with $G_0(p_0) = 1$ and constant normal values on the cuff collars, which is possible because $\pi_0(G) = \pi_1(G) = 0$, defines a smooth flat family $A|_{\widehat{T}_\epsilon} = G_\epsilon^{-1}\dd G_\epsilon$ satisfying all conditions of~{\rm(ii)}.

For any two tangent vectors $\delta_1, \delta_2$ to $\mathbb{G}_m^{D_G - 3 r_G}$ at fixed $(\hat{\mathbf{h}}_{\partial_1}, \hat{\mathbf{h}}_{\partial_2}, \hat{\mathbf{h}}_{\partial_3})$, set $\eta_{i, \epsilon} = G_\epsilon^{-1}\delta_i G_\epsilon$, so $\delta_i A = D_A \eta_{i, \epsilon}$ and $\kappa_0(\delta_1 A \wedge \delta_2 A) = \dd\bigl(\kappa_0(\eta_{1, \epsilon}, \delta_2 A)\bigr)$ on $\widehat{T}_\epsilon$ by flatness $D_A^2 = 0$. Since $\delta_2 A|_{\partial_k} = 0$, while on $e_k$ one has $\eta_{1, 0} - \eta_{1, 1} = \Ad(G_1^{-1})(g_k^{-1}\delta_1 g_k)$ with $\dd(g_k^{-1}\delta_1 g_k) = 0$ and $\Ad(G_1)(\delta_2 A) = \dd\bigl((\delta_2 G_1) G_1^{-1}\bigr)$, Stokes's theorem reduces $\int_{\overline{\Sigma}_{0,3}} \kappa_0(\delta_1 A \wedge \delta_2 A)$ to the vertex differences of $(\delta_2 G_1) G_1^{-1}$. Because $\delta_2 H_{\partial_k} = 0$, $(\delta_2 G_1) G_1^{-1}$ takes the constant value $V_k(\delta_2) = (\delta_2 C_k) C_k^{-1}$ with $C_k = g_{k-1}^{-1} F_k$ along each $\partial_k \cap \widehat{T}_1$, and collecting terms by $k = 1, 2, 3$ via $g_{k+1}^{-1}\delta_1 g_{k+1} - g_{k-1}^{-1}\delta_1 g_{k-1} = \Ad(g_{k-1}^{-1})(M_k^{-1}\delta_1 M_k)$ gives, up to a universal sign from edge orientation, $\sum_{k=1}^3 T_k(\delta_1, \delta_2)$ with
\[
T_k(\delta_1, \delta_2) = \kappa_0\Bigl(M_k^{-1}\delta_1 M_k,\, -(\delta_2 g_{k-1}) g_{k-1}^{-1} + (\delta_2 F_k) F_k^{-1}\Bigr).
\]
At $\delta_1 \mathbf{h}_{\partial_k} = 0$, we have $M_1^{-1}\delta_1 M_1 \in \mathfrak{u}_+$ while $(\delta_2 g_3) g_3^{-1} \in \mathfrak{t}$ and $(\delta_2 F_1) F_1^{-1} \in \mathfrak{u}_+$, and $M_2^{-1}\delta_1 M_2 \in \mathfrak{u}_-$ while $(\delta_2 g_1) g_1^{-1} \in \mathfrak{b}_-$ and $(\delta_2 F_2) F_2^{-1} \in \mathfrak{u}_-$; by $\kappa_0(\mathfrak{u}_\pm, \mathfrak{b}_\pm) = 0$, both $T_1$ and $T_2$ vanish.

For $k = 3$, set $W^{(\epsilon)} = (y_-^{(\epsilon)})^{-1} u_+^{(\epsilon)}$, $b_+^{(1)} = t_2 (u_+^{(1)})^{-1} \in B_+$, $\xi_-^{(\epsilon)} = (y_-^{(\epsilon)})^{-1}\delta y_-^{(\epsilon)} \in \mathfrak{u}_-$, and
\[
\tilde{g}_1 = (y_-^{(0)})^{-1} g_1 = t_1 (y_-^{(1)})^{-1}, \qquad
\tilde{g}_2 = (y_-^{(0)})^{-1} g_2 = W^{(0)} b_+^{(1)}, \qquad
\tilde{m}_3 = \tilde{g}_1 \tilde{g}_2^{-1} = v_{+, 3}^{-1} \mathbf{h}_{\partial_3} v_{+, 3}.
\] Using $(\delta_2 \tilde{m}_3)\tilde{m}_3^{-1} = (1 - \Ad(\tilde{m}_3))\bigl((\delta_2 v_{+, 3}^{-1}) v_{+, 3}\bigr) \in \mathfrak{u}_+$, $\kappa_0(\mathfrak{u}_-, \mathfrak{b}_-) = 0$ on $(\delta_2 \tilde{g}_1)\tilde{g}_1^{-1} \in \mathfrak{b}_-$, $\kappa_0(\mathfrak{u}_+, \mathfrak{b}_+) = 0$ on $(\delta_2 W^{(0)})(W^{(0)})^{-1} \in \dd\log h_0^{(0)}(\delta_2) + \mathfrak{u}_+ \subset \mathfrak{b}_+$, and $(u_+^{(0)})^{-1}\delta_1 u_+^{(0)} = \Ad((W^{(0)})^{-1})\xi_-^{(0)}(\delta_1) + (W^{(0)})^{-1}\delta_1 W^{(0)} \in \mathfrak{u}_+$, all terms involving $v_{+, 3}$ and all cross-terms between $W^{(0)}$ and $b_+^{(1)}$ cancel; rewriting $b_+^{(1)} = (\widehat{u}_+^{(1)})^{-1} t_2$ with $\widehat{u}_+^{(1)} = t_2 u_+^{(1)} t_2^{-1} = \widehat{y}_-^{(1)} \widehat{W}^{(1)}$ and anti-symmetrizing in $(\delta_1, \delta_2)$ expresses the left-hand side of \eqref{eq:single-pants-int-form} as a signed sum of pullbacks of the single-factor $2$-form
\[
\varpi_{\mathrm{Lus}} = \frac{1}{2}\, \kappa_0\Bigl(\bigl(y_-^{-1}\dd y_-\bigr) \wedge \bigl(\dd W \cdot W^{-1}\bigr)\Bigr)
\]
along the monomial maps $\mathbf{u}_{\mathrm{sl}}(\mathbf{v}^{(0)})$ and $\bigl(\alpha_{i_k}(t_2)\, u_{\mathrm{sl}, k}(\mathbf{v}^{(1)})\bigr)_{k=1}^m$ into $\mathbb{G}_m^m$, together with the constant-coefficient Cartan wedge terms $\kappa_0\bigl(\dd\log(t_1 t_2^{-1}) \wedge \dd\log \widehat{h}_0^{(1)}\bigr)$ and $\kappa_0(\dd\log t_1 \wedge \dd\log t_2)$.

To prove that $\varpi_{\mathrm{Lus}} = \sum_{1 \le k < l \le m} B_{kl}(\mathbf{u})\, \dd\log u_k \wedge \dd\log u_l$ has constant rational coefficients $B(\mathbf{u}) = (B_{kl}(\mathbf{u})) \in \Mat_{m \times m}(\mathbb{Q})$ on $\mathbb{G}_m^m$, write at $u_+ = x_{\mathbf{i}}(\mathbf{u}) = y_- W$
\[
\Xi(\delta) = y_-^{-1}(\delta u_+) W^{-1} = \Xi_- + \Xi_0 + \Xi_+ \in \mathfrak{u}_- \oplus \mathfrak{t} \oplus \mathfrak{u}_+, \qquad
\varpi_{\mathrm{Lus}}(\delta_1, \delta_2) = -\kappa_0\bigl(R_{\mathrm{sk}}(\Xi_1), \Xi_2\bigr),
\]
where $R_{\mathrm{sk}}(\xi) = \frac{1}{2}(\xi_+ - \xi_-)$, $\Xi_- = y_-^{-1}\delta y_-$, $\Xi_0 = \dd\log h_0(\delta)$, $\Xi_0 + \Xi_+ = (\delta W) W^{-1}$, $\Ad(y_-)\Xi = (\delta u_+) u_+^{-1} \in \mathfrak{u}_+$, and $\Ad(W^{-1})\Xi = u_+^{-1}\delta u_+ \in \mathfrak{u}_+$. On the Poisson submanifold $B_{+, \ad} \subset (G_{\ad}, \pi_{\mathrm{std}})$, where $\pi_{\mathrm{std}} = \Lambda^L - \Lambda^R$ is Drinfeld's standard Poisson--Lie bivector defined by the skew-symmetric part $\Lambda$ of $r_{\mathrm{AM}}$ with $\Lambda(\xi, \eta) = \kappa_0(R_{\mathrm{sk}}(\xi), \eta)$, any covector $\alpha \in T^*_E G_{\ad}$ represented by $\langle \alpha, \delta E \rangle = \kappa_0(\theta_L, E^{-1}\delta E) = \kappa_0(\theta_R, (\delta E)E^{-1})$ satisfies
\[
E^{-1}\pi_{\mathrm{std}}^\sharp(\alpha) = R_{\mathrm{sk}}(\theta_L) - \Ad(E^{-1}) R_{\mathrm{sk}}(\theta_R).
\] Applying this at $E = \bar{u}_+ \in U_{+, \ad} \cap B_{-, \ad} w_0 B_{-, \ad}$ to $\tilde{\alpha}_1 = \mathrm{pr}_2^*\bigl(\varpi_{\mathrm{Lus}}^\flat(\delta_1)\bigr)$ under $\mathrm{pr}_2 \colon G_{\ad}^{e, w_0} = T_{\ad} \times (U_{+, \ad} \cap B_{-, \ad} w_0 B_{-, \ad}) \to U_{+, \ad} \cap B_{-, \ad} w_0 B_{-, \ad}$, where $\theta_R = -\Ad(y_-) R_{\mathrm{sk}}(\Xi_1) - \frac{1}{2}\Xi_{1, 0}$ and $\theta_L = -\Ad(W^{-1}) R_{\mathrm{sk}}(\Xi_1) - \frac{1}{2}\Ad(u_+^{-1})\Xi_{1, 0}$, gives the $\mathfrak{u}_+ \oplus \mathfrak{t} \oplus \mathfrak{u}_-$ splittings via $\Ad(y_-)(\Xi_{1, -} + \frac{1}{2}\Xi_{1, 0}) \in \frac{1}{2}\Xi_{1, 0} + \mathfrak{u}_-$ and $\Ad(W^{-1})(\Xi_{1, +} + \frac{1}{2}\Xi_{1, 0}) \in \frac{1}{2} w_0(\Xi_{1, 0}) + \mathfrak{u}_-$ and yields
\[
\dd\mathrm{pr}_2\bigl(\pi_{\mathrm{std}}^\sharp(\tilde{\alpha}_1)\bigr)
= \delta_1 u_+ + \frac{1}{4}\Bigl(u_+ (1 - w_0)(\Xi_{1, 0}) - (1 - w_0)(\Xi_{1, 0}) u_+\Bigr).
\]

For $H \in \mathfrak{t}$, the conjugation vector $\delta_H u_+ = u_+ H - H u_+ = -\sum_{k=1}^m \alpha_{i_k}(H)\, \partial_{\log u_k}$ satisfies $\Xi_0(\delta_H) = (w_0 - 1)H$ and $\varpi_{\mathrm{Lus}}(\delta_2, \delta_H) = -\frac{1}{2}\kappa_0\bigl(\Xi_{2, 0}, (1 + w_0)H\bigr)$, which vanishes identically whenever $w_0(H) = -H$. On each simple factor $G_{\nu, \ad}$, Drinfeld's standard Poisson--Lie bivector in \cite[\S\S 1.2.3--1.2.6, Rem.~2, Thm.~3.5, Prop.~3.11]{FG06a} is a nonzero rational multiple of $\pi_{\mathrm{std}}|_{G_{\nu, \ad}}$, so $(\mathrm{pr}_2)_* \pi_{\mathrm{std}}$ has a constant skew-symmetric rational matrix $\Pi \in \Mat_{m \times m}(\mathbb{Q})$ in $(\partial_{\log u_1}, \dots, \partial_{\log u_m})$. In matrix form,
\[
\Pi \cdot B(\mathbf{u}) = M_0, \qquad
\ker M_0 = \bigl\{\delta_H \;:\; w_0(H) = -H\bigr\},
\]
where $M_0 \in \Mat_{m \times m}(\mathbb{Q})$ is a constant idempotent $M_0^2 = M_0$. Since $B(\mathbf{1}) \Pi = M_0^{\mathsf{T}}$ gives $\ker \Pi \subseteq \ker M_0^{\mathsf{T}}$, the difference $\Delta B = B(\mathbf{u}) - B(\mathbf{1})$ satisfies $\Pi(\Delta B) = 0$, hence $M_0^{\mathsf{T}}(\Delta B) = 0$ and $(\Delta B) M_0 = 0$; combined with $(\Delta B)\ker M_0 = 0$ and $\mathbb{C}^m = \im M_0 \oplus \ker M_0$, this forces $B(\mathbf{u}) \equiv B(\mathbf{1}) \in \Mat_{m \times m}(\mathbb{Q})$, whose entries are rational because at $\mathbf{u} = \mathbf{1}$ all factors in \eqref{eq:lusztig-bruhat-fact} lie in the split $\mathbb{Q}$-form of $G$. Substituting the monomial expressions for $\mathbf{v}^{(0)}, \mathbf{v}^{(1)}, t_1, t_2$ in $(\hat{\mathbf{x}}^{\mathrm{int}}; \hat{\mathbf{h}}_{\partial_1}, \hat{\mathbf{h}}_{\partial_2}, \hat{\mathbf{h}}_{\partial_3})$ yields \eqref{eq:single-pants-int-form} for a constant skew-symmetric matrix $B^{\mathrm{int}}_{\Sigma_{0,3}, G} \in \Mat_{(D_G - 3 r_G) \times (D_G - 3 r_G)}(\mathbb{Q})$.

Finally, choose a point of $\mathbb{G}_m^{D_G - 3 r_G} \times T^3$ over the nonempty open locus where $\mathbb{G}_m^{D_G - 3 r_G} \times T^3 \to G_{\ad}^2 /\!/ G_{\ad}$ is \'etale, the image lies in $(G_{\ad}^2)_{\mathrm{free}} / G_{\ad}$, and $\bar{\mathbf{h}}_{\partial_1}, \bar{\mathbf{h}}_{\partial_2}, \bar{\mathbf{h}}_{\partial_3} \in T_{\ad}^{\mathrm{reg}}$. Fixing $(\hat{\mathbf{h}}_{\partial_1}, \hat{\mathbf{h}}_{\partial_2}, \hat{\mathbf{h}}_{\partial_3})$ there restricts the projection to an \'etale morphism from the fiber $\mathbb{G}_m^{D_G - 3 r_G}$ to a smooth $(D_G - 3 r_G)$-dimensional fixed-holonomy symplectic leaf of $(G_{\ad}^2)_{\mathrm{free}} / G_{\ad}$ \cite[\S 9]{AB83}, \cite[\S\S 1.7--1.8]{Gol84}, \cite[Thm.~2]{AM95}, on which the relative Atiyah--Bott $2$-form \eqref{eq:single-pants-int-form} is nondegenerate; hence $\det B^{\mathrm{int}}_{\Sigma_{0,3}, G} \neq 0$.
\end{proof}

Choose a positive integer $m_2(G) \ge 1$ depending only on $G$, with $m_2(\SL_2) = 1$, such that $m_2(G) B^{\mathrm{int}}_{\Sigma_{0,3}, G}$ has integer entries. For every genus $g \ge 2$, the matrix $(2 d_G)^{-1} C_G A$ is symmetric and nonsingular with $\det(C_G A) = d_{\mathrm{wt}} \det C_G$; define the constant nonsingular matrices
\[
\mathcal{B}_0 = \Bigl((2 d_{\mathrm{wt}})^2 B^{\mathrm{int}}_{\Sigma_{0,3}, G}\Bigr)^{\oplus (2g - 2)}, \qquad
\widetilde{\mathcal{C}} = \bigl(e_0(G)(2 d_G)^{-1} C_G A\bigr)^{\oplus (3g - 3)}.
\]

\begin{proposition}\label{prop:pants-twist-chart}
For every genus $g \ge 2$, there exist a nonzero polynomial $F \in \mathbb{C}[u_1, \dots, u_{2\rho}]$ and a regular morphism $s_{\mathrm{amal}} \colon U \to \widetilde{U}_0$ on $U = \mathbb{G}_m^{2\rho} \setminus \{F(\mathbf{u}) = 0\}$ whose composite $p = \varpi \circ s_{\mathrm{amal}} \colon U \to U_0$ is dominant and satisfies
\[
p^* \omega_{\mathrm{AB}} = \sum_{1 \le i < j \le 2\rho} \Omega_{ij}(\mathbf{u})\, \dd\log u_i \wedge \dd\log u_j,
\]
where the skew-symmetric matrix $\Omega(\mathbf{u}) = \bigl(\Omega_{ij}(\mathbf{u})\bigr) \in \Mat_{2\rho \times 2\rho}\bigl(\cO(U)\bigr)$ has the block form
\begin{equation}\label{eq:Omega-block}
\Omega(\mathbf{u}) = \begin{pmatrix}
\mathcal{B}_0 & E_{xh}(\mathbf{u}) & 0 \\
-E_{xh}(\mathbf{u})^{\mathsf{T}} & E_{hh}(\mathbf{u}) & -\widetilde{\mathcal{C}} \\
0 & \widetilde{\mathcal{C}} & 0
\end{pmatrix}.
\end{equation}
\end{proposition}

\begin{proof}
Fix a loopless decomposition of $\Sigma_g$ into $2g - 2$ pairs of pants $P_1, \dots, P_{2g - 2}$ along $3g - 3$ disjoint essential simple closed curves $\gamma_1, \dots, \gamma_{3g - 3}$, using a theta dual graph $\Gamma$ for $g = 2$, the complete graph $\Gamma = K_4$ for $g = 3$, and a $3$-regular $(g - 1)$-prism dual graph $\Gamma$ for $g \ge 4$, so each $P_m$ has three distinct boundary curves and $\pi_1(P_1) \hookrightarrow \pi_1(\Sigma_g)$ is injective. Orient each edge $e$ of $\Gamma$ from $P_{m_-(e)}$ to $P_{m_+(e)}$ and equip $\gamma_e$ with the induced boundary orientation of $P_{m_-(e)}$, set $\mathbf{h}_e = \exp(H_e) = \hat{\mathbf{h}}_e^{\,e_0(G)} \in T$ with $\hat{h}_{e, i} = \varpi_i(\hat{\mathbf{h}}_e)$, and take coordinates
\[
\mathbf{u} = \bigl(\hat{\mathbf{x}}^{(1)}, \dots, \hat{\mathbf{x}}^{(2g - 2)};\, \hat{\mathbf{h}}_1, \dots, \hat{\mathbf{h}}_{3g - 3};\, \tilde{\boldsymbol{\tau}}_1, \dots, \tilde{\boldsymbol{\tau}}_{3g - 3}\bigr)
\]
on $\mathbb{G}_m^{2\rho}$, where $\hat{\mathbf{x}}^{(m)}$ are the internal coordinates of Proposition~\ref{prop:single-pants-log} on $P_m$ and $\tilde{\boldsymbol{\tau}}_e = \exp(Y_e) \in T$ has coordinates $\tilde{\tau}_{e, j} = \varpi_j(\tilde{\boldsymbol{\tau}}_e)$. On the nonempty open subvariety $U_1 \subset \mathbb{G}_m^{2\rho}$ where $\beta(\mathbf{h}_e) \neq 1$ for all $\beta \in \Phi_+$ and $w(\mathbf{h}_e)\mathbf{h}_e^{-1} \notin Z(G)$ for all $w \in W_G \setminus \{1\}$ and $1 \le e \le 3g - 3$, Bruhat projection gives $Z_G(\mathbf{h}_e) = T$ and $Z_{G_{\ad}}\bigl(\mathbf{h}_e Z(G)\bigr) = T_{\ad}$.

For every $t_M \in T$ with $\prod_{\beta \in \Phi_+} (\beta(t_M) - 1) \neq 0$ and every $u_+ \in U_+$, solving $v_+(t_M u_+)v_+^{-1} = t_M$ inductively by root height determines a unique $v_+ \in U_+$ whose root coordinates are regular functions of $(t_M, u_+)$ on that open locus. Feed $\hat{\mathbf{h}}_e$ to the outgoing cuff $\gamma_e$ of $P_{m_-(e)}$ in $\Psi_{\Sigma_{0,3}}$ from Proposition~\ref{prop:single-pants-log} and diagonalize its framed cuff monodromy $\mathbf{h}_e u_{+, e}^-$ at $q_e \in \gamma_e$ by $v_{+, e}^- \in U_+$ to $\mathbf{h}_e$; feed $w_0(\hat{\mathbf{h}}_e)^{-1}$ to the oppositely oriented cuff $\gamma_e^{-1}$ of $P_{m_+(e)}$, diagonalize its framed $\gamma_e^{-1}$-monodromy to $w_0(\mathbf{h}_e)^{-1}$ by $v_{+, e}^+ \in U_+$, and conjugate by $\overline{w}_0 \in N_G(T)$ so that its $+\gamma_e$-monodromy at $q_e \in \gamma_e$ also equals $\overline{w}_0\bigl(w_0(\mathbf{h}_e)\bigr)\overline{w}_0^{-1} = \mathbf{h}_e$. Identifying the two cuff framings across each $q_e$ via parallel-transport multiplication from $P_{m_-(e)}$ to $P_{m_+(e)}$ by the Goldman centralizer twist $\tilde{\boldsymbol{\tau}}_e = \exp(Y_e) \in T = Z_G(\mathbf{h}_e)$ under the Hamiltonian sign convention $\iota_{X_f}\omega_{\mathrm{AB}} = \dd f$ of Section~\ref{subsec:cauchon-betti} \cite[\S 4.3, Thms.~4.3, 4.5, 4.7]{Gol86} and fixing a spanning tree of $\Gamma$ rooted at $p_1 \in \operatorname{int}(P_1)$ together with standard surface generators $a_1, b_1, \dots, a_g, b_g \in \pi_1(\Sigma_g, p_1)$ defines by Seifert--van Kampen amalgamation a regular morphism $s_{\mathrm{amal}, 0} \colon U_1 \to \mu^{-1}(1)$.

By \eqref{eq:free-orbit-locus} and the proof of Proposition~\ref{prop:char-var}, the locus $(G_{\ad}^2)_{\mathrm{free}} \subset G_{\ad}^2$ of pairs lying in no proper parabolic subgroup of $G_{\ad}$ and having trivial $G_{\ad}$-centralizer is nonempty dense open in $G_{\ad}^2$. Because $(G_{\ad}^2)_{\mathrm{free}}$ consists of closed free $G_{\ad}$-orbits \cite[Thm.~16.4, Prop.~16.7]{Ric88} and is therefore $G_{\ad}$-saturated under $G_{\ad}^2 \to G_{\ad}^2 /\!/ G_{\ad}$, while the single-pants morphism $\mathbb{G}_m^{D_G - 3 r_G} \times T^3 \to G_{\ad}^2 /\!/ G_{\ad}$ of Proposition~\ref{prop:single-pants-log}(i) is dominant, there exists $\mathbf{u}_0 \in U_1(\mathbb{C})$ whose restriction to $\pi_1(P_1) \hookrightarrow \pi_1(\Sigma_g)$ projects into $(G_{\ad}^2)_{\mathrm{free}}$. Then $s_{\mathrm{amal}, 0}(\mathbf{u}_0)$ lies in no proper parabolic subgroup of $G$ and satisfies $Z_{G_{\ad}}\bigl(s_{\mathrm{amal}, 0}(\mathbf{u}_0)\bigr) = \{1\}$, so $s_{\mathrm{amal}, 0}(\mathbf{u}_0) \in \widetilde{U}_0$ by Richardson's criterion \cite[Thm.~16.4, Prop.~16.7]{Ric88}. Hence $s_{\mathrm{amal}, 0}^{-1}(\widetilde{U}_0)$ is a nonempty open subvariety of $U_1$, and choosing a nonzero polynomial $F \in \mathbb{C}[u_1, \dots, u_{2\rho}]$ vanishing on $\mathbb{G}_m^{2\rho} \setminus s_{\mathrm{amal}, 0}^{-1}(\widetilde{U}_0)$ yields $U = \mathbb{G}_m^{2\rho} \setminus \{F(\mathbf{u}) = 0\}$ and $s_{\mathrm{amal}} = s_{\mathrm{amal}, 0}|_U \colon U \to \widetilde{U}_0$.

Set $p = \varpi \circ s_{\mathrm{amal}} \colon U \to U_0$, and expand $p^* \omega_{\mathrm{AB}} = \sum_{1 \le i < j \le 2\rho} \Omega_{ij}(\mathbf{u})\, \dd\log u_i \wedge \dd\log u_j$ in the global logarithmic coframe of $\mathbb{G}_m^{2\rho}$ with skew-symmetric coefficient matrix $\Omega(\mathbf{u}) \in \Mat_{2\rho \times 2\rho}\bigl(\cO(U)\bigr)$. For each $1 \le e \le 3g - 3$ and $1 \le k \le r_G$, the cuff holonomy log-function
\[
g_{e, k} = \frac{1}{d_{\alpha_k}}\, \alpha_k(H_e) = \frac{e_0(G)}{d_{\alpha_k}} \sum_{i=1}^{r_G} A_{ki} \log \hat{h}_{e, i}
\]
has $\kappa_0$-gradient $\alpha_k^\vee \in \mathfrak{t}$ by \eqref{eq:coroot-pairing}. By Goldman's twist Hamiltonian theorem \cite[Thms.~4.3, 4.5, 4.7]{Gol86}, the twist flow $Y_e \mapsto Y_e + t \alpha_k^\vee$ along $\gamma_e$ pushes forward to the Hamiltonian vector field of $g_{e, k}$ on $U_0$ and preserves all $\hat{\mathbf{x}}^{(m)}$, all $\hat{\mathbf{h}}_{e'}$, and all $\tilde{\boldsymbol{\tau}}_{e'}$ for $e' \neq e$, while shifting $\log \tilde{\tau}_{e, j} = \varpi_j(Y_e)$ at rate $\varpi_j(\alpha_k^\vee) = \delta_{jk}$, so $\iota_{\partial_{\log \tilde{\tau}_{e, k}}}(p^* \omega_{\mathrm{AB}}) = \dd g_{e, k}$ on $U$. Because $\dd g_{e, k}$ vanishes on $\partial_{\log \hat{x}^{(m)}_s}$ and $\partial_{\log \tilde{\tau}_{e', l}}$, the $(\tilde{\boldsymbol{\tau}}, \hat{\mathbf{x}})$ and $(\tilde{\boldsymbol{\tau}}, \tilde{\boldsymbol{\tau}})$ blocks of $\Omega(\mathbf{u})$ vanish identically on $U$, while pairing against $\partial_{\log \hat{h}_{e', i}}$ gives the constant $(\tilde{\boldsymbol{\tau}}, \hat{\mathbf{h}})$ block
\[
(p^* \omega_{\mathrm{AB}})\bigl(\partial_{\log \tilde{\tau}_{e, k}},\, \partial_{\log \hat{h}_{e', i}}\bigr)
= \dd g_{e, k}\bigl(\partial_{\log \hat{h}_{e', i}}\bigr)
= \delta_{e, e'}\, e_0(G)\, \frac{c_k}{2 d_G} A_{ki}.
\]

Closedness $\dd(p^* \omega_{\mathrm{AB}}) = 0$ and vanishing of the $(\tilde{\boldsymbol{\tau}}, \hat{\mathbf{x}})$ block give $\partial_{\log \tilde{\tau}_{e, k}} \Omega_{\hat{x}^{(m)}_s, \hat{x}^{(m')}_{s'}} = 0$, so the $(\hat{\mathbf{x}}, \hat{\mathbf{x}})$ block is independent of $\tilde{\boldsymbol{\tau}}$. At fixed $(\hat{\mathbf{h}}, \tilde{\boldsymbol{\tau}})$, choose for each $1 \le m \le 2g - 2$ the collar-standardized smooth family of flat $\mathfrak{g}$-connections $A^{(m)}$ on $P_m$ from Proposition~\ref{prop:single-pants-log}(ii), which equals $-H_e\, \dd\theta_e$ on each outgoing cuff collar $\gamma_e$ and $w_0(H_e)\, \dd(-\theta_e) = -w_0(H_e)\, \dd\theta_e$ on each incoming cuff collar $\gamma_e^{-1}$. Since $\pi_0(G) = \pi_1(G) = 0$, we may choose a smooth $\hat{\mathbf{x}}$-independent map $k_m \colon P_m \to G$ equal to $1$ at the basepoint of $P_m$ and on each outgoing cuff collar, and equal to $\tilde{\boldsymbol{\tau}}_e^{-1} \overline{w}_0$ on each incoming cuff collar $\gamma_e^{-1}$ of $P_m$; gauge-transforming $A^{(m)}$ to $k_m A^{(m)} k_m^{-1} - (\dd k_m) k_m^{-1}$ satisfies $k_m^{-1}\delta k_m = 0$, realizes the parallel-transport twist $\tilde{\boldsymbol{\tau}}_e$ across $q_e \in \gamma_e$, and converts every incoming collar connection into
\[
\Ad(\tilde{\boldsymbol{\tau}}_e^{-1} \overline{w}_0)\bigl(-w_0(H_e)\bigr)\,\dd\theta_e = -H_e\,\dd\theta_e,
\]
gluing smoothly across all $3g - 3$ collars to a flat connection $A$ on $\Sigma_g$ representing $s_{\mathrm{amal}}$ with $\delta A = 0$ on every collar. Summing \eqref{eq:single-pants-int-form} over $1 \le m \le 2g - 2$ shows that the $(\hat{\mathbf{x}}, \hat{\mathbf{x}})$ block equals $\mathcal{B}_0$. In the block ordering $(\hat{\mathbf{x}}, \hat{\mathbf{h}}, \tilde{\boldsymbol{\tau}})$, this establishes \eqref{eq:Omega-block}. In particular, $\det \Omega(\mathbf{u}) = (\det \mathcal{B}_0)(\det \widetilde{\mathcal{C}})^2 \neq 0$ at every point of $U$, so $p^* \omega_{\mathrm{AB}}$ is nondegenerate on $U$; since $\dim U = 2\rho = \dim U_0$ and $U_0$ is irreducible, $p \colon U \to U_0$ is \'etale and dominant.
\end{proof}

\begin{proposition}\label{prop:toric-degeneration}
Let $U = \mathbb{G}_m^{2\rho} \setminus \{F(\mathbf{u}) = 0\}$ for a nonzero polynomial $F \in \mathbb{C}[u_1, \dots, u_{2\rho}]$, and let $\gamma_U \in H^2(U^{\mathrm{an}}, \mathbb{Z})$ be a Betti class whose image in $H^2(U^{\mathrm{an}}, \mathbb{C})$ is represented by a closed algebraic logarithmic $2$-form
\[
(2\pi\sqrt{-1})^{-2} \sum_{1 \le i < j \le 2\rho} \Theta_{ij}(\mathbf{u})\, \dd\log u_i \wedge \dd\log u_j
\]
with skew-symmetric coefficient matrix $\Theta(\mathbf{u}) \in \Mat_{2\rho \times 2\rho}\bigl(\cO(U)\bigr)$. Then there exists a unimodular torus automorphism $\Phi_C \colon \mathbb{G}_m^{2\rho} \xrightarrow{\sim} \mathbb{G}_m^{2\rho}$ with $C \in \SL_{2\rho}(\mathbb{Z})$ in coordinates $\mathbf{t} = (t_1, \dots, t_{2\rho})$ satisfying the following two properties:
\begin{enumerate}
\item[\rm(i)] On a nonempty punctured polydisk $\{0 < |t_a| < \eta\}$, the matrix $\Theta\bigl(\Phi_C(\mathbf{t})\bigr)$ expands in $\mathbb{C}[[t_1, \dots, t_{2\rho}]][t_1^{-1}, \dots, t_{2\rho}^{-1}]$ with constant term $\Theta_0 = \CT_{\mathbf{t}}\bigl(\Theta(\Phi_C(\mathbf{t}))\bigr)$, and
\[
\widetilde{\Lambda} = C^{\mathsf{T}} \Theta_0 C \in \Mat_{2\rho \times 2\rho}(\mathbb{Z}), \qquad
\Pf(\widetilde{\Lambda}) = \Pf(\Theta_0).
\]
\item[\rm(ii)] Composing $\Phi_C^* \colon \mathbb{C}(U) \xrightarrow{\sim} \mathbb{C}(t_1, \dots, t_{2\rho})$ with the natural inclusion into the iterated Laurent series field $\widetilde{K} = \mathbb{C}((t_{2\rho}))\cdots((t_2))((t_1))$ defines a field embedding $\iota_C \colon \mathbb{C}(U) \hookrightarrow \widetilde{K}$ such that for every integer $N \ge 3$ and every primitive $N$-th root of unity $\varepsilon \in \mu_N(\mathbb{C})$,
\[
\iota_C^*\bigl(\psi_\varepsilon(\gamma_U)\bigr) = \sum_{1 \le a < b \le 2\rho} \widetilde{\Lambda}_{ab}\, \bigl[(t_a, t_b)_\varepsilon\bigr] \in \Br(\widetilde{K})[N].
\]
\end{enumerate}
\end{proposition}

\begin{proof}
Set $D = \deg F$, choose an integer $M > D$, and define the unimodular matrix $C = (C_{ia}) \in \SL_{2\rho}(\mathbb{Z})$ by $C_{i, 1} = M^{i - 1}$ and $C_{i, a} = D M^{i - 1} + \delta_{ia}$ for $2 \le a \le 2\rho$, which is the product of a lower-unitriangular matrix and an upper-unitriangular matrix. Under the torus automorphism $\Phi_C \colon \mathbb{G}_m^{2\rho} \xrightarrow{\sim} \mathbb{G}_m^{2\rho}$ given by $u_i = \prod_{a=1}^{2\rho} t_a^{C_{ia}}$, the base-$M$ weights $w(\mathbf{k}) = \sum_{i=1}^{2\rho} k_i M^{i - 1}$ are pairwise distinct across $\mathbf{k} \in \Supp(F)$ and attain a unique minimum at $\mathbf{k}^* \in \Supp(F)$. Every $\mathbf{k} \in \Supp(F) \setminus \{\mathbf{k}^*\}$ satisfies $w(\mathbf{k}) - w(\mathbf{k}^*) \ge 1$ and $D\bigl(w(\mathbf{k}) - w(\mathbf{k}^*)\bigr) + (k_a - k_a^*) \ge 0$ for $2 \le a \le 2\rho$, yielding the factorization
\[
F\bigl(\Phi_C(\mathbf{t})\bigr) = c_{\mathbf{k}^*}\, t_1^{e_1^*} \cdots t_{2\rho}^{e_{2\rho}^*} \bigl(1 + t_1 G(\mathbf{t})\bigr), \qquad
c_{\mathbf{k}^*} \in \mathbb{C}^\times,\quad G \in \mathbb{C}[t_1, \dots, t_{2\rho}].
\]
Hence $U' = \Phi_C^{-1}(U) \subseteq \mathbb{G}_m^{2\rho}$ equals $X_1 \setminus E_1$, where
\[
X_1 = \bigl(\mathbb{A}^1_{t_1} \times \mathbb{G}_m^{2\rho - 1}\bigr) \setminus \bigl\{1 + t_1 G(\mathbf{t}) = 0\bigr\}, \qquad
E_1 = \{0\} \times \mathbb{G}_m^{2\rho - 1} \subset X_1.
\]

Let $\gamma = \Phi_C^*(\gamma_U) \in H^2\bigl((U')^{\mathrm{an}}, \mathbb{Z}\bigr)$. In the topological Gysin sequence for the smooth closed hypersurface $E_1^{\mathrm{an}} \subset X_1^{\mathrm{an}}$,
\[
H^2(X_1^{\mathrm{an}}, \mathbb{Z}) \longrightarrow H^2\bigl((U')^{\mathrm{an}}, \mathbb{Z}\bigr) \xrightarrow{\;\Res_{E_1}\;} H^1(E_1^{\mathrm{an}}, \mathbb{Z}),
\]
the elements $\Res_{E_1}\bigl(c_{\mathbb{Z}}(t_1) \smile c_{\mathbb{Z}}(t_b)\bigr) = \pm c_{\mathbb{Z}}(t_b)$ for $2 \le b \le 2\rho$ form a $\mathbb{Z}$-basis of $H^1(E_1^{\mathrm{an}}, \mathbb{Z})$, so subtracting $\sum_{b=2}^{2\rho} \widetilde{\Lambda}_{1, b}\, c_{\mathbb{Z}}(t_1) \smile c_{\mathbb{Z}}(t_b)$ for unique integers $\widetilde{\Lambda}_{1, b} \in \mathbb{Z}$ annihilates $\Res_{E_1}(\gamma)$ and lifts the difference to a class $\widetilde{\gamma} \in H^2(X_1^{\mathrm{an}}, \mathbb{Z})$. Restricting $\widetilde{\gamma}$ to $E_1 \cong \mathbb{G}_m^{2\rho - 1}$, where $H^2(E_1^{\mathrm{an}}, \mathbb{Z}) = \bigoplus_{2 \le a < b \le 2\rho} \mathbb{Z}\bigl(c_{\mathbb{Z}}(t_a) \smile c_{\mathbb{Z}}(t_b)\bigr)$, determines unique integers $\widetilde{\Lambda}_{ab} \in \mathbb{Z}$ for $2 \le a < b \le 2\rho$ such that
\[
\eta_1 = \widetilde{\gamma} - \sum_{2 \le a < b \le 2\rho} \widetilde{\Lambda}_{ab}\, c_{\mathbb{Z}}(t_a) \smile c_{\mathbb{Z}}(t_b) \in H^2(X_1^{\mathrm{an}}, \mathbb{Z})
\]
satisfies $\eta_1|_{E_1} = 0$ and
\begin{equation}\label{eq:gamma-gysin-decomp}
\gamma = \sum_{1 \le a < b \le 2\rho} \widetilde{\Lambda}_{ab}\, c_{\mathbb{Z}}(t_a) \smile c_{\mathbb{Z}}(t_b) + \eta_1\big|_{U'} \in H^2\bigl((U')^{\mathrm{an}}, \mathbb{Z}\bigr).
\end{equation}
Let $\widetilde{\Lambda} \in \Mat_{2\rho \times 2\rho}(\mathbb{Z})$ denote the skew-symmetric integer matrix with upper-triangular entries $\widetilde{\Lambda}_{ab}$.

Choose $0 < \eta < 1$ small enough that $\eta \sup_{|z_a| \le 1} |G(\mathbf{z})| < \frac{1}{2}$. Then $\overline{\mathbb{D}}'_\eta = \{|t_1| < \eta,\ 0 < |t_2| < \eta, \dots, 0 < |t_{2\rho}| < \eta\}$ lies inside $X_1^{\mathrm{an}}$ and deformation-retracts via $t_1 \mapsto (1 - s) t_1$ onto $\overline{\mathbb{D}}'_\eta \cap E_1^{\mathrm{an}}$, where $\eta_1$ vanishes; hence $\eta_1$ vanishes on $\mathbb{D}^*_\eta = \{0 < |t_a| < \eta\} \subset (U')^{\mathrm{an}}$. On $\mathbb{D}^*_\eta$, expanding $(1 + t_1 G(\mathbf{t}))^{-1} = \sum_{m=0}^\infty (-1)^m t_1^m G(\mathbf{t})^m$ embeds $\cO(U')$ into $\mathbb{C}[[t_1, \dots, t_{2\rho}]][t_1^{-1}, \dots, t_{2\rho}^{-1}]$, and the de Rham image of $\gamma|_{\mathbb{D}^*_\eta}$ is represented by the closed $2$-form
\[
(2\pi\sqrt{-1})^{-2} \sum_{1 \le a < b \le 2\rho} \Bigl(C^{\mathsf{T}} \Theta\bigl(\Phi_C(\mathbf{t})\bigr) C\Bigr)_{ab}\, \dd\log t_a \wedge \dd\log t_b.
\]
Integrating both sides of \eqref{eq:gamma-gysin-decomp} over the $2$-tori $\{|t_a| = r,\ |t_b| = r,\ t_c = t_c^{(0)} \text{ for } c \neq a, b\} \subset \mathbb{D}^*_\eta$ as $(t_c^{(0)})_{c \neq a, b}$ varies in $\{0 < |t_c^{(0)}| < \eta\}$ and comparing Laurent series constant terms $\CT_{\mathbf{t}}$ yields $\widetilde{\Lambda} = C^{\mathsf{T}} \Theta_0 C$, where $\Theta_0 = \CT_{\mathbf{t}}\bigl(\Theta(\Phi_C(\mathbf{t}))\bigr)$. Since $\det C = 1$, we obtain $\Pf(\widetilde{\Lambda}) = (\det C)\Pf(\Theta_0) = \Pf(\Theta_0)$. This proves~(i).

For~(ii), write $F_1 = \mathbb{C}(E_1) = \mathbb{C}(t_2, \dots, t_{2\rho})$, and consider the complete discrete valuation ring $R_1 = F_1[[t_1]]$ with fraction field $F_1((t_1))$, into which $\cO(X_1)$ embeds since $1 + t_1 G(\mathbf{t}) \in R_1^\times$. By functoriality of $\psi_\varepsilon$, the class $\beta_1 = \psi_\varepsilon(\eta_1) \in \Br'(X_1)[N]$ satisfies $\beta_1|_{E_1} = \psi_\varepsilon(\eta_1|_{E_1}) = 0$ in $\Br'(E_1)$, so $\beta_1|_{F_1} = 0$ in $\Br'(F_1) = \Br(F_1)$. Because reduction modulo $(t_1)$ is an isomorphism $\Br'(R_1) = \Br(R_1) \xrightarrow{\sim} \Br(F_1)$ \cite[I, Thm.~6.1, Cor.~6.2; II, Cor.~2.2; III, \S 2]{Gro68} and $\Spec F_1 \hookrightarrow \Spec R_1 \to X_1$ factors through $E_1 \subset X_1$, we have $\beta_1|_{R_1} = 0$ and hence $\beta_1|_{F_1((t_1))} = 0$ in $\Br\bigl(F_1((t_1))\bigr)$. The inclusion $F_1 \hookrightarrow \mathbb{C}((t_{2\rho}))\cdots((t_2))$ induces the factorization $\mathbb{C}(U') \hookrightarrow F_1((t_1)) \hookrightarrow \widetilde{K}$; applying $\psi_\varepsilon$ to \eqref{eq:gamma-gysin-decomp} via \eqref{eq:symbol-betti} and pulling back to $\widetilde{K}$ eliminates $\beta_1|_{\widetilde{K}} = 0$ and gives~(ii).
\end{proof}

\begin{lemma}\label{lem:skew-laurent-symbol}
Let $\widetilde{K} = \mathbb{C}((t_{2\rho}))\cdots((t_2))((t_1))$ be the iterated Laurent series field in $2\rho \ge 2$ variables, let $N \ge 3$ be an odd integer, let $\varepsilon \in \mu_N(\mathbb{C})$ be a primitive $N$-th root of unity, and let $\widetilde{\Lambda} \in \Mat_{2\rho \times 2\rho}(\mathbb{Z})$ be a skew-symmetric integer matrix satisfying $\gcd\bigl(N, \Pf(\widetilde{\Lambda})\bigr) = 1$. Then the Brauer class
\[
\beta_{\widetilde{\Lambda}, \varepsilon} = \sum_{1 \le a < b \le 2\rho} \widetilde{\Lambda}_{ab}\, \bigl[(t_a, t_b)_\varepsilon\bigr] \in \Br(\widetilde{K})[N]
\]
satisfies $\per_{\widetilde{K}}(\beta_{\widetilde{\Lambda}, \varepsilon}) = N$ and $\ind_{\widetilde{K}}(\beta_{\widetilde{\Lambda}, \varepsilon}) = N^\rho$.
\end{lemma}

\begin{proof}
Choose $Q_0 = (Q_{ca}) \in \GL_{2\rho}(\mathbb{Z})$ such that
\[
\widetilde{\Lambda} = Q_0^{\mathsf{T}} \operatorname{diag}(\delta_1 J_2, \dots, \delta_\rho J_2) Q_0
\]
with $\prod_{k=1}^\rho \delta_k = \pm \Pf(\widetilde{\Lambda})$. Since $\gcd\bigl(N, \Pf(\widetilde{\Lambda})\bigr) = 1$, each $\delta_k$ is coprime to $N$ and admits an integer inverse $\delta_k^*$ modulo $N$; because $Q_0^{-1} \in \GL_{2\rho}(\mathbb{Z})$, the skew-symmetric integer matrix
\[
M = Q_0^{-1} \operatorname{diag}(\delta_1^* J_2, \dots, \delta_\rho^* J_2) (Q_0^{-1})^{\mathsf{T}} \in \Mat_{2\rho \times 2\rho}(\mathbb{Z})
\]
satisfies $Q_0 M Q_0^{\mathsf{T}} = \operatorname{diag}(\delta_1^* J_2, \dots, \delta_\rho^* J_2)$. Starting from the Laurent series field $E_{2\rho} = \mathbb{C}((T_{2\rho}))$ and defining $E_a = E_{a + 1}((T_a; \tau_a))$ inductively for $a = 2\rho - 1, \dots, 1$ by the $\mathbb{C}$-automorphism $\tau_a(T_b) = \varepsilon^{M_{ab}} T_b$ for $b > a$ constructs an iterated skew Laurent series division ring $E_1$; because $\varepsilon^N = 1$, each $\tau_a$ fixes $T_b^N$ for all $b > a$, so $E_1$ contains $\widetilde{K}$ centrally via $t_a = T_a^N$ for $1 \le a \le 2\rho$.

Let $\cA_M$ be the $\widetilde{K}$-algebra generated by $T_1, \dots, T_{2\rho}$ subject to $T_a^N = t_a$ and $T_a T_b = \varepsilon^{M_{ab}} T_b T_a$, which admits a $\widetilde{K}$-algebra homomorphism $\cA_M \to E_1$ and is therefore nonzero, while the ordered monomials $T_1^{a_1} \cdots T_{2\rho}^{a_{2\rho}}$ with $0 \le a_i < N$ span $\cA_M$ over $\widetilde{K}$ and give $\dim_{\widetilde{K}} \cA_M \le N^{2\rho}$. Setting $W_c = T_1^{Q_{c, 1}} \cdots T_{2\rho}^{Q_{c, 2\rho}}$ and using that $N$ is odd and divides $\binom{N}{2}$, we obtain $w_c = W_c^N = \prod_{a=1}^{2\rho} t_a^{Q_{ca}} \in \widetilde{K}^\times$ and $W_c W_d = \varepsilon^{(Q_0 M Q_0^{\mathsf{T}})_{cd}} W_d W_c$, which induces a surjective $\widetilde{K}$-algebra homomorphism
\[
\bigotimes_{k=1}^\rho (w_{2k - 1}, w_{2k})_{\varepsilon^{\delta_k^*}} \;\twoheadrightarrow\; \cA_M.
\]
Because $\gcd(N, \delta_k^*) = 1$, the left-hand side is a central simple $\widetilde{K}$-algebra of dimension $N^{2\rho}$; since $\cA_M \neq 0$ and $\dim_{\widetilde{K}} \cA_M \le N^{2\rho}$, this surjection is an isomorphism, so $\cA_M$ is central simple over $\widetilde{K}$ of degree $N^\rho$ with Brauer class
\[
[\cA_M] = \sum_{k=1}^\rho \delta_k\, \bigl[(w_{2k - 1}, w_{2k})_\varepsilon\bigr] = \beta_{\widetilde{\Lambda}, \varepsilon} \in \Br(\widetilde{K})[N].
\]
Simplicity of $\cA_M$ forces $\cA_M \to E_1$ to be injective; as a finite-dimensional subalgebra of the division ring $E_1$, $\cA_M$ is a central division algebra over $\widetilde{K}$ of Schur index $\ind_{\widetilde{K}}(\beta_{\widetilde{\Lambda}, \varepsilon}) = \ind_{\widetilde{K}}(\cA_M) = N^\rho$. Moreover, for every odd prime divisor $p \mid N$ with $m' = N / p$ and $\zeta_p = \zeta_N^{m'}$, the Kummer inclusion $\mu_p \hookrightarrow \mu_N \hookrightarrow \mathbb{G}_m$ sends $\zeta_p^{-r_\varepsilon^*}$ to $\zeta_N^{-m' r_\varepsilon^*}$ in \eqref{eq:psi-eps-def}, so \eqref{eq:symbol-betti} on $\mathbb{G}_m^2 = \Spec \mathbb{C}[u^{\pm 1}, v^{\pm 1}]$ gives $m'[(u, v)_\varepsilon] = [(u, v)_{p, \varepsilon^{m'}}]$ in $\Br(\mathbb{G}_m^2)$, where $(u, v)_{p, \varepsilon^{m'}}$ is the degree-$p$ cyclic symbol algebra at $\varepsilon^{m'}$. Pulling back to $\Spec \widetilde{K}$ along $(u, v) \mapsto (w_{2k - 1}, w_{2k})$ shows that $m'[\cA_M]$ is represented by the degree-$p^\rho$ algebra $\cA_M^{(p)}$ generated by $\widetilde{T}_1, \dots, \widetilde{T}_{2\rho}$ subject to $\widetilde{T}_a^p = t_a$ and $\widetilde{T}_a \widetilde{T}_b = \varepsilon^{m' M_{ab}} \widetilde{T}_b \widetilde{T}_a$, which embeds by the same construction into an iterated skew Laurent series division ring and satisfies $\ind_{\widetilde{K}}(\cA_M^{(p)}) = p^\rho > 1$ since $\rho \ge 1$. Thus $N \beta_{\widetilde{\Lambda}, \varepsilon} = 0$ while $(N / p)\beta_{\widetilde{\Lambda}, \varepsilon} \neq 0$ for every prime divisor $p \mid N$, proving $\per_{\widetilde{K}}(\beta_{\widetilde{\Lambda}, \varepsilon}) = N$.
\end{proof}

\begin{theorem}\label{thm:root-of-unity-main}
For every nontrivial connected, simply connected, semisimple complex algebraic group $G$, there exists a genus-independent integer $M_G \ge 2$ divisible by every prime factor of $2 d_G d_{\mathrm{wt}}$, with $M_{\SL_2} = 2$, such that for every genus $g \ge 2$, every integer $N \ge 3$ with $\gcd(N, M_G) = 1$, and every primitive $N$-th root of unity $\hat{\varepsilon}$, the algebra $\cD_{K, \varepsilon}$ is a central division algebra over $K$ satisfying
\[
\per_K(\cD_{K, \varepsilon}) = N, \qquad
\ind_K(\cD_{K, \varepsilon}) = \degPI(\cD_{K, \varepsilon}) = N^{(g - 1)\dim G},
\]
and $\Gamma\bigl(Y_0, \cA^{\mathrm{GJS}}_\varepsilon(\Sigma_g, G)\bigr)$ embeds into $\cD_{K, \varepsilon}$ as a two-sided Noetherian domain finitely generated as a module over its center $Z_0$.
\end{theorem}

\begin{proof}
Let $M_G \ge 2$ denote the product of all distinct prime divisors of the genus-independent positive integer
\begin{equation}\label{eq:MG-def}
\widetilde{M}_G = 2\, d_G\, d_{\mathrm{wt}}\, e_0(G)\, m_{\mathrm{Cau}}(G)\, \Bigl|\Pf\bigl(m_2(G) B^{\mathrm{int}}_{\Sigma_{0,3}, G}\bigr)\Bigr|.
\end{equation}
Fix $g \ge 2$ and an integer $N \ge 3$ with $\gcd(N, M_G) = 1$; since $2 \mid M_G$, $N$ is odd and coprime to $\widetilde{M}_G$, and hence also coprime to $d_0(G)$ since every prime divisor of $d_0(G)$ divides $M_{\mathrm{Cau}}(G) \mid \widetilde{M}_G$ by Proposition~\ref{prop:single-handle-cauchon}.

We first establish the period upper bound $\per_K(\cD_{K, \varepsilon}) \mid N$. Over $K = \mathbb{C}(U_0)$, the base change $\varpi_K \colon E = \widetilde{U}_0 \times_{U_0} \Spec K \to \Spec K$ of $\varpi \colon \widetilde{U}_0 \to U_0$ is a smooth $G_{\ad}$-torsor, so $E_{\bar{K}} \cong G_{\ad, \bar{K}}$ over an algebraic closure $\bar{K}$ of $K$. Because $G_{\ad, \bar{K}}$ is connected semisimple, it has no nontrivial characters and $\Gamma(G_{\ad, \bar{K}}, \mathbb{G}_m) = \bar{K}^\times$, so $\mathbb{G}_{m, K} \xrightarrow{\sim} \varpi_{K*} \mathbb{G}_{m, E}$ is an isomorphism of \'etale sheaves on $\Spec K$. Since $H^1_{\text{\'et}}(\Spec K, \mathbb{G}_m) = 0$ by Hilbert's Theorem~90, the Leray spectral sequence
\[
E_2^{p, q} = H^p_{\text{\'et}}\bigl(\Spec K, R^q \varpi_{K*} \mathbb{G}_m\bigr) \Longrightarrow H^{p+q}_{\text{\'et}}(E, \mathbb{G}_m)
\]
gives in low degrees, via $\Br(K) = H^2_{\text{\'et}}(\Spec K, \mathbb{G}_m)$ and $\Br(E) \hookrightarrow H^2_{\text{\'et}}(E, \mathbb{G}_m)$ \cite[I, \S 2; II, Prop.~1.4]{Gro68},
\[
\ker\bigl(\varpi_K^* \colon \Br(K) \longrightarrow \Br(E)\bigr)
\subseteq \im\Bigl(d_2^{0,1} \colon H^0_{\text{\'et}}\bigl(\Spec K, R^1 \varpi_{K*} \mathbb{G}_m\bigr) \longrightarrow H^2_{\text{\'et}}(\Spec K, \mathbb{G}_m)\Bigr).
\]
By finite presentation of invertible sheaves over $E_{\bar{K}} = \varprojlim_{K'/K} E_{K'}$, the geometric stalk of $R^1 \varpi_{K*} \mathbb{G}_m$ at $\Spec \bar{K}$ is $\varinjlim_{K'/K} \Pic(E_{K'}) \xrightarrow{\sim} \Pic(E_{\bar{K}}) \cong \Pic(G_{\ad, \bar{K}})$. Since the universal cover $G_{\bar{K}} \to G_{\ad, \bar{K}}$ has kernel $Z(G)(\bar{K})$ of order $d_{\mathrm{wt}}$ and $\Pic(G_{\bar{K}}) = 0$, Sansuc's exact sequence \cite[Lem.~6.9(iii), (iv), Prop.~6.10]{San81} yields an isomorphism of groups of order $d_{\mathrm{wt}}$,
\[
\Pic(G_{\ad, \bar{K}}) \cong \Hom\bigl(Z(G)(\bar{K}), \bar{K}^\times\bigr).
\]
Hence $d_{\mathrm{wt}}$ annihilates $R^1 \varpi_{K*} \mathbb{G}_m$ and therefore annihilates $\ker(\varpi_K^*)$. By Lemmas~\ref{lem:brauer-bimodule} and~\ref{lem:cauchon-betti}, $\varpi_K^*[\cD_{K, \varepsilon}] = \bigl[\cB_\varepsilon|_E\bigr]$ lies in $\Br(E)[N]$, so $N \cdot [\cD_{K, \varepsilon}] \in \ker(\varpi_K^*)$ and $d_{\mathrm{wt}} N \cdot [\cD_{K, \varepsilon}] = 0$ in $\Br(K)$. On the other hand, $\cD_{K, \varepsilon}$ has degree $N^\rho$, so $\per_K(\cD_{K, \varepsilon}) \mid N^\rho$. Because $\gcd(N, d_{\mathrm{wt}}) = 1$, we conclude that
\[
\per_K(\cD_{K, \varepsilon}) \mid \gcd(d_{\mathrm{wt}} N, N^\rho) = N.
\]

To prove the matching lower bounds, let $s_{\mathrm{amal}} \colon U \to \widetilde{U}_0$, $p = \varpi \circ s_{\mathrm{amal}} \colon U \to U_0$, and $\Omega(\mathbf{u}) \in \Mat_{2\rho \times 2\rho}\bigl(\cO(U)\bigr)$ be given by Proposition~\ref{prop:pants-twist-chart}, and set $c_G = -\varepsilon_0\, 2^{g r_G - 1} d_0(G) \in \mathbb{Z} \setminus \{0\}$. Because $s_{\mathrm{amal}}^* \omega_{\mathrm{FR}} = p^* \omega_{\mathrm{AB}}$ is closed, Lemma~\ref{lem:cauchon-betti} shows that $\gamma_U = s_{\mathrm{amal}}^*(\Gamma^{\mathbb{Z}}_{V^\circ}) \in H^2(U^{\mathrm{an}}, \mathbb{Z})$ satisfies the hypotheses of Proposition~\ref{prop:toric-degeneration} with $\Theta(\mathbf{u}) = c_G \Omega(\mathbf{u})$. By Proposition~\ref{prop:toric-degeneration}(i) and \eqref{eq:Omega-block}, the matrix $\Omega_0 = \CT_{\mathbf{t}}\bigl(\Omega(\Phi_C(\mathbf{t}))\bigr)$ retains the block form
\[
\Omega_0 = \begin{pmatrix}
\mathcal{B}_0 & E_{xh}^{(0)} & 0 \\
-(E_{xh}^{(0)})^{\mathsf{T}} & E_{hh}^{(0)} & -\widetilde{\mathcal{C}} \\
0 & \widetilde{\mathcal{C}} & 0
\end{pmatrix},
\]
and $\widetilde{\Lambda} = C^{\mathsf{T}} (c_G \Omega_0) C \in \Mat_{2\rho \times 2\rho}(\mathbb{Z})$ satisfies $\Pf(\widetilde{\Lambda}) = \Pf(c_G \Omega_0)$. Applying the unipotent block congruence matrix
\[
L = \begin{pmatrix}
I & 0 & -E_{xh}^{(0)} \widetilde{\mathcal{C}}^{-1} \\
0 & I & -\frac{1}{2} E_{hh}^{(0)} \widetilde{\mathcal{C}}^{-1} \\
0 & 0 & I
\end{pmatrix}, \qquad
L \Omega_0 L^{\mathsf{T}} = \begin{pmatrix}
\mathcal{B}_0 & 0 & 0 \\
0 & 0 & -\widetilde{\mathcal{C}} \\
0 & \widetilde{\mathcal{C}} & 0
\end{pmatrix},
\]
with $\det L = 1$ gives for the positive integer $|\Pf(\widetilde{\Lambda})|$:
\begin{equation}\label{eq:pfaffian-factorization}
\bigl|\Pf(\widetilde{\Lambda})\bigr|
= |c_G|^\rho \cdot \bigl|\det \widetilde{\mathcal{C}}\bigr| \cdot \bigl|\Pf(\mathcal{B}_0)\bigr| \in \mathbb{Z}_{>0}.
\end{equation}
Multiplying \eqref{eq:pfaffian-factorization} by $(2 d_G)^{(3g - 3) r_G} m_2(G)^{(g - 1)(D_G - 3 r_G)} \in \mathbb{Z}_{>0}$ expresses this multiple of $|\Pf(\widetilde{\Lambda})|$ as the product
\[
\bigl(2^{g r_G - 1} d_0(G)\bigr)^\rho
\cdot \bigl(e_0(G)^{r_G} d_{\mathrm{wt}} \det C_G\bigr)^{3g - 3}
\cdot \Bigl((2 d_{\mathrm{wt}})^{D_G - 3 r_G} \bigl|\Pf\bigl(m_2(G) B^{\mathrm{int}}_{\Sigma_{0,3}, G}\bigr)\bigr|\Bigr)^{2g - 2}.
\]
Every prime divisor of this product divides $\widetilde{M}_G$, so $\gcd\bigl(N, \Pf(\widetilde{\Lambda})\bigr) = 1$.

Dominance of $p \colon U \to U_0$ yields the field extension $\iota_C \circ p^* \colon K = \mathbb{C}(U_0) \hookrightarrow \mathbb{C}(U) \hookrightarrow \widetilde{K} = \mathbb{C}((t_{2\rho}))\cdots((t_2))((t_1))$. Pulling back \eqref{eq:morita-azumaya} and \eqref{eq:betti-brauer-B} along $s_{\mathrm{amal}}$ gives $\psi_\varepsilon(\gamma_U) = (u_1 \bmod N)\, p^*\bigl[\cA^{\mathrm{GJS}}_\varepsilon|_{U_0}\bigr]$ in $\Br(U)[N]$ with $u_1 = 2^{g r_G} d_0(G)$, so Proposition~\ref{prop:toric-degeneration}(ii) yields in $\Br(\widetilde{K})[N]$:
\begin{equation}\label{eq:brauer-symbol-match}
(u_1 \bmod N)\, \bigl[\cD_{K, \varepsilon} \otimes_K \widetilde{K}\bigr]
= \sum_{1 \le a < b \le 2\rho} \widetilde{\Lambda}_{ab}\, \bigl[(t_a, t_b)_\varepsilon\bigr]
= \beta_{\widetilde{\Lambda}, \varepsilon}.
\end{equation}
Because $\gcd(N, u_1) = 1$, $[\cD_{K, \varepsilon} \otimes_K \widetilde{K}]$ and $\beta_{\widetilde{\Lambda}, \varepsilon}$ generate the same cyclic subgroup of $\Br(\widetilde{K})$ and share the same splitting fields, so Lemma~\ref{lem:skew-laurent-symbol} gives
\[
\ind_{\widetilde{K}}(\cD_{K, \varepsilon} \otimes_K \widetilde{K}) = N^\rho, \qquad
\per_{\widetilde{K}}(\cD_{K, \varepsilon} \otimes_K \widetilde{K}) = N.
\]
Since scalar extension along $K \hookrightarrow \widetilde{K}$ divides both period and Schur index,
\begin{gather*}
N = \per_{\widetilde{K}}(\cD_{K, \varepsilon} \otimes_K \widetilde{K}) \mid \per_K(\cD_{K, \varepsilon}) \mid N, \\
N^\rho = \ind_{\widetilde{K}}(\cD_{K, \varepsilon} \otimes_K \widetilde{K}) \mid \ind_K(\cD_{K, \varepsilon}) \mid \degPI(\cD_{K, \varepsilon}) = N^\rho,
\end{gather*}
whence $\per_K(\cD_{K, \varepsilon}) = N$ and $\ind_K(\cD_{K, \varepsilon}) = N^\rho$, and $\cD_{K, \varepsilon}$ is a central division algebra over $K$. For $G = \SL_2$, Lemma~\ref{lem:sl2-single-handle} gives $m_{\mathrm{Cau}}(\SL_2) = 1$, while $d_{\SL_2} = 1$, $d_{\mathrm{wt}} = 2$, $e_0(\SL_2) = 4$, and $D_{\SL_2} - 3 r_{\SL_2} = 0$, so $\widetilde{M}_{\SL_2} = 16$ in \eqref{eq:MG-def} and $M_{\SL_2} = 2$.

Finally, by Theorem~\ref{thm:MCM}(ii)--(iii), $\Gamma\bigl(Y_0, \cA^{\mathrm{GJS}}_\varepsilon(\Sigma_g, G)\bigr)$ is a $Z_0$-torsion-free, finitely generated $Z_0$-module and two-sided Noetherian algebra with center $Z_0$, so localization embeds it into the division algebra $\cD_{K, \varepsilon}$ as a two-sided Noetherian domain finitely generated as a module over its center $Z_0$.
\end{proof}

\section{The Unicity Theorem for closed-surface higher-rank skein algebras}\label{sec:unicity}

In this section we establish exactness of quantum Hamiltonian reduction on the smooth free-orbit locus $U_0 \subseteq Y_0$ for any nontrivial connected, simply connected, semisimple group $G$, prove root-of-unity tilting coend and two-hole handle-slide comparison theorems for $G = \SL_n$, and establish Theorem~B.

\subsection{Larson--Sweedler projectivity and exactness on the smooth locus}\label{subsec:larson-sweedler}

Let $G$ be a nontrivial connected, simply connected, semisimple complex algebraic group, let $g \ge 2$, and let $N \ge 3$ be an odd integer with $\gcd(N, 2 d_G d_{\mathrm{wt}}) = 1$. Let $W = D_{Y_0}(f) \subseteq U_0$ be any principal affine open subset of the smooth $G_{\ad}$-free orbit locus $U_0 \subseteq Y_0$, where $0 \neq f \in Z_0 = \cO(\mu^{-1}(1))^G$. Because $G$ is linearly reductive over $\mathbb{C}$, the function $f$ lifts along the $G$-equivariant restriction $\cO(G^{2g}) \twoheadrightarrow \cO(\mu^{-1}(1))$ to a $G$-invariant regular function $\tilde{f} \in \cO(G^{2g})^G$. Since $\mathfrak{u}_\varepsilon(\mathfrak{g})^+$ annihilates $\Fr^*(\cO(G^{2g}))$ and $U_\varepsilon^{\mathrm{lus}}(\mathfrak{g})$ acts on $\Fr^*(\cO(G^{2g}))$ through $U(\mathfrak{g})$, the element $\Fr^*(\tilde{f})$ is $U_\varepsilon^{\mathrm{lus}}(\mathfrak{g})$-invariant and central in $\cB_\varepsilon$. Write $\widetilde{W} = \varpi^{-1}(W) = D_{\mu^{-1}(1)}(f) \subseteq \widetilde{U}_0$, and let
\[
\Pi_\varepsilon = m_{\cB_\varepsilon} \circ (\mathrm{id}_{\cB_\varepsilon} \otimes \mu_\varepsilon) \colon \cB_\varepsilon \otimes_{\mathbb{C}} I_1 \twoheadrightarrow J_\varepsilon = \cB_\varepsilon \mu_\varepsilon(I_1)
\]
denote the $U_\varepsilon^{\mathrm{lus}}(\mathfrak{g})$-equivariant multiplication surjection, and write $\cA^{\mathrm{GJS}}_\varepsilon = \cA^{\mathrm{GJS}}_\varepsilon(\Sigma_g, G)$.

\begin{lemma}\label{lem:larson-sweedler}
For every principal affine open $W = D_{Y_0}(f) \subseteq U_0$ and lift $\tilde{f} \in \cO(G^{2g})^G$ of $f$, both localization homomorphisms
\begin{equation}\label{eq:exact-reduction-1}
(\cB_\varepsilon)^{U_\varepsilon^{\mathrm{lus}}(\mathfrak{g})}\bigl[\Fr^*(\tilde{f})^{-1}\bigr]
\;\twoheadrightarrow\;
\Gamma\bigl(W,\, \cA^{\mathrm{GJS}}_\varepsilon(\Sigma_g, G)\big|_W\bigr),
\end{equation}
\begin{equation}\label{eq:exact-reduction-2}
\bigl(\cB_\varepsilon \otimes_{\mathbb{C}} I_1\bigr)^{U_\varepsilon^{\mathrm{lus}}(\mathfrak{g})}\bigl[\Fr^*(\tilde{f})^{-1}\bigr]
\;\twoheadrightarrow\;
\Bigl(J_\varepsilon\bigl[\Fr^*(\tilde{f})^{-1}\bigr]\Bigr)^{U_\varepsilon^{\mathrm{lus}}(\mathfrak{g})}
\end{equation}
induced by $\cB_\varepsilon \twoheadrightarrow \cP_\varepsilon$ and $\Pi_\varepsilon \colon \cB_\varepsilon \otimes_{\mathbb{C}} I_1 \twoheadrightarrow J_\varepsilon$ are surjective.
\end{lemma}

\begin{proof}
Set $H = \mathfrak{u}_\varepsilon(\mathfrak{g})$, which is a finite-dimensional Frobenius Hopf algebra of dimension $N^{D_G}$ with bijective antipode $S$ \cite[\S 2, Thm., p.~79, Prop.~2, Rem., p.~85]{LS69}. For any left $H$-module $V$, the diagonal Hopf tensor product $H \otimes_{\mathbb{C}} V$ is isomorphic as a left $H$-module to $H \otimes_{\mathbb{C}} V_{\mathrm{triv}}$, where $H$ acts only on the first factor, via the linear bijection
\[
\Theta_V \colon H \otimes_{\mathbb{C}} V_{\mathrm{triv}} \;\xrightarrow{\;\;\sim\;\;}\; H \otimes_{\mathbb{C}} V, \qquad
\Theta_V(h \otimes v) = \sum h_{(1)} \otimes (h_{(2)} \cdot v),
\]
with inverse $\Theta_V^{-1}(h \otimes w) = \sum h_{(1)} \otimes \bigl(S(h_{(2)}) \cdot w\bigr)$. At every closed point $x \in \widetilde{U}_0(\mathbb{C})$, we saw in the proof of Lemma~\ref{lem:brauer-bimodule} that $\cB_{\varepsilon, x} \cong W_x \otimes_{\mathbb{C}} W_x^*$ and $\cP_{\varepsilon, x} \cong W_x \otimes_{\mathbb{C}} (W_x^H)^*$ with $W_x \cong H^{\oplus a}$ free over $H$ of rank $a = N^{(g - 1) D_G}$ and diagonal Hopf $H$-action. Via $\Theta_{W_x^*}$ and $\Theta_{(W_x^H)^*}$, it follows that $\cB_{\varepsilon, x}$ and $\cP_{\varepsilon, x}$ are free left $H$-modules of ranks $N^{(2g - 1) D_G}$ and $N^{2(g - 1) D_G}$, respectively.

We next show that the locus
\[
V_H = \bigl\{y \in G^{2g} \;:\; \cB_{\varepsilon, y} \text{ is projective over } H\bigr\}
\]
is a $G$-invariant Zariski-open subset of $G^{2g}$ containing $\widetilde{U}_0$. Define the restricted dominant weight set and the direct sum of restricted simple $U_\varepsilon^{\mathrm{lus}}(\mathfrak{g})$-modules,
\[
P_N = \bigl\{\lambda \in P_+ \;:\; 0 \le \langle \lambda, \alpha_i^\vee \rangle < N \text{ for } 1 \le i \le r_G\bigr\}, \qquad
\widetilde{S} = \bigoplus_{\lambda \in P_N} L_\varepsilon(\lambda) \in \mathcal{C}_\varepsilon,
\]
where $|P_N| = N^{r_G} = |P / N P|$. Because $\gcd(N, 2 d_G d_{\mathrm{wt}}) = 1$ makes $Q / N Q \xrightarrow{\sim} P / N P$ an isomorphism identifying $\{L_\lambda\}_{\lambda \in P}$ with the subgroup generated by $\{K_i\}_{i=1}^{r_G}$ in $H \cong \bigotimes_{\nu=1}^s \mathfrak{u}_\varepsilon(\mathfrak{g}_\nu)$ \cite[Chs.~35--36]{Lus93} and makes $(\mu, \lambda) \mapsto \hat{\varepsilon}^{2 d_{\mathrm{wt}}(\mu, \lambda)}$ nondegenerate on $P / N P$, their highest-weight $H^0$-characters are pairwise distinct and exhaust all characters of $H^0$, so across the simple factors $\mathfrak{u}_\varepsilon(\mathfrak{g}_\nu)$ their restrictions to $H$ exhaust all simple left $H$-modules up to isomorphism \cite[\S 3.2]{AM15}. Because $H$ is self-injective, a finite-dimensional left $H$-module $M$ is projective over $H$ if and only if $\Ext^1_H(\widetilde{S}, M) = 0$.

Set $\rho_{\mathrm{wt}} = \sum_{i=1}^{r_G} \varpi_i \in P_+$, $\sigma = (N - 1)\rho_{\mathrm{wt}} \in P_N$, and $\mathrm{St}_\varepsilon = L_\varepsilon(\sigma) \in \mathcal{C}_\varepsilon$. By strong linkage \cite[Thm.~4.3, Cors.~4.4--4.6]{And03}, Serre duality \cite[Prop.~3.4(1)]{GJS25}, and the Steinberg tensor product theorem on each simple factor \cite[Thm.~3.1]{AM15} with Weyl's character formula \cite[Thm.~5.5]{RH03}, $\mathrm{St}_\varepsilon = \Delta_\varepsilon(\sigma) = \nabla_\varepsilon(\sigma)$ has dimension $N^{|\Phi_+|}$ and satisfies for all $\lambda_1 \in P_+$,
\[
\mathrm{St}_\varepsilon \otimes_{\mathbb{C}} \Fr^{\mathrm{pb}}\bigl(L_1(\lambda_1)\bigr) \cong L_\varepsilon(\sigma + N\lambda_1) = \nabla_\varepsilon(\sigma + N\lambda_1).
\]
Equip $A = \cO_\varepsilon(G)$ and its central Hopf subalgebra $C = \Fr^*(\cO(G))$ here with the right regular $A$-coaction $\Delta_A$. By Lemma~\ref{lem:hopf-local-free} and \cite[6.4, Thm.~7.2]{DCL94}, $A$, with antipode $S_A$, is locally free of rank $N^{D_G}$ and hence faithfully flat over $C$, with Hopf quotient $A / \Fr^*(\mathfrak{m}_1) A \xrightarrow{\sim} H^*$, $a \mapsto a|_H$; the left $H^*$-comodule isomorphism $A \otimes_C A \xrightarrow{\sim} H^* \otimes_{\mathbb{C}} A$, $a \otimes_C b \mapsto \sum (a_{(1)}|_H) \otimes a_{(2)} b$, with inverse $x|_H \otimes y \mapsto \sum x_{(1)} \otimes_C S_A(x_{(2)}) y$, yields $(M \square_{H^*} A) \otimes_C A \xrightarrow{\sim} M \otimes_{\mathbb{C}} A$ for all $M \in \Rep(H)$, so $\cO_\varepsilon(G)$ is faithfully coflat over $H^*$, right-adjoint coinduction $\mathrm{Ind}_H^{\mathcal{C}_\varepsilon}(-) = (-) \square_{H^*} A \colon \Rep(H) \to \mathcal{C}_\varepsilon$ is exact, and the untwisting $\mathcal{C}_\varepsilon$-isomorphism $\mathrm{St}_\varepsilon \otimes_{\mathbb{C}} C \xrightarrow{\sim} \mathrm{St}_\varepsilon \square_{H^*} A$, $v \otimes c \mapsto \sum v_{(0)} \otimes v_{(1)} c$, with inverse $\sum_i v_i \otimes a_i \mapsto \sum_i v_{i, (0)} \otimes S_A(v_{i, (1)}) a_i$, yields
\[
\mathrm{Ind}_H^{\mathcal{C}_\varepsilon}(\mathrm{St}_\varepsilon) \cong \mathrm{St}_\varepsilon \otimes_{\mathbb{C}} \Fr^{\mathrm{pb}}\bigl(\cO(G)\bigr) \cong \bigoplus_{\lambda_1 \in P_+} L_1(\lambda_1)^* \otimes_{\mathbb{C}} \nabla_\varepsilon(\sigma + N\lambda_1).
\]
Because $L_\varepsilon(\nu)$ is finite-dimensional in the comodule category $\mathcal{C}_\varepsilon$, $\Ext^1_{\mathcal{C}_\varepsilon}\bigl(L_\varepsilon(\nu), -\bigr)$ commutes with direct sums; since $(\sigma + N\lambda_1) + \rho_{\mathrm{wt}} = N(\rho_{\mathrm{wt}} + \lambda_1) \in N P$ whereas $\nu + \rho_{\mathrm{wt}} \notin N P$ separates linkage orbits for $\nu \in P_N \setminus \{\sigma\}$ \cite[Thm.~4.3, Cor.~4.4]{And03}, while $L_\varepsilon(\sigma) = \Delta_\varepsilon(\sigma)$, Eckmann--Shapiro and quantum Kempf vanishing \cite[Thm.~5.5]{RH03} give $\Ext^1_H\bigl(L_\varepsilon(\nu), \mathrm{St}_\varepsilon\bigr) = 0$ for all $\nu \in P_N$, making $\mathrm{St}_\varepsilon|_H$ injective and projective over $H$.

Because $-w_0$ permutes $\{\varpi_1, \dots, \varpi_{r_G}\}$, one has $-w_0\bigl((N - 1)\rho_{\mathrm{wt}}\bigr) = (N - 1)\rho_{\mathrm{wt}}$ and $\mathrm{St}_\varepsilon^* \cong \mathrm{St}_\varepsilon$ in $\mathcal{C}_\varepsilon$, so $\mathrm{St}_\varepsilon^*$ is also projective over $H$. For every finite-dimensional object $E \in \mathcal{C}_\varepsilon$, embedding $\mathrm{St}_\varepsilon^*$ as an $H$-direct summand of a finite free left $H$-module and applying $\Theta_{\mathrm{St}_\varepsilon \otimes_{\mathbb{C}} E}$ shows that $\mathrm{St}_\varepsilon^* \otimes_{\mathbb{C}} \mathrm{St}_\varepsilon \otimes_{\mathbb{C}} E \in \mathcal{C}_\varepsilon$ is projective over $H$. Since $\mathrm{St}_\varepsilon \neq 0$, the left evaluation morphism $\mathrm{ev}_{\mathrm{St}_\varepsilon} \colon \mathrm{St}_\varepsilon^* \otimes_{\mathbb{C}} \mathrm{St}_\varepsilon \to \mathbb{C}$ in $\mathcal{C}_\varepsilon$ is nonzero and hence surjective, yielding a surjection in $\mathcal{C}_\varepsilon$,
\[
\mathrm{ev}_{\mathrm{St}_\varepsilon} \otimes \mathrm{id}_E \colon \mathrm{St}_\varepsilon^* \otimes_{\mathbb{C}} \mathrm{St}_\varepsilon \otimes_{\mathbb{C}} E \;\twoheadrightarrow\; E.
\] Iterating this construction three times produces an exact sequence
\[
F_2 \longrightarrow F_1 \longrightarrow F_0 \longrightarrow \widetilde{S} \longrightarrow 0
\]
in $\mathcal{C}_\varepsilon$ whose terms $F_0, F_1, F_2 \in \mathcal{C}_\varepsilon$ are finite-dimensional projective left $H$-modules.

For each $0 \le i \le 2$, the assignment $b \otimes \xi \mapsto (v \mapsto \xi(v) b)$ identifies $\cB_\varepsilon \otimes_{\mathbb{C}} F_i^* \xrightarrow{\sim} \Hom_{\mathbb{C}}(F_i, \cB_\varepsilon)$ as left $H$-modules, so
\[
K^i = \Hom_H(F_i, \cB_\varepsilon) \cong (\cB_\varepsilon \otimes_{\mathbb{C}} F_i^*)^H
\]
carries a rational action of $G$, and the differentials $d^0 \colon K^0 \to K^1$ and $d^1 \colon K^1 \to K^2$ are $G$-equivariant and $\cO(G^{2g})$-linear. Because $\cB_\varepsilon$ is locally free over the connected variety $G^{2g}$ by Lemma~\ref{lem:hopf-local-free} and each $F_i$ is a direct summand of a finite free left $H$-module $H^{\oplus m_i}$, for which $\Hom_H(H^{\oplus m_i}, -)$ commutes with arbitrary base change on $\cO(G^{2g})$, each $K^i$ is a finitely generated locally free $\cO(G^{2g})$-module of constant finite rank and satisfies $K^i \otimes_{\cO(G^{2g})} \mathbb{C}_y \xrightarrow{\sim} \Hom_H(F_i, \cB_{\varepsilon, y})$ at every $y \in G^{2g}(\mathbb{C})$. Thus the cohomology of $K^\bullet_y$ in degree $1$ is $\Ext^1_H(\widetilde{S}, \cB_{\varepsilon, y})$, while $d^1_y \circ d^0_y = 0$ implies $\rk(d^0_y) + \rk(d^1_y) \le \rk_{\cO(G^{2g})}(K^1)$ everywhere on $G^{2g}$. By lower-semicontinuity of matrix rank in the Zariski topology,
\[
V_H = \bigl\{ y \in G^{2g} \;:\; \rk(d^0_y) + \rk(d^1_y) = \rk_{\cO(G^{2g})}(K^1) \bigr\}
\]
is a $G$-invariant Zariski-open subset of $G^{2g}$ containing $\widetilde{U}_0$.

Fix any closed point $x \in \widetilde{W}(\mathbb{C}) \subseteq \widetilde{U}_0(\mathbb{C})$. By definition of $\widetilde{U}_0$, the orbit $G \cdot x$ is closed in $G^{2g}$ and contained in $D_{G^{2g}}(\tilde{f}) \cap V_H$, hence disjoint from the closed $G$-invariant subset $Z_H = G^{2g} \setminus \bigl(D_{G^{2g}}(\tilde{f}) \cap V_H\bigr)$. By GIT separation for the linearly reductive group $G$, there exists $\tilde{g} \in \cO(G^{2g})^G$ vanishing on $Z_H$ with $\tilde{g}(x) = 1$. Put $\tilde{f}_0 = \tilde{f} \tilde{g} \in \cO(G^{2g})^G$ and $f_0 = \tilde{f}_0|_{\mu^{-1}(1)} \in f Z_0$, so that $f_0(x) \neq 0$, $V_0 = D_{G^{2g}}(\tilde{f}_0) \subseteq D_{G^{2g}}(\tilde{f}) \cap V_H$, $W_0 = D_{Y_0}(f_0) \subseteq W$, and $\widetilde{W}_0 = \varpi^{-1}(W_0) = V_0 \cap \mu^{-1}(1)$. Because $\Fr^*(\tilde{f}_0) \in Z(\cB_\varepsilon) \cap (\cB_\varepsilon)^{U_\varepsilon^{\mathrm{lus}}(\mathfrak{g})}$, the localized modules
\[
\cM = \Gamma(V_0, \cB_\varepsilon) = \cB_\varepsilon\bigl[\Fr^*(\tilde{f}_0)^{-1}\bigr], \qquad
\mathcal{J}_0 = J_\varepsilon\bigl[\Fr^*(\tilde{f}_0)^{-1}\bigr], \qquad
\cP_0 = \cP_\varepsilon[f_0^{-1}]
\]
inherit $U_\varepsilon^{\mathrm{lus}}(\mathfrak{g})$-actions whose $H$-invariants are localizations of rational $G$-modules at $G$-invariant functions and therefore carry rational $G$-actions satisfying $M^{U_\varepsilon^{\mathrm{lus}}(\mathfrak{g})} = (M^H)^G$.

Over $V_0 \subseteq V_H$, set $\Lambda_0 = \cO(V_0) \otimes_{\mathbb{C}} H$ and choose a $\Lambda_0$-linear surjection $\pi_0 \colon \Lambda_0^{\oplus m} \twoheadrightarrow \cM$. At any maximal ideal $\mathfrak{m}_y \subset \cO(V_0)$, choosing a finite-dimensional complement $H^{\oplus m_y} \cong \cB_{\varepsilon, y} \oplus Q_y$ and lifting the $m_y$ free $H$-generators to $\cM_{\mathfrak{m}_y} \oplus \bigl(\cO(V_0)_{\mathfrak{m}_y} \otimes_{\mathbb{C}} Q_y\bigr)$ yields by Nakayama's lemma a $(\Lambda_0)_{\mathfrak{m}_y}$-linear surjection from $(\Lambda_0)_{\mathfrak{m}_y}^{\oplus m_y}$ between free $\cO(V_0)_{\mathfrak{m}_y}$-modules of equal finite rank $m_y N^{D_G}$ by Lemma~\ref{lem:hopf-local-free}, hence an isomorphism. Thus $\cM_{\mathfrak{m}_y}$ is projective over $(\Lambda_0)_{\mathfrak{m}_y}$. Because $\cM$ is finitely presented over the module-finite $\cO(V_0)$-algebra $\Lambda_0$, $\Hom_{\Lambda_0}(\cM, -)$ commutes with localization on $\cO(V_0)$, so $\pi_0$ splits locally at every maximal ideal of $\cO(V_0)$ and therefore globally; as $\Lambda_0$ is free over $H$, $\cM$ is projective over $H$. The same local-to-global lifting over $\Lambda'_0 = \cO(\widetilde{W}_0) \otimes_{\mathbb{C}} H$, using $\cP_{\varepsilon, y} \cong H^{\oplus a^2}$ for $y \in \widetilde{W}_0(\mathbb{C}) \subseteq \widetilde{U}_0(\mathbb{C})$ and Lemma~\ref{lem:brauer-bimodule}, shows that $\cP_0$ is projective over $H$. Projectivity of $\cP_0$ over $H$ splits the $U_\varepsilon^{\mathrm{lus}}(\mathfrak{g})$-equivariant exact sequence
\[
0 \longrightarrow \mathcal{J}_0 \longrightarrow \cM \longrightarrow \cP_0 \longrightarrow 0
\]
over $H$, so $\mathcal{J}_0$ is projective over $H$ and $\Pi_\varepsilon \colon \cM \otimes_{\mathbb{C}} I_1 \twoheadrightarrow \mathcal{J}_0$ splits over $H$. Taking $H$-invariants and then exact $G$-invariants gives both surjections
\[
\cM^{U_\varepsilon^{\mathrm{lus}}(\mathfrak{g})} \;\twoheadrightarrow\; \Gamma\bigl(W_0, \cA^{\mathrm{GJS}}_\varepsilon\big|_{W_0}\bigr), \qquad
\bigl(\cM \otimes_{\mathbb{C}} I_1\bigr)^{U_\varepsilon^{\mathrm{lus}}(\mathfrak{g})} \;\twoheadrightarrow\; \mathcal{J}_0^{U_\varepsilon^{\mathrm{lus}}(\mathfrak{g})}.
\]

Finally, by Proposition~\ref{prop:char-var}(ii), finitely many such functions $f_1, \dots, f_r \in f Z_0$ with lifts $\tilde{f}_1, \dots, \tilde{f}_r \in \tilde{f} \cO(G^{2g})^G$ cover $W = \bigcup_{j=1}^r D_{Y_0}(f_j)$. Given $s \in \Gamma(W, \cA^{\mathrm{GJS}}_\varepsilon|_W)$ and $t \in \bigl(J_\varepsilon[\Fr^*(\tilde{f})^{-1}]\bigr)^{U_\varepsilon^{\mathrm{lus}}(\mathfrak{g})}$, torsion-freeness from Theorem~\ref{thm:MCM}(ii) and Lemma~\ref{lem:hopf-local-free} provides an integer $m \ge 1$ and local lifts $b_j \in (\cB_\varepsilon)^{U_\varepsilon^{\mathrm{lus}}(\mathfrak{g})}[\Fr^*(\tilde{f})^{-1}]$ and $u_j \in (\cB_\varepsilon \otimes_{\mathbb{C}} I_1)^{U_\varepsilon^{\mathrm{lus}}(\mathfrak{g})}[\Fr^*(\tilde{f})^{-1}]$ satisfying
\[
f_j^m s = \bar{b}_j, \qquad
\Fr^*(\tilde{f}_j)^m t = \Pi_\varepsilon(u_j) \qquad (1 \le j \le r).
\]
Choose $c_j \in Z_0$ and $M \ge 1$ with $\sum_{j=1}^r c_j f_j^m = f^M$, and lift $c_j$ to $\tilde{c}_j \in \cO(G^{2g})^G$. Then $\Fr^*(\tilde{f})^{-M}\sum_{j=1}^r \Fr^*(\tilde{c}_j) b_j$ maps to $s$, proving \eqref{eq:exact-reduction-1}. By Proposition~\ref{prop:char-var}(i) and linear reductivity of $G$, $\tilde{h} = \sum_{j=1}^r \tilde{c}_j \tilde{f}_j^m - \tilde{f}^M \in \bigl(\mu^*(\mathfrak{m}_1)\cO(G^{2g})\bigr)^G$ lifts to $\sum_\alpha \tilde{a}_\alpha \otimes \bar{h}_\alpha \in \bigl(\cO(G^{2g}) \otimes_{\mathbb{C}} \mathfrak{m}_1\bigr)^G$; because $\Fr^*(\mathfrak{m}_1) \subseteq (I_1)^H$, the element
\[
w = \sum_\alpha \bigl(\Fr^*(\tilde{a}_\alpha) t\bigr) \otimes \Fr^*(\bar{h}_\alpha) \in \bigl(\cB_\varepsilon \otimes_{\mathbb{C}} I_1\bigr)^{U_\varepsilon^{\mathrm{lus}}(\mathfrak{g})}\bigl[\Fr^*(\tilde{f})^{-1}\bigr]
\]
satisfies $\Pi_\varepsilon(w) = \Fr^*(\tilde{h}) t$, so $\Fr^*(\tilde{f})^{-M}\bigl(\sum_{j=1}^r \Fr^*(\tilde{c}_j) u_j - w\bigr)$ maps under $\Pi_\varepsilon$ to $t$, proving \eqref{eq:exact-reduction-2}.
\end{proof}

\subsection{Tilting coends, two-hole handle slides, and proof of Theorem~B}\label{subsec:unicity-proof}

Before specializing to $G = \SL_n$, we prove a root-of-unity coend comparison in $\mathcal{C}_\varepsilon = \Rep^{\mathrm{int}}\bigl(U_\varepsilon^{\mathrm{lus}}(\mathfrak{g})\bigr)$ replacing semisimple Peter--Weyl decomposition by Ringel-dual tilting resolutions. Let $\mathcal{C}_\varepsilon^{\mathrm{fd}} \subset \mathcal{C}_\varepsilon$ denote the full subcategory of finite-dimensional modules, and let $\Tilt(\mathcal{C}_\varepsilon) \subset \mathcal{C}_\varepsilon^{\mathrm{fd}}$ denote the full subcategory of finite-dimensional tilting modules, that is, modules admitting both a Weyl filtration by standard modules $\Delta_\varepsilon(\lambda)$ and a good filtration by costandard modules $\nabla_\varepsilon(\lambda)$ for $\lambda \in P_+$ \cite[\S\S 1--3]{APW91}, \cite[Thm.~3.3]{Par94}, \cite[\S 3.2]{GJS25}.

\begin{lemma}\label{lem:tilting-coend}
Let $G$ be a nontrivial connected, simply connected, semisimple complex algebraic group, and let $N \ge 3$ be an odd integer with $\gcd(N, 2 d_G d_{\mathrm{wt}}) = 1$. For every integer $m \ge 1$ and every Weyl-filtered module $W \in \mathcal{C}_\varepsilon^{\mathrm{fd}}$, the matrix-coefficient morphisms $X^* \otimes_{\mathbb{C}} X \to \cO_\varepsilon(G)$ induce a linear isomorphism
\begin{equation}\label{eq:tilting-coend-iso}
\int^{(X_1, \dots, X_m) \in \Tilt(\mathcal{C}_\varepsilon)^m} \Hom_{\mathcal{C}_\varepsilon}\Bigl(W,\, \bigotimes_{r=1}^m (X_r^* \otimes_{\mathbb{C}} X_r)\Bigr)
\;\xrightarrow{\;\;\sim\;\;}\;
\Hom_{\mathcal{C}_\varepsilon}\bigl(W,\, \cO_\varepsilon(G)^{\otimes m}\bigr).
\end{equation}
\end{lemma}

\begin{proof}
Let $\Pi \subset P_+$ be any finite saturated subset in the dominance order, let $\mathcal{C}_\varepsilon(\Pi) \subset \mathcal{C}_\varepsilon^{\mathrm{fd}}$ be the Serre subcategory of modules whose composition factors have highest weights in $\Pi$, and let $\cO_\varepsilon(G)_\Pi \subset \cO_\varepsilon(G)$ be the finite-dimensional subcoalgebra spanned by matrix coefficients of objects in $\mathcal{C}_\varepsilon(\Pi)$. By finite-dimensional coalgebra duality \cite[\S 29.2, \S 29.5]{Lus93}, quantum Kempf vanishing $\Ext^i_{\mathcal{C}_\varepsilon}\bigl(\Delta_\varepsilon(\lambda), \nabla_\varepsilon(\mu)\bigr) = 0$ for $i \ge 1$ \cite[Thm.~5.5]{RH03}, and \cite[Thms.~3.5, 3.6]{CPS88}, the dual algebra $S_\Pi = \cO_\varepsilon(G)_\Pi^*$ is a quotient of $U_\varepsilon^{\mathrm{lus}}(\mathfrak{g})$ and is quasi-hereditary over $\mathbb{C}$ with weight poset $\Pi$, module category $S_\Pi\text{-mod}^{\mathrm{fd}} \simeq \mathcal{C}_\varepsilon(\Pi)$, standard modules $\{\Delta_\varepsilon(\lambda)\}_{\lambda \in \Pi}$, and costandard modules $\{\nabla_\varepsilon(\lambda)\}_{\lambda \in \Pi}$.

Let $T_\Pi = \bigoplus_{\lambda \in \Pi} T_\varepsilon(\lambda) \in \mathcal{C}_\varepsilon(\Pi) \cap \Tilt(\mathcal{C}_\varepsilon)$ be its characteristic tilting module, and set $E_\Pi = \End_{S_\Pi}(T_\Pi) = \End_{\mathcal{C}_\varepsilon}(T_\Pi)$. By Ringel duality \cite[Thms.~5, 6]{Rin91}, $E_\Pi$ is quasi-hereditary of finite global dimension $d_\Pi = \gldim(E_\Pi) < \infty$ \cite[Thm.~3.6]{CPS88}, and as a left $E_\Pi$-module $T_\Pi$ is a characteristic tilting module satisfying $\End_{E_\Pi}(T_\Pi) \cong S_\Pi$ and $\Ext^i_{E_\Pi}(T_\Pi, T_\Pi) = 0$ for all $i \ge 1$ \cite[Thms.~5, 6]{Rin91}. Under the right $E_\Pi$-action $(f \cdot \varphi)(t) = f(\varphi(t))$ on $T_\Pi^*$, finite-dimensional Hom-tensor duality $\bigl(T_\Pi^* \otimes_{E_\Pi} Y\bigr)^* \cong \Hom_{E_\Pi}(Y, T_\Pi)$ yields $\Tor^{E_\Pi}_i(T_\Pi^*, T_\Pi) = 0$ for all $i \ge 1$ and $\dim_{\mathbb{C}}(T_\Pi^* \otimes_{E_\Pi} T_\Pi) = \dim_{\mathbb{C}} S_\Pi = \dim_{\mathbb{C}} \cO_\varepsilon(G)_\Pi$. Moreover, because ${}_{S_\Pi} S_\Pi$ is Weyl-filtered and each $\Delta_\varepsilon(\lambda)$ for $\lambda \in \Pi$ embeds into $T_\varepsilon(\lambda)$, ${}_{S_\Pi} S_\Pi$ embeds into an object of $\operatorname{add}(T_\Pi)$ \cite[Lem.~4', Prop.~2, Thm.~5]{Rin91}; every functional in $\cO_\varepsilon(G)_\Pi = S_\Pi^*$ therefore extends from $1 \in {}_{S_\Pi} S_\Pi$ to a sum of matrix coefficients of $T_\Pi$, so the matrix-coefficient morphism
\[
\Phi_{T_\Pi} \colon T_\Pi^* \otimes_{E_\Pi} T_\Pi \;\xrightarrow{\;\;\sim\;\;}\; \cO_\varepsilon(G)_\Pi
\]
is surjective and hence an isomorphism in $\mathcal{C}_\varepsilon$.

Set $A = E_\Pi \otimes_{\mathbb{C}} E_\Pi^{\mathrm{op}}$, which satisfies $\gldim(A) = 2 d_\Pi < \infty$ over $\mathbb{C}$, equip $T_\Pi^* \otimes_{\mathbb{C}} T_\Pi$ with the right $A$-action $(f \otimes t) \cdot (\varphi \otimes \psi^{\mathrm{op}}) = (f \cdot \varphi) \otimes (\psi \cdot t)$ by morphisms in $\mathcal{C}_\varepsilon$, and equip $E_\Pi$ with the left $A$-action $(\varphi \otimes \psi^{\mathrm{op}}) \cdot \eta = \varphi \eta \psi$. Fix a finite $\mathbb{C}$-basis $\varphi_1, \dots, \varphi_{m_1}$ of $E_\Pi$ and choose a resolution by finitely generated projective left $A$-modules
\[
0 \longrightarrow P_r \longrightarrow \cdots \longrightarrow P_2 \longrightarrow P_1 \xrightarrow{\;\delta_1\;} P_0 \xrightarrow{\;\delta_0\;} E_\Pi \longrightarrow 0
\]
in which $P_0 = A$ with $\delta_0(\varphi \otimes \psi^{\mathrm{op}}) = \varphi \psi$ and $P_1 = \bigoplus_{l=1}^{m_1} A$ mapping the $l$-th summand to $\varphi_l \otimes 1 - 1 \otimes \varphi_l^{\mathrm{op}}$, which generate $\ker(\delta_0)$ over $A$ by $\mathbb{C}$-linearity. Because every term of $P_\bullet \to E_\Pi \to 0$ is projective as a right $E_\Pi$-module, the augmented complex splits over $E_\Pi^{\mathrm{op}}$, so $P_\bullet \otimes_{E_\Pi} T_\Pi \to T_\Pi \to 0$ is a projective left $E_\Pi$-module resolution of $T_\Pi$. Using $(T_\Pi^* \otimes_{\mathbb{C}} T_\Pi) \otimes_A M \cong T_\Pi^* \otimes_{E_\Pi} (M \otimes_{E_\Pi} T_\Pi)$ and $\Tor^{E_\Pi}_i(T_\Pi^*, T_\Pi) = 0$ for $i \ge 1$, we obtain an exact resolution in $\mathcal{C}_\varepsilon$:
\[
0 \longrightarrow M_r \longrightarrow \cdots \longrightarrow M_1 \xrightarrow{\;\partial_1\;} M_0 \xrightarrow{\;\partial_0\;} \cO_\varepsilon(G)_\Pi \longrightarrow 0,
\]
where $M_j = (T_\Pi^* \otimes_{\mathbb{C}} T_\Pi) \otimes_A P_j$ is a direct summand of $(T_\Pi^* \otimes_{\mathbb{C}} T_\Pi)^{\oplus m_j}$, hence finite-dimensional and tilting in $\mathcal{C}_\varepsilon$ \cite[Thm.~3.3]{Par94}, \cite[Prop.~3.4]{GJS25}, with $M_0 = T_\Pi^* \otimes_{\mathbb{C}} T_\Pi$.

For any Weyl-filtered module $W \in \mathcal{C}_\varepsilon^{\mathrm{fd}}$, one has $\Ext^s_{\mathcal{C}_\varepsilon}(W, M_j) = 0$ for all $s \ge 1$ and $0 \le j \le r$ \cite[Thm.~5.5]{RH03}, \cite[Thm.~3.5, Cor.~3.7, Lem.~3.8]{CPS88}; dimension-shifting from $M_r$ down to $M_0$ shows that
\[
\Hom_{\mathcal{C}_\varepsilon}(W, M_1) \xrightarrow{\;(\partial_1)_*\;} \Hom_{\mathcal{C}_\varepsilon}(W, T_\Pi^* \otimes_{\mathbb{C}} T_\Pi) \xrightarrow{\;(\partial_0)_*\;} \Hom_{\mathcal{C}_\varepsilon}\bigl(W, \cO_\varepsilon(G)_\Pi\bigr) \longrightarrow 0
\]
is exact. For any $X, Y \in \operatorname{add}(T_\Pi)$ with decompositions $\mathrm{id}_X = \sum_a r_a \circ s_a$ and $\mathrm{id}_Y = \sum_b r'_b \circ s'_b$ through $T_\Pi$, any $h \colon X \to Y$, and any $\beta \in \Hom_{\mathcal{C}_\varepsilon}(W, Y^* \otimes_{\mathbb{C}} X)$, setting $\varphi_{ba} = s'_b \circ h \circ r_a \in E_\Pi$ identifies the coend over $\operatorname{add}(T_\Pi)$ with $\coker\bigl((\partial_1)_*\bigr)$ via $[\alpha]_X \mapsto \sum_a (r_a^* \otimes s_a) \circ \alpha + \im\bigl((\partial_1)_*\bigr)$ and yields an isomorphism
\[
\int^{X \in \operatorname{add}(T_\Pi)} \Hom_{\mathcal{C}_\varepsilon}(W,\, X^* \otimes_{\mathbb{C}} X) \;\xrightarrow{\;\;\sim\;\;}\; \Hom_{\mathcal{C}_\varepsilon}\bigl(W,\, \cO_\varepsilon(G)_\Pi\bigr).
\]
Passing to the filtered colimit over all finite saturated $\Pi \subset P_+$ establishes \eqref{eq:tilting-coend-iso} for $m = 1$.

Suppose inductively that \eqref{eq:tilting-coend-iso} holds for $m - 1 \ge 1$, and let $W \in \mathcal{C}_\varepsilon^{\mathrm{fd}}$ be Weyl-filtered. For each fixed $X_m \in \Tilt(\mathcal{C}_\varepsilon)$, the right dual ${}^*(X_m^* \otimes_{\mathbb{C}} X_m) \cong X_m^* \otimes_{\mathbb{C}} X_m$ is tilting and $W \otimes_{\mathbb{C}} {}^*(X_m^* \otimes_{\mathbb{C}} X_m)$ is Weyl-filtered \cite[Prop.~3.4]{GJS25}, so rigid adjunction and the induction hypothesis identify the inner $(m - 1)$-fold coend with
\[
\Hom_{\mathcal{C}_\varepsilon}\bigl(W,\, \cO_\varepsilon(G)^{\otimes (m - 1)} \otimes_{\mathbb{C}} (X_m^* \otimes_{\mathbb{C}} X_m)\bigr)
= \varinjlim_\Pi \Hom_{\mathcal{C}_\varepsilon}\bigl(W,\, C_\Pi \otimes_{\mathbb{C}} (X_m^* \otimes_{\mathbb{C}} X_m)\bigr),
\]
where $C_\Pi = \bigl(\cO_\varepsilon(G)_\Pi\bigr)^{\otimes (m - 1)}$. By \cite[Thm.~3.3]{Par94} and \cite[Prop.~3.4, Thm.~3.7]{GJS25}, $\cO_\varepsilon(G)_\Pi$ admits a filtration in $\mathcal{C}_\varepsilon$ with good-filtered layers $\nabla_\varepsilon(-w_0\lambda) \otimes_{\mathbb{C}} \nabla_\varepsilon(\lambda)$ for $\lambda \in \Pi$ and hence a good filtration, so $C_\Pi$ has a good filtration and its left dual $C_\Pi^*$ is Weyl-filtered, making $C_\Pi^* \otimes_{\mathbb{C}} W$ Weyl-filtered. Applying the $m = 1$ isomorphism to $C_\Pi^* \otimes_{\mathbb{C}} W$, commuting the $X_m$-coend with $\varinjlim_\Pi$, and using left-dual adjunction yields \eqref{eq:tilting-coend-iso} for $m$.
\end{proof}

Throughout the remainder of this section, let $\Sigma_g$ be a closed, connected, oriented surface of genus $g \ge 2$, fix an integer $n \ge 2$ and an odd integer $N > n$ with $\gcd(N, 2n) = 1$, choose a primitive $N$-th root of unity $\hat{\varepsilon} \in \mathbb{C}^\times$, and set $\varepsilon = \hat{\varepsilon}^{2n}$. Specializing to $G = \SL_n$, we have $D_G = n^2 - 1$, $d_G = 1$, and $d_{\mathrm{wt}} = n$. Because $N > n$ is odd and $\varepsilon$ is a primitive $N$-th root of unity, $N \nmid 2k$ and $[k]_\varepsilon \in \mathbb{C}^\times$ for all $1 \le k \le n$, so $[n]_\varepsilon! \in \mathbb{C}^\times$.

Inside $\mathcal{C}_\varepsilon = \Rep^{\mathrm{int}}\bigl(U_\varepsilon^{\mathrm{lus}}(\mathfrak{sl}_n)\bigr)$, let $\mathcal{V}_\varepsilon \subset \mathcal{C}_\varepsilon^{\mathrm{fd}}$ be the full ribbon subcategory whose objects are finite tensor products of the fundamental representations $V_\varepsilon(\varpi_k)$ for $1 \le k \le n - 1$ and their duals, equipped with the positive crossing $\beta_{X, Y} = \sigma_{Y, X}^{-1}$ and the untwisted spherical pivotal element $g_0 = L_{-2\rho_{\mathrm{wt}}}$. Because each fundamental weight $\varpi_k$ is minuscule, $V_\varepsilon(\varpi_k) = \Delta_\varepsilon(\varpi_k) = \nabla_\varepsilon(\varpi_k) = T_\varepsilon(\varpi_k)$ is tilting, and every indecomposable tilting module $T_\varepsilon(\lambda)$ for $\lambda = \sum_{k=1}^{n - 1} m_k \varpi_k \in P_+$ is a direct summand of $\bigotimes_{k=1}^{n - 1} V_\varepsilon(\varpi_k)^{\otimes m_k}$, so the Karoubi envelope of $\mathcal{V}_\varepsilon$ in $\mathcal{C}_\varepsilon$ equals $\Tilt(\mathcal{C}_\varepsilon)$. For $|\mu| \in \mathbb{Z}/n\mathbb{Z}$ denoting $n$-ality on $P / Q \cong \mathbb{Z}/n\mathbb{Z}$, let $\mathcal{C}_\varepsilon^{\mathrm{tw}}$, and $\mathcal{C}_1^{\mathrm{tw}}$ at $\hat{\varepsilon} = 1$, denote the balanced braided monoidal categories obtained from $\mathcal{C}_\varepsilon$ and $\mathcal{C}_1$ by multiplying the balancing twist on weight $\mu \in P$ by $(-1)^{(n - 1)|\mu|}$, and let $\mathcal{V}_\varepsilon^{\mathrm{tw}} \subset \mathcal{C}_\varepsilon^{\mathrm{tw}}$ denote the full ribbon subcategory on the objects of $\mathcal{V}_\varepsilon$ with pivotal element $\widetilde{g}_0 = (-1)^{(n - 1)|\mu|} L_{-2\rho_{\mathrm{wt}}}$. For the standard basis $e_1, \dots, e_n$ of $V_1 = V_\varepsilon(\varpi_1)$ and $\varepsilon^{1/n} = \hat{\varepsilon}^2$, one has
\begin{equation}\label{eq:beta-V1}
\beta_{V_1, V_1}(e_j \otimes e_i)
= \varepsilon^{-1/n}\Bigl(\delta_{j < i}(\varepsilon - \varepsilon^{-1})\, e_j \otimes e_i + \varepsilon^{\delta_{i, j}}\, e_i \otimes e_j\Bigr).
\end{equation}

For $c_k = \hat{\varepsilon}^{n - 1}(-\varepsilon)^{n - k}$ with $1 \le k \le n$, $\hat{\omega} \in \mu_N(\mathbb{C})$ with $\hat{\omega}^n = \hat{\varepsilon}$, and $a_\varepsilon = \hat{\omega}^{n^2(1 - n)(2n + 1)/2}$, the rotation-invariant determinant morphisms in $\mathcal{V}_\varepsilon^{\mathrm{tw}}$,
\begin{gather*}
\mathrm{codet}^{\mathrm{tw}}_\varepsilon(1) = a_\varepsilon \sum_{\sigma \in S_n} (-\varepsilon)^{\ell(\sigma)} e_{\sigma(1)} \otimes \dots \otimes e_{\sigma(n)}, \\
\det^{\mathrm{tw}}_\varepsilon\bigl(e_{\pi(1)} \otimes \dots \otimes e_{\pi(n)}\bigr) = a_\varepsilon \Bigl(\prod_{k=1}^n c_k\Bigr)(-\varepsilon)^{\ell(\pi)},
\end{gather*}
satisfy $a_\varepsilon^2 \prod_{k=1}^n c_k = (-1)^{\binom{n}{2}}\varepsilon^{-\binom{n}{2}}$ and $\det^{\mathrm{tw}}_\varepsilon \circ \mathrm{codet}^{\mathrm{tw}}_\varepsilon = (-1)^{\binom{n}{2}}[n]_\varepsilon!$. Because $[1]_\varepsilon, \dots, [n]_\varepsilon \in \mathbb{C}^\times$, pivotal duality, the determinant tags $V_\varepsilon(\varpi_k)^* \cong V_\varepsilon(\varpi_{n - k})$, and the $\mathbb{Z}[q^{\pm 1/n}]$-linear upward-web expansions of positive and negative crossings in \cite[Thms.~3.3.1, 6.2.1]{CKM14} reduce all morphism spaces and braided compositions of $\mathcal{V}_\varepsilon^{\mathrm{tw}}$ to upward fundamental web spaces whose $\mathbb{Z}[\hat{q}^{\pm 1}]$-free double-ladder bases \cite[Thms.~2.57, 2.58]{Eli15} specialize to $\hat{q} = \hat{\varepsilon}$ where $L_\lambda^N = 1$ already holds on every tensor product of fundamental modules, so \cite[Thms.~6.5, 6.6, 7.1, 7.2, Cors.~7.1, 7.2]{Pou25} identify L\^e--Sikora's $\SL_n$-skein algebra $\cS^{\mathrm{LS}}_\varepsilon(\Sigma, \SL_n)$ \cite[\S\S 3--4]{LS24} with $\End_{\mathrm{Sk}_{\mathcal{V}_\varepsilon^{\mathrm{tw}}}(\Sigma)}(\emptyset_\Sigma)$ on every unmarked oriented surface $\Sigma$.

Set $\cS_\varepsilon(\Sigma, \SL_n) = \End_{\mathrm{Sk}_{\mathcal{V}_\varepsilon}(\Sigma)}(\emptyset_\Sigma)$, which equals $\cS^{\mathrm{LS}}_\varepsilon(\Sigma, \SL_n)$ when $n$ is odd. More generally, for any $\mathbb{Z}/2\mathbb{Z}$-graded ribbon category whose generating coupons have even total parity and whose twisted pivotal element is $(-1)^{|X|} g_0$, a spin structure $\mathfrak{s}$ on $\Sigma_g$ with class $\chi_{\mathfrak{s}} \in H^1(UT\Sigma_g; \mathbb{Z}/2\mathbb{Z})$ evaluating to $1$ on unit tangent fibers \cite[Thm.~1]{Bar99} closes the $|X|$-weighted unit-tangent lifts of directed edges of any surface-framed ribbon diagram $D$ on any subsurface $\Sigma \subseteq \Sigma_g$ by pairing the even number of odd-parity vertical leg tangents $\pm \partial_y^v$ of each oriented coupon $R_v \hookrightarrow \Sigma$ with right-pointing tag $\vec{\nu}_v = +\partial_x^v$ inside the singly punctured tangent circle $UT_v\Sigma \setminus \{\vec{\nu}_v\}$ into a mod-$2$ cycle $\widehat{D}_{\vec{\nu}} \in Z_1(UT\Sigma; \mathbb{Z}/2\mathbb{Z})$. Rotating a coupon tag $\vec{\nu}_v$ across an odd-parity leg, adding a $+1$ framing curl, or forming a right evaluation cap or right coevaluation cup crosses $\vec{\nu}_v$ once, shifting $[\widehat{D}_{\vec{\nu}}]$ by $[UT_v\Sigma]$ and cancelling the $(-1)^{|X|}$ pivotal sign, so $D \mapsto (-1)^{\langle \chi_{\mathfrak{s}}, [\widehat{D}_{\vec{\nu}}] \rangle} D_{\vec{\nu}}$ defines natural algebra isomorphisms
\[
\tau_{\mathfrak{s}, \varepsilon} \colon \cS^{\mathrm{LS}}_\varepsilon(\Sigma, \SL_n) \;\xrightarrow{\;\;\sim\;\;}\; \cS_\varepsilon(\Sigma, \SL_n), \qquad
\tau_{\mathfrak{s}, 1} \colon \cS^{\mathrm{LS}}_1(\Sigma, \SL_n) \;\xrightarrow{\;\;\sim\;\;}\; \cS_1(\Sigma, \SL_n)
\]
when $n$ is even; compare \cite[Thm.~1]{Bar99}, \cite[\S 4.4]{GJS25}.

\begin{lemma}\label{lem:frobenius-unprojected}
\leavevmode
\begin{enumerate}
\item[\rm(i)] Reshetikhin--Turaev evaluation induces canonical $\mathbb{C}$-algebra isomorphisms
\begin{equation}\label{eq:punctured-skein-iso}
\mathrm{ev}_{\Sigma_{g, 1}, \varepsilon} \colon \cS_\varepsilon(\Sigma_{g, 1}, \SL_n) \;\xrightarrow{\;\;\sim\;\;}\; (\cB_\varepsilon)^{U_\varepsilon^{\mathrm{lus}}(\mathfrak{sl}_n)},
\end{equation}
\begin{equation}\label{eq:two-punctured-skein-iso}
\mathrm{ev}_{\Sigma_{g, 2}, \varepsilon} \colon \cS_\varepsilon(\Sigma_{g, 2}, \SL_n) \;\xrightarrow{\;\;\sim\;\;}\; \bigl(\cB_\varepsilon \widetilde{\otimes} \cO_\varepsilon^{\mathrm{RE}}(\SL_n)\bigr)^{U_\varepsilon^{\mathrm{lus}}(\mathfrak{sl}_n)}.
\end{equation}
\item[\rm(ii)] In L\^e--Sikora's stated $\SL_n$-skein theory at $\varepsilon$, the puncture-enlarging ideals $K_{\varepsilon, \Sigma_{g, 1}} \triangleleft \cS^{\mathrm{LS}}_\varepsilon(\Sigma_{g, 1}, \SL_n)$ and $K_{\varepsilon, \Sigma_g} \triangleleft \cS^{\mathrm{LS}}_\varepsilon(\Sigma_g, \SL_n)$ vanish. Consequently, \cite[Thm.~8.11]{KLW25} and \cite[Props.~9.4, 9.6]{KLW25} induce canonical Chebyshev--Frobenius central algebra homomorphisms
\[
\Fr_{N, \Sigma_{g, 1}} \colon \cS_1(\Sigma_{g, 1}, \SL_n) \longrightarrow Z\bigl(\cS_\varepsilon(\Sigma_{g, 1}, \SL_n)\bigr), \qquad
\Fr_N \colon \cS_1(\Sigma_g, \SL_n) \longrightarrow Z\bigl(\cS_\varepsilon(\Sigma_g, \SL_n)\bigr)
\]
commuting with the puncture-filling surjections $\Sigma_{g, 1} \hookrightarrow \Sigma_g$ and satisfying
\begin{equation}\label{eq:frobenius-intertwining}
\mathrm{ev}_{\Sigma_{g, 1}, \varepsilon} \circ \Fr_{N, \Sigma_{g, 1}} = \Fr^* \circ \mathrm{ev}_{\Sigma_{g, 1}, 1}.
\end{equation}
\end{enumerate}
\end{lemma}

\begin{proof}
Let $\mathcal{A}_0 = \mathrm{Free}(\mathcal{V}_\varepsilon) = [\mathcal{V}_\varepsilon^{\mathrm{op}}, \mathrm{Vect}_{\mathbb{C}}]$ be the free cocompletion of $\mathcal{V}_\varepsilon$ equipped with its Day convolution ribbon structure, Yoneda embedding $y \colon \mathcal{V}_\varepsilon \hookrightarrow \mathcal{A}_0$, and cocontinuous balanced braided monoidal functor $\widehat{\iota} \colon \mathcal{A}_0 \to \mathcal{C}_\varepsilon$ sending $y(X) \mapsto X$. Identifying $\mathcal{V}_\varepsilon$ with its ribbon strictification, Cooke \cite[Thm.~3.27]{Coo23} gives an equivalence $\mathrm{Free}\bigl(\mathrm{Sk}_{\mathcal{V}_\varepsilon}(\Sigma)\bigr) \simeq \int_\Sigma \mathcal{A}_0$ natural in $\Sigma \in \mathrm{Mfld}_2^{\mathrm{or}}$ sending $y(\emptyset_\Sigma)$ to $\mathcal{O}_{\mathcal{A}_0, \Sigma}$, so functoriality of factorization homology along $\widehat{\iota}$ yields canonical algebra homomorphisms
\[
\mathrm{ev}_{\Sigma, \varepsilon} \colon \cS_\varepsilon(\Sigma, \SL_n) \;\xrightarrow{\;\;\sim\;\;}\; \End_{\int_\Sigma \mathcal{A}_0}(\mathcal{O}_{\mathcal{A}_0, \Sigma}) \longrightarrow \End_{\int_\Sigma \mathcal{C}_\varepsilon}(\mathcal{O}_{\mathcal{C}_\varepsilon, \Sigma})
\]
commuting with all oriented embeddings and orientation-preserving diffeomorphisms. On the surface $\Sigma^\circ_{g, r}$ obtained by attaching $m = 2g + r - 1$ handles to a disk for $r \in \{1, 2\}$, handle gluing preserves the compact projective dualizable generators $y(X)$ of $\mathcal{A}_0$, so its right adjoints are cocontinuous and satisfy the projection formula on $y(X)$ and hence by cocontinuity on all of $\mathcal{A}_0$; Barr--Beck handle reconstruction as in \cite[Prop.~3.11, Thm.~4.12, Thm.~5.14]{BBJ18a} therefore identifies
\[
\int_{\Sigma_{g, r}} \mathcal{A}_0 \simeq \operatorname{mod-}a_P(\mathcal{A}_0), \qquad
a_P(\mathcal{A}_0) \cong \int^{(X_1, \dots, X_m) \in \mathcal{V}_\varepsilon^m} y\Bigl(\bigotimes_{s=1}^m (X_s^* \otimes X_s)\Bigr),
\]
while \cite[Thm.~5.14]{BBJ18a} on the rigid category $\mathcal{C}_\varepsilon$ identifies $\End_{\int_{\Sigma_{g, r}} \mathcal{C}_\varepsilon}(\mathcal{O}_{\mathcal{C}_\varepsilon, \Sigma_{g, r}})$ with $(\cB_\varepsilon)^{U_\varepsilon^{\mathrm{lus}}(\mathfrak{sl}_n)}$ for $r = 1$ and $\bigl(\cB_\varepsilon \widetilde{\otimes} \cO_\varepsilon^{\mathrm{RE}}(\SL_n)\bigr)^{U_\varepsilon^{\mathrm{lus}}(\mathfrak{sl}_n)}$ for $r = 2$.
Compact projectivity of $y(\mathbf{1})$ commutes $\Hom_{\mathcal{A}_0}(y(\mathbf{1}), -)$ past the coend. Because every object $T \in \Tilt(\mathcal{C}_\varepsilon)$ splits as $r \circ s = \mathrm{id}_T$ through some $V \in \mathcal{V}_\varepsilon$, the assignment $[z]_T \mapsto [F(r, s)(z)]_V$ identifies any coend over $\mathcal{V}_\varepsilon$ with the corresponding coend over its Karoubi envelope $\Tilt(\mathcal{C}_\varepsilon)$. Applying Lemma~\ref{lem:tilting-coend} with $W = \mathbf{1} = \Delta_\varepsilon(0)$ for $m = 2g$ and $m = 2g + 1$ proves that $\mathrm{ev}_{\Sigma_{g, 1}, \varepsilon}$ and $\mathrm{ev}_{\Sigma_{g, 2}, \varepsilon}$ are bijective, giving~{\rm(i)}. The same argument for $\Rep(\SL_n)$ at $\hat{\varepsilon} = 1$ yields the isomorphisms $\mathrm{ev}_{\Sigma_{g, 1}, 1} \colon \cS_1(\Sigma_{g, 1}, \SL_n) \xrightarrow{\sim} \cO(\SL_n^{2g})^{\SL_n}$ and $\mathrm{ev}_{\Sigma_{g, 2}, 1} \colon \cS_1(\Sigma_{g, 2}, \SL_n) \xrightarrow{\sim} \bigl(\cO(\SL_n^{2g}) \otimes_{\mathbb{C}} \cO(\SL_n)\bigr)^{\SL_n}$.

For~{\rm(ii)}, remove an open monogon at the puncture $p_0$ of $\Sigma_{g, 1}$ to obtain the essentially bordered surface $S'$ of genus $g$ with a single boundary edge $e_0$ and no interior punctures, together with the puncture-enlarging inclusion $f \colon \Sigma_{g, 1} \hookrightarrow S'$ inducing $f_{*, \varepsilon} \colon \cS^{\mathrm{LS}}_\varepsilon(\Sigma_{g, 1}, \SL_n) \to \cS^{\mathrm{st}, \mathrm{LS}}_\varepsilon(S')$ with kernel $K_{\varepsilon, \Sigma_{g, 1}}$ \cite[\S 8.6]{KLW25}. Viewing $e_0$ on the right of $S'$ equips $\int_{S'} \mathcal{C}_\varepsilon^{\mathrm{tw}}$ with a right $\mathcal{C}_\varepsilon^{\mathrm{tw}}$-module structure whose internal endomorphism object $\cB_{\mathrm{R}, \varepsilon}^{\mathrm{tw}}$ comes with natural transformations
\[
\sigma^{\mathrm{R}}_W \colon \Hom_{\mathrm{Sk}_{\mathcal{V}_\varepsilon^{\mathrm{tw}}}(S')}(\emptyset_{S'} \triangleleft W,\, \emptyset_{S'}) \longrightarrow \Hom_{\mathcal{C}_\varepsilon^{\mathrm{tw}}}(W,\, \cB_{\mathrm{R}, \varepsilon}^{\mathrm{tw}})
\]
sending $\underline{\alpha} \circ (\underline{\beta} \triangleleft \mathrm{id}_{W_\alpha})$ to $m_{\mathrm{R}} \circ \bigl(\sigma^{\mathrm{R}}_{W_\beta}(\underline{\beta}) \otimes \sigma^{\mathrm{R}}_{W_\alpha}(\underline{\alpha})\bigr)$, so that $(\cB_{\mathrm{R}, \varepsilon}^{\mathrm{tw}})^{\mathrm{op}}$ restricts on $U_\varepsilon^{\mathrm{lus}}(\mathfrak{sl}_n)$-invariants to $\End_{\int_{S'} \mathcal{C}_\varepsilon^{\mathrm{tw}}}(\mathcal{O}_{S'})$.

Set $u_+(k) = e_k \in V_1$ and $u_-(k) = c_{\bar{k}} e_{\bar{k}}^* \in V_1^*$ for $1 \le k \le n$, where $\bar{k} = n + 1 - k$. Given any positively ordered stated $n$-web diagram $(\alpha; i_1, \dots, i_r)$ on $S'$ with states $i_1, \dots, i_r \in \{1, \dots, n\}$ and strand directions $\eta_1, \dots, \eta_r \in \{+, -\}$ ordered from bottom to top along $e_0$, where $+$ points into $S'$ and $-$ points towards $e_0$, pushing the endpoints clockwise onto the bottom collar yields a morphism
\[
\underline{\alpha} \in \Hom_{\mathrm{Sk}_{\mathcal{V}_\varepsilon^{\mathrm{tw}}}(S')}\bigl(\emptyset_{S'} \triangleleft (V_1^{\eta_1} \otimes \dots \otimes V_1^{\eta_r}),\, \emptyset_{S'}\bigr),
\]
and we define
\[
\widetilde{\mathrm{ev}}_{S', \varepsilon}\bigl(\alpha; i_1, \dots, i_r\bigr)
= \sigma^{\mathrm{R}}_{V_1^{\eta_1} \otimes \dots \otimes V_1^{\eta_r}}(\underline{\alpha})\bigl(u_{\eta_1}(i_1) \otimes \dots \otimes u_{\eta_r}(i_r)\bigr) \in (\cB_{\mathrm{R}, \varepsilon}^{\mathrm{tw}})^{\mathrm{op}}.
\]
Direct evaluation gives $\mathrm{ev}_{V_1}\bigl(u_-(j) \otimes u_+(i)\bigr) = \delta_{\bar{j}, i} c_i$ and
\[
\widetilde{\mathrm{ev}}'_{V_1}\bigl(u_+(j) \otimes u_-(i)\bigr)
= u_-(i)\bigl(\widetilde{g}_0 e_j\bigr)
= \delta_{\bar{i}, j}\, (-1)^{n - 1} \varepsilon^{2j - n - 1} c_{\bar{i}}
= \delta_{\bar{j}, i} c_i,
\]
together with the dual coevaluation identities for $\mathrm{coev}_{V_1}$ and $\widetilde{\mathrm{coev}}'_{V_1}$, the crossing identity \eqref{eq:beta-V1} on both $u_+(j) \otimes u_+(i)$ and $u_-(j) \otimes u_-(i)$ by nested pairing, and the boundary sink-source identities from our definitions of $\mathrm{codet}^{\mathrm{tw}}_\varepsilon$ and $\det^{\mathrm{tw}}_\varepsilon$. Hence $\widetilde{\mathrm{ev}}_{S', \varepsilon}$ respects all interior and boundary relations \cite[eqs.~(54)--(61)]{KLW25} and defines an algebra homomorphism
\[
\widetilde{\mathrm{ev}}_{S', \varepsilon} \colon \cS^{\mathrm{st}, \mathrm{LS}}_\varepsilon(S') \longrightarrow (\cB_{\mathrm{R}, \varepsilon}^{\mathrm{tw}})^{\mathrm{op}}.
\]
On closed webs without endpoints, $\widetilde{\mathrm{ev}}_{S', \varepsilon} \circ f_{*, \varepsilon}$ coincides with the isomorphism
\[
\mathrm{ev}^{\mathrm{tw}}_{\Sigma_{g, 1}, \varepsilon} \colon \cS^{\mathrm{LS}}_\varepsilon(\Sigma_{g, 1}, \SL_n) \;\xrightarrow{\;\;\sim\;\;}\; \End_{\int_{S'} \mathcal{C}_\varepsilon^{\mathrm{tw}}}(\mathcal{O}_{S'})
\]
obtained from \eqref{eq:punctured-skein-iso} via $\tau_{\mathfrak{s}, \varepsilon}$. Thus $f_{*, \varepsilon}$ is injective, so $K_{\varepsilon, \Sigma_{g, 1}} = 0$ and its image $K_{\varepsilon, \Sigma_g} \triangleleft \cS^{\mathrm{LS}}_\varepsilon(\Sigma_g, \SL_n)$ also vanishes.

Since $\hat{\omega} \in \mu_N(\mathbb{C})$ with $\gcd(N, 2n) = 1$ satisfies $\omega = \hat{\omega}^{2n^2} = \varepsilon$, $[n]_\omega! = [n]_\varepsilon! \in \mathbb{C}^\times$, $\operatorname{ord}(\hat{\omega}^{4n^2}) = N$, $\hat{\omega}^{N^2} = 1$, and $\operatorname{ord}(\hat{\omega}^{4nN}) = 1$, while $[n]_1! = n! \in \mathbb{C}^\times$ eliminates all sinks and sources via \cite[eq.~(58)]{KLW25} so that framed oriented links generate $\cS^{\mathrm{LS}}_1(\Sigma_{g, 1}, \SL_n)$ and $\cS^{\mathrm{LS}}_1(\Sigma_g, \SL_n)$, precomposing \cite[Thm.~8.11, Props.~9.4, 9.6]{KLW25} with the projected-skein quotient at $\hat{q} = 1$ and transporting via $\tau_{\mathfrak{s}, \varepsilon}$ and $\tau_{\mathfrak{s}, 1}$ yields the unprojected Chebyshev--Frobenius central algebra homomorphisms $\Fr_{N, \Sigma_{g, 1}}$ and $\Fr_N$ commuting with $\Sigma_{g, 1} \hookrightarrow \Sigma_g$.

When $n$ is even, any two spin structures $\mathfrak{s}, \mathfrak{s}'$ on $\Sigma_g$ differ by a class $\eta \in H^1(\Sigma_g; \mathbb{Z}/2\mathbb{Z})$ vanishing on unit tangent fibers, so $\tau_{\mathfrak{s}, \varepsilon} \circ \tau_{\mathfrak{s}', \varepsilon}^{-1}$ acts on each $H_1(\Sigma; \mathbb{Z}/n\mathbb{Z})$-homogeneous component of degree $x$ with mod-$2$ reduction $\bar{x} \in H_1(\Sigma; \mathbb{Z}/2\mathbb{Z})$ by $(-1)^{\langle \eta, \bar{x} \rangle}$; because $e_0$ is contractible, $H_1(\Sigma_{g, 1}; \mathbb{Z}/n\mathbb{Z}) \xrightarrow{\sim} H_1(S', e_0; \mathbb{Z}/n\mathbb{Z})$, and the stated Frobenius map $\Phi_{S'} \colon \cS^{\mathrm{st}, \mathrm{LS}}_1(S') \to \cS^{\mathrm{st}, \mathrm{LS}}_\varepsilon(S')$ of \cite[Thm.~6.1(a), (d)]{KLW25} multiplies the $H_1(S', e_0; \mathbb{Z}/n\mathbb{Z})$-grading by the odd integer $N$, so both $\Fr_{N, \Sigma_{g, 1}}$ and $\Fr_N$ are independent of $\mathfrak{s}$.

On a planar $2g$-handle ribbon presentation of $S'$, Majid transmutation and handle cross-multiplication use only the shared braided monoidal structure and left duals independently of $\widetilde{g}_0$, identifying $(\cB_{\mathrm{R}, \varepsilon}^{\mathrm{tw}}, m_{\mathrm{R}} \circ \sigma^{-1}) = \cB_\varepsilon$ in $\mathcal{C}_\varepsilon$ and $(\cB_{\mathrm{R}, 1}^{\mathrm{tw}}, m_{\mathrm{R}, 1} \circ \tau) = \cO(\SL_n^{2g})$ in $\mathcal{C}_1$, so that $\sigma_{\mathbf{1}, \mathbf{1}}^{-1} = \tau$ identifies $\bigl((\cB_{\mathrm{R}, \varepsilon}^{\mathrm{tw}})^{\mathrm{op}}\bigr)^{U_\varepsilon^{\mathrm{lus}}(\mathfrak{sl}_n)} = (\cB_\varepsilon)^{U_\varepsilon^{\mathrm{lus}}(\mathfrak{sl}_n)}$ and $\bigl((\cB_{\mathrm{R}, 1}^{\mathrm{tw}})^{\mathrm{op}}\bigr)^{\SL_n} = \cO(\SL_n^{2g})^{\SL_n}$, while its blackboard spin structure evaluates to $\chi(S') = 1 - 2g \equiv 1 \pmod 2$ on $[\widetilde{\partial S'}]$ and hence extends to a spin structure $\mathfrak{s}$ on $\Sigma_g$ identifying $\mathrm{ev}^{\mathrm{tw}}_{\Sigma_{g, 1}, \varepsilon} = \mathrm{ev}_{\Sigma_{g, 1}, \varepsilon} \circ \tau_{\mathfrak{s}, \varepsilon}$ and $\mathrm{ev}^{\mathrm{tw}}_{\Sigma_{g, 1}, 1} = \mathrm{ev}_{\Sigma_{g, 1}, 1} \circ \tau_{\mathfrak{s}, 1}$. Since $N$ is odd, $\widetilde{g}_0$ acts on weight $N\mu$ of Lusztig's Frobenius pullback $\Fr^{\mathrm{pb}}(V_{1, \mathrm{cl}})$ by $(-1)^{(n - 1)|N\mu|}\varepsilon^{-(N\mu, 2\rho_{\mathrm{wt}})} = (-1)^{(n - 1)|\mu|}$, making $\Fr^{\mathrm{pb}} \colon \mathcal{C}_1^{\mathrm{tw}} \to \mathcal{C}_\varepsilon^{\mathrm{tw}}$ a ribbon functor whose induced morphism $\Fr^* \colon \cB_{\mathrm{R}, 1}^{\mathrm{tw}} \to \cB_{\mathrm{R}, \varepsilon}^{\mathrm{tw}}$ gives an algebra homomorphism $\Fr^* \colon (\cB_{\mathrm{R}, 1}^{\mathrm{tw}})^{\mathrm{op}} \to (\cB_{\mathrm{R}, \varepsilon}^{\mathrm{tw}})^{\mathrm{op}}$ restricting on $\SL_n$-invariants to $\Fr^* \colon \cO(\SL_n^{2g})^{\SL_n} \to (\cB_\varepsilon)^{U_\varepsilon^{\mathrm{lus}}(\mathfrak{sl}_n)}$.

Let
\[
\pi_S \colon V_1^{\otimes N} \;\twoheadrightarrow\; S^N_\varepsilon(V_1)
= V_1^{\otimes N} \Big/ \sum_{r=1}^{N - 1} \im\bigl(\beta_{r, r + 1} - \hat{\varepsilon}^{2(n - 1)}\mathrm{id}\bigr)
\]
be the $N$-th quantum symmetric power quotient in $\mathcal{C}_\varepsilon^{\mathrm{tw}}$. Because $\begin{bmatrix} N \\ r \end{bmatrix}_\varepsilon = 0$ for $1 \le r < N$, the linear map $\iota_N \colon \Fr^{\mathrm{pb}}(V_{1, \mathrm{cl}}) \hookrightarrow S^N_\varepsilon(V_1)$ sending $e_k^{\mathrm{cl}} \mapsto \pi_S(e_k^{\otimes N})$ is a morphism in $\mathcal{C}_\varepsilon^{\mathrm{tw}}$, while $(c_{\bar{k}})^N = (-1)^{k - 1} = c_{\bar{k}, 1}$ implies that $u_-(k)^{\otimes N} = c_{\bar{k}, 1}(e_{\bar{k}}^*)^{\otimes N}$ vanishes on $\ker(\pi_S)$ and descends to $\tilde{u}_-(k) \in S^N_\varepsilon(V_1)^*$ satisfying $\iota_N^*\bigl(\tilde{u}_-(k)\bigr) = u_{-, 1}(k)$. For any properly embedded stated $\partial S'$-arc $\gamma_{i_1, i_2}$ on $S'$ without crossings, $\Phi_{S'}([\gamma_{i_1, i_2}]_1) = [(\gamma_{i_1, i_2})^{(N)}]_\varepsilon$ differs from the $V_1^{\otimes N}$-cabled ribbon $\underline{\gamma}_{V_1^{\otimes N}}$ by a half-twist of $\binom{N}{2}$ crossings acting on $u_-(i_2)^{\otimes N}$ or $u_-(i_1)^{\otimes N}$ by $\bigl(\hat{\varepsilon}^{\pm 2(n - 1)}\bigr)^{\binom{N}{2}} = 1$. Dinaturality of ribbon coloring along $\pi_S$ and $\iota_N$ gives
\[
\widetilde{\mathrm{ev}}_{S', \varepsilon}\bigl(\Phi_{S'}([\gamma_{i_1, i_2}]_1)\bigr) = \Fr^*\bigl(\widetilde{\mathrm{ev}}_{S', 1}([\gamma_{i_1, i_2}]_1)\bigr).
\] At $\hat{q} = 1$, $\beta = \tau$ makes boundary height order inconsequential, so disjoint unions of crossingless stated $\partial S'$-arcs equal their products and such arcs generate $\cS^{\mathrm{st}, \mathrm{LS}}_1(S')$ as an algebra by \cite[Lem.~5.4(b)]{KLW25}. Since $\Phi_{S'}$ is an algebra homomorphism \cite[Thm.~6.1(a)]{KLW25}, $\widetilde{\mathrm{ev}}_{S', \varepsilon} \circ \Phi_{S'} = \Fr^* \circ \widetilde{\mathrm{ev}}_{S', 1}$; restricting along $f_{*, 1}$ yields \eqref{eq:frobenius-intertwining}.
\end{proof}

Denote by $Z_{\Fr} = \im(\Fr_N) \subseteq Z\bigl(\cS_\varepsilon(\Sigma_g, \SL_n)\bigr)$ the Frobenius central subalgebra of $\cS_\varepsilon(\Sigma_g, \SL_n)$, write $Y_0 = \cX(\Sigma_g, \SL_n) = \Spec Z_0$, $K = \Frac(Z_0)$, $U_0 \subseteq Y_0$ for the smooth $\PGL_n$-free orbit locus, and $\cA^{\mathrm{GJS}}_\varepsilon = \cA^{\mathrm{GJS}}_\varepsilon(\Sigma_g, \SL_n)$, and set
\[
\overline{\cS}_\varepsilon(\Sigma_g, \SL_n) = \cS_\varepsilon(\Sigma_g, \SL_n) \big/ \Tors_{Z_{\Fr}}\bigl(\cS_\varepsilon(\Sigma_g, \SL_n)\bigr).
\]

\begin{proposition}\label{prop:handle-slide}
Under the isomorphism \eqref{eq:punctured-skein-iso}, the kernel $I_{\mathrm{slide}, \varepsilon}$ of the puncture-filling surjection $\cS_\varepsilon(\Sigma_{g, 1}, \SL_n) \twoheadrightarrow \cS_\varepsilon(\Sigma_g, \SL_n)$ equals
\begin{equation}\label{eq:handle-slide-ideal}
I_{\mathrm{slide}, \varepsilon}
= \Pi_\varepsilon\Bigl(\bigl(\cB_\varepsilon \otimes_{\mathbb{C}} I_1\bigr)^{U_\varepsilon^{\mathrm{lus}}(\mathfrak{sl}_n)}\Bigr),
\end{equation}
and the quotient $\cB_\varepsilon \twoheadrightarrow \cP_\varepsilon = \cB_\varepsilon / J_\varepsilon$ induces an algebra homomorphism
\[
\Phi_\varepsilon \colon \cS_\varepsilon(\Sigma_g, \SL_n) \longrightarrow \Gamma\bigl(Y_0, \cA^{\mathrm{GJS}}_\varepsilon(\Sigma_g, \SL_n)\bigr).
\]
\end{proposition}

\begin{proof}
Fix an embedded closed disk $D^2 \subset \Sigma_g$, an embedded arc $\gamma_{1, 0} \subset \operatorname{int}(D^2)$ connecting two distinct interior points $p_1, p_0 \in \operatorname{int}(D^2)$, and set $\Sigma_{g, 1} = \Sigma_g \setminus \{p_0\}$ and $\Sigma_{g, 2} = \Sigma_g \setminus \{p_0, p_1\}$. Let $\varphi_{1, 0} \colon \Sigma_g \xrightarrow{\sim} \Sigma_g$ be the time-$1$ map of an ambient isotopy of $\Sigma_g$ supported inside $\operatorname{int}(D^2)$ sliding $p_1$ along $\gamma_{1, 0}$ to $p_0$, and let $\pi_{p_1}, \pi_{p_0} \colon \cS_\varepsilon(\Sigma_{g, 2}, \SL_n) \twoheadrightarrow \cS_\varepsilon(\Sigma_{g, 1}, \SL_n)$ be the algebra surjections induced by $\Sigma_{g, 2} \hookrightarrow \Sigma_{g, 1}$ and by $\Sigma_{g, 2} \hookrightarrow \Sigma_g \setminus \{p_1\} \xrightarrow{\varphi_{1, 0}} \Sigma_{g, 1}$, respectively.

Because every $3$-ball supporting a local skein relation isotopes off the codimension-$2$ arc $\{p_0\} \times (0, 1)$ and any generic ambient isotopy in $\Sigma_g \times (0, 1)$ between framed webs in $\Sigma_{g, 1} \times (0, 1)$ avoids $\{p_0\} \times (0, 1)$ on vertices while edges cross it transversely one arc at a time, radially expanding a small disk around $p_0$ onto $D^2$ factors each crossing as $(\pi_{p_0} - \pi_{p_1})(z)$ for a web $z \in \cS_\varepsilon(\Sigma_{g, 2}, \SL_n)$ passing across $\gamma_{1, 0}$ between $p_0$ and $p_1$. Thus $I_{\mathrm{slide}, \varepsilon}$ is spanned by $(\pi_{p_0} - \pi_{p_1})(z)$ for $z \in \cS_\varepsilon(\Sigma_{g, 2}, \SL_n)$.

By naturality of $\int_{(-)} \widehat{\iota}$ in Lemma~\ref{lem:frobenius-unprojected}(i), $\pi_{p_1}$ and $\pi_{p_0}$ commute with \eqref{eq:punctured-skein-iso} and \eqref{eq:two-punctured-skein-iso}. Presenting $\Sigma^\circ_{g, 2}$ as the boundary fusion of $\Sigma^\circ_{g, 1}$ with a punctured collar annulus whose internal algebra is $\cO_\varepsilon^{\mathrm{RE}}(\SL_n)$ with identity moment map, filling $p_1$ acts on $\cB_\varepsilon \widetilde{\otimes} \cO_\varepsilon^{\mathrm{RE}}(\SL_n)$ as $\mathrm{id}_{\cB_\varepsilon} \otimes \epsilon$ with algebra section $\sigma_{p_1}(b) = b \otimes 1$ representing webs supported outside $D^2$, on which $\pi_{p_0}(\sigma_{p_1}(b)) = b$. Capping off the outer boundary $p_0$ of $\Sigma^\circ_{g, 2}$ leaves the unmarked punctured surface $\Sigma_g \setminus \{p_1\}$, so \cite[Thms.~5.3, 5.4]{BBJ18b} and fusion of quantum moment maps \cite[Prop.~3.11, \S 4.2]{GJS25} identify $\End_{\int_{\Sigma_g \setminus \{p_1\}} \mathcal{C}_\varepsilon}(\mathcal{O}_{\mathcal{C}_\varepsilon, \Sigma_g \setminus \{p_1\}})$ with the $U_\varepsilon^{\mathrm{lus}}(\mathfrak{sl}_n)$-invariant reduction
\[
\Bigl(\bigl(\cB_\varepsilon \widetilde{\otimes} \cO_\varepsilon^{\mathrm{RE}}(\SL_n)\bigr) \big/ \bigl(\cB_\varepsilon \widetilde{\otimes} \cO_\varepsilon^{\mathrm{RE}}(\SL_n)\bigr)\mu_{\Sigma_{g, 2}, \varepsilon}(I_1)\Bigr)^{U_\varepsilon^{\mathrm{lus}}(\mathfrak{sl}_n)}
\]
along the fused moment map
\[
\mu_{\Sigma_{g, 2}, \varepsilon} = \bigl(\mu_\varepsilon \otimes \mathrm{id}_{\cO_\varepsilon^{\mathrm{RE}}(\SL_n)}\bigr) \circ \Delta^{\mathrm{RE}} \colon \cO_\varepsilon^{\mathrm{RE}}(\SL_n) \longrightarrow \cB_\varepsilon \widetilde{\otimes} \cO_\varepsilon^{\mathrm{RE}}(\SL_n).
\]

Because $1 \in \cO_\varepsilon^{\mathrm{RE}}(\SL_n)$ spans the unit subobject $\mathbf{1} \subset \cO_\varepsilon^{\mathrm{RE}}(\SL_n)$, naturality of the braiding gives $\sigma_{\mathbf{1}, \cB_\varepsilon}(1 \otimes b') = b' \otimes 1$ and $(b_1 \otimes 1)(b_2 \otimes u) = b_1 b_2 \otimes u$ in $\cB_\varepsilon \widetilde{\otimes} \cO_\varepsilon^{\mathrm{RE}}(\SL_n)$. Define the morphism $\Psi_0 = m_{\cB_\varepsilon} \circ \bigl(\mathrm{id}_{\cB_\varepsilon} \otimes (\mu_\varepsilon \circ S^{\mathrm{RE}})\bigr)$ in $\mathcal{C}_\varepsilon$. For every $b \in \cB_\varepsilon$ and $u \in \cO_\varepsilon^{\mathrm{RE}}(\SL_n)$ with braided coproduct $\Delta^{\mathrm{RE}}(u) = \sum u_{[1]} \otimes u_{[2]}$ and braided antipode $S^{\mathrm{RE}}$, coassociativity and the braided antipode axiom $\sum S^{\mathrm{RE}}(u_{[1]}) u_{[2]} = \epsilon(u) 1$ give
\[
b \otimes u
= \sum \bigl(b \mu_\varepsilon(S^{\mathrm{RE}}(u_{[1]})) \otimes 1\bigr)\bigl(\mu_\varepsilon(u_{[2],[1]}) \otimes u_{[2],[2]}\bigr)
\equiv \Psi_0(b \otimes u) \otimes 1
\]
modulo $(\cB_\varepsilon \widetilde{\otimes} \cO_\varepsilon^{\mathrm{RE}}(\SL_n))\mu_{\Sigma_{g, 2}, \varepsilon}(I_1)$. For every $z \in \bigl(\cB_\varepsilon \widetilde{\otimes} \cO_\varepsilon^{\mathrm{RE}}(\SL_n)\bigr)^{U_\varepsilon^{\mathrm{lus}}(\mathfrak{sl}_n)}$, we have $\Psi_0(z) \in (\cB_\varepsilon)^{U_\varepsilon^{\mathrm{lus}}(\mathfrak{sl}_n)}$ and $z \equiv \sigma_{p_1}(\Psi_0(z))$ modulo $(\cB_\varepsilon \widetilde{\otimes} \cO_\varepsilon^{\mathrm{RE}}(\SL_n))\mu_{\Sigma_{g, 2}, \varepsilon}(I_1)$, so functoriality along $\varphi_{1, 0}$ and $\pi_{p_0}(\sigma_{p_1}(\Psi_0(z))) = \Psi_0(z)$ yield on $\bigl(\cB_\varepsilon \widetilde{\otimes} \cO_\varepsilon^{\mathrm{RE}}(\SL_n)\bigr)^{U_\varepsilon^{\mathrm{lus}}(\mathfrak{sl}_n)}$ the identity
\[
\pi_{p_0} = m_{\cB_\varepsilon} \circ \bigl(\mathrm{id}_{\cB_\varepsilon} \otimes (\mu_\varepsilon \circ S^{\mathrm{RE}})\bigr).
\]
For every $z \in \cS_\varepsilon(\Sigma_{g, 2}, \SL_n)$, setting $z_0 = z - \sigma_{p_1}(\pi_{p_1}(z))$ gives
\[
z_0 \in \ker(\pi_{p_1}) = \bigl(\cB_\varepsilon \otimes_{\mathbb{C}} I_1\bigr)^{U_\varepsilon^{\mathrm{lus}}(\mathfrak{sl}_n)}, \qquad
(\pi_{p_0} - \pi_{p_1})(z) = \pi_{p_0}(z_0),
\]
and $\pi_{p_0}\bigl(\ker(\pi_{p_1})\bigr)$ is a two-sided ideal of $\cS_\varepsilon(\Sigma_{g, 1}, \SL_n)$ since $b \cdot \pi_{p_0}(z_0) = \pi_{p_0}(\sigma_{p_1}(b) z_0)$ and $\pi_{p_0}(z_0) \cdot b = \pi_{p_0}(z_0 \sigma_{p_1}(b))$ for all $b \in \cS_\varepsilon(\Sigma_{g, 1}, \SL_n)$.

On the coend
\[
\int^{X \in \mathcal{C}_\varepsilon(\Pi)} X^* \otimes_{\mathbb{C}} X \;\xrightarrow{\;\;\sim\;\;}\; \cO_\varepsilon(\SL_n)_\Pi,
\]
Majid's braided antipode $S^{\mathrm{RE}}$ is induced on each coend term $X^* \otimes_{\mathbb{C}} X$ via the invertible composition of $\sigma^{\pm 1}$ with the pivotal isomorphism $X \xrightarrow{\sim} X^{**}$ along the duality anti-equivalence $X \mapsto X^*$ from $\mathcal{C}_\varepsilon(\Pi)$ to $\mathcal{C}_\varepsilon(-w_0(\Pi))$ \cite[\S 9.4, Ex.~9.4.10]{Maj95}, \cite[Def.~4.17, \S 6.1]{BBJ18a}, mapping $\cO_\varepsilon(\SL_n)_\Pi$ isomorphically onto $\cO_\varepsilon(\SL_n)_{-w_0(\Pi)}$ while preserving $\epsilon$; hence $S^{\mathrm{RE}}$ restricts to a $U_\varepsilon^{\mathrm{lus}}(\mathfrak{sl}_n)$-module automorphism of $I_1 = \ker(\epsilon)$, giving \eqref{eq:handle-slide-ideal}. Since $\Pi_\varepsilon(\cB_\varepsilon \otimes_{\mathbb{C}} I_1) = J_\varepsilon$, the quotient $(\cB_\varepsilon)^{U_\varepsilon^{\mathrm{lus}}(\mathfrak{sl}_n)} / I_{\mathrm{slide}, \varepsilon} = \cS_\varepsilon(\Sigma_g, \SL_n)$ maps canonically into $(\cB_\varepsilon / J_\varepsilon)^{U_\varepsilon^{\mathrm{lus}}(\mathfrak{sl}_n)} = \Gamma\bigl(Y_0, \cA^{\mathrm{GJS}}_\varepsilon(\Sigma_g, \SL_n)\bigr)$, defining $\Phi_\varepsilon$.
\end{proof}

\begin{theorem}\label{thm:unicity}
Under the standing hypotheses of this subsection:
\begin{enumerate}
\item[\rm(i)] At $\hat{q} = 1$, $\mathrm{ev}_{\Sigma_{g, 1}, 1}$ descends to an algebra isomorphism $\mathrm{ev}_{\mathrm{cl}} \colon \cS_1(\Sigma_g, \SL_n) \xrightarrow{\sim} Z_0$ such that $\Fr_N \circ \mathrm{ev}_{\mathrm{cl}}^{-1}$ maps $Z_0$ isomorphically onto $Z_{\Fr}$, $\Phi_\varepsilon$ is a $Z_0$-algebra homomorphism with kernel $\Tors_{Z_{\Fr}}\bigl(\cS_\varepsilon(\Sigma_g, \SL_n)\bigr)$, $\cS_\varepsilon(\Sigma_g, \SL_n)$ is a finitely generated $Z_{\Fr}$-module and a two-sided Noetherian PI-algebra, and $Z\bigl(\overline{\cS}_\varepsilon(\Sigma_g, \SL_n)\bigr) = Z_{\Fr}$.
\item[\rm(ii)] For every principal affine open $W = D_{Y_0}(f) \subseteq U_0$ with Frobenius lift $\hat{f} \in Z_{\Fr}$ of $f \in Z_0$, localization induces an isomorphism
\begin{equation}\label{eq:unicity-local-iso}
\Phi_\varepsilon\big|_W \colon \cS_\varepsilon(\Sigma_g, \SL_n)\bigl[\hat{f}^{-1}\bigr]
\;\xrightarrow{\;\;\sim\;\;}\;
\Gamma\bigl(W,\, \cA^{\mathrm{GJS}}_\varepsilon(\Sigma_g, \SL_n)\big|_W\bigr)
\end{equation}
onto an Azumaya $\cO(W)$-algebra of degree $N^{(n^2 - 1)(g - 1)}$, and for every character $x \in U_0(\mathbb{C})$ there is up to isomorphism a unique finite-dimensional irreducible representation of $\cS_\varepsilon(\Sigma_g, \SL_n)$ with Frobenius central character $x$, which has dimension $N^{(n^2 - 1)(g - 1)}$.
\item[\rm(iii)] Whenever $N > n$ and $\gcd(N, M_{\SL_n}) = 1$, $\cS_\varepsilon(\Sigma_g, \SL_n) \otimes_{Z_{\Fr}} K \xrightarrow{\sim} \cD_{K, \varepsilon}$ is a central division algebra over $K$ of Brauer period $N$ and Schur index $N^{(n^2 - 1)(g - 1)}$, and $\overline{\cS}_\varepsilon(\Sigma_g, \SL_n)$ is a two-sided Noetherian domain finitely generated as a module over its center $Z_{\Fr}$.
\end{enumerate}
\end{theorem}

\begin{proof}
At $\hat{q} = 1$ in the semisimple category $\Rep(\SL_n)$, where $\cB_1 = \cO(\SL_n^{2g})$, $I_{1, \mathrm{cl}} = \mathfrak{m}_1 \subset \cO(\SL_n)$, and $\mu_1 = \mu^*$, the two-hole handle-slide argument of Proposition~\ref{prop:handle-slide} and linear reductivity of $\SL_n$ identify $\mathrm{ev}_{\Sigma_{g, 1}, 1}\bigl(\ker(\cS_1(\Sigma_{g, 1}, \SL_n) \twoheadrightarrow \cS_1(\Sigma_g, \SL_n))\bigr) = \bigl(\mu^*(\mathfrak{m}_1)\cO(\SL_n^{2g})\bigr)^{\SL_n}$; by scheme-theoretic reducedness of $\mu^{-1}(I_n)$ from Proposition~\ref{prop:char-var}(i) and exactness of $(-)^{\SL_n}$, $\mathrm{ev}_{\Sigma_{g, 1}, 1}$ descends to the classical evaluation isomorphism $\mathrm{ev}_{\mathrm{cl}} \colon \cS_1(\Sigma_g, \SL_n) \xrightarrow{\sim} Z_0 = \cO\bigl(\mu^{-1}(I_n)\bigr)^{\SL_n}$; compare \cite[Thm.~3.7]{Sik01}, \cite[Cor.~20]{Sik05}, \cite[Cor.~7.2, Thm.~7.2]{Pou25}. Passing to the quotient along $\cS_1(\Sigma_{g, 1}, \SL_n) \twoheadrightarrow \cS_1(\Sigma_g, \SL_n)$ in \eqref{eq:frobenius-intertwining} of Lemma~\ref{lem:frobenius-unprojected}(ii) yields
\[
\mathrm{ev}_{\mathrm{cl}} \colon \cS_1(\Sigma_g, \SL_n) \;\xrightarrow{\;\;\sim\;\;}\; Z_0 = \cO\bigl(\mu^{-1}(I_n)\bigr)^{\SL_n}, \qquad
\Phi_\varepsilon \circ \Fr_N = \iota_{Z_0} \circ \mathrm{ev}_{\mathrm{cl}},
\]
where $\iota_{Z_0}$ is injective by Theorem~\ref{thm:MCM}(iii). Hence $\Fr_N$ is injective as well as surjective onto $Z_{\Fr}$, identifying $Z_0 \xrightarrow{\sim} Z_{\Fr}$ via $\Fr_N \circ \mathrm{ev}_{\mathrm{cl}}^{-1}$ and making $\Phi_\varepsilon$ a $Z_0$-algebra homomorphism.

To prove that $\cS_\varepsilon(\Sigma_g, \SL_n)$ is a finitely generated $Z_{\Fr}$-module, set $H = \mathfrak{u}_\varepsilon(\mathfrak{sl}_n)$ and $M_H = (\cB_\varepsilon)^H$. Because $\cB_\varepsilon$ is a finitely generated $\cO(\SL_n^{2g})$-module by Lemma~\ref{lem:hopf-local-free}, $M_H$ is a finitely generated $\cO(\SL_n^{2g})$-module carrying a rational action of $\SL_n$. For the maximal ideal $\mathfrak{m}_1 \subset \cO(\SL_n)$ of $I_n \in \SL_n$, one has $\Fr^*(\mathfrak{m}_1) \subseteq (I_1)^H$, so $\bigl(M_H \otimes_{\mathbb{C}} \Fr^*(\mathfrak{m}_1)\bigr)^{\SL_n} \subseteq (\cB_\varepsilon \otimes_{\mathbb{C}} I_1)^{U_\varepsilon^{\mathrm{lus}}(\mathfrak{sl}_n)}$. The composite $\SL_n$-equivariant homomorphism
\[
M_H \otimes_{\mathbb{C}} \mathfrak{m}_1 \xrightarrow{\;\mathrm{id}_{M_H} \otimes \Fr^*\;} M_H \otimes_{\mathbb{C}} (I_1)^H \xrightarrow{\;\Pi_\varepsilon\;} \cB_\varepsilon
\]
sends $b \otimes \bar{h} \mapsto b \mu_\varepsilon\bigl(\Fr^*(\bar{h})\bigr) = \Fr^*\bigl(\mu^*(\bar{h})\bigr) b$, surjecting onto $\mu^*(\mathfrak{m}_1) M_H$, and remains surjective on $\SL_n$-invariants by linear reductivity of $\SL_n$. Thus
\[
\bigl(\mu^*(\mathfrak{m}_1) M_H\bigr)^{\SL_n}
\subseteq \Pi_\varepsilon\Bigl(\bigl(\cB_\varepsilon \otimes_{\mathbb{C}} I_1\bigr)^{U_\varepsilon^{\mathrm{lus}}(\mathfrak{sl}_n)}\Bigr)
= I_{\mathrm{slide}, \varepsilon}.
\]
Consequently, $\cS_\varepsilon(\Sigma_g, \SL_n) = (M_H)^{\SL_n} / I_{\mathrm{slide}, \varepsilon}$ is a quotient of
\[
(M_H)^{\SL_n} \big/ \bigl(\mu^*(\mathfrak{m}_1) M_H\bigr)^{\SL_n} \;\xrightarrow{\;\;\sim\;\;}\; \bigl(M_H / \mu^*(\mathfrak{m}_1) M_H\bigr)^{\SL_n}.
\]
Set $B_0 = \cO\bigl(\mu^{-1}(I_n)\bigr)$ and $N_H = M_H / \mu^*(\mathfrak{m}_1) M_H$; choosing a finite-dimensional $\SL_n$-stable generating subspace of the finitely generated $B_0$-module $N_H$ makes the square-zero extension $B_0 \oplus N_H$ a finitely generated commutative rational $\SL_n$-algebra, so the Reynolds-projection argument of Proposition~\ref{prop:char-var} shows that $(B_0 \oplus N_H)^{\SL_n} = Z_0 \oplus N_H^{\SL_n}$ is a finitely generated $\mathbb{C}$-algebra whose generator components in $N_H^{\SL_n}$ generate $N_H^{\SL_n}$, and hence its quotient $\cS_\varepsilon(\Sigma_g, \SL_n)$, as a $Z_0$-module over $Z_0 \cong Z_{\Fr}$. Because $Z_0$ is a finitely generated commutative $\mathbb{C}$-algebra, $\cS_\varepsilon(\Sigma_g, \SL_n)$ is a two-sided Noetherian PI-algebra \cite[Cor.~13.1.13]{MR01}.

Let $W = D_{Y_0}(f) \subseteq U_0$ be any principal affine open, lift $f \in Z_0$ to $\tilde{f} \in \cO(\SL_n^{2g})^{\SL_n}$, and write $\widetilde{F} = \Fr^*(\tilde{f}) \in Z(\cB_\varepsilon) \cap (\cB_\varepsilon)^{U_\varepsilon^{\mathrm{lus}}(\mathfrak{sl}_n)}$, which identifies under \eqref{eq:punctured-skein-iso} with an element of $Z\bigl(\cS_\varepsilon(\Sigma_{g, 1}, \SL_n)\bigr)$ mapping to $\hat{f} \in Z_{\Fr}$. Combining \eqref{eq:handle-slide-ideal} with \eqref{eq:exact-reduction-2} of Lemma~\ref{lem:larson-sweedler} gives
\begin{align*}
\Bigl(J_\varepsilon\bigl[\widetilde{F}^{-1}\bigr]\Bigr)^{U_\varepsilon^{\mathrm{lus}}(\mathfrak{sl}_n)}
&\subseteq I_{\mathrm{slide}, \varepsilon}\bigl[\widetilde{F}^{-1}\bigr] \\
&\subseteq \ker\Bigl((\cB_\varepsilon)^{U_\varepsilon^{\mathrm{lus}}(\mathfrak{sl}_n)}\bigl[\widetilde{F}^{-1}\bigr] \longrightarrow \Gamma\bigl(W, \cA^{\mathrm{GJS}}_\varepsilon\big|_W\bigr)\Bigr) = \Bigl(J_\varepsilon\bigl[\widetilde{F}^{-1}\bigr]\Bigr)^{U_\varepsilon^{\mathrm{lus}}(\mathfrak{sl}_n)}.
\end{align*}
Together with the surjection \eqref{eq:exact-reduction-1} of Lemma~\ref{lem:larson-sweedler}, this proves that $\Phi_\varepsilon|_W$ in \eqref{eq:unicity-local-iso} is an isomorphism onto the Azumaya $\cO(W)$-algebra $\Gamma\bigl(W, \cA^{\mathrm{GJS}}_\varepsilon(\Sigma_g, \SL_n)|_W\bigr)$ of degree $N^{(n^2 - 1)(g - 1)}$, identifying the sheaf restriction of $\cS_\varepsilon(\Sigma_g, \SL_n)$ over $U_0$ with $\cA^{\mathrm{GJS}}_\varepsilon(\Sigma_g, \SL_n)|_{U_0}$.

By Schur's lemma, on every finite-dimensional irreducible representation $V$ of $\cS_\varepsilon(\Sigma_g, \SL_n)$, the central subalgebra $Z_{\Fr} \cong Z_0$ acts by a classical character $x \in Y_0(\mathbb{C})$. When $x \in U_0(\mathbb{C})$, choose $f \in Z_0$ with $f(x) \neq 0$ and $W = D_{Y_0}(f) \subseteq U_0$. Since $\hat{f}$ acts on $V$ by the nonzero scalar $f(x)$, the module $V$ extends uniquely along
\[
\cS_\varepsilon(\Sigma_g, \SL_n) \longrightarrow \cS_\varepsilon(\Sigma_g, \SL_n)\bigl[\hat{f}^{-1}\bigr] \cong \Gamma\bigl(W, \cA^{\mathrm{GJS}}_\varepsilon\big|_W\bigr) \;\twoheadrightarrow\; \cA^{\mathrm{GJS}}_{\varepsilon, x} \cong \Mat_{N^{(n^2 - 1)(g - 1)}}(\mathbb{C})
\]
to a simple module over the fiber $\cA^{\mathrm{GJS}}_{\varepsilon, x}$, which is unique up to isomorphism and has dimension $N^{(n^2 - 1)(g - 1)}$. Conversely, because $\hat{f}$ maps in $\cA^{\mathrm{GJS}}_{\varepsilon, x}$ to $f(x) \in \mathbb{C}^\times$, this composite homomorphism is surjective, so pulling the simple $\cA^{\mathrm{GJS}}_{\varepsilon, x}$-module back along it produces a simple $\cS_\varepsilon(\Sigma_g, \SL_n)$-module with Frobenius central character $x$.

By Proposition~\ref{prop:char-var}(ii), $U_0$ is a nonempty open subvariety of the irreducible affine variety $Y_0 = \Spec Z_0$, so the defining ideal of $Y_0 \setminus U_0$ in the domain $Z_0$ contains a nonzero element $f_0 \in Z_0$ satisfying $D_{Y_0}(f_0) \subseteq U_0$. Injectivity of $\Phi_\varepsilon[\hat{f}_0^{-1}]$ shows that every element of $\ker(\Phi_\varepsilon)$ is annihilated by a power of $\hat{f}_0$, while global $Z_0$-torsion-freeness of $\Gamma\bigl(Y_0, \cA^{\mathrm{GJS}}_\varepsilon(\Sigma_g, \SL_n)\bigr)$ from Theorem~\ref{thm:MCM}(ii) gives the reverse inclusion; hence
\[
\ker(\Phi_\varepsilon) = \Tors_{Z_{\Fr}}\bigl(\cS_\varepsilon(\Sigma_g, \SL_n)\bigr),
\]
so that $\overline{\cS}_\varepsilon(\Sigma_g, \SL_n)$ embeds as a $Z_0$-subalgebra into $\Gamma\bigl(Y_0, \cA^{\mathrm{GJS}}_\varepsilon(\Sigma_g, \SL_n)\bigr)$. By \eqref{eq:inv-loc} and \eqref{eq:unicity-local-iso}, any $z \in Z\bigl(\overline{\cS}_\varepsilon(\Sigma_g, \SL_n)\bigr)$ commutes with
\[
\overline{\cS}_\varepsilon(\Sigma_g, \SL_n)\bigl[\hat{f}_0^{-1}\bigr] = \Gamma\bigl(Y_0, \cA^{\mathrm{GJS}}_\varepsilon(\Sigma_g, \SL_n)\bigr)\bigl[f_0^{-1}\bigr],
\]
so Theorem~\ref{thm:MCM}(iii) implies that $z$ lies in the center $Z_0 \cong Z_{\Fr}$ of $\Gamma\bigl(Y_0, \cA^{\mathrm{GJS}}_\varepsilon(\Sigma_g, \SL_n)\bigr)$, and hence $Z\bigl(\overline{\cS}_\varepsilon(\Sigma_g, \SL_n)\bigr) = Z_{\Fr}$. Finally, when $\gcd(N, M_{\SL_n}) = 1$, localizing \eqref{eq:unicity-local-iso} to $K = \Frac(Z_0)$ identifies $\cS_\varepsilon(\Sigma_g, \SL_n) \otimes_{Z_{\Fr}} K \xrightarrow{\sim} \cD_{K, \varepsilon}$, which by Theorem~\ref{thm:root-of-unity-main} is a central division algebra over $K$ of Brauer period $N$ and Schur index $N^{(n^2 - 1)(g - 1)}$ containing $\overline{\cS}_\varepsilon(\Sigma_g, \SL_n)$ as a two-sided Noetherian domain finitely generated as a module over its center $Z_{\Fr}$. In particular, parts~{\rm(i)} and~{\rm(ii)} establish Theorem~B.
\end{proof}

\begin{remark}\label{rem:singular-torsion}
Set $H = \mathfrak{u}_\varepsilon(\mathfrak{sl}_n)$, and consider the $\SL_n$-equivariant cokernel
\[
Q_H = \coker\Bigl(\bigl(\cB_\varepsilon \otimes_{\mathbb{C}} I_1\bigr)^H \xrightarrow{\;\Pi_\varepsilon\;} (J_\varepsilon)^H\Bigr).
\]
Because $\cO(\SL_n^{2g})$ is Noetherian and $\cB_\varepsilon$ is finitely generated over $\cO(\SL_n^{2g})$ by Lemma~\ref{lem:hopf-local-free}, the submodule $(J_\varepsilon)^H \subseteq \cB_\varepsilon$ is finitely generated over $\cO(\SL_n^{2g})$, and since every $\bar{h} \in \mathfrak{m}_1 \subset \cO(\SL_n)$ and $t \in (J_\varepsilon)^H$ satisfy $t \otimes \Fr^*(\bar{h}) \in (\cB_\varepsilon \otimes_{\mathbb{C}} I_1)^H$ with $\Pi_\varepsilon\bigl(t \otimes \Fr^*(\bar{h})\bigr) = \Fr^*(\mu^*(\bar{h})) t$, the ideal $\mu^*(\mathfrak{m}_1)$ annihilates $Q_H$ and $Q_H$ defines a coherent sheaf on $\mu^{-1}(I_n)$ whose $\SL_n$-invariant global sections satisfy $Q_H^{\SL_n} \cong \ker(\Phi_\varepsilon) = \Tors_{Z_{\Fr}}\bigl(\cS_\varepsilon(\Sigma_g, \SL_n)\bigr)$ by exactness of $(-)^{\SL_n}$. At any smooth point $x \in \mu^{-1}(I_n)^{\mathrm{sm}}(\mathbb{C}) \subset V^\circ(\mathbb{C})$ with maximal ideal $\widetilde{\mathfrak{m}}_x \subset \cO(\SL_n^{2g})$ and regular local ring $R_x = \cO_{\mu^{-1}(I_n), x}$, Theorem~\ref{thm:MCM}(ii) and the Auslander--Buchsbaum formula imply that $(\widetilde{\cP}_\varepsilon)_x$ is free over $R_x$, while surjectivity of $\dd\mu_x$ gives $\cB_{\varepsilon, x} \cong H^{\oplus N^{(2g - 1)(n^2 - 1)}}$ and $\cP_{\varepsilon, x} \cong H^{\oplus N^{2(g - 1)(n^2 - 1)}}$ as in Lemma~\ref{lem:brauer-bimodule}. Local Nakayama lifting as in Lemma~\ref{lem:larson-sweedler} shows that $(\cB_\varepsilon)_{\widetilde{\mathfrak{m}}_x}$ and $(\widetilde{\cP}_\varepsilon)_x$, and hence $(J_\varepsilon)_{\widetilde{\mathfrak{m}}_x}$, are projective over $H$; since $\mathbb{C}$ is finitely presented over the finite-dimensional algebra $H$, $(-)^H = \Hom_H(\mathbb{C}, -)$ commutes with flat localization at $\widetilde{\mathfrak{m}}_x$ on arbitrary modules, so $\Pi_\varepsilon$ splits over $H$ at $\widetilde{\mathfrak{m}}_x$ and $(Q_H)_x = 0$. By Proposition~\ref{prop:char-var}(i), $Q_H$ vanishes on $\mu^{-1}(I_n)^{\mathrm{sm}}$ and is supported entirely on the singular locus $Z_{\mathrm{sing}}$ of codimension at least $2$ in $\mu^{-1}(I_n)$.
\end{remark}

\section{Generic-parameter and integral Ore domain theorems}\label{sec:generic}

In this section we lift the absence of zero divisors from the root-of-unity division algebras $\cD_{K, \varepsilon_p}$ of Theorem~\ref{thm:root-of-unity-main} back to generic and integral quantum parameters, establishing Theorem~C{\rm(i)} and Theorem~A.

\subsection{Two-boundary FRT filtration and noncommutative generic freeness}\label{subsec:generic-freeness}

Let $G$ be a nontrivial connected, simply connected, semisimple complex algebraic group, and let $\Sigma_g$ be a closed, connected, oriented surface of genus $g \ge 2$. Set $\cA_0 = \mathbb{C}[\hat{q}, \hat{q}^{-1}]$ and $q = \hat{q}^{2 d_{\mathrm{wt}}}$, with $q_\alpha = q^{d_\alpha}$ for $\alpha \in \Phi$. Let $U_{\cA_0}^{\mathrm{lus}}(\mathfrak{g})$ be Lusztig's weight-lattice divided-powers quantum group over $\cA_0$ as in Section~\ref{subsec:hopf-local-free} \cite[Ch.~31]{Lus93}, and let $\mathcal{C}_{\cA_0}$ be the category of locally finite integrable type-$1$ $U_{\cA_0}^{\mathrm{lus}}(\mathfrak{g})$-modules whose weight spaces are projective over $\cA_0$. For every $\beta \in \Phi_+$ and $k \ge 0$, the coefficients
\[
(q_\beta - q_\beta^{-1})^k [k]_{q_\beta}! = \prod_{m=1}^k (q_\beta^m - q_\beta^{-m}) \in \mathbb{Z}[\hat{q}, \hat{q}^{-1}] \subset \cA_0
\]
have no denominators, while $E_\beta^{(k)}$ and $F_\beta^{(k)}$ act locally nilpotently on every object of $\mathcal{C}_{\cA_0}$ and $2 d_{\mathrm{wt}}(\mu, \nu) \in 2\mathbb{Z}$ for all $\mu, \nu \in P$. Hence Lusztig's quasi-$R$-matrix $\Theta \in 1 + \sum_{\nu \in Q_+ \setminus \{0\}} U^-_{-\nu} \widehat{\otimes} U^+_\nu$ and its inverse $\Theta^{-1}$ act well-definedly on all tensor products in $\mathcal{C}_{\cA_0}$ \cite[4.1.2, 24.1.2--24.1.3, Ch.~32]{Lus93}, equipping $\mathcal{C}_{\cA_0}$, via $\Upsilon(w_1 \otimes w_2) = \hat{q}^{2 d_{\mathrm{wt}}(\mu, \nu)} w_1 \otimes w_2$ for $w_1 \in W_{1, \mu}$ and $w_2 \in W_{2, \nu}$, with the braiding
\[
\sigma_{W_1, W_2} = (\Theta \circ \Upsilon^{-1}) \circ \tau, \qquad
\sigma_{W_2, W_1}^{-1} = \tau \circ (\Upsilon \circ \Theta^{-1}) = \tau \circ \mathcal{R}.
\]

Let $\cO_{\cA_0}(G)$ be Lusztig's integral quantum coordinate Hopf algebra \cite[\S\S 29.1--29.2, 29.5.1]{Lus93}: for every finite saturated subset $\Pi \subset P_+$, the cell quotient ${}_{\cA_0}\dot{U} / {}_{\cA_0}\dot{U}[\notin \Pi]$ is a finite-rank free $\cA_0$-module in $\mathcal{C}_{\cA_0}$ commuting with base change, so dualizing over all $\Pi$ identifies $\cO_{\cA_0}(G)$ with the matrix-coefficient Hopf algebra of finite-rank lattices in $\mathcal{C}_{\cA_0}$; decomposing $G \cong \prod_{\nu=1}^s G_\nu$ into its simple factors, applying \cite[Prop.~2.18]{BR24} to $\cO_{\mathbb{C}[q^{\pm 1}]}(G_\nu)$ over $\mathbb{C}[q, q^{-1}]$, and base-changing along $\mathbb{C}[q, q^{-1}] \hookrightarrow \cA_0$ shows that $\cO_{\cA_0}(G) \cong \bigotimes_{\nu=1}^s \cO_{\cA_0}(G_\nu)$ is a free $\cA_0$-module and a finitely generated $\cA_0$-algebra satisfying $\cO_{\cA_0}(G) \otimes_{\cA_0} \mathbb{C}_{\hat{\varepsilon}} \xrightarrow{\sim} \cO_\varepsilon(G)$ at every root of unity $\hat{\varepsilon}$ of odd order coprime to $2 d_G d_{\mathrm{wt}}$. Set $M(G) = 2 d_G d_{\mathrm{wt}}$ and form the localized principal ideal domain
\[
R' = \mathbb{C}\bigl[\hat{q}^{\pm 1}, h_0(\hat{q})^{-1}\bigr], \qquad
h_0(\hat{q}) = \prod_{\alpha \in \Phi_+} \prod_{m=1}^{M(G)} [m]_{q_\alpha}.
\]
Choosing finitely many $\cA_0$-algebra generators of $\cO_{\cA_0}(G)$ and taking the direct sum $L_{\mathrm{gen}} \in \mathcal{C}_{\cA_0}$ of finite-rank integrable $U_{\cA_0}^{\mathrm{lus}}(\mathfrak{g})$-lattices \cite[\S 31.2]{Lus93} realizing them as matrix coefficients, each weight space of $L_{\mathrm{gen}}$ is a finite-rank projective $\cA_0$-module, hence free because $\cA_0$ is a principal ideal domain. Thus $V_{\mathrm{gen}} = L_{\mathrm{gen}} \otimes_{\cA_0} R'$ is a finite-rank free $R'$-module in $\mathcal{C}_{R'}$ admitting an $R'$-basis $\{e_1, \dots, e_{N_{\mathrm{gen}}}\}$ of weight vectors with dual basis $\{e^1, \dots, e^{N_{\mathrm{gen}}}\}$ whose matrix coefficients $c_{e^x, e_y}$ generate $\cO_{R'}(G) = \cO_{\cA_0}(G) \otimes_{\cA_0} R'$ as an $R'$-algebra.

Over $R'$, the Hopf algebra $\cO_{R'}(G)$ carries the two commuting integrable left $U_{R'}^{\mathrm{lus}}(\mathfrak{g})$-actions
\[
(u \triangleright_0 f)(z) = f\bigl(S(u) z\bigr), \qquad
(u \triangleright_1 f)(z) = f(z u),
\]
whose diagonal action is the quantum coadjoint action $u \triangleright_{\mathrm{coad}} f = \sum u_{(1)} \triangleright_0 (u_{(2)} \triangleright_1 f)$. For $2\rho_{\mathrm{wt}} = \sum_{\alpha \in \Phi_+} \alpha \in Q$, one has $(2\rho_{\mathrm{wt}}, P) \subseteq \mathbb{Z}$, so $L_{\pm 2\rho_{\mathrm{wt}}}$ acts on weight $\lambda \in P$ in $\mathcal{C}_{R'}$ by $q^{\pm (2\rho_{\mathrm{wt}}, \lambda)} \in (R')^\times$, and $S^2 = \operatorname{Ad}(L_{-2\rho_{\mathrm{wt}}})$ gives $S_{\cO}^2(c_{\xi, w}) = c_{\xi \circ L_{-2\rho_{\mathrm{wt}}},\, L_{2\rho_{\mathrm{wt}}} w}$ on matrix coefficients of every finite-rank lattice $W \in \mathcal{C}_{R'}$, making $S_{\cO}$ invertible over $R'$. Across the exhaustion $\cO_{R'}(G) = \varinjlim_\Pi \cO_{R'}(G)_\Pi$ by finite-rank $R'$-free subcoalgebras in $\mathcal{C}_{R'}$, coquasitriangular Majid transmutation \cite[\S 9.4, Ex.~9.4.10]{Maj95} on $(\cO_{R'}(G), \triangleright_{\mathrm{coad}})$ together with the braided-commutator and fusion formulas of \cite[\S 4.1, \S\S 5.1--5.2]{BBJ18a} and \cite[Prop.~3.11, \S\S 4.1--4.2]{GJS25} use only $m_{\cO}, \Delta_{\cO}, S_{\cO}^{\pm 1}, \epsilon_{\cO}$, and $\sigma^{\pm 1}$, defining over $R'$ the integral reflection-equation braided Hopf algebra $\cO_{R'}^{\mathrm{RE}}(G)$ with augmentation ideal $I_{1, R'} = \ker\bigl(\epsilon_{R'} \colon \cO_{R'}^{\mathrm{RE}}(G) \to R'\bigr)$, the single-handle algebra $\cD_{R'}(G)$ on $\cO_{R'}^{\mathrm{RE}}(G) \otimes_{R'} \cO_{R'}^{\mathrm{RE}}(G)$, the $g$-handle braided tensor product algebra $\cB_{R'} = \cD_{R'}(G)^{\widetilde{\otimes}_{R'} g}$ with fused quantum moment map $\mu_{R'} \colon \cO_{R'}^{\mathrm{RE}}(G) \to \cB_{R'}$, and the integral moment fiber
\[
J_{R'} = \cB_{R'} \mu_{R'}(I_{1, R'}), \qquad
\cP_{R'} = \cB_{R'} / J_{R'}.
\]

For every prime $p > M(G)$ and every primitive $p$-th root of unity $\hat{\varepsilon}_p \in \mathbb{C}^\times$, set $\varepsilon_p = \hat{\varepsilon}_p^{2 d_{\mathrm{wt}}}$. Then $h_0(\hat{\varepsilon}_p) \neq 0$, and base change from $\cO_{\cA_0}(G)$ \cite[\S\S 29.1--29.2, 29.5.1]{Lus93} yields a Hopf algebra isomorphism $\cO_{R'}(G) \otimes_{R'} \mathbb{C}_{\hat{\varepsilon}_p} \xrightarrow{\sim} \cO_{\varepsilon_p}(G)$ intertwining $\sigma^{\pm 1} \otimes_{R'} \mathbb{C}_{\hat{\varepsilon}_p}$ with $\sigma_{\varepsilon_p}^{\pm 1}$. Because $\cO_{R'}^{\mathrm{RE}}(G) = R' \cdot 1 \oplus I_{1, R'}$ and all structure maps of $\cO_{R'}^{\mathrm{RE}}(G)$, $\cB_{R'}$, and $\mu_{R'}$ are $R'$-multilinear composites of $m_{\cO}, \Delta_{\cO}, S_{\cO}^{\pm 1}, \epsilon_{\cO}$ with $\sigma^{\pm 1}$, base change induces isomorphisms
\[
\cO_{R'}^{\mathrm{RE}}(G) \otimes_{R'} \mathbb{C}_{\hat{\varepsilon}_p} \;\xrightarrow{\;\;\sim\;\;}\; \cO_{\varepsilon_p}^{\mathrm{RE}}(G), \qquad
I_{1, R'} \otimes_{R'} \mathbb{C}_{\hat{\varepsilon}_p} \;\xrightarrow{\;\;\sim\;\;}\; \ker(\epsilon_{\varepsilon_p}), \qquad
\cB_{R'} \otimes_{R'} \mathbb{C}_{\hat{\varepsilon}_p} \;\xrightarrow{\;\;\sim\;\;}\; \cB_{\varepsilon_p},
\]
intertwining $\mu_{R'}$ with $\mu_{\varepsilon_p}$, and right-exactness of $- \otimes_{R'} \mathbb{C}_{\hat{\varepsilon}_p}$ on $\cB_{R'} \otimes_{R'} I_{1, R'} \to \cB_{R'} \to \cP_{R'} \to 0$ yields a canonical $U_{\varepsilon_p}^{\mathrm{lus}}(\mathfrak{g})$-equivariant isomorphism
\[
\cP_{R'} \otimes_{R'} \mathbb{C}_{\hat{\varepsilon}_p} \;\xrightarrow{\;\;\sim\;\;}\; \cP_{\varepsilon_p}.
\]
Write $I_{1, \mathbb{C}(\hat{q})} = I_{1, R'} \otimes_{R'} \mathbb{C}(\hat{q})$, $\cB_{\mathbb{C}(\hat{q})} = \cB_{R'} \otimes_{R'} \mathbb{C}(\hat{q})$, $\mu_{\hat{q}} = \mu_{R'} \otimes_{R'} \mathbb{C}(\hat{q})$, $J_{\mathbb{C}(\hat{q})} = J_{R'} \otimes_{R'} \mathbb{C}(\hat{q}) = \cB_{\mathbb{C}(\hat{q})} \mu_{\hat{q}}(I_{1, \mathbb{C}(\hat{q})})$, and $\cP_{\mathbb{C}(\hat{q})} = \cP_{R'} \otimes_{R'} \mathbb{C}(\hat{q})$ for the generic base changes to $\mathbb{C}(\hat{q})$.

Index $3g$ tensor factors by $a = 3(j - 1) + r + 1 \in \{1, \dots, 3g\}$ for $1 \le j \le g$ and $r \in \{0, 1, 2\}$, set $\mathrm{h}(a) = j$, and define the source and target permutations $\mathrm{pos}_0, \mathrm{pos}_1$ of $\{1, \dots, 3g\}$ for $1 \le j \le g$ and $0 \le r \le 2$ by
\[
\mathrm{pos}_0\bigl(3(j - 1) + r + 1\bigr) = 3(j - 1) + \bigl((r + 1) \bmod 3\bigr) + 1, \qquad
\mathrm{pos}_1\bigl(3(j - 1) + r + 1\bigr) = 3(j - 1) + (3 - r).
\]

\begin{lemma}\label{lem:star-frt-envelope}
On the free $R'$-module $\widetilde{\cB}_{R'} = \bigotimes_{a=1}^{3g} \cO_{R'}(G)^{(a)}$ with factor inclusions $\iota_a \colon \cO_{R'}(G) \hookrightarrow \widetilde{\cB}_{R'}$, set $R_{12} = \mathcal{R}_{V_{\mathrm{gen}}, V_{\mathrm{gen}}}$ and $T^{(a)}_{xy} = \iota_a(c_{e^x, e_y})$ for $1 \le a \le 3g$ and $1 \le x, y \le N_{\mathrm{gen}}$.
\begin{enumerate}
\item[\rm(i)] There exists an associative unital $R'$-algebra structure on $\widetilde{\cB}_{R'}$ restricting on each factor to $\iota_a \colon \cO_{R'}(G) \hookrightarrow \widetilde{\cB}_{R'}$ such that the $R'$-algebra generators $T^{(a)}_{xy}$ satisfy
\begin{equation}\label{eq:single-edge-FRT}
R_{12} T^{(a)}_1 T^{(a)}_2 = T^{(a)}_2 T^{(a)}_1 R_{12}
\end{equation}
and, for $1 \le a < b \le 3g$,
\begin{equation}\label{eq:two-boundary-cross}
R_{\mathrm{row}}(a, b) T^{(a)}_1 T^{(b)}_2 = T^{(b)}_2 T^{(a)}_1 R_{\mathrm{col}}(a, b),
\end{equation}
where $\bigl(R_{\mathrm{row}}(a, b), R_{\mathrm{col}}(a, b)\bigr)$ equals $(R_{12}, R_{21}^{-1})$ if $\mathrm{h}(a) = \mathrm{h}(b)$ with $\mathrm{pos}_0(a) < \mathrm{pos}_0(b)$, $(R_{21}^{-1}, R_{21}^{-1})$ if $\mathrm{h}(a) = \mathrm{h}(b)$ with $\mathrm{pos}_0(a) > \mathrm{pos}_0(b)$, and $(I, R_{12})$ if $\mathrm{h}(a) < \mathrm{h}(b)$.
\item[\rm(ii)] There exists a unital $R'$-algebra embedding $\cB_{R'} \hookrightarrow \widetilde{\cB}_{R'}$ such that, for the subalgebra $\cO_{\mathrm{ref}} \subset \widetilde{\cB}_{R'}$ generated by $\iota_3(\cO_{R'}(G)), \dots, \iota_{3g}(\cO_{R'}(G))$, identified as an $R'$-module with $\cO_{R'}(G)^{\otimes_{R'} g}$ via $f_1 \otimes \dots \otimes f_g \mapsto \iota_3(f_1)\cdots \iota_{3g}(f_g)$ with counit-retraction kernel $I_{\mathrm{ref}} = \ker(\epsilon_{\cO_{R'}(G)}^{\otimes g})$, multiplication induces a right $\cB_{R'}$-module isomorphism $\cO_{\mathrm{ref}} \otimes_{R'} \cB_{R'} \xrightarrow{\sim} \widetilde{\cB}_{R'}$ with retraction $\epsilon_{\cO_{R'}(G)}^{\otimes g} \otimes \mathrm{id}_{\cB_{R'}}$, and the induced cyclic left $\widetilde{\cB}_{R'}$-module
\begin{equation}\label{eq:tilde-P-split}
\widetilde{\cP}_{R'} = \widetilde{\cB}_{R'} \otimes_{\cB_{R'}} \cP_{R'}
= \widetilde{\cB}_{R'} \big/ \widetilde{\cB}_{R'} \mu_{R'}(I_{1, R'})
\cong \cP_{R'} \oplus \bigl(I_{\mathrm{ref}} \otimes_{R'} \cP_{R'}\bigr)
\end{equation}
contains $\cP_{R'}$ as an $R'$-module direct summand, compatibly with base change along $R' \to \mathbb{C}_{\hat{\varepsilon}_p}$.
\end{enumerate}
\end{lemma}

\begin{proof}
Multiplying inside each factor of $\widetilde{\cB}_{R'}$ by $m_{\cO}$ and across $1 \le a < b \le 3g$ by
\[
\iota_b(h)\iota_a(f) = m_{a, b}\Bigl(\bigl(\mathcal{R}_{0, \mathrm{row}}(a, b) \otimes_{\mathrm{comm}} \mathcal{R}_{1, \mathrm{col}}(a, b)^{-1}\bigr)\tau(h \otimes f)\Bigr),
\]
where $\mathcal{R}_{0, \mathrm{row}}(a, b)$ acts via $\triangleright_0 \otimes \triangleright_0$ as $\mathcal{R}_0$ when $\mathrm{h}(a) = \mathrm{h}(b)$ with $\mathrm{pos}_0(a) < \mathrm{pos}_0(b)$, as $(\mathcal{R}_0)_{21}^{-1}$ when $\mathrm{h}(a) = \mathrm{h}(b)$ with $\mathrm{pos}_0(a) > \mathrm{pos}_0(b)$, and as $1 \otimes 1$ when $\mathrm{h}(a) < \mathrm{h}(b)$, while $\mathcal{R}_{1, \mathrm{col}}(a, b)^{-1}$ acts via $\triangleright_1 \otimes \triangleright_1$ as $(\mathcal{R}_1)_{21}$ when $\mathrm{h}(a) = \mathrm{h}(b)$ and as $\mathcal{R}_1^{-1}$ when $\mathrm{h}(a) < \mathrm{h}(b)$, rewriting the simultaneous braided tensor product for the commuting actions $\triangleright_0^{(1)}, \dots, \triangleright_0^{(g)}$ ordered by $\mathrm{pos}_0$ with braiding $\mathcal{R}_{12} \circ \tau$ and $\triangleright_1$ ordered by $\mathrm{pos}_1$ with braiding $\mathcal{R}_{12}^{-1} \circ \tau$ in ascending factor order equips $\widetilde{\cB}_{R'}$ with an associative unital $R'$-algebra structure carrying $\triangleright_0^{(1)}, \dots, \triangleright_0^{(g)}$ and $\triangleright_1$; compare \cite[\S\S 2.3, 3]{AGS95}. For every finite-rank lattice $W \in \mathcal{C}_{R'}$, $(S \otimes S)(\mathcal{R}) = \mathcal{R}$ gives the FRT relations on $T^{(a)}_W$, and specializing to $W = V_{\mathrm{gen}}$ yields \eqref{eq:single-edge-FRT} and \eqref{eq:two-boundary-cross}, proving~{\rm(i)}.

For~{\rm(ii)}, given $1 \le j \le g$, $s \in \{1, 2\}$, and $f \in \cO_{R'}(G)$, define
\[
\jmath_{j, s}(f) = \sum \iota_{3j}\bigl(S(f_{(1)})\bigr) \cdot \iota_{3j - s}(f_{(2)}) \in \widetilde{\cB}_{R'},
\]
which is $\triangleright_0^{(k)}$-invariant for all $1 \le k \le g$ and satisfies $u \triangleright_1 \jmath_{j, s}(f) = \jmath_{j, s}(u \triangleright_{\mathrm{coad}} f)$. Writing $M^{(j, s)}_W = S\bigl(T^{(3j)}_W\bigr) T^{(3j - s)}_W$ so that $T^{(3j - s)}_W = T^{(3j)}_W M^{(j, s)}_W$, the $(3j - s, 3j)$ relation and $R_{W, 21}^{-1} T^{(3j)}_{W, 1} T^{(3j)}_{W, 2} = T^{(3j)}_{W, 2} T^{(3j)}_{W, 1} R_{W, 21}^{-1}$ give
\[
M^{(j, s)}_{W, 1} T^{(3j)}_{W, 2} = T^{(3j)}_{W, 2} R_{W, 21} M^{(j, s)}_{W, 1} R_{W, 21}^{-1}, \qquad
\jmath_{j, s}(T_{W, 1} \cdot_{\cO} T_{W, 2}) = R_{W, 21} M^{(j, s)}_{W, 1} R_{W, 21}^{-1} M^{(j, s)}_{W, 2};
\]
cancelling $T^{(3j)}_{W, 2} T^{(3j)}_{W, 1}$ on handle $j$ and cancelling $T^{(3j)}_{W, 2} T^{(3j')}_{W, 1}$ across $1 \le j < j' \le g$, and likewise for any pair of finite-rank lattices in $\mathcal{C}_{R'}$, yields
\begin{gather*}
R_{W, 21}^{-1} M^{(j, s)}_{W, 2} R_{W, 12}^{-1} M^{(j, s)}_{W, 1} = M^{(j, s)}_{W, 1} R_{W, 21}^{-1} M^{(j, s)}_{W, 2} R_{W, 12}^{-1}, \\
R_{W, 21}^{-1} M^{(j, 1)}_{W, 2} R_{W, 12}^{-1} M^{(j, 2)}_{W, 1} = M^{(j, 2)}_{W, 1} R_{W, 21}^{-1} M^{(j, 1)}_{W, 2} R_{W, 21}, \\
R_{W, 21}^{-1} M^{(j, s)}_{W, 2} R_{W, 21} M^{(j', s')}_{W, 1} = M^{(j', s')}_{W, 1} R_{W, 21}^{-1} M^{(j, s)}_{W, 2} R_{W, 21},
\end{gather*}
matching the reflection-equation multiplication, single-handle cross-relation, and braided tensor-product relation of the braided $g$-handle algebra $\cB_{R'}$ \cite[\S 3]{AGS95}, \cite[\S 4.1, \S\S 5.1--5.2]{BBJ18a}.

By \eqref{eq:two-boundary-cross}, ascending multiplication $f_1 \otimes \dots \otimes f_g \mapsto \iota_3(f_1)\cdots \iota_{3g}(f_g)$ identifies $\cO_{R'}(G)^{\otimes_{R'} g} = R' \cdot 1 \oplus I_{\mathrm{ref}}$ as an $R'$-module with $\cO_{\mathrm{ref}}$. On each handle $j$, expanding $\iota_{3j}(f_3)\jmath_{j, 1}(h_1)\jmath_{j, 2}(h_2)$ factors as the inverse Hopf shear $(f_3, h_1) \mapsto \sum f_3 S(h_{1(1)}) \otimes h_{1(2)}$ on $(3j, 3j - 1)$, followed by the invertible $(3j - 1, 3j)$ $R$-matrix cross-swap moving $\iota_{3j}$ adjacent to $\jmath_{j, 2}(h_2)$, the inverse Hopf shear on $(3j, 3j - 2)$, and the three-factor multiplication bijection onto $\bigotimes_{r=0}^2 \cO_{R'}(G)^{(3(j - 1) + r + 1)}$. Reordering distinct handle factors via the $\triangleright_1$-braiding $\sigma^{\pm 1}$ therefore embeds $\cB_{R'} \hookrightarrow \widetilde{\cB}_{R'}$ as a unital $R'$-subalgebra via $\iota_{j, s}^{\cB}(f) \mapsto \jmath_{j, s}(f)$ with right $\cB_{R'}$-module isomorphism and retraction
\[
\cO_{\mathrm{ref}} \otimes_{R'} \cB_{R'} \;\xrightarrow{\;\;\sim\;\;}\; \widetilde{\cB}_{R'}, \qquad
\epsilon_{\cO_{R'}(G)}^{\otimes g} \otimes \mathrm{id}_{\cB_{R'}} \colon \widetilde{\cB}_{R'} \;\twoheadrightarrow\; \cB_{R'},
\]
yielding the direct-sum decomposition \eqref{eq:tilde-P-split} compatibly with base change along $R' \to \mathbb{C}_{\hat{\varepsilon}_p}$.
\end{proof}

\begin{lemma}\label{lem:frt-filtration}
The algebra $\widetilde{\cB}_{R'}$ admits an exhausting algebra $\mathbb{N}$-filtration $F_\bullet \widetilde{\cB}_{R'}$ by finite-rank free $R'$-submodules such that $\operatorname{gr}^F \widetilde{\cB}_{R'}$ is a quotient of a $\hat{q}$-commutative polynomial ring
\[
S_{R'} = R'\langle X_1, \dots, X_m \rangle \big/ \bigl(X_u X_v - \hat{q}^{\Gamma_{uv}} X_v X_u : 1 \le u < v \le m\bigr)
\]
with $\Gamma_{uv} \in \mathbb{Z}$, and for a constant $C \ge 1$ the induced filtration on $\cB_{\mathbb{C}(\hat{q})}$ satisfies
\[
F_d \cB_{\mathbb{C}(\hat{q})} = \bigl(F_d \widetilde{\cB}_{R'} \cap \cB_{R'}\bigr) \otimes_{R'} \mathbb{C}(\hat{q}), \qquad
\dim_{\mathbb{C}(\hat{q})}\bigl(F_d \cB_{\mathbb{C}(\hat{q})}\bigr) \le C d^m
\]
for all $d \ge 1$.
\end{lemma}

\begin{proof}
Let $2\rho^\vee = \sum_{\alpha \in \Phi_+} \alpha^\vee \in Q^\vee$ be the sum of the positive coroots, so $\langle 2\rho^\vee, \lambda \rangle \in \mathbb{Z}$ for all $\lambda \in P$ and $\langle 2\rho^\vee, \nu \rangle \in \mathbb{Z}_{\ge 1}$ for all $\nu \in Q_+ \setminus \{0\}$. Set $N_0 = N_{\mathrm{gen}}$ and define $w(x) = -\langle 2\rho^\vee, \mathrm{wt}(e_x) \rangle \in \mathbb{Z}$ for $1 \le x \le N_0$. Write $R_{12}(e_\alpha \otimes e_\beta) = \sum_{i, k} (R_{12})_{ik, \alpha\beta}\, e_i \otimes e_k$. On $V_{\mathrm{gen}} \otimes_{R'} V_{\mathrm{gen}}$, the operator $\mathcal{R} = \Upsilon \circ \Theta^{-1}$ has diagonal part $\hat{q}^{\gamma_{\alpha\beta}} \delta_{i, \alpha}\delta_{k, \beta}$ with $\gamma_{\alpha\beta} = 2 d_{\mathrm{wt}}(\mathrm{wt}(e_\alpha), \mathrm{wt}(e_\beta)) \in \mathbb{Z}$, while every off-diagonal term comes from $U^-_{-\nu} \otimes U^+_\nu$ for some $\nu \in Q_+ \setminus \{0\}$ and therefore shifts weights by $\mathrm{wt}(e_i) = \mathrm{wt}(e_\alpha) - \nu$ and $\mathrm{wt}(e_k) = \mathrm{wt}(e_\beta) + \nu$. Setting $\delta = \langle 2\rho^\vee, \nu \rangle \in \mathbb{Z}_{\ge 1}$, we obtain
\begin{equation}\label{eq:R12-shift}
(R_{12})_{ik, \alpha\beta} \neq 0 \text{ with } (\alpha, \beta) \neq (i, k)
\implies w(\alpha) = w(i) - \delta,\quad w(\beta) = w(k) + \delta
\end{equation}
for some integer $\delta \ge 1$, and equivalently $(R_{12})_{\alpha\beta, jl} \neq 0$ with $(\alpha, \beta) \neq (j, l)$ implies $w(\alpha) = w(j) + \delta$ and $w(\beta) = w(l) - \delta$ for some integer $\delta \ge 1$. Since $R_{12}^{-1}$ has off-diagonal terms in $U^-_{-\nu} \otimes U^+_\nu$ as well and $R_{21}^{-1} = \tau \circ R_{12}^{-1} \circ \tau$ swaps the two tensor factors into $U^+_\nu \otimes U^-_{-\nu}$, every nonzero off-diagonal entry of $R_{21}^{-1}$ satisfies
\begin{equation}\label{eq:R21inv-shift}
(R_{21}^{-1})_{\alpha\beta, jl} \neq 0 \text{ with } (\alpha, \beta) \neq (j, l)
\implies w(\alpha) = w(j) - \delta,\quad w(\beta) = w(l) + \delta
\end{equation}
for some integer $\delta \ge 1$.

Choose positive integers $C_1, C_2, C_3$ exceeding $2 \max_x w(x)^2 + 1$, define
\[
d_0\bigl(T^{(a)}_{xy}\bigr) = 3^{3g - \mathrm{pos}_0(a)}\bigl(w(x) + C_1\bigr) + 3^{3g - \mathrm{pos}_1(a)}\bigl(C_1 - w(y)\bigr),
\]
and assign to each generator $T^{(a)}_{xy}$ for $1 \le a \le 3g$ and $1 \le x, y \le N_0$ the four-tuple $\mathbf{d} = (d_0, d_1, d_2, d_3)$ given by
\[
\mathbf{d}\bigl(T^{(a)}_{xy}\bigr) = \Bigl(d_0\bigl(T^{(a)}_{xy}\bigr),\;\; C_2 - w(x)^2,\;\; C_3 + w(x) w(y),\;\; C_2 - w(y)^2\Bigr) \in \mathbb{N}^4_{\mathrm{lex}}.
\]
Select an integer $K > 2 \max_{a, x, y, r} d_r\bigl(T^{(a)}_{xy}\bigr) + 1$ so that addition of two four-tuples in $\{0, \dots, \max d_r\}^4$ compares lexicographically in the same way as the single positive integer weight
\[
\deg\bigl(T^{(a)}_{xy}\bigr) = \sum_{r=0}^3 K^{3 - r} d_r\bigl(T^{(a)}_{xy}\bigr) \in \mathbb{Z}_{>0},
\]
and define $F_d \widetilde{\cB}_{R'} \subset \widetilde{\cB}_{R'}$ to be the $R'$-span of all monomials $T^{(a_1)}_{x_1 y_1} \cdots T^{(a_q)}_{x_q y_q}$ of total weight $\sum_{s=1}^q \deg\bigl(T^{(a_s)}_{x_s y_s}\bigr) \le d$. Because $\widetilde{\cB}_{R'} = \cO_{R'}(G)^{\otimes_{R'} 3g}$ is a free $R'$-module over the principal ideal domain $R'$, each finitely generated $R'$-submodule $F_d \widetilde{\cB}_{R'}$ is a free $R'$-module of finite rank, and $F_\bullet \widetilde{\cB}_{R'}$ is an exhausting algebra $\mathbb{N}$-filtration on $\widetilde{\cB}_{R'}$.

For $d_{a, xy} = \deg\bigl(T^{(a)}_{xy}\bigr)$, we verify that the graded cosets $\bar{T}^{(a)}_{ij} = T^{(a)}_{ij} + F_{d_{a, ij} - 1}\widetilde{\cB}_{R'}$ and $\bar{T}^{(b)}_{kl} = T^{(b)}_{kl} + F_{d_{b, kl} - 1}\widetilde{\cB}_{R'}$ skew-commute up to an integer power of $\hat{q}$ in $\operatorname{gr}^F \widetilde{\cB}_{R'}$. Since $\bigl(T^{(b)}_2 T^{(a)}_1\bigr)_{ik, \alpha\beta} = T^{(b)}_{k\beta} T^{(a)}_{i\alpha}$ in $\End(V_{\mathrm{gen}}^{\otimes 2}) \otimes_{R'} \widetilde{\cB}_{R'}$, consider $1 \le a < b \le 3g$ in \eqref{eq:two-boundary-cross}. When $\mathrm{h}(a) = \mathrm{h}(b)$, one has $\mathrm{pos}_1(a) > \mathrm{pos}_1(b)$, and setting $\varepsilon_{a, b} = 1$ if $\mathrm{pos}_0(a) < \mathrm{pos}_0(b)$ and $\varepsilon_{a, b} = -1$ if $\mathrm{pos}_0(a) > \mathrm{pos}_0(b)$, expanding the $(e_i \otimes e_k, e_j \otimes e_l)$ entry gives
\[
\hat{q}^{\varepsilon_{a, b}\gamma_{ik}} T^{(a)}_{ij} T^{(b)}_{kl} + \sum_{(\alpha, \beta) \neq (i, k)} R_{\mathrm{row}}(a, b)_{ik, \alpha\beta}\, T^{(a)}_{\alpha j} T^{(b)}_{\beta l}
= \hat{q}^{-\gamma_{jl}} T^{(b)}_{kl} T^{(a)}_{ij} + \sum_{(\alpha, \beta) \neq (j, l)} T^{(b)}_{k\beta}\, T^{(a)}_{i\alpha}\, (R_{21}^{-1})_{\alpha\beta, jl},
\]
where \eqref{eq:R12-shift} and \eqref{eq:R21inv-shift} change $d_0$ on the left off-diagonal sum by $-\varepsilon_{a, b}\bigl(3^{3g - \mathrm{pos}_0(a)} - 3^{3g - \mathrm{pos}_0(b)}\bigr)\delta_1 < 0$ and \eqref{eq:R21inv-shift} changes $d_0$ on the right off-diagonal sum by $+\bigl(3^{3g - \mathrm{pos}_1(a)} - 3^{3g - \mathrm{pos}_1(b)}\bigr)\delta_2 < 0$. When $\mathrm{h}(a) < \mathrm{h}(b)$, one has $\mathrm{pos}_1(a) < \mathrm{pos}_1(b)$, $R_{\mathrm{row}}(a, b) = I$, and $R_{\mathrm{col}}(a, b) = R_{12}$, so
\[
T^{(a)}_{ij} T^{(b)}_{kl}
= \hat{q}^{\gamma_{jl}} T^{(b)}_{kl} T^{(a)}_{ij} + \sum_{(\alpha, \beta) \neq (j, l)} T^{(b)}_{k\beta}\, T^{(a)}_{i\alpha}\, (R_{12})_{\alpha\beta, jl},
\]
where $w(\alpha) = w(j) + \delta_2$ and $w(\beta) = w(l) - \delta_2$ with $\delta_2 \ge 1$ change $d_0$ on the off-diagonal sum by $-\bigl(3^{3g - \mathrm{pos}_1(a)} - 3^{3g - \mathrm{pos}_1(b)}\bigr)\delta_2 < 0$. Since $\hat{q} \in (R')^\times$, $\bar{T}^{(a)}_{ij}$ and $\bar{T}^{(b)}_{kl}$ skew-commute in $\operatorname{gr}^F \widetilde{\cB}_{R'}$ whenever $a < b$.

For $a = b$, consider any unordered pair $\{T^{(a)}_{ij}, T^{(a)}_{kl}\}$, oriented without loss of generality so that either $w(k) > w(i)$, or $w(k) = w(i)$ and $w(j) \ge w(l)$. Expanding the $(e_i \otimes e_k, e_j \otimes e_l)$ entry of \eqref{eq:single-edge-FRT} gives
\[
\hat{q}^{\gamma_{ik}} T^{(a)}_{ij} T^{(a)}_{kl} + \sum_{(\alpha, \beta) \neq (i, k)} (R_{12})_{ik, \alpha\beta}\, T^{(a)}_{\alpha j} T^{(a)}_{\beta l}
= \hat{q}^{\gamma_{jl}} T^{(a)}_{kl} T^{(a)}_{ij} + \sum_{(\alpha, \beta) \neq (j, l)} T^{(a)}_{k\beta} T^{(a)}_{i\alpha}\, (R_{12})_{\alpha\beta, jl}.
\]
Because $w(\alpha) + w(\beta) = w(i) + w(k)$ on the left and $w(\alpha) + w(\beta) = w(j) + w(l)$ on the right, every term has identical $d_0$-value. On the left-hand off-diagonal sum, $w(\alpha) = w(i) - \delta_1$ and $w(\beta) = w(k) + \delta_1$ with $\delta_1 \ge 1$ yield
\[
w(\alpha)^2 + w(\beta)^2 = w(i)^2 + w(k)^2 + 2\delta_1\bigl(w(k) - w(i) + \delta_1\bigr) > w(i)^2 + w(k)^2
\]
since $w(k) \ge w(i)$, strictly decreasing $d_1$. On the right-hand off-diagonal sum, the row indices $i, k$ are unchanged so $d_1$ is conserved, while $w(\alpha) = w(j) + \delta_2$ and $w(\beta) = w(l) - \delta_2$ with $\delta_2 \ge 1$ give
\[
w(i) w(\alpha) + w(k) w(\beta) = w(i) w(j) + w(k) w(l) - \delta_2\bigl(w(k) - w(i)\bigr).
\]
When $w(k) > w(i)$, this strictly decreases $d_2$. When $w(k) = w(i)$ and $w(j) \ge w(l)$, $d_2$ is conserved while
\[
w(\alpha)^2 + w(\beta)^2 = w(j)^2 + w(l)^2 + 2\delta_2\bigl(w(j) - w(l) + \delta_2\bigr) > w(j)^2 + w(l)^2
\]
strictly decreases $d_3$. Ordering the $m = 3g N_0^2$ generators as $X_1, \dots, X_m$ and using $\hat{q} \in (R')^\times$ shows that $\operatorname{gr}^F \widetilde{\cB}_{R'}$ is a quotient of the $\hat{q}$-commutative polynomial ring $S_{R'}$ in $m$ generators of degree at least $1$. Setting $\widetilde{\cB}_{\mathbb{C}(\hat{q})} = \widetilde{\cB}_{R'} \otimes_{R'} \mathbb{C}(\hat{q})$ and $F_d \widetilde{\cB}_{\mathbb{C}(\hat{q})} = \bigl(F_d \widetilde{\cB}_{R'}\bigr) \otimes_{R'} \mathbb{C}(\hat{q})$, localization commutes with finite intersections to give $F_d \cB_{\mathbb{C}(\hat{q})} = F_d \widetilde{\cB}_{\mathbb{C}(\hat{q})} \cap \cB_{\mathbb{C}(\hat{q})} = \bigl(F_d \widetilde{\cB}_{R'} \cap \cB_{R'}\bigr) \otimes_{R'} \mathbb{C}(\hat{q})$, and $\bigoplus_{e=0}^d \operatorname{gr}^F_e \widetilde{\cB}_{\mathbb{C}(\hat{q})}$ is spanned by ordered monomials $X_1^{r_1} \cdots X_m^{r_m}$ with $\sum_{u=1}^m r_u \deg(X_u) \le d$, hence with $\sum_{u=1}^m r_u \le d$, so for all $d \ge 1$ we obtain
\[
\dim_{\mathbb{C}(\hat{q})}\bigl(F_d \cB_{\mathbb{C}(\hat{q})}\bigr)
\le \dim_{\mathbb{C}(\hat{q})}\bigl(F_d \widetilde{\cB}_{\mathbb{C}(\hat{q})}\bigr)
\le \binom{d + m}{m} \le C d^m.
\]
\end{proof}

\begin{proposition}\label{prop:generic-freeness}
\leavevmode
\begin{enumerate}
\item[\rm(i)] There exists a nonzero element $h(\hat{q}) \in R'$ such that $\widetilde{\cP}_{R'}\bigl[h(\hat{q})^{-1}\bigr]$ is a free $R'\bigl[h(\hat{q})^{-1}\bigr]$-module and $\cP_{R'}\bigl[h(\hat{q})^{-1}\bigr]$ is projective and $R'\bigl[h(\hat{q})^{-1}\bigr]$-torsion-free.
\item[\rm(ii)] Every nonzero element $a \in \cA^{\mathrm{GJS}}_{\mathbb{C}(\hat{q})}(\Sigma_g, G)$ admits a nonzero multiplier $d_1(\hat{q}) \in R'$, a lift $\tilde{a} \in (\cB_{R'})^{U_{R'}^{\mathrm{lus}}(\mathfrak{g})} \setminus J_{\mathbb{C}(\hat{q})}$ of $d_1(\hat{q}) a$, and an integer $P_1(a) > M(G)$ such that $\tilde{a}(\hat{\varepsilon}_p) + J_{\varepsilon_p} \neq 0$ in $\cP_{\varepsilon_p}$ for every prime $p > P_1(a)$ and every primitive $p$-th root of unity $\hat{\varepsilon}_p \in \mathbb{C}^\times$, where $\varepsilon_p = \hat{\varepsilon}_p^{2 d_{\mathrm{wt}}}$.
\end{enumerate}
\end{proposition}

\begin{proof}
Let $F_\bullet \widetilde{\cB}_{R'}$ and $S_{R'}$ be as in Lemma~\ref{lem:frt-filtration}, and equip $\widetilde{\cP}_{R'} = \widetilde{\cB}_{R'} / \widetilde{\cB}_{R'} \mu_{R'}(I_{1, R'})$ with the quotient filtration $F_d \widetilde{\cP}_{R'}$, so that $\mathcal{N} = \operatorname{gr}^F \widetilde{\cP}_{R'}$ is a cyclic left $S_{R'}$-module. Because $\hat{q} \in (R')^\times$, the opposite ring $S_{R'}^{\mathrm{op}}$ is obtained from the commutative Noetherian principal ideal domain $R'$ by $m$ successive Ore extensions $S_k^{\mathrm{op}} = S_{k-1}^{\mathrm{op}}[X_k; \tau_k]$ with $R'$-algebra automorphisms $\tau_k(X_u) = \hat{q}^{\Gamma_{uk}} X_u$ for $1 \le u < k$ and zero derivations. By Irving's generic flatness theorem for iterated Ore extensions \cite[Def., p.~263, Thm.~1, p.~270]{Irv79}, whose generic flatness property on p.~263 is freeness after simple localization, there exists a nonzero element $h(\hat{q}) \in R'$ such that the finitely generated right $S_{R'}^{\mathrm{op}}$-module $\mathcal{N}$ localizes to a free $R'[h^{-1}]$-module $\mathcal{N}[h^{-1}] = \bigoplus_{d \ge 0} (\operatorname{gr}^F_d \widetilde{\cP}_{R'})[h^{-1}]$. Because $R'[h^{-1}]$ is a principal ideal domain, every direct summand $(\operatorname{gr}^F_d \widetilde{\cP}_{R'})[h^{-1}]$ of $\mathcal{N}[h^{-1}]$ is free over $R'[h^{-1}]$, splitting the filtration step by step so that
\[
\widetilde{\cP}_{R'}[h^{-1}] \cong \bigoplus_{d \ge 0} \bigl(\operatorname{gr}^F_d \widetilde{\cP}_{R'}\bigr)[h^{-1}]
\]
is a free $R'[h^{-1}]$-module, and its direct summand $\cP_{R'}[h^{-1}]$ in \eqref{eq:tilde-P-split} is likewise free, hence projective and $R'[h^{-1}]$-torsion-free. This proves~(i).

For~(ii), let $0 \neq a \in \cA^{\mathrm{GJS}}_{\mathbb{C}(\hat{q})}(\Sigma_g, G) = (\cP_{\mathbb{C}(\hat{q})})^{U_{\mathbb{C}(\hat{q})}(\mathfrak{g})}$, and choose any preimage $x \in \cB_{\mathbb{C}(\hat{q})}$ of $a$ under $\cB_{\mathbb{C}(\hat{q})} \twoheadrightarrow \cP_{\mathbb{C}(\hat{q})}$. Because $\cB_{\mathbb{C}(\hat{q})}$ is a locally finite integrable type-$1$ $U_{\mathbb{C}(\hat{q})}(\mathfrak{g})$-module, the cyclic submodule $W = U_{\mathbb{C}(\hat{q})}(\mathfrak{g}) \cdot x \subset \cB_{\mathbb{C}(\hat{q})}$ is finite-dimensional, so complete reducibility of finite-dimensional integrable $U_{\mathbb{C}(\hat{q})}(\mathfrak{g})$-modules \cite[Thm.~6.2.2, Prop.~6.3.6]{Lus93} splits $W \twoheadrightarrow \mathbb{C}(\hat{q}) \cdot a$ and produces an invariant lift
\[
\hat{a} \in W^{U_{\mathbb{C}(\hat{q})}(\mathfrak{g})} \subseteq (\cB_{\mathbb{C}(\hat{q})})^{U_{\mathbb{C}(\hat{q})}(\mathfrak{g})} = \bigl(\cB_{R'} \otimes_{R'} \mathbb{C}(\hat{q})\bigr)^{U_{\mathbb{C}(\hat{q})}(\mathfrak{g})}.
\]
Clearing a denominator $d_1(\hat{q}) \in R' \setminus \{0\}$ yields $\tilde{a} = d_1(\hat{q}) \hat{a} \in \cB_{R'} \setminus J_{\mathbb{C}(\hat{q})}$. Since $U_{\mathbb{C}(\hat{q})}(\mathfrak{g}) = U_{R'}^{\mathrm{lus}}(\mathfrak{g}) \otimes_{R'} \mathbb{C}(\hat{q})$ and $\cB_{R'}$ is $R'$-torsion-free, $u \triangleright \tilde{a} = \epsilon(u)\tilde{a}$ holds in $\cB_{R'}$ for all $u \in U_{R'}^{\mathrm{lus}}(\mathfrak{g})$, giving
\[
\tilde{a} = d_1(\hat{q}) \hat{a} \in (\cB_{R'})^{U_{R'}^{\mathrm{lus}}(\mathfrak{g})} \setminus J_{\mathbb{C}(\hat{q})}.
\]
Because $\tilde{a} \notin J_{\mathbb{C}(\hat{q})}$, its image $\bar{a}$ in $\cP_{R'}[h(\hat{q})^{-1}] \hookrightarrow \widetilde{\cP}_{R'}[h(\hat{q})^{-1}]$ is nonzero. In a free $R'[h(\hat{q})^{-1}]$-basis $\{e_\alpha\}$ of $\widetilde{\cP}_{R'}[h(\hat{q})^{-1}]$, expand $\bar{a} = \sum_{j=1}^r c_j(\hat{q}) e_j$ with $c_1(\hat{q}) \neq 0$; there are only finitely many roots of unity where $h_0(\hat{q})$ or a $\mathbb{C}[\hat{q}^{\pm 1}]$-numerator of $h(\hat{q})$ or $c_1(\hat{q})$ vanishes. Hence there exists $P_1(a) > M(G)$ such that for every prime $p > P_1(a)$ and every primitive $p$-th root of unity $\hat{\varepsilon}_p \in \mathbb{C}^\times$, one has $\bar{a}(\hat{\varepsilon}_p) \neq 0$ in $\widetilde{\cP}_{R'} \otimes_{R'} \mathbb{C}_{\hat{\varepsilon}_p}$, which by the direct-sum decomposition \eqref{eq:tilde-P-split} implies $\tilde{a}(\hat{\varepsilon}_p) + J_{\varepsilon_p} \neq 0$ in $\cP_{\varepsilon_p}$.
\end{proof}

\subsection{Proofs of Theorem~C(i) and Theorem~A}\label{subsec:generic-ore-proof}

We now deduce the generic and integral Ore domain theorems from Theorem~\ref{thm:root-of-unity-main}, Lemma~\ref{lem:frt-filtration}, and Proposition~\ref{prop:generic-freeness} for the quantized character variety algebra
\[
\cA^{\mathrm{GJS}}_{\mathbb{C}(\hat{q})}(\Sigma_g, G) = \Bigl(\cB_{\mathbb{C}(\hat{q})} \big/ \cB_{\mathbb{C}(\hat{q})} \mu_{\hat{q}}(I_{1, \mathbb{C}(\hat{q})})\Bigr)^{U_{\mathbb{C}(\hat{q})}(\mathfrak{g})}
\]
and for higher-rank closed-surface skein algebras.

\begin{theorem}\label{thm:generic-ore}
For every connected, simply connected, semisimple complex algebraic group $G$ and every closed, connected, oriented surface $\Sigma_g$ of genus $g \ge 2$, the generic quantized character variety algebra $\cA^{\mathrm{GJS}}_{\mathbb{C}(\hat{q})}(\Sigma_g, G)$ is a two-sided Ore domain of finite Gelfand--Kirillov dimension.
\end{theorem}

\begin{proof}
If $G = \{1\}$, then $\cB_{\mathbb{C}(\hat{q})} = \mathbb{C}(\hat{q})$ and $I_{1, \mathbb{C}(\hat{q})} = 0$ give $\cA^{\mathrm{GJS}}_{\mathbb{C}(\hat{q})}(\Sigma_g, G) = \mathbb{C}(\hat{q})$ of Gelfand--Kirillov dimension $0$; assume henceforth that $G$ is nontrivial and set $D_{\hat{q}} = \cA^{\mathrm{GJS}}_{\mathbb{C}(\hat{q})}(\Sigma_g, G)$. As in \eqref{eq:qmm-commutation}, the quantum moment map axiom for $\mu_{\hat{q}} \colon \cO_{\mathbb{C}(\hat{q})}^{\mathrm{RE}}(G) \to \cB_{\mathbb{C}(\hat{q})}$ implies $J_{\mathbb{C}(\hat{q})} \cdot s \subseteq J_{\mathbb{C}(\hat{q})}$ whenever $s + J_{\mathbb{C}(\hat{q})} \in D_{\hat{q}}$ \cite[Thms.~1.1, 4.3, \S 5.2, Thm.~5.4]{BBJ18b}, \cite[Def.~3.8, Prop.~3.13]{GJS25}; because every element of $D_{\hat{q}}$ lifts to $(\cB_{\mathbb{C}(\hat{q})})^{U_{\mathbb{C}(\hat{q})}(\mathfrak{g})}$ by the cyclic semisimplicity argument of Proposition~\ref{prop:generic-freeness}(ii), the quotient map $\pi_{\hat{q}} \colon (\cB_{\mathbb{C}(\hat{q})})^{U_{\mathbb{C}(\hat{q})}(\mathfrak{g})} \twoheadrightarrow D_{\hat{q}}$ is a surjective $\mathbb{C}(\hat{q})$-algebra homomorphism with two-sided ideal kernel $J_{\mathbb{C}(\hat{q})} \cap (\cB_{\mathbb{C}(\hat{q})})^{U_{\mathbb{C}(\hat{q})}(\mathfrak{g})}$.

Let $0 \neq a, b \in D_{\hat{q}}$. By Proposition~\ref{prop:generic-freeness}(ii), there exist nonzero elements $d_1(\hat{q}), d_2(\hat{q}) \in R'$, lifts $\tilde{a}, \tilde{b} \in (\cB_{R'})^{U_{R'}^{\mathrm{lus}}(\mathfrak{g})} \setminus J_{\mathbb{C}(\hat{q})}$ of $d_1(\hat{q}) a$ and $d_2(\hat{q}) b$, and integers $P_1(a), P_1(b) > M(G)$ such that $\bar{a}_p = \tilde{a}(\hat{\varepsilon}_p) + J_{\varepsilon_p} \neq 0$ and $\bar{b}_p = \tilde{b}(\hat{\varepsilon}_p) + J_{\varepsilon_p} \neq 0$ in $\cP_{\varepsilon_p}$ for all primes $p > \max\bigl(P_1(a), P_1(b)\bigr)$ and any primitive $p$-th root of unity $\hat{\varepsilon}_p$. Let $h(\hat{q}) \in R' \setminus \{0\}$ be the element of Proposition~\ref{prop:generic-freeness}(i), let $M_G \ge 1$ be the genus-independent integer of Theorem~\ref{thm:root-of-unity-main}, and choose a prime $p > \max\bigl(P_1(a), P_1(b), M_G\bigr)$ together with a primitive $p$-th root of unity $\hat{\varepsilon}_p$ such that $h(\hat{\varepsilon}_p) \neq 0$.

Because $\tilde{a}, \tilde{b} \in (\cB_{R'})^{U_{R'}^{\mathrm{lus}}(\mathfrak{g})}$ and $U_{R'}^{\mathrm{lus}}(\mathfrak{g}) \otimes_{R'} \mathbb{C}_{\hat{\varepsilon}_p} \twoheadrightarrow U_{\varepsilon_p}^{\mathrm{lus}}(\mathfrak{g})$, their specializations $\bar{a}_p$ and $\bar{b}_p$ lie in $(\cP_{\varepsilon_p})^{U_{\varepsilon_p}^{\mathrm{lus}}(\mathfrak{g})} = \Gamma\bigl(Y_0, \cA^{\mathrm{GJS}}_{\varepsilon_p}(\Sigma_g, G)\bigr)$, and the image of $\tilde{a}\tilde{b}$ in $\cP_{\varepsilon_p}$ is the product $\bar{a}_p \cdot \bar{b}_p$ in $\Gamma\bigl(Y_0, \cA^{\mathrm{GJS}}_{\varepsilon_p}(\Sigma_g, G)\bigr)$. By Theorem~\ref{thm:root-of-unity-main}, $\Gamma\bigl(Y_0, \cA^{\mathrm{GJS}}_{\varepsilon_p}(\Sigma_g, G)\bigr)$ embeds into the central division algebra $\cD_{K, \varepsilon_p}$ and is a domain, so $\bar{a}_p \cdot \bar{b}_p \neq 0$ in $\cP_{\varepsilon_p}$. Since $h(\hat{\varepsilon}_p) \neq 0$, this implies that $\tilde{a}\tilde{b} + J_{R'} \neq 0$ in $\cP_{R'}\bigl[h(\hat{q})^{-1}\bigr]$. Because $\cP_{R'}\bigl[h(\hat{q})^{-1}\bigr]$ is $R'\bigl[h(\hat{q})^{-1}\bigr]$-torsion-free by Proposition~\ref{prop:generic-freeness}(i), $\tilde{a}\tilde{b} + J_{R'}$ remains nonzero in $\cP_{R'}\bigl[h(\hat{q})^{-1}\bigr] \otimes_{R'[h^{-1}]} \mathbb{C}(\hat{q}) = \cP_{\mathbb{C}(\hat{q})}$. As $\tilde{a}\tilde{b}$ represents $d_1(\hat{q}) d_2(\hat{q})(ab)$ with $d_1(\hat{q}) d_2(\hat{q}) \neq 0$, we obtain $ab \neq 0$ in $D_{\hat{q}}$, so $D_{\hat{q}}$ is a domain.

Equip $(\cB_{\mathbb{C}(\hat{q})})^{U_{\mathbb{C}(\hat{q})}(\mathfrak{g})}$ with the subalgebra filtration $F_d \cB_{\mathbb{C}(\hat{q})} \cap (\cB_{\mathbb{C}(\hat{q})})^{U_{\mathbb{C}(\hat{q})}(\mathfrak{g})}$ from Lemma~\ref{lem:frt-filtration}, and equip $D_{\hat{q}}$ with the image filtration
\[
F_d D_{\hat{q}} = \pi_{\hat{q}}\Bigl(F_d \cB_{\mathbb{C}(\hat{q})} \cap (\cB_{\mathbb{C}(\hat{q})})^{U_{\mathbb{C}(\hat{q})}(\mathfrak{g})}\Bigr) \subseteq \bigl(F_d \cB_{\mathbb{C}(\hat{q})} + J_{\mathbb{C}(\hat{q})}\bigr) \big/ J_{\mathbb{C}(\hat{q})}.
\]
Because $\pi_{\hat{q}}$ is a surjective algebra homomorphism, $F_\bullet D_{\hat{q}}$ is an exhausting algebra $\mathbb{N}$-filtration on $D_{\hat{q}}$ satisfying $F_{d_1} D_{\hat{q}} \cdot F_{d_2} D_{\hat{q}} \subseteq F_{d_1 + d_2} D_{\hat{q}}$ and $\dim_{\mathbb{C}(\hat{q})}(F_d D_{\hat{q}}) \le \dim_{\mathbb{C}(\hat{q})}(F_d \cB_{\mathbb{C}(\hat{q})}) \le C d^m$ for all $d \ge 1$. For any finite-dimensional subspace $V \subset D_{\hat{q}}$, choosing $d_0 \ge 1$ with $V \subseteq F_{d_0} D_{\hat{q}}$ gives $V^L \subseteq F_{L d_0} D_{\hat{q}}$ and $\dim_{\mathbb{C}(\hat{q})}(V^L) \le C (L d_0)^m$ for all $L \ge 1$, so $\GKdim(D_{\hat{q}}) \le m < \infty$ \cite[8.1.11]{MR01}. Since every domain of finite Gelfand--Kirillov dimension over a field is a left and right Ore domain \cite[Cor.~8.1.21]{MR01}, $D_{\hat{q}}$ is a two-sided Ore domain. This proves Theorem~C{\rm(i)}.
\end{proof}

Recall the parameter conventions $q = \hat{q}^{2 d_{\mathrm{wt}}}$, $R_G = R\bigl[\hat{q}^{\pm 1}, \delta_G(\hat{q})^{-1}\bigr]$, and $R_G^\circ \subset R_G$ from Section~\ref{subsec:main-results}.

\begin{corollary}\label{cor:skein-ore}
Let $\Sigma_g$ be a closed, connected, oriented surface of genus $g \ge 2$.
\begin{enumerate}
\item[\rm(i)] For every integer $n \ge 2$ and each field $F \in \bigl\{\mathbb{Q}(q^{1/n}), \mathbb{Q}(\hat{q}), \mathbb{C}(q^{1/n}), \mathbb{C}(\hat{q})\bigr\}$, the closed-surface $\SL_n$-skein algebra $\cS_F(\Sigma_g, \SL_n)$ is a two-sided Ore domain.
\item[\rm(ii)] For each $G \in \{\SL_3, \Sp_4, G_2\}$ and every integral domain $R$ of characteristic zero, both spider skein algebras $\cS_{R_G^\circ}(\Sigma_g, G)$ and $\cS_{R_G}(\Sigma_g, G)$ are two-sided Ore domains.
\end{enumerate}
\end{corollary}

\begin{proof}
For any $n \ge 2$ and each field $F \in \bigl\{\mathbb{Q}(q^{1/n}), \mathbb{Q}(\hat{q}), \mathbb{C}(q^{1/n}), \mathbb{C}(\hat{q})\bigr\}$, both $q^{1/n}$ and $[1]_q, \dots, [n]_q$ are invertible in $F$; transporting Poudel's $(-1)^{n - 1}$-twisted comparison theorems \cite[\S 2.1, \S 3, Thms.~6.5, 6.6, 7.1, 7.2, Cors.~7.1, 7.2]{Pou25} across the parameter-independent spin-structure isomorphism $\tau_{\mathfrak{s}}$ of Section~\ref{subsec:unicity-proof} when $n$ is even identifies the untwisted closed-surface $\SL_n$-web skein algebra $\cS_F(\Sigma_g, \SL_n)$ of \cite[\S 1.2, Thm.~1, Prop.~3, \S 3.1]{Sik05} with the untwisted combinatorial Cautis--Kamnitzer--Morrison spider skein algebra \cite[\S 2.2, Cor.~6.2.3]{CKM14} over $F$, and, after base change to an extension containing $\hat{\omega}$ with $\hat{\omega}^{2n} = q^{1/n}$, directly for odd $n$ and via $\tau_{\mathfrak{s}}$ for even $n$ with L\^e--Sikora's $(-1)^{n - 1}$-twisted closed-surface $\SL_n$-skein algebra \cite[\S\S 3--4]{LS24}. Because the defining closed-surface skein relations have coefficients in $\mathbb{Z}\bigl[q^{\pm 1/n}, ([n]_q!)^{-1}\bigr] \subset \mathbb{Q}(q^{1/n}) \subseteq F$ \cite[\S 1.2, Thm.~1, \S 3.1]{Sik05}, \cite[\S 2.1, \S 3]{Pou25}, right-exactness of tensor products yields canonical isomorphisms $\cS_F(\Sigma_g, \SL_n) \otimes_F E \xrightarrow{\sim} \cS_E(\Sigma_g, \SL_n)$ for every field extension $F \hookrightarrow E$, and faithful flatness of field extensions gives base-change embeddings
\[
\cS_{\mathbb{Q}(q^{1/n})}(\Sigma_g, \SL_n) \hookrightarrow \cS_{\mathbb{Q}(\hat{q})}(\Sigma_g, \SL_n) \hookrightarrow \cS_{\mathbb{C}(\hat{q})}(\Sigma_g, \SL_n), \qquad
\cS_{\mathbb{C}(q^{1/n})}(\Sigma_g, \SL_n) \hookrightarrow \cS_{\mathbb{C}(\hat{q})}(\Sigma_g, \SL_n).
\]

For any nontrivial connected, simply connected, semisimple group $G$, let $\mathcal{V}_{\mathbb{C}(\hat{q})}(G)$ be the full untwisted ribbon subcategory of $\Rep^{\mathrm{int}}\bigl(U_{\mathbb{C}(\hat{q})}(\mathfrak{g})\bigr)$ monoidally generated by the fundamental representations of $G$ and their duals; by semisimplicity \cite[Thm.~6.2.2, Cor.~6.2.3, Prop.~6.3.6]{Lus93} identifying its Cauchy completion with $\Rep^{\mathrm{fd}}\bigl(U_{\mathbb{C}(\hat{q})}(\mathfrak{g})\bigr)$, additive Karoubi invariance \cite[Prop.~3.26]{Coo23} gives $\mathrm{Free}\bigl(\mathcal{V}_{\mathbb{C}(\hat{q})}(G)\bigr) \simeq \mathrm{Free}\bigl(\Rep^{\mathrm{fd}}(U_{\mathbb{C}(\hat{q})}(\mathfrak{g}))\bigr) \simeq \Rep^{\mathrm{int}}\bigl(U_{\mathbb{C}(\hat{q})}(\mathfrak{g})\bigr)$ with exact invariants $(-)^{U_{\mathbb{C}(\hat{q})}(\mathfrak{g})}$, so after ribbon strictification \cite[Thm.~3.27]{Coo23}, \cite[Thm.~5.14]{BBJ18a}, \cite[Thms.~5.3, 5.4]{BBJ18b}, and \cite[Prop.~3.13, \S 4.4]{GJS25} identify $\End_{\mathrm{Sk}_{\mathcal{V}_{\mathbb{C}(\hat{q})}(G)}(\Sigma_g)}(\emptyset_{\Sigma_g}) \xrightarrow{\sim} \cA^{\mathrm{GJS}}_{\mathbb{C}(\hat{q})}(\Sigma_g, G)$. Whenever a combinatorial disk ribbon spider category is monoidally equivalent to $\mathcal{V}_{\mathbb{C}(\hat{q})}(G)$, splitting composite tensor-product strands in $\mathrm{Sk}_{\mathcal{V}_{\mathbb{C}(\hat{q})}(G)}(\Sigma_g)$ into parallel generating fundamental strands and replacing each coupon inside a small enclosing $3$-ball by its disk-spider linear combination defines a two-sided inverse modulo the $3$-ball relations of \cite[Def.~1.9]{Coo23} to the natural map from the closed-surface spider skein algebra. Taking $G = \SL_n$, the disk spider equivalence of \cite[Thms.~3.3.1, 6.2.1, Cor.~6.2.3]{CKM14} thus identifies the untwisted spider skein algebra
\[
\cS_{\mathbb{C}(\hat{q})}(\Sigma_g, \SL_n) \;\xrightarrow{\;\;\sim\;\;}\; \End_{\mathrm{Sk}_{\mathcal{V}_{\mathbb{C}(\hat{q})}(\SL_n)}(\Sigma_g)}(\emptyset_{\Sigma_g}) \;\xrightarrow{\;\;\sim\;\;}\; \cA^{\mathrm{GJS}}_{\mathbb{C}(\hat{q})}(\Sigma_g, \SL_n),
\]
which is a domain with filtration growth $\dim_{\mathbb{C}(\hat{q})}(F_d) \le C d^m$ by Theorem~\ref{thm:generic-ore}. For each field $F$ above, $\cS_F(\Sigma_g, \SL_n)$ embeds into $\cS_{\mathbb{C}(\hat{q})}(\Sigma_g, \SL_n)$ as a domain, and for any finite-dimensional $F$-subspace $V \subset \cS_F(\Sigma_g, \SL_n)$ whose image in $\cS_{\mathbb{C}(\hat{q})}(\Sigma_g, \SL_n)$ lies in $F_{d_0}$, the isomorphism $\cS_F(\Sigma_g, \SL_n) \otimes_F \mathbb{C}(\hat{q}) \xrightarrow{\sim} \cS_{\mathbb{C}(\hat{q})}(\Sigma_g, \SL_n)$ gives $\dim_F(V^L) = \dim_{\mathbb{C}(\hat{q})}\bigl((V \otimes_F \mathbb{C}(\hat{q}))^L\bigr) \le C(L d_0)^m$ for all $L \ge 1$. Thus $\GKdim_F\bigl(\cS_F(\Sigma_g, \SL_n)\bigr) \le m < \infty$, so $\cS_F(\Sigma_g, \SL_n)$ is a two-sided Ore domain by \cite[Cor.~8.1.21]{MR01}, proving~{\rm(i)}.

Now let $G \in \{\SL_3, \Sp_4, G_2\}$ and let $R$ be an integral domain of characteristic zero. We first record an explicit free $R_G^\circ$-module basis $\mathfrak{B}_G(\Sigma_g)$ of $\cS_{R_G^\circ}(\Sigma_g, G)$, and hence of $\cS_{R_G}(\Sigma_g, G) \cong \cS_{R_G^\circ}(\Sigma_g, G) \otimes_{R_G^\circ} R_G$, in each of the three cases:
\begin{itemize}
\item For $G = \SL_3$, Sikora--Westbury \cite[Thm.~9.5]{SW07} and Frohman--Sikora \cite[Thm.~2]{FS22} prove that $\cS_{R_{\SL_3}^\circ}(\Sigma_g, \SL_3)$ is free over $R_{\SL_3}^\circ$ with basis $\mathfrak{B}_{\SL_3}(\Sigma_g)$ the equivalence classes of non-elliptic $A_2$-webs on $\Sigma_g$ modulo surface isotopy and flip moves of parallel loops.
\item For $G = \Sp_4$, because $q_{\mathrm{Kup}}^{1/2} = q$ and $q_{\mathrm{Kup}} + 1 = q [2]_q$ are units in $R_{\Sp_4}^\circ$, on $B_2$-web diagrams on $\Sigma_g$ modulo surface isotopy and loop-switch moves on parallel vertexless single and double loops bounding an embedded annulus, the reduction rules $S_1, \dots, S_{18}, C_1, \dots, C_4$ are terminal and globally confluent across both disk and annular overlaps \cite[\S 4]{Kup96}, \cite[Thms.~2.3, 6.2, Prop.~6.3, Cor.~6.4, \S 6.1]{SW07}, while single- and double-strand framing curls evaluate to invertible powers of $q$ and give invariance under balanced first, second, and third Reidemeister and vertex-slide moves \cite[Thm.~9.2(3), Cor.~9.3]{SW07}. Thus $\cS_{R_{\Sp_4}^\circ}(\Sigma_g, \Sp_4)$ is free over $R_{\Sp_4}^\circ$ with basis $\mathfrak{B}_{\Sp_4}(\Sigma_g)$ the equivalence classes of crossingless, internal-double-edge-free irreducible $B_2$-webs on $\Sigma_g$ modulo surface isotopy and loop-switch moves.
\item For $G = G_2$, where $\cS_{R_{G_2}^\circ}(\Sigma_g, G_2)$ is defined by the complete two-strand $G_2$-skein relations of \cite[Def.~1, Prop.~1, Thm.~2]{SY17}, \cite[Defs.~2.2--2.3]{BBH25} in which $[12]_q^{-1} \in R_{G_2}^\circ$ eliminates internal double edges and contractible double-strand loops while retaining essential vertexless double-strand loops \cite[\S 4, \S 6]{Kup96}, \cite[Rem.~2.5, Prop.~2.8]{BBH25}, Beaumont-Gould et~al.\ \cite[Thm.~2.4, Prop.~2.8]{BBH25} prove that $\cS_{R_{G_2}^\circ}(\Sigma_g, G_2)$ is free over $R_{G_2}^\circ$ with basis $\mathfrak{B}_{G_2}(\Sigma_g)$ the equivalence classes of crossingless, internal-double-edge-free, non-elliptic $G_2$-webs on $\Sigma_g$ modulo surface isotopy and loop-switch moves.
\end{itemize}
Given any two nonzero elements $a, b \in \cS_{R_G}(\Sigma_g, G)$, only finitely many elements of $R$ occur in the $\hat{q}$-Laurent numerators of the $R_G$-coefficients of $a$ and $b$ in the basis $\mathfrak{B}_G(\Sigma_g)$; let $R_0 \subseteq R$ be the $\mathbb{Z}$-subalgebra generated by those elements inside $R$, so $F_0 = \Frac(R_0)$ has finite transcendence degree over $\mathbb{Q}$ and embeds into $\mathbb{C}$. Because $\delta_G(\hat{q}) \in \mathbb{Z}[\hat{q}^{\pm 1}] \setminus \{0\}$ is invertible in $F_0(\hat{q})$ and $\mathbb{C}(\hat{q})$, setting $\cS^{\mathrm{sp}}_E(\Sigma_g, G) = \cS_{(R_0)_G}(\Sigma_g, G) \otimes_{(R_0)_G} E$ for $E \in \bigl\{F_0(\hat{q}), \mathbb{C}(\hat{q})\bigr\}$, freeness of $\mathfrak{B}_G(\Sigma_g)$ over $(R_0)_G = R_0\bigl[\hat{q}^{\pm 1}, \delta_G(\hat{q})^{-1}\bigr]$ and $R_G$ yields embeddings $\cS_{(R_0)_G}(\Sigma_g, G) \hookrightarrow \cS_{R_G}(\Sigma_g, G)$ and
\[
\cS_{(R_0)_G}(\Sigma_g, G) \hookrightarrow \cS^{\mathrm{sp}}_{F_0(\hat{q})}(\Sigma_g, G) \hookrightarrow \cS^{\mathrm{sp}}_{\mathbb{C}(\hat{q})}(\Sigma_g, G).
\]

At $q_{\mathrm{Kup}} = q^2$, the positive crossing of \cite[\S 5]{Kup96} and \cite[\S\S 5--6, \S 9]{SW07} evaluates to the mirror braiding $\sigma = \beta^{-1}$, whereas those of \cite[\S 1.4]{Sik05}, \cite[\S 3, eq.~(3)]{FS22} at $q_{\mathrm{Kup}} = q^{-2}$, \cite[Thm.~2, \S 5]{SY17}, and \cite[Def.~2.2]{BBH25} evaluate to $\beta$. For $G = G_2$, where $[12]_q \in \mathbb{C}(\hat{q})^\times$, the double-strand vertices and crossings reduce inside embedded $3$-balls via the idempotent projector $V(\varpi_1)^{\otimes 2} \twoheadrightarrow V(\varpi_2) \hookrightarrow V(\varpi_1)^{\otimes 2}$ to single-strand $G_2$-webs \cite[Def.~1, Prop.~1, Thms.~1--2, \S\S 5--6]{SY17}, \cite[Defs.~2.2--2.3, Rem.~2.5]{BBH25}. By the same $3$-ball coupon replacement on $\Sigma_g$ \cite[Def.~1.9, Prop.~3.26]{Coo23}, the rank-$2$ disk ribbon spider equivalences of \cite[Thms.~1.1, 2.1, \S 3]{Kup94}, \cite[\S 4, \S 5, Thm.~5.1, \S\S 6.1--6.2, Thms.~6.1, 6.10]{Kup96}, and \cite[Thms.~1--2, \S 5]{SY17} identify $\cS^{\mathrm{sp}}_{\mathbb{C}(\hat{q})}(\Sigma_g, \SL_3)$ directly in the \cite[\S 3]{FS22} convention with $\End_{\mathrm{Sk}_{\mathcal{V}_{\mathbb{C}(\hat{q})}(\SL_3)}(\Sigma_g)}(\emptyset_{\Sigma_g})$ and via vertical reflection $(x, t) \mapsto (x, 1 - t)$ on $\Sigma_g \times [0, 1]$ in the \cite[\S 5]{Kup96}, \cite[\S 9]{SW07} convention, and identify $\cS^{\mathrm{sp}}_{\mathbb{C}(\hat{q})}(\Sigma_g, G_2)$ directly,
\[
\cS^{\mathrm{sp}}_{\mathbb{C}(\hat{q})}(\Sigma_g, \SL_3) \;\xrightarrow{\;\;\sim\;\;}\; \End_{\mathrm{Sk}_{\mathcal{V}_{\mathbb{C}(\hat{q})}(\SL_3)}(\Sigma_g)}(\emptyset_{\Sigma_g})^{\mathrm{op}}, \qquad
\cS^{\mathrm{sp}}_{\mathbb{C}(\hat{q})}(\Sigma_g, G_2) \;\xrightarrow{\;\;\sim\;\;}\; \End_{\mathrm{Sk}_{\mathcal{V}_{\mathbb{C}(\hat{q})}(G_2)}(\Sigma_g)}(\emptyset_{\Sigma_g}),
\]
while for $G = \Sp_4$, \cite[\S 3, \S 4, \S 5, Thm.~5.1, \S 6.2, Thm.~6.9]{Kup96} and \cite[Thm.~9.2(3), Cor.~9.3]{SW07} with vertical reflection and the spin-structure unit-tangent mod-$2$ cycle isomorphism of Section~\ref{subsec:unicity-proof} \cite[Thm.~1]{Bar99}, \cite[\S 4.4]{GJS25} identify
\[
\cS^{\mathrm{sp}}_{\mathbb{C}(\hat{q})}(\Sigma_g, \Sp_4) \;\xrightarrow{\;\;\sim\;\;}\; \End_{\mathrm{Sk}_{\mathcal{V}^{\mathrm{uni}}_{\mathbb{C}(\hat{q})}(\Sp_4)}(\Sigma_g)}(\emptyset_{\Sigma_g})^{\mathrm{op}} \;\xrightarrow{\;\;\sim\;\;}\; \End_{\mathrm{Sk}_{\mathcal{V}_{\mathbb{C}(\hat{q})}(\Sp_4)}(\Sigma_g)}(\emptyset_{\Sigma_g})^{\mathrm{op}},
\]
where $\mathcal{V}^{\mathrm{uni}}_{\mathbb{C}(\hat{q})}(\Sp_4)$ twists the pivotal element $L_{-2\rho_{\mathrm{wt}}}$ of $\mathcal{V}_{\mathbb{C}(\hat{q})}(\Sp_4)$ by the central $Z(\Sp_4)$-parity $(-1)^{|X|}$.

Thus $\cS^{\mathrm{sp}}_{\mathbb{C}(\hat{q})}(\Sigma_g, G)$ is isomorphic as a $\mathbb{C}(\hat{q})$-algebra to $\cA^{\mathrm{GJS}}_{\mathbb{C}(\hat{q})}(\Sigma_g, G)^{\mathrm{op}}$ or $\cA^{\mathrm{GJS}}_{\mathbb{C}(\hat{q})}(\Sigma_g, G)$, hence is a domain of filtration growth $\dim_{\mathbb{C}(\hat{q})}(F_d) \le C d^m$ by Theorem~\ref{thm:generic-ore}. Since $\cS^{\mathrm{sp}}_{\mathbb{C}(\hat{q})}(\Sigma_g, G) = \cS^{\mathrm{sp}}_{F_0(\hat{q})}(\Sigma_g, G) \otimes_{F_0(\hat{q})} \mathbb{C}(\hat{q})$, the same base-change dimension bound as in~{\rm(i)} makes $\cS^{\mathrm{sp}}_{F_0(\hat{q})}(\Sigma_g, G)$ a two-sided Ore domain, so $ab \neq 0$ and there exist nonzero elements $u_0, v_0, u'_0, v'_0 \in \cS^{\mathrm{sp}}_{F_0(\hat{q})}(\Sigma_g, G)$ with $a u_0 = b v_0 \neq 0$ and $u'_0 a = v'_0 b \neq 0$. Clearing a common nonzero denominator in $(R_0)_G \setminus \{0\} \subseteq R_G \setminus \{0\}$ from the $\mathfrak{B}_G(\Sigma_g)$-expansions of $u_0, v_0, u'_0, v'_0$ produces nonzero elements $u, v, u', v' \in \cS_{R_G}(\Sigma_g, G)$ satisfying
\[
a u = b v \neq 0, \qquad
u' a = v' b \neq 0.
\]
Thus $\cS_{R_G}(\Sigma_g, G)$ is a two-sided Ore domain.

Finally, set $\ell_{\SL_3} = 2$, $\ell_{\Sp_4} = 4$, and $\ell_{G_2} = 2$. Because $\hat{q}^{\ell_G}$ and $\delta_G(\hat{q})$ lie in $(R_G^\circ)^\times$, one has $R_G = \bigoplus_{j=0}^{\ell_G - 1} \hat{q}^j R_G^\circ$ and hence a central $\mathbb{Z}/\ell_G\mathbb{Z}$-graded decomposition
\[
\cS_{R_G}(\Sigma_g, G) = \bigoplus_{j=0}^{\ell_G - 1} \hat{q}^j \cS_{R_G^\circ}(\Sigma_g, G).
\]
In particular, $\cS_{R_G^\circ}(\Sigma_g, G) \subseteq \cS_{R_G}(\Sigma_g, G)$ has no zero divisors. For any nonzero $a, b \in \cS_{R_G^\circ}(\Sigma_g, G)$, choose nonzero $u = \sum_{j=0}^{\ell_G - 1} \hat{q}^j u_j$ and $v = \sum_{j=0}^{\ell_G - 1} \hat{q}^j v_j$ in $\cS_{R_G}(\Sigma_g, G)$ with $u_j, v_j \in \cS_{R_G^\circ}(\Sigma_g, G)$ such that $a u = b v \neq 0$. Comparing homogeneous $\mathbb{Z}/\ell_G\mathbb{Z}$-components gives $a u_j = b v_j$ for all $0 \le j < \ell_G$; picking $j$ with $u_j \neq 0$ forces $a u_j = b v_j \neq 0$ and $v_j \neq 0$ in $\cS_{R_G^\circ}(\Sigma_g, G)$. The left Ore condition follows symmetrically, proving that $\cS_{R_G^\circ}(\Sigma_g, G)$ is also a two-sided Ore domain. This establishes~{\rm(ii)} and Theorem~A.
\end{proof}

\appendix

\section{Explicit Cauchon and cluster matrices in type~\texorpdfstring{$A$}{A}}\label{app:type-A-matrices}

In this appendix we carry out two explicit integer matrix computations in type~$A$ supplementing Section~\ref{sec:division}: the single-handle quantum-torus localization for $G = \SL_2$ used in Theorem~\ref{thm:root-of-unity-main} to establish $m_{\mathrm{Cau}}(\SL_2) = 1$ and $M_{\SL_2} = 2$, and the Smith normal form of Fock--Goncharov's single-pants cluster exchange matrix for $G = \SL_n$ for all $n \ge 3$. We follow the notation of Sections~\ref{subsec:MCM-proof}, \ref{subsec:cauchon-betti}, and~\ref{subsec:pants-pfaffian}.

\begin{lemma}\label{lem:sl2-single-handle}
For $G = \SL_2$, one has $m_{\mathrm{Cau}}(\SL_2) = 1$. For every odd integer $N \ge 3$ and every primitive $N$-th root of unity $\hat{\varepsilon}$, the single-handle localization \eqref{eq:single-handle-cauchon-iso} of Proposition~\ref{prop:single-handle-cauchon} holds with exponent matrix
\[
\widehat{B}_{\SL_2, 1} = \begin{pmatrix}
0 & 2 & -4 & 4 & -4 & 4 \\
-2 & 0 & -2 & 2 & 2 & -2 \\
4 & 2 & 0 & 8 & 0 & 0 \\
-4 & -2 & -8 & 0 & 0 & 0 \\
4 & -2 & 0 & 0 & 0 & -8 \\
-4 & 2 & 0 & 0 & 8 & 0
\end{pmatrix},
\]
whose skew normal form over $\mathbb{Z}$ is $\operatorname{diag}(2 J_2, 8 J_2, 8 J_2)$, with $d_0(\SL_2) = 8$ and $\bigl|\Pf(\widehat{B}_{\SL_2, 1})\bigr| = 2^7$.
\end{lemma}

\begin{proof}
For $G = \SL_2$, one has $d_{\SL_2} = 1$, $d_{\mathrm{wt}} = 2$, $q = \hat{q}^4$, $|\Phi_+| = 1$, and $m_{\mathrm{DCL}}(\SL_2) = 1$. In the four-step big-cell Ore presentation $(\bar{c}_1, \widehat{F}_1, \widetilde{e}^\flat_1, \bar{b}_1)$ in the proof of Proposition~\ref{prop:single-handle-cauchon}, one has $\delta_1 = 0$, $\delta_2(\bar{c}_1) = q^2 \in R_0$, $\delta_3(\bar{c}_1) = 0$, $\delta_3(\widehat{F}_1) = (1 - q^{-2})^{-1} K_1 \in R_0$, $\delta_4(\bar{c}_1) = \delta_4(\widehat{F}_1) = 0$, and $\delta_4(\widetilde{e}^\flat_1) = -q M_1 \in R_0$; hence $n_{\max, s} \le 1$ for $1 \le s \le 4$ and $m_{\mathrm{Cau}}(\SL_2) = 1$.

To obtain $\widehat{B}_{\SL_2, 1}$ explicitly, work over $\cA'_{\SL_2} = \mathbb{C}\bigl[\hat{q}^{\pm 1}, (\hat{q}^4 - \hat{q}^{-4})^{-1}, (1 - \hat{q}^8)^{-1}\bigr]$, whose inverted elements are nonzero at every primitive $N$-th root of unity $\hat{\varepsilon}$ of odd order $N \ge 3$. In the standard representation $V(\varpi) = \cA'_{\SL_2} e_1 \oplus \cA'_{\SL_2} e_2$ of $U_{\cA'_{\SL_2}}^{\mathrm{DK}}(\mathfrak{sl}_2)$ with highest-weight vector $e_1$ and $e_2 = F e_1$, the generators $L_\varpi^{\pm 1}, E, F$ satisfy
\[
L_\varpi E = \hat{q}^4 E L_\varpi, \qquad
L_\varpi F = \hat{q}^{-4} F L_\varpi, \qquad
E F - F E = \frac{L_\varpi^2 - L_\varpi^{-2}}{\hat{q}^4 - \hat{q}^{-4}},
\]
act by $L_\varpi e_1 = \hat{q}^2 e_1$, $L_\varpi e_2 = \hat{q}^{-2} e_2$, $E e_2 = e_1$, $F e_1 = e_2$, and $E e_1 = F e_2 = 0$, and carry Lusztig's coproduct
\[
\Delta(L_\varpi) = L_\varpi \otimes L_\varpi, \qquad
\Delta(E) = E \otimes 1 + L_\varpi^2 \otimes E, \qquad
\Delta(F) = F \otimes L_\varpi^{-2} + 1 \otimes F.
\]

Write $T = \begin{pmatrix} a & b \\ c & d \end{pmatrix}$ for the FRT matrix of $\cO_{\cA'_{\SL_2}}(\SL_2)$. On the opposite big cell $\SL_{2, -}^\circ = B_+ B_- = \{d \neq 0\}$, the relations $b d = \hat{q}^4 d b$, $c d = \hat{q}^4 d c$, $b c = c b$, and $d a - \hat{q}^{-4} b c = 1$ give $a = d^{-1} + b d^{-1} c$. Under the left translation action $u \triangleright T_{ij} = \sum_{k=1}^2 T_{ik} (u)_{kj}$, the smash product $\cO_{\cA'_{\SL_2}}(\SL_{2, -}^\circ) \# U_{\cA'_{\SL_2}}^{\mathrm{DK}}(\mathfrak{sl}_2)$ is generated over $\cA'_{\SL_2}$ by $d^{\pm 1}, L_\varpi^{\pm 1}, b, c, E, F$ with cross-relations
\begin{gather*}
L_\varpi d = \hat{q}^{-2} d L_\varpi, \qquad
L_\varpi b = \hat{q}^{-2} b L_\varpi, \qquad
L_\varpi c = \hat{q}^2 c L_\varpi, \\
E c = \hat{q}^4 c E, \qquad
E d = c + \hat{q}^{-4} d E, \qquad
E b = d^{-1} + b d^{-1} c + \hat{q}^{-4} b E, \\
F d = d F, \qquad
F b = b F, \qquad
F c = c F + d L_\varpi^{-2}.
\end{gather*}
Define
\[
\widetilde{e} = d E - (\hat{q}^4 - \hat{q}^{-4})^{-1} c, \qquad
\widetilde{f} = \hat{q}^{-4} d^{-1} F L_\varpi^2.
\]
By $d b = \hat{q}^{-4} b d$ and $\hat{q}^{-4} - (\hat{q}^4 - \hat{q}^{-4})^{-1} = -\hat{q}^{-8}(\hat{q}^4 - \hat{q}^{-4})^{-1}$, direct substitution cancels $b d^{-1} c$ in $\widetilde{e} b$ and yields
\begin{gather*}
\widetilde{e} d = \hat{q}^{-4} d \widetilde{e}, \qquad
\widetilde{e} L_\varpi = \hat{q}^{-2} L_\varpi \widetilde{e}, \qquad
\widetilde{e} c = c \widetilde{e}, \qquad
\widetilde{e} b = \hat{q}^{-8} b \widetilde{e} + 1, \\
\widetilde{f} d = \hat{q}^{-4} d \widetilde{f}, \qquad
\widetilde{f} L_\varpi = \hat{q}^2 L_\varpi \widetilde{f}, \qquad
\widetilde{f} b = b \widetilde{f}, \qquad
\widetilde{f} c = \hat{q}^8 c \widetilde{f} + 1, \\
\widetilde{e} \widetilde{f} = \widetilde{f} \widetilde{e} + (\hat{q}^4 - \hat{q}^{-4})^{-1} L_\varpi^4.
\end{gather*}

Adjoining $c, b, \widetilde{e}, \widetilde{f}$ in order to $\cA'_{\SL_2}[d^{\pm 1}, L_\varpi^{\pm 1}]$ presents $\cO_{\cA'_{\SL_2}}(\SL_{2, -}^\circ) \# U_{\cA'_{\SL_2}}^{\mathrm{DK}}(\mathfrak{sl}_2)$ and its specialization at $\hat{q} = \hat{\varepsilon}$ as four-step iterated skew polynomial domains. In the division ring of fractions over $\cA'_{\SL_2}$, where leading $\widetilde{e}$- and $\widetilde{f}$-degrees make $\widetilde{e}, \tilde{b}, \tilde{f}, \tilde{c}$ nonzero, set
\begin{gather*}
\tilde{b} = b - (1 - \hat{q}^{-8})^{-1} \widetilde{e}^{-1}, \qquad
\tilde{f} = \widetilde{f} + \frac{\hat{q}^4}{(1 - \hat{q}^8)^2}\, \widetilde{e}^{-1} L_\varpi^4 - \frac{\hat{q}^4}{(1 - \hat{q}^8)^3}\, \tilde{b}^{-1} \widetilde{e}^{-2} L_\varpi^4, \\
\tilde{c} = c - (1 - \hat{q}^8)^{-1} \tilde{f}^{-1}.
\end{gather*}
Since
\[
\tilde{b} \widetilde{e} = \hat{q}^8 \widetilde{e} \tilde{b}, \qquad
L_\varpi^4 \widetilde{e} = \hat{q}^8 \widetilde{e} L_\varpi^4, \qquad
\tilde{b} L_\varpi^4 = \hat{q}^8 L_\varpi^4 \tilde{b}, \qquad
\tilde{b} \widetilde{f} - \widetilde{f} \tilde{b} = \frac{\hat{q}^4}{(1 - \hat{q}^8)^2}\, \widetilde{e}^{-2} L_\varpi^4,
\]
the term $\tilde{b}^{-1} \widetilde{e}^{-2} L_\varpi^4$ commutes with $\widetilde{e}$ while $\widetilde{e}^{-1} L_\varpi^4$ commutes with $\tilde{b}$, so $\tilde{f}$ commutes with both $\widetilde{e}$ and $\tilde{b}$ and still satisfies $\tilde{f} c = \hat{q}^8 c \tilde{f} + 1$. Because $\hat{\varepsilon}^{\pm 8} \neq 1$ is a primitive $N$-th root of unity with $\sum_{r=0}^{N-1} \hat{\varepsilon}^{\pm 8 r} = 0$, these relations and leading $\widetilde{e}$- and $\widetilde{f}$-degrees imply inductively at $\hat{q} = \hat{\varepsilon}$ that $\widetilde{e}^N, \tilde{b}^N, \tilde{f}^N, \tilde{c}^N$ are nonzero and central upon successively inverting the preceding $N$-th powers, where the above formulas define
\[
(Y_1, Y_2, Y_3, Y_4, Y_5, Y_6) = (d, L_\varpi, \tilde{b}, \widetilde{e}, \tilde{c}, \tilde{f}), \qquad
Y_i Y_j = \hat{\varepsilon}^{(\widehat{B}_{\SL_2, 1})_{ij}} Y_j Y_i,
\]
with the stated exponent matrix $\widehat{B}_{\SL_2, 1}$ lifted from $Y_i Y_j = \hat{q}^{(\widehat{B}_{\SL_2, 1})_{ij}} Y_j Y_i$.

At $\hat{q} = \hat{\varepsilon}$, $\Fr^*(\Delta_1^-) = d^N$ gives $d^{-1} = d^{N - 1}\Fr^*(\Delta_1^-)^{-1} \in \cO_\varepsilon(\SL_{2, -}^\circ)$, while $\alpha_1 = 2\varpi \in 2P$ makes $U_\varepsilon^{\mathrm{DK}, \mathrm{ev}}(\mathfrak{sl}_2)$ closed under $\Delta$ so that $\varrho_\varepsilon^\circ$ identifies $\Gamma\bigl(U_{\mathrm{big}}, \cD_\varepsilon(\SL_2)\bigr)$ with the central localization of the even smash-product domain $\cO_\varepsilon(\SL_{2, -}^\circ) \# U_\varepsilon^{\mathrm{DK}, \mathrm{ev}}(\mathfrak{sl}_2)$ along the dense open subvariety $U_{\mathrm{big}} = (\SL_{2, -}^\circ \times \SL_2^\circ) \cap V_1^\circ \subseteq \SL_{2, -}^\circ \times \SL_2^\circ$. Since $E, \widetilde{F} \in U_\varepsilon^{\mathrm{DK}, \mathrm{ev}}(\mathfrak{sl}_2)$ for $\widetilde{F} = F L_\varpi^{-2}$, the identities $L_\varpi^2 = L_{2\varpi}$, $L_\varpi^4 = L_{2\varpi}^2$, and $F L_\varpi^2 = \widetilde{F} L_{2\varpi}^2$ place $\widetilde{e}, \widetilde{f}$ in $\cO_\varepsilon(\SL_{2, -}^\circ) \# U_\varepsilon^{\mathrm{DK}, \mathrm{ev}}(\mathfrak{sl}_2)$ and $\tilde{b}, \tilde{f}, \tilde{c}$ as nonzero elements of its successive central localizations. Because $\cD_\varepsilon(\SL_2)|_{V_1^\circ}$ is Azumaya over $V_1^\circ$ \cite[Thm.~1.1(2), Prop.~4.3, Thm.~4.5]{GJS25} with $Z\bigl(\Gamma(U_{\mathrm{big}}, \cD_\varepsilon(\SL_2))\bigr) = \cO(U_{\mathrm{big}})$ and each localization stage is a domain, the central $N$-th powers $\widetilde{e}^N, \tilde{b}^N, \tilde{f}^N, \tilde{c}^N$ are nonzero in successive localizations of $\cO(U_{\mathrm{big}})$ and hence lie in $\mathbb{C}(U_{\mathrm{big}})^\times = \mathbb{C}(\SL_{2, -}^\circ \times \SL_2^\circ)^\times$.

Choosing a nonempty principal affine open $W_1 \subseteq U_{\mathrm{big}}$ on which $\widetilde{e}^N, \tilde{b}^N, \tilde{f}^N, \tilde{c}^N$ are regular units and forming its $2$-sheeted \'etale cover $\pi_1 \colon \widetilde{W}_1 \to W_1$, where $p_2^*(\Delta_1)^{-1}$ corresponds under $\varrho_\varepsilon^\circ \circ \Fr^*$ to $L_{2\varpi}^N$ so that $y_2 = z_{2, 1}^{-1}$ in Section~\ref{subsec:cauchon-betti} and
\[
y_2^2 = p_2^*(\Delta_1)^{-1}, \qquad
L_\varpi = y_2 L_{2\varpi}^{-(N - 1)/2}, \qquad
y_i = Y_i^N \in \cO(\widetilde{W}_1)^\times \quad (1 \le i \le 6),
\] sending the central Laurent generators $Y_i^{\pm N}$ of $\cT_{\widehat{B}_{\SL_2, 1}}(\hat{\varepsilon})$ to $y_i^{\pm 1} \in \cO(\widetilde{W}_1)^\times$ and inverting the triangular substitutions above reconstructs $c, b, \widetilde{f}$, $\widetilde{F} = \hat{\varepsilon}^4 Y_1 \widetilde{f} Y_2^{-4}$, $E$, and $a$ from $Y_1^{\pm 1}, \dots, Y_6^{\pm 1}$, so the induced $\cO(\widetilde{W}_1)$-algebra map from the right-hand side of \eqref{eq:single-handle-cauchon-iso} to $\Gamma(\widetilde{W}_1, \pi_1^* \cD_\varepsilon(\SL_2))$ is a surjection between finitely generated projective $\cO(\widetilde{W}_1)$-modules of equal constant rank $N^6$; this surjection splits with rank-$0$ projective kernel and is therefore an isomorphism whose inverse yields \eqref{eq:single-handle-cauchon-iso}, with $\mathbb{C}(\widetilde{W}_1) = \mathbb{C}(y_1, \dots, y_6)$ as in Proposition~\ref{prop:single-handle-cauchon}{\rm(ii)}. Finally, the integer matrix
\[
P_0 = \begin{pmatrix}
1 & 0 & 0 & 0 & 0 & 0 \\
0 & 1 & 0 & 0 & 0 & 0 \\
-1 & 2 & 1 & 0 & 0 & 0 \\
0 & 0 & 1 & 1 & 0 & 0 \\
0 & 0 & 0 & 0 & 1 & 1 \\
1 & 2 & -1 & -1 & 1 & 0
\end{pmatrix} \in \GL_6(\mathbb{Z})
\]
has determinant $-1$ and satisfies $P_0 \widehat{B}_{\SL_2, 1} P_0^{\mathsf{T}} = \operatorname{diag}(2 J_2, 8 J_2, 8 J_2)$, giving $d_0(\SL_2) = 8$ and $\bigl|\Pf(\widehat{B}_{\SL_2, 1})\bigr| = 2 \cdot 8 \cdot 8 = 2^7$.
\end{proof}

Now let $G = \SL_n$ with $n \ge 3$, with notation as in Section~\ref{subsec:pants-pfaffian}. Realize the pair of pants $\Sigma_{0,3}$ by gluing two oriented ideal triangles $T_0 = (v_0, v_1, v_2)$ and $T_1 = (v_0, v_2, v_1)$ of opposite cyclic vertex orderings along all three ideal edges, and let $B_{\Sigma_{0,3}, \SL_n} \in \Mat_{(n^2 - 1) \times (n^2 - 1)}(\mathbb{Z})$ be Fock--Goncharov's amalgamated cluster Poisson exchange matrix \cite[\S\S 9--10]{FG06}.

\begin{proposition}\label{prop:pants-unimodular}
For every integer $n \ge 3$, the matrix $B_{\Sigma_{0,3}, \SL_n} \in \Mat_{(n^2 - 1) \times (n^2 - 1)}(\mathbb{Z})$ has rank $(n - 1)(n - 2)$, and all $(n - 1)(n - 2)$ of its nonzero Smith normal form invariant factors over $\mathbb{Z}$ are equal to $1$.
\end{proposition}

\begin{proof}
On the oriented ideal triangle $T_0 = (v_0, v_1, v_2)$, Fock--Goncharov's quiver vertices are the non-corner barycentric triples
\[
\bigl\{(a, b, c) \in \mathbb{Z}_{\ge 0}^3 \;:\; a + b + c = n,\ \max(a, b, c) < n\bigr\}, \qquad
\cI = \bigl\{(a, b, c) \in \mathbb{Z}_{\ge 1}^3 \;:\; a + b + c = n\bigr\},
\]
consisting of $m = \binom{n - 1}{2} = |\Phi_+| - r_{\SL_n}$ interior vertices $\cI$ and $3(n - 1)$ edge vertices $E$ where one coordinate vanishes. Under the convention that each unit arrow $u \to v$ contributes $+1$ to $(B_{T_0})_{u, v}$ and $-1$ to $(B_{T_0})_{v, u}$, Fock--Goncharov's single-triangle exchange matrix $B_{T_0}$ \cite[\S\S 9--10]{FG06} is the sum over all triples $(i, j, k) \in \mathbb{Z}_{\ge 0}^3$ with $i + j + k = n - 2$ of the oriented $3$-cycles
\[
(i, j + 1, k + 1) \longrightarrow (i + 1, j, k + 1) \longrightarrow (i + 1, j + 1, k) \longrightarrow (i, j + 1, k + 1)
\]
together with half-integer boundary arrows supported entirely in $E \times E$ along the three sides of $T_0$. Partition the $2m + 3(n - 1) = n^2 - 1$ vertices of $\Sigma_{0,3} = T_0 \cup T_1$ into the $m$ interior vertices $T_0^{\mathrm{int}}$ of $T_0$, the $m$ mirror interior vertices $T_1^{\mathrm{mir}}$ of $T_1$ carrying the same barycentric weights on $(v_0, v_1, v_2)$, and the $3(n - 1)$ shared edge vertices $E$. The boundary half-arrows do not meet $T_0^{\mathrm{int}}$, while gluing $T_1$ to $T_0$ along all three edges with the opposite orientation gives $B_{T_1}[E, E] = -B_{T_0}[E, E]$ in $B_{\Sigma_{0,3}, \SL_n} = B_{T_0} + B_{T_1}$, so $P = B_{T_0}[T_0^{\mathrm{int}}, T_0^{\mathrm{int}}]$ and $Q = B_{T_0}[T_0^{\mathrm{int}}, E]$ are determined strictly by the oriented $3$-cycles above and satisfy
\begin{gather*}
B_{\Sigma_{0,3}, \SL_n}[E, E] = 0, \qquad B_{\Sigma_{0,3}, \SL_n}[T_0^{\mathrm{int}}, T_1^{\mathrm{mir}}] = 0, \\
B_{\Sigma_{0,3}, \SL_n}[T_1^{\mathrm{mir}}, T_1^{\mathrm{mir}}] = -P, \qquad B_{\Sigma_{0,3}, \SL_n}[T_1^{\mathrm{mir}}, E] = -Q.
\end{gather*}
Under the unimodular $\GL_{n^2 - 1}(\mathbb{Z})$ basis change replacing $T_1^{\mathrm{mir}}$ by $T_0^{\mathrm{int}} + T_1^{\mathrm{mir}}$, the matrix $B_{\Sigma_{0,3}, \SL_n}$ becomes congruent over $\mathbb{Z}$ to
\[
\begin{pmatrix} P & \widetilde{Q} \\ -\widetilde{Q}^{\mathsf{T}} & 0 \end{pmatrix}, \qquad
\widetilde{Q} = \begin{pmatrix} P & Q \end{pmatrix} = B_{T_0}\bigl[T_0^{\mathrm{int}},\, T_0^{\mathrm{int}} \cup E\bigr] \in \Mat_{m \times (m + 3n - 3)}(\mathbb{Z}).
\]

Equip $\cI$ with the total order sorting $a$ in ascending order and breaking ties by $c$ in descending order, and define the injective map $\phi \colon \cI \to T_0^{\mathrm{int}} \cup E$ by $\phi(a, b, c) = (a - 1, b, c + 1)$, which never hits a corner since $b \ge 1$ and $c + 1 \ge 2$. For any $(a, b, c) \in \cI$, the three $3$-cycles containing $(a, b, c)$, indexed by $(i, j, k) \in \{(a, b - 1, c - 1),\, (a - 1, b, c - 1),\, (a - 1, b - 1, c)\}$, give at most six nonzero entries in row $(a, b, c)$ of $\widetilde{Q}$: entries at $(a + 1, b - 1, c)$ and $(a + 1, b, c - 1)$, entries at $(a, b + 1, c - 1)$ and $(a, b - 1, c + 1)$, an entry $-1$ at $(a - 1, b + 1, c)$, and an entry $+1$ at $(a - 1, b, c + 1) = \phi(a, b, c)$. Whenever $\phi(\tilde{a}, \tilde{b}, \tilde{c}) = (\tilde{a} - 1, \tilde{b}, \tilde{c} + 1)$ coincides with one of the five off-diagonal neighbors of $(a, b, c)$, either $\tilde{a} \in \{a + 1, a + 2\} > a$, or $\tilde{a} = a$ and $\tilde{c} = c - 1 < c$; in every case $(\tilde{a}, \tilde{b}, \tilde{c})$ strictly follows $(a, b, c)$ in our total order on $\cI$. Hence the $m \times m$ submatrix $\widetilde{Q}[\cI, \phi(\cI)] \in \GL_m(\mathbb{Z})$ is upper-unitriangular with $+1$ along the diagonal, so choosing $R_1 \in \GL_{m + 3n - 3}(\mathbb{Z})$ with $\widetilde{Q} R_1 = (I_m \mid 0)$ and applying congruence by $\operatorname{diag}(I_m, R_1^{\mathsf{T}})$ reduces $\widetilde{Q}$ and $-\widetilde{Q}^{\mathsf{T}}$ to $(I_m \mid 0)$ and $(-I_m \mid 0)^{\mathsf{T}}$ without altering $P$, and writing the skew-symmetric integer matrix $P$ as $P = U - U^{\mathsf{T}}$ with $U \in \Mat_{m \times m}(\mathbb{Z})$ strictly upper-triangular eliminates $P$ via
\[
\begin{pmatrix} I_m & U \\ 0 & I_m \end{pmatrix}
\begin{pmatrix} P & I_m \\ -I_m & 0 \end{pmatrix}
\begin{pmatrix} I_m & 0 \\ U^{\mathsf{T}} & I_m \end{pmatrix}
= \begin{pmatrix} 0 & I_m \\ -I_m & 0 \end{pmatrix}.
\]
Thus $B_{\Sigma_{0,3}, \SL_n}$ has rank $2m = (n - 1)(n - 2)$ and all $2m$ of its nonzero Smith normal form invariant factors equal $1$.
\end{proof}

\begin{corollary}\label{cor:type-A-pfaffian}
For every integer $n \ge 2$, one may take $m_2(\SL_n) = 1$ with $\bigl|\Pf(B^{\mathrm{int}}_{\Sigma_{0,3}, \SL_n})\bigr| = 1$, contributing no prime divisors to $\widetilde{M}_{\SL_n}$ in \eqref{eq:MG-def}.
\end{corollary}

\begin{proof}
For $n = 2$, the matrix $B^{\mathrm{int}}_{\Sigma_{0,3}, \SL_2}$ is the empty $0 \times 0$ matrix of Pfaffian $1$; assume henceforth that $n \ge 3$. Indexing $\mathbf{u} = (u^{(1)}_1, \dots, u^{(1)}_{n - 1};\, u^{(2)}_1, \dots, u^{(2)}_{n - 2};\, \dots;\, u^{(n - 1)}_1) \in \mathbb{G}_m^{\binom{n}{2}}$ along the $n - 1$ blocks of the standard reduced expression $(1, \dots, n - 1;\, 1, \dots, n - 2;\, \dots;\, 1)$ of $w_0 \in S_n$ in Proposition~\ref{prop:single-pants-log} and writing $u^{(\epsilon, c)}_a$ for the components of $\mathbf{u}_{\mathrm{sl}}(\mathbf{v}^{(\epsilon)})$ with $u^{(\epsilon, 1)}_a = 1$ for $\epsilon \in \{0, 1\}$, identifying $(v_0, v_1, v_2)$ with the cuff flags $\bigl(B_{+, \ad},\, B_{-, \ad},\, \bar{u}_+^{(\epsilon)} B_{-, \ad}(\bar{u}_+^{(\epsilon)})^{-1}\bigr)$ at $(\partial_1, \partial_2, \partial_3)$ and expanding the solid flag minors of $x_{\mathbf{i}}(\mathbf{u})$ by column induction expresses Fock--Goncharov's interior triangle coordinates \cite[\S 9.2]{FG06} on $T_0$ and on the oppositely oriented mirror vertices $T_1^{\mathrm{mir}}$ of $T_1$ as
\[
X_{T_0;\, a, b, c} = \frac{u^{(0, c)}_a}{u^{(0, c + 1)}_a}, \qquad
X_{T_1;\, a, b, c} = \frac{u^{(1, c + 1)}_a}{u^{(1, c)}_a} \qquad ((a, b, c) \in \cI),
\]
while the $3(n - 1)$ edge cross-ratios \cite[\S 9.2]{FG06} across $\bar{g}_1, \bar{g}_2, \bar{g}_3$ equal $-\alpha_a(\bar{t}_k)^{\pm 1}$ times Laurent monomials in $(\mathbf{v}^{(0)}, \mathbf{v}^{(1)})$. Thus Fock--Goncharov's cluster torus $\mathbb{G}_{m, X}^{n^2 - 1}$ with coordinates $(X_1, \dots, X_{n^2 - 1})$ and the slice torus $\mathbb{G}_m^m \times \mathbb{G}_m^m \times T_{\ad}^3$ of Proposition~\ref{prop:single-pants-log} differ by negating the $3(n - 1)$ edge coordinates composed with a block-triangular monomial transformation in $\GL_{n^2 - 1}(\mathbb{Z})$. Because each cuff encircles two ideal edges so that the edge signs cancel pairwise in $\alpha_i(\bar{\mathbf{h}}_{\partial_k})$, the boundary Cartan holonomy morphism $\mathbb{G}_{m, X}^{n^2 - 1} \to T_{\ad}^3$ is a torus homomorphism whose exponent matrix $E_\partial \in \Mat_{3(n - 1) \times (n^2 - 1)}(\mathbb{Z})$ satisfies $\rk(E_\partial) = 3(n - 1) = (n^2 - 1) - \rk(B_{\Sigma_{0,3}, \SL_n})$ by Proposition~\ref{prop:pants-unimodular}. Since the boundary holonomies are Casimirs of $B_{\Sigma_{0,3}, \SL_n}$ \cite[\S\S 9--10]{FG06}, $E_\partial B_{\Sigma_{0,3}, \SL_n} = 0$ forces the saturated sublattices $\ker_{\mathbb{Z}}(E_\partial)$ and $\ker_{\mathbb{Z}}(B_{\Sigma_{0,3}, \SL_n})^\perp$ to coincide. Choosing $W \in \GL_{n^2 - 1}(\mathbb{Z})$ whose last $3(n - 1)$ rows form a $\mathbb{Z}$-basis of $\ker_{\mathbb{Z}}(B_{\Sigma_{0,3}, \SL_n})$ makes the first $2m$ columns of $W^{-1}$ a $\mathbb{Z}$-basis of $\ker_{\mathbb{Z}}(E_\partial)$ and block-diagonalizes $B_{\Sigma_{0,3}, \SL_n}$:
\[
E_\partial W^{-1} = \begin{pmatrix} 0 & \widetilde{H}_\partial \end{pmatrix}, \qquad
\tilde{x}^{\mathrm{int}}_s = \prod_{u=1}^{n^2 - 1} X_u^{W_{su}} \quad (1 \le s \le 2m), \qquad
W B_{\Sigma_{0,3}, \SL_n} W^{\mathsf{T}} = \operatorname{diag}(B_0^{\mathrm{int}}, 0),
\]
where Proposition~\ref{prop:pants-unimodular} gives $B_0^{\mathrm{int}} \in \GL_{2m}(\mathbb{Z})$ and $\Pf\bigl((B_0^{\mathrm{int}})^{-1}\bigr) = \pm 1$, and comparison with the coordinates $(\mathbf{x}^{\mathrm{int}}, \mathbf{z})$ of Proposition~\ref{prop:single-pants-log} yields $\dd\log \tilde{\mathbf{x}}^{\mathrm{int}} = U_{\mathrm{int}}\, \dd\log \mathbf{x}^{\mathrm{int}} + V_\partial\, \dd\log \mathbf{z}$ for integer matrices $U_{\mathrm{int}} \in \GL_{2m}(\mathbb{Z})$ and $V_\partial \in \Mat_{2m \times 3(n - 1)}(\mathbb{Z})$.

On $\Sigma_{0,3} = T_0 \cup T_1$, L\^e and Yu's quantum trace homomorphism over $\mathbb{C}[\hat{\omega}^{\pm 1}]$ at Sikora parameter $q_{\mathrm{Sik}} = \hat{\omega}^{2 n^2}$ maps $\cS^{\mathrm{LS}}_{\hat{\omega}}(\Sigma_{0,3}, \SL_n)$ into the $n$-th root quantum torus \cite[Thm.~1, \S\S 9.1--9.2, \S 11.1, Thm.~12.1]{LY23}
\[
\tilde{x}_u \tilde{x}_v = \hat{\omega}^{2 Q_{uv}} \tilde{x}_v \tilde{x}_u, \qquad
Q = 2 B_{\Sigma_{0,3}, \SL_n}, \qquad
X_u X_v = \hat{\omega}^{4 n^2 (B_{\Sigma_{0,3}, \SL_n})_{uv}} X_v X_u,
\]
in Fock--Goncharov's $\mathrm{PGL}_n$-coordinates $X_v = \tilde{x}_v^n$. Identifying $\Sigma_{0,3} \cong \operatorname{int}(P_1) \subset \Sigma_2$ via the first pair of pants $P_1 \subset \Sigma_2$ in Proposition~\ref{prop:pants-twist-chart} for $g = 2$, restrict a spin structure $\mathfrak{s}$ on $\Sigma_2$ to $\Sigma_{0,3}$ and define the untwisted tagged $n$-web algebra $\cS_{\hat{\omega}}(\Sigma_{0,3}, \SL_n)$ over $\mathbb{C}[\hat{\omega}^{\pm 1}]$ to equal $\cS^{\mathrm{LS}}_{\hat{\omega}}(\Sigma_{0,3}, \SL_n)$ for odd $n$ and to be its transport via the $\hat{\omega}$-independent spin-structure sign isomorphism $\tau_{\mathfrak{s}}$ of Section~\ref{subsec:unicity-proof} for even $n$; compare \cite[Thm.~1]{Bar99}, \cite[\S 1.1, \S 4.2]{LY23}. Because $\partial\Sigma_{0,3} = \varnothing$, every closed $n$-web on $\Sigma_{0,3}$ has equally many $n$-valent sinks and sources, and rescaling each $n$-valent sink by $(-1)^{\binom{n}{2}} \hat{\omega}^{n^3(n - 1)} \in \mathbb{C}[\hat{\omega}^{\pm 1}]^\times$ while fixing $n$-valent sources and framed oriented links matches the $\tau_{\mathfrak{s}}$-transported sink-source relation \cite[\S\S 3--4]{LS24}, \cite[\S 4.2]{LY23}, \cite[eq.~(58)]{KLW25} with \cite[Thm.~1(iii)]{Sik05} and eliminates all $n$-valent sinks and sources over $\mathbb{C}[\hat{\omega}^{\pm 1}]$, reducing $\cS_{\hat{\omega}}(\Sigma_{0,3}, \SL_n)$ to framed oriented links that generate $\cS_1(\Sigma_{0,3}, \SL_n) \xrightarrow{\sim} \mathbb{C}[\SL_n^2 /\!/ \SL_n]$ on $\pi_1(\Sigma_{0,3}) = F_2$ \cite[Thm.~3.7]{Sik01}, \cite[Cor.~20]{Sik05}.

At $\hat{\omega} = 1$, \cite[Thm.~1(i)]{LY23} identifies the quantum trace on $\cS^{\mathrm{LS}}_1(\Sigma_{0,3}, \SL_n)$ with Fock--Goncharov's $s_{\SL_n}$-twisted trace homomorphism normalizing $\mathrm{GL}_n(\mathbb{C}[X^{\pm 1}])$-monodromies by $(\det)^{-1/n}$ in $\tilde{x}_v = X_v^{1/n}$ \cite[\S 9]{FG06}, while for even $n$ the inverse isomorphism $\tau_{\mathfrak{s}, 1}^{-1}$ twists each framed oriented loop $\gamma$ by $(-1)^{\langle \chi_{\mathfrak{s}}, [\widehat{\gamma}] \rangle} \in \{\pm 1\}$ \cite[Thm.~1]{Bar99}, cancelling $s_{\SL_n} = -I_n$ on the unit-tangent fiber class $[UT_v\Sigma_{0,3}]$. Since both the $(\det)^{-1/n}$ scalar normalization and $\{\pm I_n\} \subseteq \mu_n = \ker(\SL_n \to \mathrm{PGL}_n)$ vanish in $\mathrm{PGL}_n = \mathrm{GL}_n / \mathbb{G}_m$, specialization at $\hat{\omega} = 1$ defines a dominant $n$-th root framing morphism
\[
\mathbb{G}_{m, \tilde{x}}^{n^2 - 1} \longrightarrow \SL_n^2 /\!/ \SL_n \longrightarrow \mathrm{PGL}_n^2 /\!/ \mathrm{PGL}_n = (\SL_n^2 /\!/ \SL_n) / \mu_n^2
\]
commuting over Fock--Goncharov's dominant chart $\mathbb{G}_{m, X}^{n^2 - 1} \to \mathrm{PGL}_n^2 /\!/ \mathrm{PGL}_n$ \cite[\S 9]{FG06}, because $\mathbb{G}_{m, \tilde{x}}^{n^2 - 1} \to \mathbb{G}_{m, X}^{n^2 - 1}$ is finite surjective and $\SL_n^2 /\!/ \SL_n \to \mathrm{PGL}_n^2 /\!/ \mathrm{PGL}_n$ is finite between irreducible varieties of dimension $n^2 - 1$.

Moreover, for any oriented Conway triple $(L_+, L_-, L_0)$ of positive crossing, negative crossing, and orientation-preserving smoothing in $\cS_{\hat{\omega}}(\Sigma_{0,3}, \SL_n) \otimes_{\mathbb{C}[\hat{\omega}^{\pm 1}]} \mathbb{C}[[\hbar]]$ at $\hat{\omega} = e^\hbar$, expanding the Conway skein relation \cite[Thm.~1(i)]{Sik05} at $q_{\mathrm{Sik}} = e^{2 n^2 \hbar}$ gives
\[
q_{\mathrm{Sik}}^{1/n} L_+ - q_{\mathrm{Sik}}^{-1/n} L_- = (q_{\mathrm{Sik}} - q_{\mathrm{Sik}}^{-1}) L_0, \qquad
L_+ - L_- = 4 n^2 \hbar\bigl(L_0 - n^{-1} L_+\bigr) + O(\hbar^2).
\]
Taking $\frac{1}{4 n^2 \hbar}[-,-]\big|_{\hbar = 0}$ therefore intertwines Turaev's topological loop-trace Poisson bracket \cite[Ch.~I, \S\S 2.2, 2.4, Thm.~3.3]{Tur91} up to sign along $\mathbb{C}(\SL_n^2 /\!/ \SL_n) \hookrightarrow \mathbb{C}(\mathbb{G}_{m, \tilde{x}}^{n^2 - 1})$ with
\[
\{\tilde{x}_u, \tilde{x}_v\} = n^{-2}(B_{\Sigma_{0,3}, \SL_n})_{uv} \tilde{x}_u \tilde{x}_v, \qquad
\{X_u, X_v\} = (B_{\Sigma_{0,3}, \SL_n})_{uv} X_u X_v,
\]
on $\mathbb{C}(\mathbb{G}_{m, X}^{n^2 - 1})$ \cite[\S\S 9--10]{FG06}.

Embed $\overline{\Sigma}_{0,3}$ as the first pair of pants $P_1 \subset \Sigma_2$ in Proposition~\ref{prop:pants-twist-chart} for $g = 2$ with all three theta-graph edges oriented out of $P_1$, where $\pi_1(P_1) \hookrightarrow \pi_1(\Sigma_2)$ is injective, $U_0 \to \mathrm{PGL}_n^2 /\!/ \mathrm{PGL}_n$ is dominant, and $\{-,-\}_{\mathrm{AB}}$ denotes the Poisson bracket on $U_0$ dual to $\omega_{\mathrm{AB}}$ for $\kappa_0(X, Y) = \operatorname{Tr}(X Y)$ under $\iota_{X_f}\omega_{\mathrm{AB}} = \dd f$ and $\{f, g\}_{\mathrm{AB}} = X_f(g)$. By \cite[p.~266, Thms.~3.5, 3.12]{Gol86} on the closed surface $\Sigma_2$, loops in $P_1 \subset \Sigma_2$ intersect inside $P_1$ and central $\mu_n^2$-twists on $\pi_1(P_1) = F_2$ preserve the trace bracket, so $\mathbb{C}(\mathrm{PGL}_n^2 /\!/ \mathrm{PGL}_n) = \mathbb{C}(\SL_n^2 /\!/ \SL_n)^{\mu_n^2} \hookrightarrow \mathbb{C}(U_0)$ is a $\{-,-\}_{\mathrm{AB}}$-closed subfield on which $\{-,-\}_{\mathrm{AB}}$ agrees up to sign with $\{X_u, X_v\} = (B_{\Sigma_{0,3}, \SL_n})_{uv} X_u X_v$. Inverting \eqref{eq:Omega-block} on the \'etale chart $p \colon U \to U_0$, where nonsingularity of $\widetilde{\mathcal{C}}$ forces the $(\hat{\mathbf{x}}, \hat{\mathbf{h}})$ and $(\hat{\mathbf{h}}, \hat{\mathbf{h}})$ blocks of $\Omega(\mathbf{u})^{-1}$ to vanish, makes $\mathbb{C}(\mathbb{G}_m^{2m} \times T^3) \subset \mathbb{C}(U)$ closed under $\{-,-\}_{\mathrm{AB}}$ with $\{\log x^{\mathrm{int}}_a, \log z_j\}_{\mathrm{AB}} = \{\log z_i, \log z_j\}_{\mathrm{AB}} = 0$ and $\{\log x^{\mathrm{int}}_a, \log x^{\mathrm{int}}_b\}_{\mathrm{AB}} = \bigl((B^{\mathrm{int}}_{\Sigma_{0,3}, \SL_n})^{-1}\bigr)_{ab}$ via $\dd\log x^{\mathrm{int}}_a = 2 d_{\mathrm{wt}}\, \dd\log \hat{x}^{(1)}_a$. Unique derivation extension across the finite separable tower $\mathbb{C}(\mathrm{PGL}_n^2 /\!/ \mathrm{PGL}_n) \hookrightarrow \mathbb{C}(\mathbb{G}_{m, X}^{n^2 - 1}) \hookrightarrow \mathbb{C}(\mathbb{G}_m^{2m} \times T^3)$ therefore yields, compare \cite[Thm.~1.1]{BK23},
\[
\{\log \tilde{x}^{\mathrm{int}}_s, \log \tilde{x}^{\mathrm{int}}_t\}_{\mathrm{AB}} = \pm (B_0^{\mathrm{int}})_{st}, \qquad
B^{\mathrm{int}}_{\Sigma_{0,3}, \SL_n} = \pm U_{\mathrm{int}}^{\mathsf{T}} (B_0^{\mathrm{int}})^{-1} U_{\mathrm{int}} \in \GL_{2m}(\mathbb{Z}),
\]
for all $n \ge 3$. Thus one may take $m_2(\SL_n) = 1$ with $\bigl|\Pf(B^{\mathrm{int}}_{\Sigma_{0,3}, \SL_n})\bigr| = 1$ for all $n \ge 2$.
\end{proof}

\addtocontents{toc}{\protect\setcounter{tocdepth}{-1}}
\section*{Declaration of generative AI and AI-assisted technologies}

During the preparation of this manuscript, the author used Google Gemini (Gemini~4) for English language polishing and \LaTeX{} formatting, and as an exploratory aid for testing proof strategies and cross-checking intermediate mathematical derivations. Every theorem, lemma, proof step, and cited reference in this paper has been independently checked, rigorously verified, and written out in full by the author, who takes full responsibility for the mathematical correctness, originality, and integrity of the final work.

\end{document}